\documentclass[11pt,reqno]{amsart}
\usepackage{amsmath,amssymb,amsthm}
\usepackage[margin=1.1in]{geometry}
\usepackage{microtype}
\usepackage[colorlinks=true,linkcolor=blue,citecolor=blue,urlcolor=blue]{hyperref}

\newtheorem{theorem}{Theorem}[section]
\newtheorem{proposition}[theorem]{Proposition}
\newtheorem{lemma}[theorem]{Lemma}
\newtheorem{corollary}[theorem]{Corollary}
\newtheorem*{maintheorem}{Main Theorem}
\theoremstyle{definition}
\newtheorem{definition}[theorem]{Definition}
\theoremstyle{remark}
\newtheorem{remark}[theorem]{Remark}

\newcommand{\CC}{\mathbb{C}}
\newcommand{\RR}{\mathbb{R}}
\newcommand{\ZZ}{\mathbb{Z}}
\newcommand{\cH}{\mathcal{H}}
\newcommand{\cW}{\mathcal{W}}
\newcommand{\tW}{\widetilde{\mathcal{W}}}
\newcommand{\cL}{\mathcal{L}}
\newcommand{\cD}{\mathcal{D}}
\newcommand{\fD}{\mathfrak{D}}
\newcommand{\tE}{\widetilde{E}}
\newcommand{\RePart}{\operatorname{Re}}
\DeclareMathOperator{\osc}{osc}
\newcommand{\ip}[2]{\langle #1,#2\rangle}
\newcommand{\dg}{\dagger}

\numberwithin{equation}{section}

\begin{document}
\title[Lawlor neck blow-ups for rational Lagrangian MCF in $\mathbb{C}^n$]{Lawlor neck blow-ups for rational Lagrangian mean curvature flow in $\mathbb{C}^n$}

\author[Chang]{Shu-Cheng Chang}
\address{Shanghai Institute for Mathematics and Interdisciplinary Sciences\\
Shanghai 200433\\ China}
\email{scchang@math.ntu.edu.tw}

\author[Qiu]{Hongbing Qiu}
\address{School of Mathematics and Statistics\\ Wuhan University\\
Wuhan 430072\\ China}
\email{hbqiu@whu.edu.cn}

\author[Zhang]{Liuyang Zhang}
\address{School of Mathematical Sciences\\ Chongqing University of Technology\\
Chongqing 400054\\ China}
\email{zhangliuyang@cqut.edu.cn}

\date{\today}
\begin{abstract}
Fix $n\ge 3$, and let $L_t$ be a mean curvature flow of closed, immersed, zero-Maslov, rational Lagrangians in $\CC^n$ which develops a curvature singularity at $(0,0)$. Suppose that one tangent flow there is a static union $W_0=P_1\cup P_2$ of transverse multiplicity-one planes with the same real Lagrangian angle, $P_1=U\RR^n$, $P_2=U\,\mathrm{diag}(e^{i\varphi_j})\RR^n$, where $U$ is unitary, $0<\varphi_j<\pi$, and $\sum_j\varphi_j=k\pi$. Without assuming equality in the Lawlor--Nance angle criterion, we show that $k\in\{1,n-1\}$, and that some Type II blow-up sequence converges locally smoothly, with multiplicity one, to a Lawlor neck asymptotic to $W_0$. In the Legendrian lift to a compact Sasakian quotient of $\mathrm{Heis}_n$, the corresponding contact rescalings converge locally smoothly to the lift of the neck, translating in the Reeb direction.
Independently of the flow, fix $n\ge 4$, and suppose that transverse $n$-planes $P,Q$ through $0$ are special Lagrangian with a common phase. If the index $k$, defined as above, satisfies $2\le k\le n-2$, then every boundaryless, locally integral $n$-current in $\CC^n$ which is special Lagrangian with that phase and has blow-down $[P]+[Q]$ is a translate of $[P]+[Q]$.
\end{abstract}
\maketitle
\tableofcontents

\section{Introduction}\label{sec:intro}

In Calabi--Yau manifolds, mean curvature flow preserves the Lagrangian
condition by a theorem of Smoczyk \cite{Sm}.  Thomas and Yau
\cite{Th,TY} proposed using this flow to deform a Lagrangian
submanifold into a special Lagrangian one under a stability condition.  Neves began studying singularities in
zero-Maslov flows.  He showed that, for bounded Lagrangian angle and
area ratios, the parabolic rescalings at a singular point subconverge to
finite unions of special Lagrangian cones whose angles do not depend on
the rescaling sequence \cite[Theorem~A]{Ne07}.  He also established that in general,
finite-time singularities are inevitable \cite{Ne13}.  The simplest
singularity in Joyce's speculative programme \cite{Jo15} connecting
Lagrangian mean curvature flow and surgery with Bridgeland stability of
the derived Fukaya categories is called a \emph{neck pinch}: a small
Lawlor neck \cite{La} connecting two almost planar sheets shrinks to a
point.

Asymptotically planar special Lagrangians and stationary cycles modelling such a pinch have been classified. In $\CC^n$ with $n\ge3$, Imagi, Joyce, and Oliveira dos Santos \cite[Theorem~1.1]{IJO} analysed closed (as subsets), embedded, exact special Lagrangians that are asymptotically conical at a rate $\rho<0$ to two transverse planes, as well as the expanders from \cite{JLT}. Jooho Lee \cite[Theorems~1.1 and~1.2]{JLee} studied the stationary integral cycles in the symmetric-angle case, where the Lawlor neck is the Lagrangian catenoid, as well as complete, smooth, embedded, oriented minimal submanifolds $M$ with $H^1(M;\RR)=0$ and the prescribed two-plane asymptotics. Li and Wang \cite[Theorem~1.1]{LiWa} classified all stationary integral $n$-cycles in $\RR^{2n}$ that are asymptotic as currents and as varifolds to a transverse pair of oriented planes with equality in the Lawlor--Nance angle criterion, without requiring exactness or smoothness. Finally, Lambert, Lotay, and Schulze \cite[Theorem~1.1]{LLS} proved the dichotomy between the planes and a Lawlor neck for exact, almost calibrated ancient solutions in $\CC^n$ with uniformly bounded area ratios and Lagrangian angle, whose blow-down is a transverse pair of multiplicity-one planes.

For the flow itself, Lotay, Schulze and Sz\'ekelyhidi \cite{LSS}
described two-plane neck pinches at the first singular time of
zero-Maslov rational flows in $\CC^2$ with uniform angle and area-ratio
bounds, as well as in compact Calabi--Yau surfaces. They showed that the
tangent flow is unique, that near the singular point the flow is
desingularized by a Lawlor neck pinching off, and that in the compact
ambient setting the flow can be continued past the singular time when
every singularity there is of this kind \cite[Theorems~1.1--1.2,
8.3]{LSS}. Stolarski and Su constructed non-compact, properly embedded,
exact, almost calibrated $\mathrm{SO}(n)$-invariant flows in $\CC^n$
forming finite-time Lawlor neck pinches at prescribed rates
$\sup|A|\asymp(T-t)^{-K/2}$, where $K\ge2$ is an integer for $n\ge4$ and
$K\in\{2,3,4\}$ for $n=3$ \cite[Theorem~1.1 and Remark~1]{StSu26a}. For
the admissible values $K\ge3$ the mean curvature stays uniformly bounded
\cite[Corollary~3.5]{StSu26b}; an informal compact immersed zero-Maslov
adaptation is discussed in \cite[Remarks~3 and~9]{StSu26a}. For exact
immersed flows in $\CC^n$ ($n\ge3$) with uniformly bounded Lagrangian
angle and area ratios, Li and Sz\'ekelyhidi \cite[Theorem~3]{LiSz}
proved that any curvature singularity with an equal-phase transverse
multiplicity-one two-plane tangent flow admits a Type~II blow-up
sequence converging to an exact Lawlor neck. They also anticipated an
extension of their methods to rational flows in compact Calabi--Yau
manifolds \cite[Remark~1]{LiSz}.

Closed Lagrangians in $\CC^n$ require a setting without any assumption on exactness or on almost calibration. Indeed, there is no exact closed embedded Lagrangian in $\CC^n$ due to Gromov's theorem \cite{Gr}. Furthermore, any closed Lagrangian $L$ in $\CC^n$ cannot be an almost calibrated Lagrangian because
$\int_L\cos(\theta-\theta_0)\,d\mathrm{vol}_L=0$
for any $\theta_0\in\RR$ as the special Lagrangian calibration $\RePart(e^{-i\theta_0}\Omega)$ is exact on $\CC^n$ \cite{HL}. Rational zero-Maslov Lagrangians, introduced by Neves \cite{Ne07}, form a natural family of closed Lagrangians with good compactness properties. The closed exact zero-Maslov immersions studied in \cite{LiSz} belong to this family. In this setting, we use contact geometry, as in our series of papers \cite{PI,PIIA,TP,PIII}, to remove the assumption of exactness. Indeed, we add the Reeb height $z=2\beta$ with $\beta$ a local primitive of the Liouville form. This allows us to obtain a Legendrian mean curvature flow in a compact Sasakian quotient of the Heisenberg group $\mathrm{Heis}_n$ from a rational zero-Maslov flow. In this situation, a single terminal Reeb fibre box provides one real Liouville primitive uniformly over all sufficiently late times and all sufficiently nearby centres. If a transverse multiplicity-one two-plane tangent flow has \emph{distinct} real angles, then near the point the flow consists of two smooth sheets with bounded curvature \cite[Corollary~4.13]{TP}. This completes, for closed flows in all dimensions, the $n=2$ statement sketched in \cite[Corollary~4.3]{Ne11}. In this paper we show that for $n\ge3$ in $\CC^n$, an \emph{equal-angle} transverse multiplicity-one two-plane tangent flow at a curvature singularity implies equality in the Lawlor--Nance angle criterion and produces a Type~II blow-up sequence converging to a Lawlor neck. Its Legendrian lift realizes the Reeb-translating neck alternative of \cite[Theorem~B]{PIII}.

\subsection{Setting and main results}\label{ss:result}

Fix $n\ge 3$ and $T_0>0$, and let $F\colon\Sigma\times[-T_0,0)\to\CC^n$ be a smooth mean curvature flow of Lagrangian immersions of a closed oriented $n$-manifold $\Sigma$.
Let $L_t=F_t(\Sigma)$. Suppose
\begin{itemize}
\item[(S1)] \emph{Zero Maslov class.} There is a smooth real valued function $\theta$ on $\Sigma\times[-T_0,0)$ such that
$F_t^*\Omega=e^{i\theta}\,d\mathrm{vol}_t$ where $\Omega=dz_1\wedge\dots\wedge dz_n$.
\item[(S2)] \emph{Rationality.} The periods of $F_t^*\lambda$ on $H_1(\Sigma;\ZZ)$ form a group $a_0\ZZ$ with $a_0\ge0$, where $\lambda$ is the Liouville form from Section~\ref{ss:conventions}.
\item[(S3)] \emph{Curvature singularity.} The second fundamental form is unbounded for all $\varrho>0$ on
$\{(p,t):|F_t(p)|<\varrho,\ -\varrho^2<t<0\}$.
\item[(S4)] \emph{Tangent flow of two planes with equal real angle.} There are transverse Lagrangian planes $P_1,P_2$ through the origin, a real number $\theta_0$, and scales $\sigma_i\to0$ such that, for each $t<0$, $\sigma_i^{-1}L_{\sigma_i^2t}$ converges as Radon measures to $\cH^n\llcorner(P_1\cup P_2)$, and
\[
    \lim_{i\to\infty}\int_{\sigma_i^{-1}L_{-\sigma_i^2}}
       |\theta-\theta_0|^2e^{-|x|^2/4}\,d\cH^n=0 .
  \]
\end{itemize}
Set $W_0=P_1\cup P_2$. According to Lemma~\ref{lem:lattice}, the period group in \textup{(S2)} is independent of $t$. Since $\Sigma$ is closed, the Lagrangian angle and the area ratios of $L_t$ are bounded (cf.~\eqref{eq:C0}). Therefore, \cite[Theorem~A]{Ne07} applies: the measure convergence in \textup{(S4)} takes place together with the convergence of the Lagrangian angle to a finite set of real constants. The integral condition in \textup{(S4)} means that these constants are equal to $\theta_0$.  In fact, under \textup{(S1)--(S3)}, once one tangent flow along $\sigma_i\to0$ is the static union of two transverse multiplicity-one Lagrangian planes as Radon measures, \cite[Proposition~4.1, Lemma~4.6 and Corollary~4.13]{TP} together with the weighted monotonicity formula \eqref{eq:huisken} for $f=|\theta-\theta_0|^2$ imply automatically that both planes carry a common real angle $\theta_0$ and that the Gaussian $L^2$ convergence in \textup{(S4)} holds. Assumption \textup{(S4)} concerns a single sequence of scales, so it requires no uniqueness of the tangent flow at $(0,0)$.

By Lemma~\ref{lem:angles}, we have a unitary map $U$ and angles
$0<\varphi_1\le\dots\le\varphi_n<\pi$ so that
\[
  P_1=U\RR^n,\qquad
  P_2=U\,\mathrm{diag}(e^{i\varphi_1},\dots,e^{i\varphi_n})\RR^n,\qquad
  \sum_{j=1}^n\varphi_j=k\pi
\]
where $1\le k\le n-1$ is a uniquely defined integer, called the \emph{index}
of the ordered pair $(P_1,P_2)$; the map $U$ does not have to be unique. Whenever
characterizing angles or currents such as $[P_1]+[P_2]$ are considered, $P_1$
and $P_2$ carry the orientations calibrated by $\RePart(e^{-i\theta_0}\Omega)$.
Switching $P_1$ and $P_2$ replaces $k$ by $n-k$. Nance \cite{Na} and Lawlor
\cite{La} showed that for oriented $n$-planes $P,Q$ in $\RR^{2n}$ intersecting
only at $0$, the current $[P]+[Q]$ is area minimizing if and only if their
characterizing angles $0<\theta_1\le\dots\le\theta_n$ (Section~\ref{ss:lawlor})
satisfy the \emph{Lawlor--Nance angle criterion}
$\theta_n\le\theta_1+\dots+\theta_{n-1}$. In the equality case, Lawlor
constructed the \emph{Lawlor necks}, which are asymptotic to $P\cup Q$ and, for
a suitable complex structure, have the same special Lagrangian phase as $P\cup Q$
\cite{La,HL,Jo15,IJO,LiWa}. Equality holds for $(P_1,P_2)$ if and only if
$k\in\{1,n-1\}$ (Lemma~\ref{lem:angles}; compare \cite[Lemma~5]{DLee}). In
contrast, when $n\ge4$, the indices $2\le k\le n-2$ give strict inequality and
do not allow an asymptotic Lawlor neck. We do not assume from the beginning that
the Lawlor--Nance angle criterion holds with equality.

\begin{maintheorem}\label{thm:main}
Assume \textup{(S1)--(S4)}, and let $k$ be the index of $(P_1,P_2)$.
\begin{itemize}
\item[(a)] $k\in\{1,n-1\}$; equivalently, the characterizing angles of
  $(P_1,P_2)$ satisfy $\theta_n=\theta_1+\dots+\theta_{n-1}$.  Thus, for
  $n\ge4$, a flow satisfying \textup{(S1)--(S3)} has no tangent flow at
  $(0,0)$ as in \textup{(S4)} whose index lies in $\{2,\dots,n-2\}$.
\item[(b)] There are points $z_m\to0$ in $\CC^n$, times $t_m\uparrow0$
  and scales $\Lambda_m\to\infty$ with
  \[
    \Lambda_m\sqrt{-t_m}\longrightarrow\infty
  \]
  such that $\Lambda_m(L_{t_m}-z_m)$ converges locally smoothly, with
  multiplicity one, to a Lawlor neck $N_\infty$ asymptotic to $W_0$.
  In particular $\sqrt{-t}\,\sup_{L_t}|A|$ is unbounded as $t\uparrow0$,
  so that the singularity at $(0,0)$ is of Type~II.
\end{itemize}
\end{maintheorem}

In this case, a Lawlor neck asymptotic to $W_0$ is interpreted as in Section~\ref{ss:lawlor}. Local smooth convergence with multiplicity one means that for every compact set $K\subset\CC^n$ and every $\ell$, the full parameter preimage of a neighbourhood of $K$ under $\Lambda_m(F_{t_m}-z_m)$ is, for all sufficiently large $m$, the normal graph of a section over an open subset of $N_\infty$ whose $C^\ell$ norm tends to zero (compare Proposition~\ref{prop:compactness}(4)). The neck occurs on the scale $\Lambda_m^{-1}=o(\sqrt{-t_m})$ in agreement with \cite[Conjecture~3.16]{Jo15}. The Main Theorem is the counterpart of \cite[Theorem~3]{LiSz} for closed rational flows, where part~(a) for exact flows is proven in \cite[Lemma~47]{LiSz}. This theorem produces a neck along a sequence of times $t_m\uparrow0$, without describing other times close to $0$ or deciding uniqueness of the tangent flow $W_0$ at $(0,0)$.

\begin{corollary}[The Main Theorem in the Heisenberg group]
\label{cor:legendrian-intro}
Assume \textup{(S1)--(S4)}, let $z_m$, $t_m$, $\Lambda_m$ and $N_\infty$
be the sequences and the neck constructed in the proof of the Main
Theorem, and let $\widehat F$ be the Legendrian lift
of the flow to a compact Sasakian quotient of the Heisenberg group
$\mathrm{Heis}_n=\CC^n\times\RR$, with Reeb coordinate $z=2\beta$
\cite[Lemma~4.2]{TP}.  Then there are points $q_m$ in the Reeb fibres
over $z_m$ such that the contact rescalings
\[
  s\longmapsto\delta_{\Lambda_m}\circ\Upsilon_{q_m}\circ
  \widehat F_{t_m+\Lambda_m^{-2}(s+1)}
\]
converge locally smoothly in $\mathrm{Heis}_n$, with multiplicity one,
to the Legendrian lift
\[
  \widehat N_s(x)=\bigl(x,\,2\beta_{N_\infty}(x)-4\theta_0(s+1)\bigr),
  \qquad x\in N_\infty,\ s<0,
\]
of $N_\infty$, where $\beta_{N_\infty}$ is a primitive of
$\lambda|_{N_\infty}$.  Here $\Upsilon_q$ is the contact normal chart
centred at $q$ \cite[Section~4.2]{TP} and
$\delta_\Lambda(x,z)=(\Lambda x,\Lambda^2z)$ is the contact dilation.
The horizontal component of the rescaled lift at time
$t=t_m+\Lambda_m^{-2}(s+1)$ is $\Lambda_m(F_t-z_m)$, and the
convergence is understood as in the Main Theorem: for every compact set
$K$ of horizontal points and every compact interval of $s$, the full
parameter preimage of a neighbourhood of $K$ under $\Lambda_m(F_t-z_m)$
is, for large $m$, a normal graph over an open subset of
$N_\infty$, and along it the rescaled heights converge; the vertical
centres $q_m$ normalize the heights at a fixed point of $N_\infty$.
The limit $(\widehat N_s)_{s<0}$ is a smooth Legendrian ancient solution
which is static in projection and translates in the Reeb direction with
velocity $-4\theta_0\,\partial_z$; it is the Lawlor neck alternative of
\cite[Theorem~B]{PIII} and \cite[Theorem~5.3(b)]{PIII}.
\end{corollary}

In Corollary~\ref{cor:legendrian-intro} (proved in Section~\ref{sec:ident} as Corollary~\ref{cor:legendrian}), points of $\mathrm{Heis}_n$ are written $(x,z)$ with Reeb coordinate $z$, not to be confused with the centres $z_m$. Part~(a) of the Main Theorem is automatic when $n=3$; when $n\ge4$ it rests on the following rigidity theorem for calibrated cycles (Proposition~\ref{prop:rigidity}), which is independent of the flow. In what follows $\eta_\lambda(x)=x/\lambda$.

\begin{theorem}[Strict-interval calibrated rigidity]
\label{thm:rigidity-intro}
Let $n\ge4$ and $\Phi_0=\RePart(e^{-i\theta_0}\Omega)$ with
$\theta_0\in\RR$, and let $T$ be a locally integral $n$-current in
$\CC^n$, with locally finite mass and $\partial T=0$, which is
calibrated by $\Phi_0$.  Suppose that for
one sequence $\lambda_i\to\infty$
\[
  (\eta_{\lambda_i})_\#T\longrightarrow[P_1]+[P_2]
  \qquad\text{as currents},
\]
where $P_1,P_2$ are oriented $n$-planes in $\CC^n$ with
$P_1\cap P_2=\{0\}$.  Then $P_1$ and $P_2$ are calibrated by $\Phi_0$.
If, moreover, the index $k$ of $(P_1,P_2)$ satisfies $2\le k\le n-2$,
then $T=[P_1+c]+[P_2+c]$ for some $c\in\CC^n$.
\end{theorem}

Theorem~\ref{thm:rigidity-intro} requires no regularity, exactness, or smooth approximation. This contrasts with \cite[Corollary~2.18]{IJO}, where Lagrangian Floer cohomology rules out $2\le k\le n-2$ for smooth, embedded, exact special Lagrangians asymptotic at a negative rate to the transverse pair. When $2\le k\le n-2$, the proof pairs $\Phi_0$ with a distinct torus calibration of Morgan and Nance \cite{Na} built from unit imaginary quaternions and deduces double calibration by an asymptotic comparison after \cite[Section~3]{JLee}. It then combines a mixed-derivative constraint on the generating function of an end with analyticity of its Kelvin transform and Almgren's regularity theorem \cite[Theorem~0.3]{DLS} to split off a planar sheet. The classification of general stationary cycles under the strict inequality is a different question, which Li and Wang announce for forthcoming work \cite{LiWa}.

To establish the Main Theorem, we adapt the contradiction argument of
\cite[Sections~3, 4 and~6]{LiSz} to yield graphical persistence at
moving centres (Theorem~\ref{thm:persistence}). That scheme is a
parabolic counterpart of the Allard--Almgren approach \cite{AA}, resting
on Huisken's monotonicity formula \cite{Hu,Ec} and White's local
regularity theorem \cite{Wh} in the style of \cite{Si83,Si85,CM15,CS}.
Under the hypothesis of no good blow-up sequence (hypothesis \textup{(N)}
of Definition~\ref{def:good}), we combine a three-annulus slice estimate
(Proposition~\ref{prop:slice}, cf.\ \cite[Lemma~3.3]{Si85} and \cite{Ed}
for minimal hypersurfaces) with a two-point Reeb-height comparison
following \cite{Ne07,LSS,LiSz} inside the terminal Reeb fibre box
(Lemmas~\ref{lem:fibrebox} and~\ref{lem:twopoint}).  From this, we
show that the blow-up limits at moving centres with a fixed small
decrease in Gaussian density are graphical outside the unit ball;
Theorem~\ref{thm:rigidity-intro} excludes $2\le k\le n-2$ for the index
of $W_0$, whether or not \textup{(N)} holds.  We then use
\cite[Theorem~1.1]{LiWa} together with the unit-scale density bound to
show that the moving-centre limits cannot be translated plane pairs.
Compactness of Lawlor necks (Lemma~\ref{lem:neckcompact}) and a diagonal
argument then contradict \textup{(N)}.
Lemma~\ref{lem:typeII} provides the Type~II scale improvement for a good
sequence.

\begin{remark}[Immersed flows]\label{rem:immersed}
A flow consisting near $0$ of two smooth sheets which cross transversely with equal real angle and remain smooth up to $t=0$ also verifies \textup{(S4)}, but no singularity occurs. This is prevented by assumption \textup{(S3)}. Besides its application in Lemma~\ref{lem:fibrebox} to locate the terminal Reeb fibre box via \cite[Corollary~4.9(1)]{TP}, it is applied in Proposition~\ref{prop:regular} to exclude rescaled times $\tau_i\to\infty$ with vanishing conicality radii, $r_{\tau_i}=0$ (see Definition~\ref{def:rtau}). Otherwise, invoking White's theorem separately for each sheet, as in \cite[Corollary~4.3]{Ne11}, would imply regularity near $(0,0)$.
\end{remark}

\subsection*{Organization of the paper}
\phantomsection\label{ss:strategy}

Section~\ref{sec:prelim} sets out the conventions and constant
dependencies, constructs the terminal Reeb fibre box, proves phase
pinching and blow-up compactness, and recalls Lawlor necks and the
theorem of Li and Wang.  Section~\ref{sec:slice} establishes the short
paths through the core, the slice estimate and the oscillation bound for
the primitive, which Section~\ref{sec:decay} combines with non-concentration
and a three-annulus property along the rescaled flow to prove graphical
persistence under~\textup{(N)}.  Section~\ref{sec:centres} analyses fixed
and moving centres and rules out zero conicality radii via \textup{(S3)}.
Section~\ref{sec:ident} proves Theorem~\ref{thm:rigidity-intro},
identifies the blow-up limits, and completes the proofs of the Main
Theorem and Corollary~\ref{cor:legendrian-intro}, with a Floer-theoretic
alternative for part~(a) under~\textup{(N)} in
Remark~\ref{rem:floer-alt}.
\section{Preliminaries}\label{sec:prelim}

Throughout the paper we fix an integer $n\ge3$, the complex dimension of the ambient space $\CC^n$; constants may depend on $n$ without further mention.
$F\colon\Sigma\times[-T_0,0)\to\CC^n$ is the flow defined in the Introduction with $\partial_tF=H$. Assumptions \textup{(S1)--(S4)} are in force unless the contrary is stated.
Constants may also depend on the fixed flow $L_t$, for instance through the constant $C_0$ from \eqref{eq:C0} below; the pair $W_0$; the angle $\theta_0$; the period $a_0$; the size of the Reeb fibre box near the end point in Lemma~\ref{lem:fibrebox}; and the pinching radii $\sigma_0(\psi)$ in Proposition~\ref{prop:pinching}, measuring how rapidly angles concentrate in \textup{(S4)}. They can also depend on previously fixed quantities, but not on the centre or the scale of any rescaling.
In \cite{LiSz} and \cite{LSS} we refer to the numbering in the first arXiv version.

\subsection{Conventions}\label{ss:conventions}

\subsubsection*{Symplectic conventions}
Let $\omega(v,w)=\ip{Jv}{w}$ on $\CC^n=\RR^{2n}$ where $J$ is the complex structure.
\[
  \lambda_X(v)=\ip{JX}{v},\qquad d\lambda=2\omega .
\]
In particular, for constant vector fields $v,w$, $d\lambda(v,w)=\ip{Jv}{w}-\ip{Jw}{v}=2\ip{Jv}{w}$. For a Lagrangian immersion with Lagrangian angle $\theta$, the mean curvature vector is $H=J\nabla\theta$, and under the flow $(\partial_t-\Delta)\theta=0$; see \cite{HL,Sm,TY,Ne07}. Since $J$ sends the tangent bundle of a Lagrangian isometrically to the normal bundle, $(JX)^T=J(X^\perp)$. Hence, if $f$ is a local primitive of $\lambda$ on the immersion such that $df=\lambda$, then
\begin{equation}\label{eq:gradf}
  \nabla f=(JX)^T=J(X^\perp),\qquad |\nabla f|=|X^\perp|,\qquad
  \Delta f=\ip{JX}{H}.
\end{equation}
To prove the last identity, note that the tangential divergence of the linear vector field $JX$ is $\sum_i\ip{Je_i}{e_i}=0$, whereas the tangential divergence of a normal vector field $N$ is $-\ip{N}{H}$. By \cite{HL}, $\Phi_0=\RePart(e^{-i\theta_0}\Omega)$ is a closed $n$-form of comass one; on an oriented Lagrangian with Lagrangian angle $\theta$, its restriction is $\cos(\theta-\theta_0)$ times the volume form.

\subsubsection*{Immersed objects}
For an immersion $G\colon\Sigma\to\CC^n$ with range $L$, the integration of $L$ means integration in the parametrization domain, taking multiplicities into account: $\int_L f\,d\cH^n=\int_\Sigma f\,d\mathrm{vol}_{G^*g}$. The notations $\|L\|$ and $|L|$ stand for the corresponding Radon measure $G_\#(\mathrm{vol}_{G^*g})$ and the corresponding integral varifold, respectively. The corresponding integral current is $[L]=G_\#[\Sigma]$, which is a cycle because $\Sigma$ is closed. By the full preimage of a set $U\subset\CC^n$ we mean $G^{-1}(U)\subset\Sigma$. Denote $A_{R,r}=\{r<|x|<R\}$ and $\eta_R(x)=x/R$.

\subsubsection*{Gaussian densities and monotonicity}
Set
\[
  \rho_{x_0,t_0}(x,t)=\bigl(4\pi(t_0-t)\bigr)^{-n/2}
  \exp\Bigl(-\frac{|x-x_0|^2}{4(t_0-t)}\Bigr),\qquad t<t_0,
\]
and, for a Radon measure or an immersed submanifold $L$,
\[
  \Theta(L,x,r)=(4\pi r^2)^{-n/2}\int_L e^{-|z-x|^2/4r^2}\,d\cH^n(z),
  \qquad \Theta(L)=\Theta(L,0,1),
\]
so that $\Theta(L_t,x,r)=\int_{L_t} \rho_{x,t+r^2}(\cdot,t)\,d\cH^n$ and
$\Theta(W_0)=2$. We will employ the following four standard facts.

\begin{itemize}
\item[(T1)] \emph{Huisken's monotonicity formula} \cite{Hu}. Suppose
$f$ is a smooth function on $\Sigma\times[-T_0,0)$, then for $t<t_0$,
\begin{equation}\label{eq:huisken}
 \frac{d}{dt}\int_{L_t}f\rho_{x_0,t_0}\,d\cH^n
 =\int_{L_t}(\partial_tf-\Delta f)\rho_{x_0,t_0}\,d\cH^n
  -\int_{L_t}f\,\Bigl|H+\frac{(x-x_0)^\perp}{2(t_0-t)}\Bigr|^2
   \rho_{x_0,t_0}\,d\cH^n .
\end{equation}
In particular, $t\mapsto\Theta(L_t,x_0,\sqrt{t_0-t})$ is non-increasing.
Also if $f\ge0$, and $(\partial_t-\Delta)f\le0$, then for all
$(p_0,t_0)$ with $t_0<0$ and $t<t_0$, we have
\begin{equation}\label{eq:pointwise}
  f(p_0,t_0)\le\int_{L_t}f\,\rho_{F_{t_0}(p_0),t_0}(\cdot,t)\,d\cH^n ,
\end{equation}
since the right hand side is non-increasing in $t$ and converges to the
sum of $f(p,t_0)$ over the preimages $p$ of $F_{t_0}(p_0)$ under
$F_{t_0}$ for $t\uparrow t_0$.

\item[(T2)] \emph{Gaussian monotonicity for stationary varifolds.} If $V$
is a stationary integral $n$-varifold in $\RR^{2n}$ with
$\|V\|(B_\varrho(x))\le C\varrho^n$ for all $x$ and $\varrho$, then
\begin{equation}\label{eq:gaussmono}
 \frac{d}{dr}\Theta(V,x,r)=\frac{(4\pi r^2)^{-n/2}}{2r^3}
 \int|\pi_{S^\perp}(z-x)|^2e^{-|z-x|^2/4r^2}\,dV(z,S)\ \ge0 ,
\end{equation}
where $\pi_{S^\perp}$ is the projection to the orthogonal complement of
the plane $S$.  This is a consequence of checking the stationarity using
the vector field $(z-x)e^{-|z-x|^2/4r^2}$ cut off at infinity, and the
cut off parts will disappear in the limit by the area bound.  In
particular, if $\Theta(V,x,r_1)=\Theta(V,x,r_2)$ with some $r_1<r_2$,
then $\pi_{S^\perp}(z-x)=0$ for $V$-almost every $(z,S)$, and $V$ is a cone with
vertex $x$ \cite[\S19]{SiGMT}.

\item[(T3)] \emph{White's local regularity theorem} \cite{Wh}. There exist
$\varepsilon_W\in(0,1)$ and constants $C_k$ such that the following
holds. Consider a smooth mean curvature flow $(M_t)$ of closed immersed
$n$-manifolds in $\RR^{2n}$, defined for $t\in[t_0-5\varrho^2,t_0]$,
satisfying $\Theta(M_{t-\varrho^2},x,\varrho)\le1+\varepsilon_W$
for all $x\in B_{2\varrho}(x_0)$ and $t\in[t_0-4\varrho^2,t_0]$.
Then $|\nabla^kA|\le C_k\varrho^{-k-1}$ on $M_t\cap B_\varrho(x_0)$
for $t\in[t_0-\varrho^2,t_0]$ and any $k\ge0$. By
\eqref{eq:huisken}, the condition implies a bound on the Gaussian
density ratios for all scales $r\le\varrho$. As $r\downarrow0$, the
density at a space-time point in the controlled cylinder converges to
the number of parameter preimages of that point, each contributing
$1$. As $1+\varepsilon_W<2$, multiple preimages are ruled out. On the
open cylinder, the immersion of the closed parameter manifold is
proper, and the flow there has locally multiplicity one; thus White's
theorem can be applied.

\item[(T4)] \emph{Two-sheeted cones.} There exists
$\bar c_{\rm cone}>0$, depending on $W_0$, such that the following
holds for any $c_0\le\bar c_{\rm cone}$. Consider a stationary
integral $n$-varifold $V$ in $\RR^{2n}$ which is a cone with vertex
$0$, and let $V\llcorner A_{2,1}$ be a multiplicity-one
$c_0$-graph over $W_0$, see below for the definition. Then
$V=|P_1''|+|P_2''|$ for two $n$-planes through $0$, and
$\Theta(V,0,r)=2$ for all $r$.

Indeed $V=|C_1|+|C_2|$, where $C_j$ is the cone over the $j$-th sheet. The cones $C_j$ are smooth, disjoint outside of 0.
Each $|C_j|$ is stationary in $\RR^{2n}\setminus\{0\}$, and hence in
$\RR^{2n}$: for a test field $Y$ and a cut-off $\chi_\epsilon$
supported in $B_{2\epsilon}$ with $|D\chi_\epsilon|\le2/\epsilon$ we
have $|\delta|C_j|(Y)|=|\delta|C_j|(\chi_\epsilon Y)|\le C\epsilon^{n-1}\to0$. The density of $|C_j|$ at all scales is the $(n-1)$-dimensional
area of its link divided by the area $|S^{n-1}|$ of the unit sphere, which
is at most $1+Cc_0$. According to Allard's regularity theorem \cite{Al},
for small $c_0$ the cone $C_j$ is a $C^1$ submanifold in a neighbourhood of its
vertex, and a cone that is $C^1$ at its vertex is a plane.
\end{itemize}

\subsubsection*{Area and angle bounds}
Since $\Sigma$ is closed, the maximum principle for $\theta$ along with \eqref{eq:huisken} for $f\equiv1$ gives us a constant $C_0$ such that
\begin{equation}\label{eq:C0}
  |\theta|\le C_0,\qquad
  \cH^n\bigl(F_t^{-1}(B_r(x))\bigr)\le C_0r^n
  \quad\text{for all }x,\ r>0,\ t .
\end{equation}
Indeed,
$\Theta(L_t,x,r)\le\Theta(L_{-T_0},x,\sqrt{r^2+t+T_0})\le
\sup_{x,\varrho}\Theta(L_{-T_0},x,\varrho)<\infty$ because of the
closed immersed initial submanifold, and
$\cH^n(F_t^{-1}(B_r(x)))\le e^{1/4}(4\pi r^2)^{n/2}\Theta(L_t,x,r)$.
These estimates \eqref{eq:C0} are invariant under translations and parabolic
dilations. The area estimate is preserved under the limit of the weight
measures, including varifold limits, whereas the estimate on $\theta$ is
preserved under the limit of the measures on $\CC^n\times\RR$ obtained by
pushing the area measure forward from the parameter manifold under $(F_t,\theta)$; see
\cite{Ne07}. We will make use of these estimates by means of the following
tail estimate: if a Radon measure $m$ satisfies $m(B_\varrho(x))\le
C_0\varrho^n$, then
\begin{equation}\label{eq:tail}
  \int_{\{|z-x|>\varrho\}}e^{-|z-x|^2/8}\,dm(z)\le C_0\,\varpi(\varrho),
  \qquad
  \varpi(\varrho)=\sum_{k\ge0}(2^{k+1}\varrho)^n e^{-4^k\varrho^2/8}
  \xrightarrow[\varrho\to\infty]{}0 .
\end{equation}

\subsubsection*{Rescaled flows and the drift heat operator}
For $y\in\CC^n$, $S\le0$, $R>0$, the \emph{rescaled flow} of radius $R$
around $(y,S)$ is given by
$N_\tau=e^{\tau/2}R^{-1}(L_{S-R^2e^{-\tau}}-y)$.  Let
$r(\tau)=Re^{-\tau/2}$ and $t=S-r^2$.  Then the velocity of motion of a
fixed parameter point is $H+\frac12X$, where $H$ is the mean curvature of
$N_\tau$.  Let $u$ be a function defined on the rescaled flow.  Then we
define
\[
  \cD u=\partial_\tau u-\Delta u+\tfrac12X^T\cdot\nabla u ,
\]
where $\partial_\tau$ denotes the derivative with respect to the normal motion
$H+\frac12X^\perp$; equivalently, $\cD u=\partial_\tau|_p u-\Delta u$ with the
derivative taken at a fixed parameter point.  Thus $\cD
u=0$ if and only if $u$ corresponds to a solution to the heat equation
$(\partial_t-\Delta)w=0$ on the unrescaled flow.  In this case, we say
that $u$ is a solution of the \emph{drift heat equation}.

\subsubsection*{Graphs}
Let $W$ be a pair of planes through $0$ and $c>0$ small.  We say that
$L$ is a \emph{$c$-graph over $W$ on $A_{R,r}$} if the full parameter
preimage of $A_{R,r}$ is the graph $\{z+v(z):z\in U'\}$ of a normal
vector field $v$ over its projected domain $U'\subset W$, where
\[
  W\cap A_{(1-c)R,(1+c)r}\ \subset\ U'\ \subset\ W\cap A_{(1+c)R,(1-c)r},
  \qquad \sum_{k\le k_0}|z|^{k-1}|\nabla^kv|<c\ \text{ on }U',
\]
for a fixed integer $k_0\ge3$; compare \cite[Definition~22]{LiSz} and
the remark following it.  The \emph{height} of the graph is $\sup|v|$.
Since $v(z)$ is orthogonal to the plane containing $z$,
\begin{equation}\label{eq:pythagoras}
  |z+v(z)|^2=|z|^2+|v(z)|^2,\qquad\text{so}\qquad
  |z|\le|z+v(z)|\le(1+c^2)^{1/2}|z| .
\end{equation}
The notion is invariant under dilations.  Whenever graphs on two annuli
are compared, or a graph on an annulus is restricted to a smaller one,
the annuli are understood with a fixed buffer, which we do not record.
By the implicit function theorem, if the two planes of $W$ are
transverse and $c$ and $\kappa$ are small in terms of the angle between
them, then a $c$-graph over $W$ is a $C(c+\kappa)$-graph over any pair
$W'$ whose planes are $\kappa$-close to the corresponding planes of
$W$, on a slightly smaller annulus, that is, with the fixed buffer just
mentioned; here each sheet is rewritten as a graph over the
corresponding plane of $W'$, and $C$ depends only on $k_0$ and on a
lower bound for the angle.

\subsection{The Legendrian lift and the terminal Reeb fibre box}
\label{ss:lift}

Rationality enters the proof of the Main Theorem through the
Legendrian lift of the flow, which we recall from \cite[\S\S4.1--4.2]{TP}; see also
\cite[Proposition~2.8]{PIII}.  On $\RR^{2n+1}=\CC^n\times\RR$, with points
$(x,\mathsf z)$, let
\[
  \alpha=\tfrac12\,d\mathsf z-\lambda,\qquad d\alpha=-2\omega .
\]
This is a contact form with Reeb field $2\partial_{\mathsf z}$; it is the
form denoted $\bar\eta$ in \cite[(4.2)]{TP}.  The product
\[
  (y,c)\cdot(x,\mathsf z)=\bigl(y+x,\ c+\mathsf z+2\ip{Jy}{x}\bigr)
\]
makes $\RR^{2n+1}$ into the Heisenberg group $\mathrm{Heis}_n$.  The form $\alpha$ is
invariant under left translations, and the contact dilations
$\mathrm{dil}_\Lambda(x,\mathsf z)=(\Lambda x,\Lambda^2\mathsf z)$,
$\Lambda>0$, satisfy $\mathrm{dil}_\Lambda^*\alpha=\Lambda^2\alpha$;
compare \cite[Lemma~2.3]{PIII}.  For $q=(y,c)$ we write
\begin{equation}\label{eq:Upsilon}
  \Upsilon_q(x,\mathsf z)=\bigl(x-y,\ \mathsf z-c-2\ip{Jy}{x}\bigr)
\end{equation}
for the left translation by $q^{-1}$, sending $q$ to zero.  A map $(G,\mathsf z)$ into
$\RR^{2n+1}$ is annihilated by $\alpha$ if and only if $d(\frac12\mathsf z)=G^*\lambda$.  So the
Legendrian immersions are maps $(G,2\beta)$ where $G$ is a Lagrangian
immersion, $\beta$ is a primitive of $G^*\lambda$, and $\Upsilon_q$ and
$\mathrm{dil}_\Lambda$ operate on such pairs as follows:
\begin{equation}\label{eq:liftsym}
  (G,\beta)\longmapsto\bigl(G-y,\ \beta-\ip{Jy}{G}-\tfrac12c\bigr),
  \qquad (G,\beta)\longmapsto(\Lambda G,\Lambda^2\beta).
\end{equation}

Under \textup{(S1)--(S2)}, by \cite[(4.3)--(4.4)]{TP}; see also \cite[\S6]{Ne07}, there exists a smooth function $\beta$ on $\Sigma\times[-T_0,0)$ with values in $\RR/a_0\ZZ$ (with values in $\RR$ for $a_0=0$) such that
\begin{equation}\label{eq:betaflow}
  d\beta_t=F_t^*\lambda,\qquad \partial_t\beta=\lambda(H)-2\theta ;
\end{equation}
The function $\beta$ is determined uniquely up to adding a constant to it on each connected component of $\Sigma$. In particular, we fix $\beta$ by fixing its initial values on each connected component at time $-T_0$ and then specifying the fibre constant as $c_{\rm fib}=2a_0$ for $a_0>0$ or $c_{\rm fib}>0$ for $a_0=0$, where $c_{\rm fib}$ should coincide with $c_0$ from \cite[(4.5)]{TP}. In the second case, $c_0$ depends on the choice of initial values through $\sup|\beta(\cdot,-T_0)|$. The lattice $\Gamma_L\subset\mathrm{Heis}_n$ is the one defined in \cite[(4.13)]{TP} with translations along the vertical direction by integer multiples of $c_{\rm fib}$, and we consider the manifold
\[
  \mathsf N=\Gamma_L\backslash\RR^{2n+1},\qquad
  \widehat F_t=\bigl[(F_t,2\beta_t)\bigr]\colon\Sigma\to\mathsf N .
\]
Hence $\mathsf N$ is a compact nilmanifold, fibred over a flat torus by the orbits of the Reeb field; these are circles on which the height coordinate $\mathsf z$ is defined modulo $c_{\rm fib}$. The metric length of each fibre is $\frac12 c_{\rm fib}$, since the unit Reeb vector field is $2\partial_{\mathsf z}$. Notably, if $a_0 > 0$, the lift height $\mathsf z = 2 \beta$ has period $2 a_0$, which is twice the period of $\beta$. The lattice is so coarse that a ball containing all $L_t$ embeds in the torus, so that the projection of $\widehat F_t(p)$ may be identified with $F_t(p)$ \cite[Lemma~4.2(b),(c)]{TP}. The upright $\mathsf z$ and $\mathsf N$ will denote the height and the quotient; the lowercase $z$ will still denote points in planes, and the uppercase $N_\tau$, $N_a$, and $N_\infty$ will denote rescaled flows and Lawlor necks.

By \cite[Lemma~4.2]{TP}, $\widehat F$ satisfies the standing hypotheses of
\cite{PI,PIIA} for Legendrian mean curvature flows of closed
manifolds in compact Sasakian manifolds. It inherits from $F$ its
induced metric and area measure, the norms of its second fundamental
forms are the same, the mean curvature vector is the horizontal lift of
$H=J\nabla\theta$, and
\begin{equation}\label{eq:reebspeed}
  \alpha\bigl(\partial_t\widehat F\bigr)=-2\theta
\end{equation}
by \eqref{eq:betaflow}: the velocity of the lift is the horizontal
lift of $H$ plus $-2\theta$ times the Reeb field $2\partial_{\mathsf
z}$, that is, its Reeb component is $-4\theta\,\partial_{\mathsf z}$,
which is consistent with the height equation
$(\partial_t-\Delta)\mathsf z=-4\theta$; compare \cite[Remark~4.3]{TP}.

\begin{lemma}[Period lattice]\label{lem:lattice}
Assume \textup{(S1)--(S2)}.  Then
$\frac{d}{dt}F_t^*\lambda=d\bigl(\lambda(H)-2\theta\bigr)$.
Consequently the periods of $F_t^*\lambda$ are independent of $t$; they
are unchanged if $\lambda$ is replaced by the Liouville form centred at
any $y\in\CC^n$; and the periods of the rescaled immersion
$\Lambda(F_t-y)$ form the group $\Lambda^2a_0\ZZ$.
\end{lemma}

\begin{proof}
This first identity can be derived from Cartan's formula
$\frac{d}{dt}F_t^*\lambda=d(\lambda(H))+F_t^*(H\lrcorner\,d\lambda)$
along with the equation $F_t^*(H\lrcorner\,d\lambda)=2\ip{JH}{dF_t}=-2\,d\theta$,
since $JH=-\nabla\theta$, as seen in \cite[\S6]{Ne07} and
\cite[\S4.1]{TP}. It is the differential of the second identity in
\eqref{eq:betaflow}. As its right hand side is exact, the periods are constant
in $t$. The other statements concern the action \eqref{eq:liftsym} of left
translations and contact dilations on Legendrian lifts: the Liouville form based
at $y$ is $\lambda^y=\lambda-d\ip{Jy}{X}$, and
$(\Lambda(F_t-y))^*\lambda=\Lambda^2F_t^*\lambda^y$.
\end{proof}

\begin{lemma}[Primitive along trajectories]\label{lem:trajectory}
Let $V$ be a connected $n$-manifold and let
$\phi\colon V\times I\to\Sigma$ be a smooth family of open embeddings
such that $F_t^*\lambda$ is exact on $\phi_t(V)$ for one $t\in I$.  Then
it is exact on $\phi_t(V)$ for every $t\in I$, and there is a smooth
function $\beta$ on $U=\bigcup_{t\in I}\phi_t(V)\times\{t\}$, unique up
to an additive constant, with
\[
  d\beta_t=F_t^*\lambda\qquad\text{and}\qquad
  (\partial_t-\Delta)(\beta+2t\theta)=0 .
\]
For every smooth curve $(p(t),t)$ in $U$, with $x(t)=F_t(p(t))$,
\begin{equation}\label{eq:trajectory}
  \frac{d}{dt}\beta(p(t),t)=\ip{Jx}{\dot x}-2\theta .
\end{equation}
Let $y\in\CC^n$, $S\le0$, $R>0$, $r(s)=Re^{-s/2}$, $t=S-r(s)^2$,
$X=(x-y)/r$ and $f=r^{-2}(\beta-\ip{Jy}{F})$.  Then $f$ is a primitive of
$\lambda$ on the rescaled flow about $(y,S)$,
\begin{equation}\label{eq:driftf}
  \cD f=f-2\theta,\qquad \cD\bigl(e^{-s}(f-2\theta)\bigr)=0 ,
\end{equation}
and along every trajectory
\begin{equation}\label{eq:rescaledtrajectory}
  \frac{d}{ds}f(X(s),s)=f-2\theta+\ip{JX}{\dot X}.
\end{equation}
\end{lemma}

\begin{proof}
Let $G_t=F_t\circ\phi_t\colon V\to\CC^n$. Then
$\partial_tG=H+\tau$ with $\tau=dF_t(\partial_t\phi)$ tangent to $L_t$.
As in Lemma~\ref{lem:lattice}, based on the Lagrangian property of $L_t$ we have
\[
 \partial_t(G_t^*\lambda)=d\bigl(\lambda(\partial_tG)-2\theta\circ\phi_t\bigr).
\]
Therefore the cohomology class of $G_t^*\lambda$ on $V$ does not depend on $t$.
This proves the first statement. Given $v_0\in V$, let $b(v,t)$ be the integral
of $G_t^*\lambda$ from $v_0$ to $v$ over a path. Then $b$ is smooth and
$d_Vb=G_t^*\lambda$. From the identity above, it follows that
$\partial_tb-\lambda(\partial_tG)+2\theta\circ\phi_t$ has vanishing
differential on $V$. So it must be equal to some smooth function $c(t)$.
After we subtract the integral of $c$ from $b$, we have $\partial_tb=\lambda(\partial_tG)-2\theta\circ\phi_t$. Now define $\beta$ on $U$ by $\beta(\phi_t(v),t)=b(v,t)$. Then $d\beta_t=F_t^*\lambda$. If we let
$p=\phi_t(v(t))$ for fixed $p$, then $dF_t(d\phi_t(\dot v))=-\tau$.
Therefore we have
\[
 \partial_t\beta(p,t)=\partial_tb+G_t^*\lambda(\dot v)
  =\lambda(H+\tau)-2\theta-\lambda(\tau)=\lambda(H)-2\theta .
\]
From \eqref{eq:gradf} we know $\lambda(H)=\Delta\beta$. Because
$(\partial_t-\Delta)\theta=0$, we have
$(\partial_t-\Delta)(\beta+2t\theta)=0$. Then if $\beta'$ is any other such function, $\beta'-\beta$ is constant on each connected slice and has zero time derivative, therefore constant.

For a curve $(p(t),t)$ in $U$, $\dot x=H+dF_t(\dot p)$ and thus
\[
 \frac{d}{dt}\beta(p(t),t)=\lambda(H)-2\theta+\lambda\bigl(dF_t(\dot p)\bigr)
  =\ip{Jx}{\dot x}-2\theta ,
\]
that is, \eqref{eq:trajectory}.

Let $\beta^y=\beta-\ip{Jy}{F}$. For any $s$, the rescaled immersion is $r^{-1}(F_t-y)$. The pull-back of $\lambda$ via this map is
$r^{-2}F_t^*\lambda^y=d(r^{-2}\beta^y)$, which means that $f$ is a primitive. Along trajectories, \eqref{eq:trajectory} gives
$\frac d{dt}\beta^y=\ip{J(x-y)}{\dot x} -2\theta$. Primes denote differentiation with respect to $s$. As $r'=-r/2$, $dt/ds=r^2$. In addition, since $x-y=rX$,
$\dot x=r^{-2}(-\frac 12rX+rX')$. Finally, as $\ip{JX}{X} =0$, we have
$\ip{J(x-y)}{\dot x}=\ip{JX}{X'}$, hence
\[
 \frac{d}{ds}f=-\frac{2r'}{r}\,f+\frac{d}{dt}\beta^y
   =f+\ip{JX}{X'}-2\theta ,
\]
that is, \eqref{eq:rescaledtrajectory}. At a fixed parameter point,
$X'=H+\frac 12X$ and by \eqref{eq:gradf},
$\ip{JX}{H}=\Delta f$. Also, $\ip{JX}{X} =0$. Consequently, $\partial_s|_pf=f-2\theta+\Delta f$, which means
$\cD f=f-2\theta$. In view of $\cD\theta=0$, we deduce that
$\cD(e^{-s}(f-2\theta))=e^{-s}(-(f-2\theta)+\cD f)=0$.
\end{proof}

The lemma below is where the role of the Legendrian lift becomes apparent in our proof. It provides a single real-valued primitive of the Liouville form on a full space-time neighbourhood of the singular point, simultaneously for all nearby centres and all sufficiently late times.

\begin{lemma}[Terminal Reeb fibre box]\label{lem:fibrebox}
Assume \textup{(S1)--(S4)}.
\begin{itemize}
\item[(a)] On the Reeb fibre of $\mathsf N$ over $0\in\CC^n$ there is
  exactly one point $q_0$ at which the terminal contact Gaussian density
  of $\widehat F$ at time $0$, in the sense of \cite{PI,PIIA}, is
  positive; this density equals $2$.  Every other point of the fibre has
  a neighbourhood which $\widehat F_t(\Sigma)$ does not meet for $t$
  close to $0$.  Every weak contact tangent flow of $\widehat F$ at
  $(q_0,0)$ along a subsequence of the scales of \textup{(S4)} consists
  of the lifts of $P_1$ and $P_2$ at the common height $4|s|\theta_0$,
  $s<0$.
\item[(b)] Write $q_0=[(0,h_0)]$ with a fixed real representative
  $h_0\in\RR$; if $a_0=0$ we take the representative with
  $|h_0|\le\frac12c_{\rm fib}-\frac12$, which exists and is unique (see
  the proof and \cite[(4.5) and Remark~4.3(2)]{TP}).  Let
  $U_0\subset\mathsf N$ be the domain of the
  contact normal chart of $q_0$ \cite[\S4.2]{TP}, on which the centred
  height coordinate $\mathsf z_{q_0}$ satisfies
  $\mathsf z_{q_0}\equiv 2\beta-h_0\pmod{c_{\rm fib}}$.  Define the
  uncentred smooth real height $\mathsf Z=h_0+\mathsf z_{q_0}$ on
  $U_0$, so that $\mathsf Z\equiv 2\beta\pmod{c_{\rm fib}}$.  There are
  $b_{\rm box}>0$ and $\delta_{\rm box}\in(0,T_0]$ such that for all
  $p\in\Sigma$ and all $t$,
  \[
    |F_t(p)|<b_{\rm box},\quad -\delta_{\rm box}\le t<0
    \qquad\Longrightarrow\qquad \widehat F_t(p)\in U_0
    \ \text{ and }\ \bigl|\mathsf z_{q_0}(\widehat F_t(p))\bigr|<\tfrac14 .
  \]
  Moreover, if $(p_m,t_m)$ satisfies $F_{t_m}(p_m)\to0$ and
  $t_m\uparrow0$, then $\widehat F_{t_m}(p_m)\to q_0$ in $\mathsf N$.
\item[(c)] Let
  $\mathcal U_{\rm box}=\{(p,t):|F_t(p)|<b_{\rm box},\
  -\delta_{\rm box}\le t<0\}$.  If $a_0>0$, the function
  $\frac12\,\mathsf Z\circ\widehat F$ is a smooth real-valued function
  on $\mathcal U_{\rm box}$ whose class modulo $a_0$ is $\beta$.  If
  $a_0=0$, then $\beta$ is already real-valued and
  $\frac12\,\mathsf Z\circ\widehat F=\beta$ at every point of
  $\mathcal U_{\rm box}$, whether or not this set is connected: with
  the choice of $h_0$ in \textup{(b)}, one and the same integer
  multiple of $\frac12c_{\rm fib}$, namely zero, relates the two
  functions on all of $\mathcal U_{\rm box}$.  In both cases we denote
  this real function on $\mathcal U_{\rm box}$ again by $\beta$.  It satisfies
  \eqref{eq:betaflow},
  \[
    (\partial_t-\Delta)\beta=-2\theta,\qquad
    (\partial_t-\Delta)(\beta+2t\theta)=0 ,
  \]
  and \eqref{eq:trajectory} along every smooth curve in
  $\mathcal U_{\rm box}$.  In particular $F_t^*\lambda$ is exact on
  $F_t^{-1}(B_{b_{\rm box}})$ for every $t\in[-\delta_{\rm box},0)$.
\item[(d)] Let $\sigma>0$ with
  \[
    5\sigma\le b_{\rm box},\qquad \tfrac52\sigma^2\le\delta_{\rm box},
  \]
  let $y\in\CC^n$, $S\le0$ and $R>0$ with $|y|\le\sigma$, $R\le\sigma$
  and $-S\le\sigma^2$, and let $N_s$ be the rescaled flow about $(y,S)$
  with radius $R$, with $r=Re^{-s/2}$ and $t=S-r^2$.  For
  $s\ge-\log\frac32$ the full preimage of $B_3\cup B(0,e^{s/2})$ under
  $N_s$ lies in the slice of $\mathcal U_{\rm box}$ at the time $t$;
  more precisely $-\frac52\sigma^2\le t<0$ and
  \[
    |F_t(p)|<\begin{cases}
      (1+\sqrt6)\,\sigma &\text{if }|F_t(p)-y|<2r,\\
      (1+3\sqrt{3/2})\,\sigma<5\sigma &\text{if }|F_t(p)-y|<3r,\\
      2\sigma &\text{if }|F_t(p)-y|<R .
    \end{cases}
  \]
  Consequently
  \begin{equation}\label{eq:fbox}
    f=r^{-2}\bigl(\beta-\ip{Jy}{F_t}\bigr)
  \end{equation}
  is a smooth real-valued primitive of $\lambda$ on the part of the
  rescaled flow in $B_3\cup B(0,e^{s/2})$, for all $s\ge-\log\frac32$
  simultaneously.  It satisfies \eqref{eq:driftf} and
  \eqref{eq:rescaledtrajectory}, and $2f$ is the height of the contact
  rescaling $\mathrm{dil}_{1/r}\circ\Upsilon_{(y,0)}\circ\widehat F_t$ of
  the lift, computed in the uncentred coordinates $(x,\mathsf Z)$ of
  $U_0$.
\end{itemize}
The constants $b_{\rm box}$ and $\delta_{\rm box}$ are chosen for the
fixed lift $\widehat F$, the point $q_0$ and the contact normal chart
$U_0$; once these are fixed, they are the same for all later times,
scales and admissible centres.
\end{lemma}

\begin{proof}
\emph{Part~\textup{(a)}.} We apply \cite[Proposition~4.1]{TP}, which is Theorem~A of \cite{Ne07} at an arbitrary point of the final time and for immersed flows, to the scales $\sigma_i$ in \textup{(S4)}. After passing to a subsequence, there exist finitely many distinct real numbers $\theta^{(j)}$ and non-zero Radon measures $\mathfrak m_j$ on $\CC^n$, each the weight of an integral special Lagrangian cone counted with multiplicity, so that for any $s<0$, $\varphi\in C_c^\infty(\CC^n)$ and $g\in C^2(\RR)$,
\[
  \lim_{i\to\infty}\int_{\sigma_i^{-1}L_{\sigma_i^2s}}
    g(\theta)\,\varphi\,d\cH^n=\sum_jg(\theta^{(j)})\,\mathfrak m_j(\varphi).
\]
Choosing $g\equiv1$, we conclude from \textup{(S4)} that $\sum_j\mathfrak m_j=\cH^n\llcorner P_1+\cH^n\llcorner P_2$. Further, setting $s=-1$, $g(\theta)=(\theta-\theta_0)^2$, and choosing $\varphi\in C_c^\infty(\CC^n)$ with $0\le\varphi\le e^{-|x|^2/4}$ and $\varphi>0$ on $B_1$, from \textup{(S4)} it follows that $\sum_j(\theta^{(j)}-\theta_0)^2\mathfrak m_j(\varphi)=0$. Since any non-zero cone has positive mass in $B_1$, $\theta^{(j)}=\theta_0$ for each $j$. Hence, the Lagrangian tangent flow along the sequence in question in the sense of \cite[(4.12)]{TP} consists of multiplicity-one planes $P_1$ and $P_2$ of angle $\theta_0$. This is an equal-angle case of \cite[(4.17)]{TP}.  The assumption \textup{(S3)} guarantees that $(0,0)$ is a curvature singularity in the terminology of \cite[\S4.1]{TP} since the flow is smooth on $\Sigma\times [-T_0,t_1]$ for any $t_1<0$. Therefore, we can use \cite[Corollary~4.9(1)--(2)]{TP} to obtain \textup{(a)}. In its proof, Corollary~4.9 uses the height--angle structure of weak contact tangent flows \cite[Theorem~4.5]{PI}, by which two planes with the same angle have the same height, and the terminal regularity theorem \cite[Theorem~6.2]{PIIA}, which provides the empty neighbourhoods of the fibre points of density zero.

\emph{Part \textup{(b)}.} Let $\mathrm{pr}$ stand for the projection of $\mathsf N$ onto the torus, so that $\mathrm{pr}\circ\widehat F_t$ gives the class of $F_t$. The fibre $\mathrm{pr}^{-1}([0])$ is compact, and, by \textup{(a)}, its compact subset $\mathrm{pr}^{-1}([0])\setminus U_0$ admits a finite covering by open sets $\mathcal V_1,\dots,\mathcal V_k\subset\mathsf N$ such that $\widehat F_t(\Sigma)\cap\mathcal V_l=\emptyset$ for $-\delta_l\le t<0$, where $\delta_l>0$. Since $\mathsf N$ is compact, there is $b_{\rm box}>0$ such that
\[
  \mathrm{pr}^{-1}\bigl([B_{b_{\rm box}}]\bigr)\subset
  U_0\cup\mathcal V_1\cup\dots\cup\mathcal V_k .
\]
Let $\delta_{\rm box}=\min\{T_0,\delta_1,\dots,\delta_k\}$. Then, if $|F_t(p)|<b_{\rm box}$ and $-\delta_{\rm box}\le t<0$, $\widehat F_t(p)$ belongs to the left-hand side but not to any of the sets $\mathcal V_l$, hence belongs to $U_0$. This is the reasoning of \cite[Lemma~4.7(c)]{TP}; see also \cite[Lemma~4.15(d)]{TP}. Applying the same covering argument to any open neighbourhood of $q_0$ in $\mathsf N$ shows that every sequence $(p_m,t_m)$ such that $F_{t_m}(p_m)\to0$ and $t_m\uparrow0$ satisfies $\widehat F_{t_m}(p_m)\to q_0$. None of this depends on the choice of the real representative $h_0$, since the chart and its centred height $\mathsf z_{q_0}$ depend only on $q_0$.

We now fix $h_0$ when $a_0=0$.  In this case $\beta$ is real-valued and
\[
  |2\beta|\le\tfrac12c_{\rm fib}-\tfrac12
  \qquad\text{on }\Sigma\times[-T_0,0),
\]
by the definition \cite[(4.5)]{TP} of $c_{\rm fib}$; see \cite[Remark~4.3(2)]{TP}.  By \textup{(S4)} there are points $(p_m,t_m)$ with $F_{t_m}(p_m)\to0$ and $t_m\uparrow0$, for instance parameter points of $\sigma_i^{-1}L_{-\sigma_i^2}$ in $B_1$, which exist for large $i$ because these rescalings converge to $|P_1|+|P_2|$.  After passing to a subsequence, the real numbers $2\beta(p_m,t_m)$ converge to a number $\bar h$ satisfying $|\bar h|\le\frac12c_{\rm fib}-\frac12$, and then $\widehat F_{t_m}(p_m)=[(F_{t_m}(p_m),2\beta(p_m,t_m))]\to[(0,\bar h)]$ in $\mathsf N$.  As we have just seen, this limit is $q_0$, so $\bar h$ is a real representative of the fibre constant of $q_0$ in the stated range, and we set $h_0=\bar h$.  Two representatives in this range differ by a multiple of $c_{\rm fib}$ of absolute value at most $c_{\rm fib}-1$, so $h_0$ is unique.

Finally, we apply the covering argument once more to the open
neighbourhood $\{q\in U_0:|\mathsf z_{q_0}(q)|<\frac14\}$ of $q_0$ in
place of $U_0$, decreasing $b_{\rm box}$ and $\delta_{\rm box}$
accordingly.  This gives the second conclusion of the display in
\textup{(b)}, for $a_0>0$ as well as for $a_0=0$.

\emph{Part \textup{(c)}.} By construction of the chart $U_0$ and the uncentred height $\mathsf Z=h_0+\mathsf z_{q_0}$, we get $\mathsf Z\circ\widehat F_t(p)\equiv 2\beta(p,t)\pmod{c_{\rm fib}}$ on $\mathcal U_{\rm box}$. If $a_0>0$, then $c_{\rm fib}=2a_0$, and by (b) the real-valued function $\frac12\,\mathsf Z\circ\widehat F$ on $\mathcal U_{\rm box}$ is a representative of $\beta$ modulo $a_0$. This function is smooth and it satisfies \eqref{eq:betaflow} since $\beta$ does, as the two functions differ locally by constants.
If $a_0=0$, let $(p,t)\in\mathcal U_{\rm box}$ be arbitrary. Then, by (b), $|\mathsf Z\circ\widehat F_t(p)-h_0|<\frac14$ and $|h_0|\le\frac12c_{\rm fib}-\frac12$, whence $|\mathsf Z\circ\widehat F_t(p)|<\frac12c_{\rm fib}-\frac14$. On the other hand, the bound from Part (b) implies that $|2\beta(p,t)|\le\frac12c_{\rm fib}-\frac12$. Therefore, $\mathsf Z\circ\widehat F_t(p)-2\beta(p,t)$ is an integer multiple of $c_{\rm fib}$ whose absolute value is less than $c_{\rm fib}$, and thus it must be zero. Since this holds for each point of $\mathcal U_{\rm box}$ separately, no connectedness of $\mathcal U_{\rm box}$ is required, and $\frac12\,\mathsf Z\circ\widehat F=\beta$ on $\mathcal U_{\rm box}$.
Since $\Delta\beta=\lambda(H)$ by \eqref{eq:gradf}, we obtain the two evolution equations. In terms of the height, these are $(\partial_t-\Delta)\mathsf Z=-4\theta$ and $(\partial_t-\Delta)(\mathsf Z+4t\theta)=0$, as in \cite[Lemma~3.1(d)]{PI}, where $-t$ is the remaining time until the final time. The proof of \eqref{eq:trajectory} in Lemma~\ref{lem:trajectory} uses only \eqref{eq:betaflow}.

\emph{Part \textup{(d)}.} For $s\ge-\log\frac32$, we have $r\le\sqrt{3/2}\,R\le\sqrt{3/2}\,\sigma$. Hence,
$0<-t=-S+r^2\le\frac52\sigma^2\le\delta_{\rm box}$. Further, the bound
$|F_t(p)|\le|y|+|F_t(p)-y|$ gives the three bounds stated, because $2\sqrt{3/2}=\sqrt6$ and $1+3\sqrt{3/2}<5$. The points of $N_s$ contained in $B_3\cup B(0,e^{s/2})$ are exactly those for which $|F_t(p)-y|<\max\{3r,R\}$; hence, their parameter points are in $\mathcal U_{\rm box}$. Using \eqref{eq:liftsym} with $q=(y,0)$ and $\Lambda=r^{-1}$, we see that $f$ is a primitive of $\lambda$ on the rescaled flow, and that $2f$ is the height stated. The equalities \eqref{eq:driftf} and \eqref{eq:rescaledtrajectory} follow from (c) as in the last paragraph of the proof of Lemma~\ref{lem:trajectory}.
\end{proof}

\begin{remark}[Dictionary]\label{rem:dictionary}
For the reader's convenience, we note the correspondence with \cite{PI,PIIA,TP,PIII}. The Liouville form $\lambda$ is from \cite[(4.1)]{TP}; the contact form $\alpha$ is referred to as $\bar\eta$ there, while its Reeb vector $2\partial_{\mathsf z}$ as $\bar\xi$. If $a_0>0$, the periods $a_0$ of $\beta$ and $c_{\rm fib}=2a_0$ of the height $\mathsf z=2\beta$ are called $p$ and $c_0$, respectively, in \cite[(4.3)--(4.5)]{TP}. For $a_0=0$, the period $c_{\rm fib}>0$ is defined as such in \cite[(4.5)]{TP}. The final time is $T=0$, and the terminal density in Lemma~\ref{lem:fibrebox}\textup{(a)} is the contact Gaussian density from \cite{PI,PIIA} at the point $(q,T)$. The diffeomorphisms $\Upsilon_q$ and $\mathrm{dil}_\Lambda$ are the contact normal coordinates and dilations from these papers, respectively, whereas symmetries \eqref{eq:liftsym} correspond to those in \cite[Lemma~2.3]{PIII}. By \eqref{eq:reebspeed}, the lift of a special Lagrangian of angle $\theta_0$ moves in the Reeb direction with velocity $-4\theta_0\,\partial_{\mathsf z}$; see also \cite[Examples~2.12 and~2.13]{PIII}.  In these terms the function $f$ of
\eqref{eq:fbox} is one half of the Reeb height of the lift after a left
translation of $\mathrm{Heis}_n$ and a contact dilation; the term
$\ip{Jy}{F_t}$ is the shear of the left translation.  The Liouville
form $\lambda$, with $d\lambda=2\omega$, is also the one used in
\cite{Ne07,LSS}, so that $f$ corresponds to the primitive denoted
$\beta$ there.  The static potentials in \cite[Definition~15]{LiSz} and
\cite[\S5.1, (221)]{LiSz} satisfy $df_{\rm LiSz}=\frac12\lambda$, and
therefore correspond, on each connected component of a fixed slice, to
$f/2$ up to an additive constant.  Replacing the centre $(y,0)$ by $(y,c)$ changes $f$ by $-\frac12 cr^{-2}$, which affects neither \eqref{eq:driftf} nor \eqref{eq:rescaledtrajectory}, nor the difference of $f$ at any two points on the same rescaled time slice.
\end{remark}

\subsection{The admissible class}\label{ss:class}
After a parabolic dilation we assume $T_0\ge2$.

\begin{definition}[Admissible data; cf.\ {\cite[(52)]{LiSz}}]
\label{def:admissible}
A triple $(y,S,R)$ is \emph{admissible} if
\[
  -\tfrac12\le S\le 0,\qquad |y|^2\le -S,\qquad 0<R\le1 .
\]
Its rescaled flow is
$N_\tau=e^{\tau/2}R^{-1}\bigl(L_{S-R^2e^{-\tau}}-y\bigr)$,
$\tau\ge-\log\frac32$.  A flow $\cL_t$, $t\in[-1,0)$, belongs to the
\emph{$(\dg)$-class} if
\[
 \cL_t=h^{-1}\bigl(L_{T+h^2(t+1)}-X\bigr),\qquad
 T\in[-2,0),\quad |X|<\sqrt{-T},\quad 0<h<\sqrt{-T}.
 \tag{$\dg$}
\]
We call $(X,T,h)$ the \emph{data} of $\cL$.
\end{definition}

\begin{lemma}[Rolling slices]\label{lem:rolling}
Let $(y,S,R)$ be admissible and $\tau\ge0$.  With $h=Re^{-\tau/2}$,
$X=y$ and $T=S-\frac32h^2$, the flow $\cL_t$ of \textup{($\dg$)} belongs
to the $(\dg)$-class, $\cL_{-1/2}=N_\tau$ and
$\cL_{-1}=\sqrt{3/2}\,N_{\tau-\log(3/2)}$.
\end{lemma}

\begin{proof}
As $h\le 1$, then $T\ge -\frac12-\frac32=-2$, but at the same time, $T<0$. Moreover, $-T=-S+\frac32h^2$ is strictly larger than $-S\ge|y|^2$ and than $h^2$. In case $t=-\frac12$, the time is defined by the equality $T+\frac12h^2=S-R^2e^{-\tau}$, $h^{-1}=e^{\tau/2}R^{-1}$, which yields $\cL_{-1/2}=N_\tau$. For $t=-1$, $T=S-R^2e^{-\tau'}$, where $\tau'=\tau-\log\frac32$, and $N_{\tau'}=(2/3)^{1/2}h^{-1}(L_T-y)$.
\end{proof}

\subsection{Phase pinching}

\begin{proposition}[Phase pinching on a cylinder; after
{\cite[Lemma~20]{LiSz}}]\label{prop:pinching}
Assume \textup{(S1)}, \textup{(S4)}.  For every $\psi>0$ there is
$\sigma_0(\psi)>0$ such that
\[
  |\theta-\theta_0|\le\psi\quad\text{on }
  \{(p,t):|F_t(p)|\le\sigma_0,\ -\sigma_0^2\le t<0\}.
\]
Consequently, for $(x_i,t_i)\to(0,0)$ with $t_i<0$ and $r_i\to0$,
\begin{equation}\label{eq:concentration}
  \lim_{i\to\infty}\int_{r_i^{-1}(L_{t_i}-x_i)}
    |\theta-\theta_0|^2e^{-|x|^2/4}\,d\cH^n=0 .
\end{equation}
\end{proposition}

\begin{proof}
Set $u=|\theta-\theta_0|^2$. Then $(\partial_t-\Delta)u=-2|\nabla\theta|^2\le0$. From \textup{(S4)} and \eqref{eq:C0}, $|\theta_0|\le C_0$. Hence $u\le4C_0^2$. Set
\[
  \epsilon_i=\int_{\sigma_i^{-1}L_{-\sigma_i^2}}
     u\,e^{-|w|^2/4}\,d\cH^n(w)\longrightarrow0 .
\]
Fix $i$ and set $\sigma=\sigma_i$. Pick $(p_0,t_0)$ with $|F_{t_0}(p_0)|\le\sigma$ and $t_0\in[-\sigma^2/2,0)$. Then, using \eqref{eq:pointwise} at $t=-\sigma^2$ and the transformation $z=\sigma w$, $F_{t_0}(p_0)=\sigma\xi$, $t_0+\sigma^2=\sigma^2\varsigma$ we have
\[
 u(p_0,t_0)\le\int_{\sigma^{-1}L_{-\sigma^2}}
   u\,(4\pi\varsigma)^{-n/2}e^{-|w-\xi|^2/4\varsigma}\,d\cH^n(w),
 \qquad |\xi|\le1,\ \ \varsigma\in[\tfrac12,1).
\]
Observe that $|w-\xi|^2\ge\frac12|w|^2-1$, so the kernel is $\le Ce^{-|w|^2/8}$. Splitting at $|w|=\varrho$, applying $e^{-|w|^2/8}\le e^{\varrho^2/8}e^{-|w|^2/4}$ on $B_\varrho$ and using \eqref{eq:tail} outside $B_\varrho$, we obtain
\[
  u(p_0,t_0)\le C\bigl(e^{\varrho^2/8}\epsilon_i
       +4C_0^3\,\varpi(\varrho)\bigr).
\]
Given $\psi>0$, choose first $\varrho$ and then $i$ so that the right-hand side is at most $\psi^2$. Set $\sigma_0=\sigma_i/\sqrt2$.

In \eqref{eq:concentration} take $\psi>0$, $\varrho>0$. For large $i$ points of $r_i^{-1}(L_{t_i}-x_i)$
inside $B_\varrho$ correspond to the points of $L_{t_i}$ inside $B_{\sigma_0(\psi)}$, $t_i\ge-\sigma_0^2$,
so $u\le\psi^2$ there. Then by \eqref{eq:C0} and \eqref{eq:tail} we have that the integral in
\eqref{eq:concentration} is at most $C\psi^2+4C_0^3\varpi(\varrho)$ for large $i$. Take $\psi\to0$,
$\varrho\to\infty$.
\end{proof}

\subsection{Compactness}

\begin{proposition}[Compactness; after {\cite[Theorem~A]{Ne07}},
{\cite[Proposition~19]{LiSz}}]\label{prop:compactness}
Let $A\ge0$, let $(x_i,t_i)\to(0,0)$ and $r_i\to0$ with
$t_i+(A+1)r_i^2\le0$, and put
$\cL^i_t=r_i^{-1}(L_{t_i+r_i^2(t+1)}-x_i)$, $t\in[-1,A)$.  After passing
to a subsequence there is an integral $n$-current $T$ in $\CC^n$ with
$\partial T=0$ and $\|T\|(B_\varrho(x))\le C_0\varrho^n$ such that:
\begin{enumerate}
\item $T$ is calibrated by $\Phi_0$; in particular $T$ is area
  minimizing and $|T|$ is stationary.
\item For every $t\in[-1,A)$, $[\cL^i_t]\to T$ as currents and
  $|\cL^i_t|\to|T|$ as varifolds, and the weight measures converge
  uniformly in $t$: for every $\varphi\in C_c(\CC^n)$,
  $\sup_t|\int\varphi\,d\|\cL^i_t\|-\int\varphi\,d\|T\||\to0$.
\item For every $\varrho>0$,
  $\int_{-1}^{A}\int_{\cL^i_t\cap B_\varrho}|H|^2\,d\cH^n\,dt\to0$, and
  $\Theta(\cL^i_t,x,r)\to\Theta(T,x,r)$ uniformly for $t\in[-1,A)$ and
  $(x,r)$ in compact subsets of $\CC^n\times(0,\infty)$.
\item If $O\subset\CC^n$ is open and $T\llcorner O$ is the current of
  multiplicity one of a smooth embedded oriented $n$-dimensional
  submanifold $\Gamma$ of $O$, closed in $O$, so that
  $\Gamma=O\cap\operatorname{spt}T$, then for every compact
  $K\subset O$, every compact interval $[a,b]\subset(-1,A)$ and every
  $k$, for large $i$ and $t\in[a,b]$ the full preimage under $\cL^i_t$
  of a neighbourhood of $K$ is the normal graph over an open subset of
  $\Gamma$ of a section whose $C^k$ norm tends to zero.
\end{enumerate}
\end{proposition}

\begin{proof}
Flows $\cL^i$ are mean curvature flows of immersions of $\Sigma$ that are smooth on $[-1,A)$, since their physical times are negative, and satisfy \eqref{eq:C0}. Let $u=|\theta-\theta_0|^2\le4C_0^2$.

\emph{Step 1: the angle and the mean curvature.} In view of \eqref{eq:concentration}, the integrals $\int_{\cL^i_{-1}}u\,e^{-|x|^2/4}$ tend to zero. Kernel $\rho_{0,A+1}(\cdot,-1)$ is proportional to $e^{-|x|^2/4(A+2)}$. Decomposing the integral into two parts on $|x|=\varrho$, as we did in the proof of Proposition~\ref{prop:pinching}, we obtain
$\epsilon_i':=\int_{\cL^i_{-1}}u\,\rho_{0,A+1}(\cdot,-1)\to0$. By \eqref{eq:huisken}, with $f=u$ and $(\partial_t-\Delta)u=-2|H|^2$,
\[
  \sup_{t\in[-1,A)}\int_{\cL^i_t}u\,\rho_{0,A+1}(\cdot,t)
  +2\int_{-1}^{A}\!\!\int_{\cL^i_t}|H|^2\rho_{0,A+1}\le2\epsilon_i' .
\]
In $B_\varrho\times[-1,A)$, the kernel is bounded from below by a positive constant depending on $\varrho$ and $A$. Thus, for every $\varrho$,
\begin{equation}\label{eq:step1}
  \sup_{t\in[-1,A)}\int_{\cL^i_t\cap B_\varrho}|\theta-\theta_0|^2\to0,
  \qquad
  \int_{-1}^{A}\!\!\int_{\cL^i_t\cap B_\varrho}|H|^2\to0 .
\end{equation}
This establishes the first statement of (3).

\emph{Step 2: a varifold limit at one time.} Let
$h_i^m(t)=\int_{\cL^i_t\cap B_m}|H|^2$ and
$g_i=\sum_{m\ge1}2^{-m}\min\{1,h_i^m\}$. From \eqref{eq:step1} it follows that
$\int_{-1}^Ag_i\to0$. Therefore, after passing to a subsequence $g_i\to0$ almost everywhere, and we fix $t_\circ\in(-1,A)$ satisfying
$\int_{\cL^i_{t_\circ}\cap B_m}|H|^2\to0$ for all $m$. The integral varifolds $|\cL^i_{t_\circ}|$ have locally bounded mass, and their first variations satisfy
$|\delta|\cL^i_{t_\circ}|(Y)|\le\sup|Y|\,(C_0m^n)^{1/2}
(\int_{\cL^i_{t_\circ}\cap B_m}|H|^2)^{1/2}\to0$ for vector fields $Y$ with support in
$B_m$. Then, by Allard's compactness theorem \cite{Al}, \cite[\S42]{SiGMT}, a subsequence converges to a stationary integral varifold $V$.

\emph{Step 3: The limiting current and calibration.} The currents
$[\cL^i_{t_\circ}]$ are integral cycles satisfying
$\|[\cL^i_{t_\circ}]\|\le\|\cL^i_{t_\circ}\|$. According to the
Federer--Fleming compactness theorem \cite[\S27]{SiGMT}, there exists a
subsequence converging to an integral current $T$ with $\partial T=0$. By
the lower semicontinuity of mass, we obtain $\|T\|\le\|V\|$. Moreover,
for each smooth, compactly supported function $\varphi\ge0$,
\[
 [\cL^i_{t_\circ}](\varphi\Phi_0)=\int_{\cL^i_{t_\circ}}\varphi\cos(\theta-\theta_0)
 \,d\cH^n ,
\]
Since
$|1-\cos(\theta-\theta_0)|\le\frac12|\theta-\theta_0|^2$, equation
\eqref{eq:step1} implies that the right-hand side has the same limit as
$\int\varphi\,d\|\cL^i_{t_\circ}\|$, namely $\|V\|(\varphi)$. We
conclude that
\[
  \|V\|(\varphi)=T(\varphi\Phi_0)\le\int\varphi\,d\|T\|\le\|V\|(\varphi),
\]
due to the fact that $\Phi_0$ has comass one. This shows that
$\|T\|=\|V\|$ and that $\ip{\Phi_0}{\vec T}=1$
$\|T\|$-almost everywhere. Hence, $T$ is calibrated and thus area
minimizing \cite{HL}. Since an integral varifold is uniquely determined
by its weight measure, $|T|=V$, and therefore $|T|$ is stationary. The area
estimate for $T$ follows from \eqref{eq:C0}. This completes the proof of
(1).

\emph{Step 4: Convergence of the weight measures at all times.}
For $\varphi\in
C^2_c(B_\varrho)$, the computation of the first variation yields
$\frac{d}{dt}\int_{\cL^i_t}\varphi=\int_{\cL^i_t}(\ip{D\varphi}{H}-
\varphi|H|^2)$. Using the Cauchy--Schwarz inequality along with
\eqref{eq:C0} and \eqref{eq:step1}, one concludes
\[
 \sup_{t\in[-1,A)}\Bigl|\int\varphi\,d\|\cL^i_t\|-
   \int\varphi\,d\|\cL^i_{t_\circ}\|\Bigr|
 \le C_\varphi\Bigl(\int_{-1}^A\!\!\int_{\cL^i_t\cap B_\varrho}|H|^2
 \Bigr)^{1/2}+C_\varphi\int_{-1}^A\!\!\int_{\cL^i_t\cap B_\varrho}|H|^2
 \to0 .
\]
By the density of this family of functions in combination with uniform
boundedness of the mass, the result generalizes to
$\varphi\in C_c(\CC^n)$. We have completed the proof of the last part
of (2). As for (3), we argue in the following way. The family of
functions
$z\mapsto(4\pi r^2)^{-n/2}e^{-|z-x|^2/4r^2}$ indexed by $(x,r)$ in a compact set is equicontinuous. In addition, \eqref{eq:tail} implies that their integrals outside sufficiently large balls are uniformly small; so uniform convergence follows from that of the weight measures.

\emph{Step 5: currents at all times.} Let $\zeta$ be a smooth $n$-form compactly supported in $B_\varrho$. Denote the immersion of $\cL^i_t$ by $G_t$. Applying the Cartan formula and Stokes's formula to the closed manifold $\Sigma$, we have the following
\[
 \frac{d}{dt}\int_\Sigma G_t^*\zeta=\int_\Sigma G_t^*(H\lrcorner\,d\zeta),
 \qquad\text{so}\qquad
 \bigl|[\cL^i_t](\zeta)-[\cL^i_{t_\circ}](\zeta)\bigr|\le\sup|d\zeta|
 \int_{-1}^A\!\!\int_{\cL^i_s\cap B_\varrho}|H| .
\]
By \eqref{eq:step1} and \eqref{eq:C0}, we see that the right side converges to $0$ as $i\to\infty$. Thus, $[\cL^i_t]\to T$ for all $t\in[-1,A)$.

\emph{Step 6: varifolds at all times.}  Let $t$ be fixed and $B$ be a ball
with $\|T\|(\partial B)=0$.  From Steps 4, 5, and the lower
semicontinuity
\[
 \|T\|(B)\le\liminf\|[\cL^i_t]\|(B)\le\limsup\|[\cL^i_t]\|(B)
 \le\lim\|\cL^i_t\|(B)=\|T\|(B).
\]
Hence with $T_i=[\cL^i_t]$ we have $\|T_i\|(B)\to\|T\|(B)$ and weak
convergence $\vec{T_i}\|T_i\|\rightharpoonup\vec T\|T\|$ in $B$.  From
lower semicontinuity in open subsets of $B$ we also have weak
convergence $\|T_i\|\rightharpoonup\|T\|$ in $B$.  Take
$\varepsilon>0$.  There exists $\eta\in C_c(B;\Lambda_n\RR^{2n})$ with
$|\eta|\le1$ and $\int_B|\vec T-\eta|^2\,d\|T\|<\varepsilon^2$.
Expanding the square and using the fact that $\|T_i\|(B)\to\|T\|(B)$,
$\|T_i\|\rightharpoonup\|T\|$ and
$\vec{T_i}\|T_i\|\rightharpoonup\vec T\|T\|$ we get
\[
  \lim_{i\to\infty}\int_B|\vec{T_i}-\eta|^2\,d\|T_i\|
  =\lim_{i\to\infty}\Bigl(\int_B(1+|\eta|^2)\,d\|T_i\|
    -2\int_B\ip{\vec{T_i}}{\eta}\,d\|T_i\|\Bigr)
  =\int_B|\vec T-\eta|^2\,d\|T\|<\varepsilon^2 .
\]
If we take $f\in C_c(B\times\{|\xi|\le1\})$ and $L$-Lipschitz in $\xi$
we see from Cauchy--Schwarz
$\bigl|\int_B(f(x,\vec{T_i})-f(x,\eta))\,d\|T_i\|\bigr|\le
L\,\|T_i\|(B)^{1/2}\bigl(\int_B|\vec{T_i}-\eta|^2\,d\|T_i\|\bigr)^{1/2}$
and the same estimate for $T$.  Also
$\int_B f(x,\eta)\,d\|T_i\|\to\int_B f(x,\eta)\,d\|T\|$.  If we let
$i\to\infty$ and then $\varepsilon\to0$ we get
$\int_B f(x,\vec{T_i})\,d\|T_i\|\to\int_B f(x,\vec T)\,d\|T\|$.  By
uniform approximation this holds for all
$f\in C_c(B\times\{|\xi|=1\})$.  If we restrict it to functions of the
unoriented $n$-plane of $\xi$ we have $|T_i|\to|T|$ as varifolds in $B$.
Also at $\cH^n$-almost all image points the preimages have the same tangent
plane, so $|\cL^i_t|-|T_i|$ is a non-negative varifold with
weight $\|\cL^i_t\|-\|T_i\|$, which converges
to zero on $B$ by the display.  Hence $|\cL^i_t|\to|T|$.  This proves (2).

\emph{Step 7: smooth convergence.} Let $K$, $[a,b]$, and $\Gamma$ satisfy (4), and set $K_s$ as the closed $s$-neighbourhood of $K$. As the surface $\Gamma$ is smooth and embedded, and it has multiplicity one in $O$, and as $T$ satisfies the area bound, we can find $\varrho>0$ so that $5\varrho^2<a+1$, $K_{4\varrho}\subset O$, and $\Theta(T,x,\varrho)\le 1+\frac12\varepsilon_W$ for every $x\in K_{3\varrho}$. From (3) it follows that for all sufficiently large $i$ we have $\Theta(\cL^i_s,x,\varrho)\le 1+\varepsilon_W$ for all $x\in K_{3\varrho}$ and $s\in[a-5\varrho^2,b]$. Furthermore, from (T3) we get the estimates $|\nabla^kA|\le C_k\varrho^{-k-1}$ on $\cL^i_t\cap K_\varrho$ for $t\in[a,b]$.
Let $\eta\in(0,\varrho)$, and choose $\varrho'\le\varrho$ so that $\Theta(T,x,\varrho')\le\frac12$ for any $x\in K_\varrho$ with $\operatorname{dist}(x,\Gamma)\ge\eta$. The existence of such a $\varrho'$ is guaranteed by \eqref{eq:tail}. Now, if such a point $x$ belongs to $\cL^i_t$, then \eqref{eq:huisken} and the smoothness of the flow give $1\le\Theta(\cL^i_{t-\varrho'^2},x,\varrho')$, contradicting (3) for large $i$. In particular, for sufficiently large $i$, $\cL^i_t\cap K_\varrho$ lies in the $\eta$-neighbourhood of $\Gamma$. The curvature bounds show that each point of $\cL^i_t\cap K_{\varrho/2}$ belongs to a graph over a disc of fixed radius in the tangent space, with uniformly bounded $C^k$ norms for each $k$. The limits of these graphs are graphs over a fixed disc in $\Gamma$, thus smooth $n$-dimensional submanifolds of $\Gamma$. In particular, their tangent planes tend to the tangent planes of $\Gamma$, which implies that the pieces are normal graphs over $\Gamma$ whose sections are bounded in every $C^k$ and tend to zero uniformly, hence in every $C^k$.
According to (2), the corresponding weights converge to $\cH^n\llcorner\Gamma$. Therefore, there is exactly one graph lying over each sufficiently small disc of $\Gamma$. Indeed, we test the weights with a non-negative continuous function supported in a thin tubular cylinder over the disc and positive over a smaller concentric disc. Since the Jacobians of the normal graphs converge to one, two pieces would give asymptotically twice the mass of the limit, and no piece would give zero mass, whereas the limit has multiplicity one and positive mass there. Finitely many such discs cover the part of $\Gamma$ in a compact neighbourhood of $K$.
Indeed, the pieces coincide on the intersection of any two of them because there is only one piece. Hence, the local sections glue into a global section over an open subset of $\Gamma$ with the graph coinciding with the complete inverse image of a neighbourhood of $K$. This finishes the proof of (4).
\end{proof}

\begin{remark}[The regular-point alternative]\label{rem:dichotomy}
We record what replaces Proposition~\ref{prop:compactness} when the centres do not tend to the singular point.

\emph{(A) Blow-ups in negative times.} Consider $(z_i,t_i)\to(z_*,t_*)$
with $t_*<0$. Moreover, $\varrho_i\to0$ and $A>0$. Then, there is a
subsequence of $\varrho_i^{-1}(L_{t_i+\varrho_i^2(t+1)}-z_i)$,
$t\in[-1,A]$, that locally smoothly converges to a static union of
finitely many affine $n$-planes with positive integer multiplicities
(perhaps empty). Moreover, the weights, varifolds and Gaussian
densities converge according to
Proposition~\ref{prop:compactness}\textup{(2)--(3)}. The
currents converge to the sum of the same planes. The sheet of a
plane has its orientation induced by the parametrization. The sheets of
equal images with opposite orientations cancel out in the sum. For this
reason the limit in this alternative always refers to the
varifold limit. Furthermore, the multiplicity of a plane is equal to the
number of sheets converging to that plane. In fact, $F_{t_*}$ is an
immersion of the compact manifold $\Sigma$, and thus the preimage
$F_{t_*}^{-1}(z_*)=\{p^1,\dots,p^N\}$ is a finite set, perhaps empty.
Consider the linear subspace
$\Pi^k=dF_{t_*}(T_{p^k}\Sigma)$. Denote the orthogonal projections onto
$\Pi^k$ and onto $(\Pi^k)^\perp$ by $\pi_k$ and $\pi_k^\perp$,
respectively.  Because of the inverse function theorem and the smoothness of $F$, there exist pairwise disjoint open neighbourhoods $V^k$ of the points $p^k$ in $\Sigma$, a compact interval $I$ which is a neighbourhood of $t_*$ in $[-T_0,0)$, and positive numbers $\iota$ and $C_j$ such that the following facts are true for all $t\in I$. The map $\pi_k\circ F_t$ is a diffeomorphism of $V^k$ onto an open subset of $\Pi^k$ that contains the ball $D^k:=\{a\in\Pi^k:|a-\pi_kz_*|<2\iota\}$. As a result, the set $F_t(V^k)$ can be described as a graph, namely as the set $\{a+u^k(a,t)\}$, where the function $u^k$ depends smoothly on the pair $(a,t)$ with values in the orthogonal complement $(\Pi^k)^\perp$. On $D^k\times I$, it satisfies the inequalities $|D_a^ju^k|\le C_j$ for $j\ge1$ and $|\partial_tu^k|\le C_1$. Furthermore, $D_au^k(\pi_kz_*,t_*)=0$, because $\Pi^k$ is the tangent plane to $F_{t_*}$ at $p^k$. Lastly, $|F_t(p)-z_*|\ge2\iota$ for all $p\notin\bigcup_kV^k$. That is true due to the compactness of $\Sigma\setminus\bigcup_kV^k$, which is disjoint from $F_{t_*}^{-1}(z_*)$. Thus for all $t\in I$, each parameter point $p$ such that $|F_t(p)-z_*|<2\iota$ is contained in exactly one of the $V^k$ and $\pi_kF_t(p)\in D^k$; so we have the flow near $z_*$ made up of $N$ single graphs. We never have a sheet listed twice.

Let $i$ be big enough that $|z_i-z_*|<\iota$ and the physical times $t_i+\varrho_i^2(t+1)$ for $t\in[-1,A]$ belong to $I$. Then we recentre the $k$-th sheet around the projection of $z_i$. So let $a_i^k=\pi_kz_i$, $\nu_i^k=\pi_k^\perp z_i$. Then the part of the $k$-th sheet above $D^k$ after rescaling by $\varrho_i^{-1}$ about $z_i$ contains the graph of
\[
  v_i^k(a',t)=\varrho_i^{-1}\Bigl(u^k\bigl(a_i^k+\varrho_ia',\,
    t_i+\varrho_i^2(t+1)\bigr)-\nu_i^k\Bigr),
\]
over $\{a'\in\Pi^k:|a'|<\iota/\varrho_i\}$, and for any $R>0$, any parameter point whose image after rescaling lies in $B_R$ belongs to one of these $N$ graphs (with $|a'|<R$) for large enough $i$. Then $D_{a'}v_i^k=D_au^k\to D_au^k(\pi_kz_*,t_*)=0$ uniformly on compact subsets of $\Pi^k\times[-1,A]$, $|D_{a'}^jv_i^k|\le
C_j\varrho_i^{j-1}\to0$ for $j\ge2$, and $|\partial_tv_i^k|\le
C_1\varrho_i\to0$. Let $c_i^k=v_i^k(0,-1)\in(\Pi^k)^\perp$ be the rescaled offset of $z_i$ from
the $k$-th sheet over its projection. After passing to a common subsequence, for each $k$ either $|c_i^k|\to\infty$ or $c_i^k\to c^k$. But in either case $v_i^k-c_i^k\to0$ uniformly on compacts, due to the bounds on first derivatives.
Therefore, in the former case, the $k$-th sheet escapes every compact subset, while in the latter case, it converges smoothly on compact subsets to the affine plane $\Pi^k+c^k$. This implies that the resulting limit will be a fixed finite set of planes $\Pi^k+c^k$ with an index $k$ of the latter kind, where the multiplicity of a plane equals the number of such indices $k$.

\emph{(B) Pairs.} In the case when the limit of (A) has a tangent cone $W_0$ at infinity of multiplicity one, it is formed by two planes, $P_1+c_1$ and $P_2+c_2$, both of multiplicity one. As $P_1\oplus P_2=\CC^n$, there exist $a_j\in P_j$ such that $c_1-c_2=a_1-a_2$. For $c:=c_1-a_1=c_2-a_2$, we get the limit to be $W_0+c$. Its Gaussian density at the origin with scale one is given by the formula $\sum_j e^{-|\pi_{P_j^\perp} c|^2/4}$ which is equal to 2 if and only if $c\in P_1\cap P_2=\{0\}$.

\emph{(C) The dichotomy.} Let us now take into account flows $\cL^i$ of the $(\dg)$-class with data $(X_i,T_i,h_i)$ such that $\cL^i_{-1}$ is a $\delta_i^2$-graph over $W_0$ on $A_{\delta_i^{-1},\delta_i}$, where $\delta_i\to0$. Then $h_i\to0$. Indeed, by the maximum principle, $L_t\subset B_D$ for a fixed $D$ and all $t$, while $L_{T_i}$ contains a point at distance at least $h_i/(2\delta_i)$ from $X_i$, and $|X_i|\le\sqrt2$. Suppose now that $|x_i|\le1$ and $r_i\in(0,\frac12]$, and consider the sub-rescalings
\[
  r_i^{-1}(\cL^i_{-1/2}-x_i)=(h_ir_i)^{-1}(L_{t_i}-z_i),\qquad
  z_i=X_i+h_ix_i,\quad t_i=T_i+\tfrac12h_i^2 .
\]
As $h_i^2<-T_i$, one has $-t_i>\frac12h_i^2$. Therefore, the physical scale $h_ir_i$ satisfies
\begin{equation}\label{eq:ratio}
  h_ir_i/\sqrt{-t_i}\le\sqrt2\,r_i ,
\end{equation}
and $t_i+2(h_ir_i)^2\le T_i+h_i^2<0$. Taking a subsequence, let us suppose that $T_i\to T_*\in[-2,0]$. If $T_*=0$, then $|X_i|,h_i<\sqrt{-T_i}\to0$, and $(z_i,t_i)\to(0,0)$, hence, Proposition~\ref{prop:compactness} is applicable to the triples $(z_i,t_i,h_ir_i)$ with $A=1$. If $T_*<0$, then $t_i\to T_*<0$. As $|z_i|\le|X_i|+h_i\le2\sqrt2$, one can choose a further subsequence such that $z_i$ converges; in this case, \textup{(A)} is applicable with $\varrho_i=h_ir_i$.
This same alternative is applicable to the flows $\cL^i$ themselves with triples $(X_i,T_i,h_i)$, and, in view of Lemma~\ref{lem:rolling}, to the rescaled flows of admissible data, whose rolling flows satisfy $\cL_{-1/2}=N_\tau$ and $\cL_{-1}=\sqrt{3/2}\,N_{\tau-\log(3/2)}$. Admissibility only provides the conditions on the space-time parameters: whenever a statement about the $(\dg)$-class requires an annular graph at time $-1$, this remains a hypothesis on the slice $\sqrt{3/2}\,N_{\tau-\log(3/2)}$. We shall call this alternative the \emph{dichotomy} of this remark.
\end{remark}

\begin{definition}[Good blow-up sequence; {\cite[Definition~21]{LiSz}}]
\label{def:good}
An integral cycle $T$ which is calibrated by $\Phi_0$ has \emph{tangent
cone $W_0$ at infinity with multiplicity one} if
$(\eta_R)_\#|T|\to|P_1|+|P_2|$ as $R\to\infty$, and it is a
\emph{translate of $W_0$} if $|T|=|P_1+c|+|P_2+c|$ for some
$c\in\CC^n$.  A sequence $(x_i,t_i,r_i)$ with $(x_i,t_i)\to(0,0)$,
$r_i\to0$ and $r_i<\sqrt{-t_i}$ is a \emph{good blow-up sequence} if
$r_i^{-1}(L_{t_i}-x_i)$ converges, in the sense of
Proposition~\ref{prop:compactness}, to a cycle $T$ whose tangent cone at
infinity is $W_0$ with multiplicity one and which is not a translate of
$W_0$.  We denote by \textup{(N)} the hypothesis that \emph{no} good
blow-up sequence exists.
\end{definition}

\subsection{Lawlor necks and the theorem of Li and Wang}
\label{ss:lawlor}
For $a\in(0,\infty)^n$ define
\[
  P_a(s)=\frac{\prod_{j}(1+a_js^2)-1}{s^2},\qquad
  \psi_j(y)=a_j\int_{-\infty}^{y}\frac{ds}{(1+a_js^2)\sqrt{P_a(s)}},\qquad
  \phi_j(a)=\psi_j(+\infty).
\]
The function $P_a$ is extended continuously to $s=0$ by putting
$P_a(0)=\sum_ja_j$.
The construction is due to Lawlor \cite{La}, whereas the
calibration approach behind it is due to Harvey and Lawson
\cite{HL}. In the explicit parametrization provided in
\cite[Example~2.5]{Jo15} and \cite[Example~3.9]{IJO},
\[
  N_a=\Bigl\{\bigl(e^{i\psi_j(y)}\sqrt{a_j^{-1}+y^2}\;\omega_j\bigr)_{j=1}^n
     : y\in\RR,\ \omega\in S^{n-1}\subset\RR^n\Bigr\}
\]
is a smooth and embedded special Lagrangian submanifold which is
diffeomorphic to $S^{n-1}\times\RR$ and is asymptotic to
$\RR^n\cup\mathrm{diag}(e^{i\phi_j(a)})\RR^n$, where
$\sum_j\phi_j(a)=\pi$. A \emph{Lawlor neck asymptotic to a pair $W$}
is a set of the form $U(N_a)+c$, where $U$ is unitary, $c\in\CC^n$,
and $U$ takes the asymptotic pair of $N_a$ to $W$.

Given an ordered pair $(P,Q)$ of oriented $n$-planes in $\RR^{2n}$ with
unit orienting $n$-vectors $\xi_P,\xi_Q$, one can choose an
orthonormal basis $e_1,\dots,e_n,f_1,\dots,f_n$ of $\RR^{2n}$, known
as a \emph{characterizing frame}, and uniquely determined real numbers
$0\le\theta_1\le\dots\le\theta_{n-1}\le\theta_n\le\pi-\theta_{n-1}$,
known as the \emph{characterizing angles} of the pair, with
\[
  \xi_P=e_1\wedge\dots\wedge e_n,\qquad
  \xi_Q=\bigwedge_{j=1}^n(\cos\theta_j\,e_j+\sin\theta_j\,f_j);
\]
see \cite{La,Na} and \cite[\S2.1]{LiWa}. The angles are
unique because $\cos\theta_1\ge\dots\ge\cos\theta_{n-1}\ge|\cos\theta_n|$
are the singular values of the orthogonal projection of $Q$ onto $P$, and
the sign of $\cos\theta_n$ is determined by the sign of
$\ip{\xi_P}{\xi_Q}=\prod_j\cos\theta_j$. However, the characterizing
frame is not necessarily unique.

\begin{lemma}[Index and the angle criterion; cf.\
{\cite[Lemma~5]{DLee}}]\label{lem:angles}
Let $P,Q$ be transverse Lagrangian planes in $\CC^n$, both calibrated by
$\Phi_0$ and oriented by it.
\begin{itemize}
\item[(i)] There is a unitary map $U$ of $\CC^n$ with
  \[
    U(P)=\RR^n,\qquad U(Q)=\mathrm{diag}(e^{i\varphi_j})\RR^n,\qquad
    0<\varphi_j<\pi .
  \]
  The numbers $\varphi_1,\dots,\varphi_n$ are determined by the ordered
  pair $(P,Q)$ up to their order, and
  $\sum_j\varphi_j=k\pi$ for an integer $1\le k\le n-1$, which we call
  the \emph{index} of $(P,Q)$.  The index of $(Q,P)$ is $n-k$.
\item[(ii)] The characterizing angles
  $0<\theta_1\le\dots\le\theta_n\le\pi-\theta_{n-1}$ of the oriented
  pair $(P,Q)$ satisfy
  \[
    \theta_n\le\theta_1+\dots+\theta_{n-1},
  \]
  with equality if and only if $k\in\{1,n-1\}$.
\item[(iii)] Let $k\in\{1,n-1\}$, and let $(e_j',f_j')$ be the
  characterizing frame of $(P,Q)$ chosen in the proof below.  Then the
  orthogonal complex structure $J'$ with $J'e_j'=f_j'$ for $j<n$ and
  $J'e_n'=-f_n'$ is $J'=J$ if $k=1$, and $J'=-J$ if $k=n-1$.
\end{itemize}
In particular, for $n=3$ the equality $\theta_3=\theta_1+\theta_2$
always holds, whereas for $n\ge4$ and $2\le k\le n-2$ the inequality in
\textup{(ii)} is strict.
\end{lemma}

\begin{proof}
\emph{Normal form.} Pick a unitary mapping that sends $P$ into $\RR^n$, and represent the image of $Q$ as $A\RR^n$, where $A$ is a unitary operator. Then $S=AA^T$ is symmetric and unitary. Its real and imaginary parts are commuting symmetric real operators and therefore there exists a real orthogonal matrix $O$ for which
$S=O\,\mathrm{diag}(e^{2i\varphi_j})\,O^T$, with $\varphi_j\in[0,\pi)$. Put $B=O\,\mathrm{diag}(e^{i\varphi_j})$; then $BB^T=AA^T$. Therefore, $B^{-1}A$ is a unitary operator satisfying $(B^{-1}A)(B^{-1}A)^T=I$; thus it is real and $A\RR^n=B\RR^n$. Applying the mapping $O^{-1}$ that preserves $\RR^n$, we get
\[
  P=\RR^n,\qquad Q=\mathrm{diag}(e^{i\varphi_j})\RR^n,\qquad
  \varphi_j\in(0,\pi),
\]
as $\varphi_j\ne0$ due to the transversality condition.
We recall that any unitary transformation preserving $\RR^n$ is a real orthogonal transformation. Thus, changing the choice of the first transformation and the corresponding $A$ gives rise to replacing $A$ with $O_1AO_2$ and $S$ with $O_1SO_1^T$, where $O_1,O_2$ are real orthogonal transformations. The eigenvalues $e^{2i\varphi_j}$ of $S$, and thus the numbers $\varphi_j$ themselves, up to the choice of the order, are defined uniquely for the given ordered pair $(P,Q)$. Unitary maps are isometries which commute with $J$; hence both the characterizing angles and property \textup{(iii)} are preserved. Since they multiply $\Omega$ by a unimodular constant, the transformed oriented planes $P$ and $Q$ are still calibrated by a common form $\RePart(e^{-i\alpha}\Omega)$.

\emph{Phases and the index.} Let $e_j,f_j=Je_j$ be the standard basis and
$q_j=\cos\varphi_je_j+\sin\varphi_jf_j$. We denote
$\xi_P=\epsilon_Pe_1\wedge\dots\wedge e_n$ and
$\xi_Q=\epsilon_Qq_1\wedge\dots\wedge q_n$ for signs
$\epsilon_P,\epsilon_Q$. From $\Omega(e_1,\dots,e_n)=1$ and
$\Omega(q_1,\dots,q_n)=e^{i\sum\varphi_j}$ we have by the calibration
condition
$e^{i\alpha}=\epsilon_P$ and
$\epsilon_Qe^{i\sum\varphi_j}=\epsilon_P$. From $\sum\varphi_j\in(0,n\pi)$
follows $\sum_j\varphi_j=k\pi$ for an integer
$1\le k\le n-1$. Thus $\epsilon_Q=(-1)^k\epsilon_P$.
The unitary map $\mathrm{diag}(e^{-i\varphi_j})$ maps $Q$ to $\RR^n$, and $P$
to $\mathrm{diag}(e^{i(\pi-\varphi_j)})\RR^n$. Thus the index of $(Q,P)$ is
$n-k$. We have thus shown \textup{(i)}.

\emph{The characterizing angles.} Denote by
$\gamma_j=\min\{\varphi_j,\pi-\varphi_j\}\in(0,\frac\pi2]$, $I=\{j:
\varphi_j>\frac\pi2\}$ and $m=|I|$. Further, put
$\varsigma_j=-1$ if $j\in I$, $\varsigma_j=1$ if $j\notin I$. Then
\[
  q_j=\varsigma_j\tilde q_j,\qquad
  \tilde q_j=\cos\gamma_j\,e_j+\sin\gamma_j\,\varsigma_jf_j ,
\]
and thus $\xi_Q=(-1)^{k+m}\epsilon_P\,\tilde q_1\wedge\dots\wedge
\tilde q_n$. Relabelling the indices, which multiplies
$e_1\wedge\dots\wedge e_n$ and $\tilde q_1\wedge\dots\wedge\tilde q_n$
by the same sign, we may suppose that $\gamma_1\le\dots\le\gamma_n$.
Then $\xi_P=\epsilon\,e_1\wedge\dots\wedge e_n$ and
$\xi_Q=(-1)^{k+m}\epsilon\,\tilde q_1\wedge\dots\wedge\tilde q_n$ for
some sign $\epsilon$. Consider
\[
  e_j'=e_j,\quad f_j'=\varsigma_jf_j\quad(j<n),\qquad
  e_n'=\epsilon e_n,\quad f_n'=(-1)^{k+m}\epsilon\,\varsigma_nf_n .
\]
It is an orthonormal basis in $\RR^{2n}$ and $\xi_P=e_1'\wedge\dots\wedge
e_n'$. Furthermore,
\[
  (-1)^{k+m}\epsilon\,\tilde q_n=(-1)^{k+m}\cos\gamma_n\,e_n'
  +\sin\gamma_n\,f_n' ,
\]
From here we get
$\xi_Q=\tilde q_1\wedge\dots\wedge\tilde q_{n-1}\wedge
\bigl((-1)^{k+m}\epsilon\,\tilde q_n\bigr)
=\bigwedge_j(\cos\theta_je_j'+\sin\theta_jf_j')$, where
\[
  \theta_j=\gamma_j\quad(j<n),\qquad
  \theta_n=\begin{cases}
    \gamma_n&\text{if $k+m$ is even,}\\
    \pi-\gamma_n&\text{if $k+m$ is odd.}
  \end{cases}
\]
The values satisfy
$0<\theta_1\le\dots\le\theta_{n-1}\le\theta_n\le\pi-\theta_{n-1}$,
since $\gamma_{n-1}\le\gamma_n\le\frac\pi2$. By the uniqueness property
these are the characterizing angles, and $(e_j',f_j')$ is a characterizing
frame.

\emph{The inequality.} Put $g_-=\sum_{j\in I}\gamma_j$,
$g_+=\sum_{j\notin I}\gamma_j$, and $g=g_-+g_+$. Since
$\varphi_j=\pi-\gamma_j$ if $j\in I$ and $\varphi_j=\gamma_j$ if
$j\notin I$, from the equality $\sum_j\varphi_j=k\pi$ we get
\[
  g_+-g_-=(k-m)\pi ,\qquad\text{so that}\qquad
  g\ge|g_+-g_-|=|k-m|\,\pi .
\]
Also, we have
\[
  k=1\ \Longrightarrow\ m\le1,\qquad\qquad
  k=n-1\ \Longrightarrow\ m\ge n-1 .
  \tag{$\ast$}
\]
Indeed, if two indices satisfy $\varphi_j>\frac\pi2$, then
$\sum_j\varphi_j>\pi$; and since $n\ge3$, if two indices satisfy
$\pi-\varphi_j\ge\frac\pi2$, then $\sum_j(\pi-\varphi_j)>\pi$,
whereas $\sum_j(\pi-\varphi_j)=\pi$ if $k=n-1$.

Firstly, let us suppose that $k+m$ is odd. Then $\theta_n=\pi-\gamma_n$, and
$\sum_{j<n}\theta_j-\theta_n=g-\pi$. Since $|k-m|\ge 1$, we get
that $g\ge\pi$, proving the inequality. Equality holds if and only if
$|k-m|=1$ and $\min\{g_-,g_+\}=0$. Under these conditions, positivity of the $\gamma_j$
means that $g_-=0$ gives $m=0$, and then $k=1$, while
$g_+=0$ gives $m=n$, and then $k=n-1$. Conversely,
if $k=1$, then $m=0$ from $(\ast)$ and the parity of $k+m$;
similarly, if $k=n-1$, then $m=n$. In both cases, $g=\pi$.

Suppose now that $k+m$ is even. Then $\theta_n=\gamma_n$, and
$\sum_{j<n}\theta_j-\theta_n=g-2\gamma_n$. If $m\ne k$, then
$|k-m|\ge 2$, and hence $g\ge 2\pi>2\gamma_n$. This proves the strictness of
the inequality, and $(\ast)$ together with the parity of $k+m$ implies that
$k\notin\{1,n-1\}$. If $m=k$, then $g_-=g_+=\frac12g$. Both $I$ and
its complement are non-empty because $1\le k\le n-1$. The set containing the
index $n$ has sum $\frac12g\ge\gamma_n$, and this proves the inequality.
Equality holds exactly when this set is $\{n\}$; in this case, $m=1$ or
$m=n-1$, and hence $k\in\{1,n-1\}$.
On the other hand, suppose $k=m=1$ and $I=\{j_0\}$. Then
$\gamma_{j_0}=\frac12g=\sum_{j\ne j_0}\gamma_j$, which is larger than each
$\gamma_j$ for $j\ne j_0$, because $n\ge3$. Hence $j_0=n$,
$I=\{n\}$, and equality holds. If $k=m=n-1$, the same reasoning applied
to the complement of $I$ shows that it is $\{n\}$. This proves \textup{(ii)}.

\emph{The adapted complex structure.} For the frame selected above, the equality $J'e_j'=f_j'$ gives $J'e_j=\varsigma_jJe_j$ for $j<n$, whereas $J'e_n'=-f_n'$ gives $J'e_n=(-1)^{k+m+1}\varsigma_nJe_n$. First consider $k=1$. As we have seen before, either $m=0$, $k+m$ is odd, and all $\varsigma_j=1$, or $m=1$, $k+m$ is even, $I=\{n\}$, and $\varsigma_n=-1$. In both cases, $J'e_j=Je_j$ for all $j$. Next let $k=n-1$. Either $m=n$, $k+m$ is odd, and all $\varsigma_j=-1$, or $m=n-1$, $k+m$ is even, $\varsigma_j=-1$ for $j<n$, and $\varsigma_n=1$. In both cases, $J'e_j=-Je_j$ for all $j$. Since $J$ and $J'$ are orthogonal complex structures which map $P=\RR^n$ onto its orthogonal complement, $J'=\pm J$ on $P$ entails $J'=\pm J$ on $\RR^{2n}$. This proves \textup{(iii)}.
\end{proof}

The theorem of Li and Wang \cite[Theorem~1.1]{LiWa} holds in every dimension $n\ge2$. It deals with transverse oriented $n$-planes in $\RR^{2n}$ such that their characterizing angles satisfy the equality $\theta_n=\theta_1+\dots+\theta_{n-1}$. Lawlor necks from the theorem are defined relative to the orthogonal complex structure $J'$ determined by the characterizing frame: $J'e_j=f_j$ for $j<n$ and $J'e_n=-f_n$; cf. \cite[\S2.1]{LiWa}. For $n\ge3$, the case that interests us in the current paper, the necks are parametrized as above in \cite[\S4]{LiWa} with parameters $\rho_j=a_j^{-1}$. The case $n=2$ is considered in \cite[\S2.3]{LiWa}. By Lemma~\ref{lem:angles}\textup{(ii)}, for the planes considered in the lemma, the angle equality holds if and only if the index $k$ of the pair belongs to $\{1,n-1\}$. In this case, the notion of Lawlor neck from \cite{LiWa} coincides with our notion of Lawlor neck. Indeed, for the characterizing frame from Lemma~\ref{lem:angles}\textup{(iii)}, one has $J'=J$ for $k=1$, and $J'=-J$ for $k=n-1$. A Lawlor neck with respect to $-J$ is the complex conjugate $\overline{U(N_a)+c}$ of a set $U(N_a)+c$, where $U$ is a unitary matrix. As the integrand in the definition of $\psi_j$ is an even function, one has $\psi_j(-y)=\phi_j(a)-\psi_j(y)$, hence, $\overline{N_a}=\mathrm{diag}(e^{-i\phi_j(a)})N_a$, and $\overline{U(N_a)+c}=\overline U\,\mathrm{diag}(e^{-i\phi_j(a)})(N_a)+\bar c$ is a Lawlor neck in our sense. In both cases, the asymptotic pair is the given pair. We thus formulate the theorem as follows.

\begin{theorem}[Li--Wang {\cite[Theorem~1.1]{LiWa}}]\label{thm:LiWang}
Let $P,Q\subset\CC^n$ be transverse Lagrangian planes which are
calibrated by $\Phi_0$ and oriented by it, and suppose that the index
of $(P,Q)$ is $k\in\{1,n-1\}$, so that by
Lemma~\ref{lem:angles}\textup{(ii)} their characterizing angles satisfy
$\theta_n=\theta_1+\dots+\theta_{n-1}$.  Let $T$ be a stationary
integral $n$-cycle with
\[
  (\eta_R)_\#T\to[P]+[Q],\qquad (\eta_R)_\#|T|\to|P|+|Q|
  \qquad(R\to\infty),\quad \eta_R(x)=x/R,
\]
locally as currents and as varifolds.  Then $T$ is a translate of
$[P]+[Q]$, or a translate of the integral current of multiplicity one
carried by a Lawlor neck asymptotic to $P\cup Q$ in the sense defined
above, with the orientation fixed by the limit $[P]+[Q]$ at infinity.
\end{theorem}

Our index hypothesis selects exactly the pairs of
Lemma~\ref{lem:angles} to which \cite[Theorem~1.1]{LiWa} applies.
If $2\le k\le n-2$, which is possible only for $n\ge4$, then by
Lemma~\ref{lem:angles}\textup{(ii)} the characterizing
angles satisfy the strict inequality $\theta_n<\theta_1+\dots+\theta_{n-1}$,
and \cite[Theorem~1.1]{LiWa} is unavailable.  Moreover, no Lawlor
neck is asymptotic to such a pair: the asymptotic pair of $N_a$ has
index $1$ or $n-1$, depending on the order of its two planes, and the index
of an ordered pair is invariant under unitary maps.  In this range, the cycles
calibrated by $\Phi_0$ are treated in Proposition~\ref{prop:rigidity}
of Section~\ref{sec:ident}: such a cycle whose tangent cone at
infinity is $[P]+[Q]$ is a translate of $[P]+[Q]$.
\section{A local primitive and the slice estimate}\label{sec:slice}

\subsection{Short paths and the primitive}\label{ss:paths}

Throughout this subsection, $F\colon M\to\CC^n$ is an arbitrary smooth
Lagrangian immersion of a closed $n$-manifold $M$ with induced metric
and real-valued Lagrangian angle $\theta$, and $\Sigma'$ is a connected
component of $F^{-1}(B_2)$. There is no reference to a flow or centre
condition here; only hypotheses \textup{(H1)--(H3)} below concerning $F$
are invoked in the statements of this subsection. In the applications,
$F$ is a time slice of a rescaled flow, so that $M=\Sigma$, or a
translate $F-x_0$ of such a slice. Let $0<a\le\frac1{16}$.
\begin{itemize}
\item[(H1)] $|\theta-\theta_*|\le\pi/3$ on $\Sigma'\cap F^{-1}(B_{8a})$
  for a real constant $\theta_*$;
\item[(H2)] the whole preimage $F^{-1}(\{a\le|x|\le2\})$ is the disjoint
  union of two embedded sheets. The $j$-th sheet is a normal graph over
  $P_j'$ of the field $v_j$ with $|v_j|\le c|z|$, $|\nabla v_j|\le c$,
  where $P_1'\cup P_2'$ is a transverse pair and the dimensional
  constant $c$ is sufficiently small to make $|x|$ strictly increasing
  along rays;
\item[(H3)] $\cH^n\bigl(F^{-1}(B_\varrho(x))\bigr)\le C_0\varrho^n$ for
  all $x\in\CC^n$ and $\varrho>0$, as in \eqref{eq:C0}; this is
  invariant under translations of $F$.
\end{itemize}
Note that in (H2), along a ray $\varrho\mapsto\varrho\omega$ of $P_j'$,
we have $\frac{d}{d\varrho}|\varrho\omega+v_j(\varrho\omega)|^2\ge2\varrho(1-c^2)>0$
by \eqref{eq:pythagoras}. The portion of a ray that is under $j$-th
sheet is one interval where $|F|$ grows from $a$ to $2$.
More precisely, let $D_j\subset P_j'$ be the domain of $v_j$.  In the part of $D_j$ where $a<|F|<2$, the sheet is an open subset of the manifold $M$ without boundary, and the graph projection is a local diffeomorphism. Hence, this part is open in $P_j'$. In addition, the whole preimage of $\{a\le |x|\le 2\}$ is compact because $M$ is closed. This means that a maximal subinterval of a ray in this open part cannot have an endpoint where $a<|F|<2$: any limit point of the subinterval on the sheet will be in the open part. Hence, $|F|$ converges to $a$ and $2$ at the endpoints. A single ray cannot have two such subintervals because $|z|\le |F|\le\sqrt{1+c^2}\,|z|$ and $a<2/\sqrt{1+c^2}$. Thus, the set of directions $\omega\in S^{n-1}$ of rays that intersect $D_j$ is open. It is also closed because it is the image under $z\mapsto z/|z|$ of the compact level set $\{|F|=1\}$ on the sheet. As $S^{n-1}$ is connected, all rays intersect $D_j$.
Therefore, every level set $\{|F|=\ell\}$, for $\ell\in[a,2]$, intersects every sheet in a smooth $(n-1)$-sphere that is a radial graph. On every sheet, the direction $\omega=z/|z|$ of the base point and the radius $|F|$ give coordinates $(\omega,|F|)\in S^{n-1}\times[a,2]$. For $\ell\in[a,2)$, let $\mathrm{ret}_\ell$ be a map from $F^{-1}(B_2)$ to itself which is equal to the identity on $F^{-1}(\overline B_\ell)$ and, on the sheets, replaces the radial coordinate $|F|$ with $\min\{|F|,\ell\}$. These definitions coincide when $|F|=\ell$ and apply on closed subsets that cover $F^{-1}(B_2)$, hence $\mathrm{ret}_\ell$ is continuous. The homotopy which replaces $|F|$ with $(1-u)|F|+u\min\{|F|,\ell\}$, for $u\in[0,1]$, joins this map to the identity.  In other words, $\mathrm{ret}_\ell$ is a deformation retraction of $F^{-1}(B_2)$ to the closed set $F^{-1}(\overline B_\ell)$. Every component of $F^{-1}(B_2)$ contains precisely one component of $F^{-1}(\overline B_\ell)$, and for every $\ell\in [a,2)$, $\Sigma'$ is retracted to $\Sigma'\cap F^{-1}(\overline B_\ell)$ along rays. In particular, the \emph{core} $K=\Sigma'\cap F^{-1}(\overline B_{2a})$ is connected.

\begin{lemma}[Short paths; after {\cite[Lemmas~7.1--7.2]{Ne07}}]
\label{lem:paths}
Assume \textup{(H1)--(H3)}.  Any two points of
$\Sigma'\cap F^{-1}(\overline B_{2a})$ are joined inside
$\Sigma'\cap F^{-1}(B_{6a})$ by a piecewise smooth path of length at
most $C_1a$, with $C_1=C_1(n,C_0)$.
\end{lemma}

\begin{proof}
\textit{Step 1: Volume of intrinsic balls.} Let $p\in\Sigma'$ be such that $|F(p)|<6a$, and let $d_p$ be the intrinsic distance from $p$, and, for $0<u\le2a$, let $B_u=\{d_p<u\}$ and $V(u)=\mathrm{vol}(B_u)$. Any point of $B_u$ is connected to $p$ by a curve of length less than $u$, the image of which is contained in $B_{8a}\subset B_2$. Hence $B_u\subset\Sigma'\cap F^{-1}(B_{8a})$, and, by (H1), the form $\varphi=\RePart(e^{-i\theta_*}\Omega)$ satisfies $F^*\varphi=\cos(\theta-\theta_*)\,d\mathrm{vol}\ge\frac12d\mathrm{vol}$.
The distance function $d_p$ is Lipschitz with $|\nabla d_p|=1$ a.e. As $M$ is compact, the coarea formula yields $V(u)=\int_0^u\cH^{n-1}(\{d_p=u'\})\,du'$. Thus, $V$ is absolutely continuous, and, for a.e. $u$, the slice $\partial([M]\llcorner B_u)$ is an integral $(n-1)$-cycle with mass not exceeding $V'(u)$ \cite[\S28]{SiGMT}. This slicing is done on the parameter manifold $M$ with the induced metric and the intrinsic distance $d_p$; then the resulting current is pushed forward by $F$. For such $u$, let $S_u=F_\#([M]\llcorner B_u)$. As $F$ is an isometric immersion with respect to the induced metric, its tangential Jacobian is one, and thus $\mathbf M(\partial S_u)\le V'(u)$. By the isoperimetric inequality \cite[\S30]{SiGMT}, there exists an integral current $Q$ such that $\partial Q=\partial S_u$ and $\mathbf M(Q)\le c_{\rm iso}V'(u)^{n/(n-1)}$. The cycle $S_u-Q$ is compactly supported, and $\varphi$ is exact on $\RR^{2n}$; hence $S_u(\varphi)=Q(\varphi)$. Since $\varphi$ has comass one,
\[
  \tfrac12V(u)\le\int_{B_u}F^*\varphi=Q(\varphi)\le c_{\rm iso}V'(u)^{n/(n-1)}
  \qquad\text{for a.e.\ }u\in(0,2a] .
\]
As $V>0$, we have $(V^{1/n})'\ge\frac1n(2c_{\rm iso})^{-(n-1)/n}$ a.e., and thus
\begin{equation}\label{eq:volume}
  \mathrm{vol}(B_u)\ge c_1u^n,\qquad 0<u\le2a,
\end{equation}
for some constant $c_1>0$ depending only on $n$.

\emph{Step 2: chains.} Given $p,q\in K$, take a continuous path $\gamma$ in $K$ joining $p$ and $q$; its existence follows from the connectivity of $K$. Let us assume that points $p_1,\dots,p_N$ lying on $\gamma$ have pairwise intrinsic distances not less than $a$. The intrinsic balls of radius $a/2$ centred at $p_1,\dots,p_N$ are disjoint, their images lie inside $B_{3a}$, and, according to \eqref{eq:volume}, their volumes are greater than or equal to $c_1(a/2)^n$. Consequently, $N\le N_0:=6^n C_0/c_1$ holds by (H3).
Take one such collection of maximal cardinality and define $I_k=\{s:d(\gamma(s),p_k)\le a\}$. These closed sets cover $[0,1]$. Since the interval $[0,1]$ is connected, the graph having vertices $\{1,\dots,N\}$, with vertices $k$ and $l$ connected whenever $I_k\cap I_l\ne\emptyset$, is also connected. Therefore, for any two adjacent vertices we have $d(p_k,p_l)\le 2a$. Construct a chain in this graph connecting a vertex $k$, such that $0\in I_k$, with a vertex $l$ with $1\in I_l$. We conclude that $d(p,q)\le 2N_0a$.
Approximating each of the at most $N_0+1$ links by a piecewise smooth curve with the lengths exceeding the intrinsic distances by not more than $a/N_0$, we find a path from $p$ to $q$ of length not greater than $C_1a$ with $C_1=2N_0+2$. Each point on such a segment of length no more than $2a+a/N_0$ connecting two points of $K$ has an intrinsic distance no greater than $\frac{1}{2}(2a+a/N_0)\le \frac{3}{2}a$ from the closer endpoint, whose image lies in $\overline{B}_{2a}$, and therefore maps into $\overline{B}_{\frac{7}{2}a}\subset B_{4a}$.
Hence this path lies in $F^{-1}(B_{6a})$ and, being connected and lying in $F^{-1}(B_2)$, in $\Sigma'$.
\end{proof}

In the proof of the Main Theorem, a primitive of the Liouville form in a slice is provided by the terminal Reeb fibre box. Let us take a slice $N_s$, with $s\ge-\log\frac32$, for which there are given the data of Lemma~\ref{lem:fibrebox}\textup{(d)}. Then the function $f$, as introduced in \eqref{eq:fbox}, is a smooth real-valued primitive of $\lambda$ over the entire preimage of $B_3$. Thus $F^*\lambda$ is exact on each component $\Sigma'$ of $F^{-1}(B_2)$. No restrictions on the periods of $\lambda$ on $\Sigma'$ are needed beyond those of Lemma~\ref{lem:fibrebox}, which include the rationality \textup{(S2)} of the flow. The function $f$ applies to all components at all times. In Corollary~\ref{cor:osc}, Lemma~\ref{lem:paths} will be used to estimate the oscillation of $f$. The next claim describes the tracking of the components.

\begin{corollary}[Primitive on a transported component]\label{cor:primitive}
Let $I$ be an interval of rescaled times on which the full preimage of
$\{1\le|x|\le2\}$ is a two-sheeted graph as in \textup{(H2)}, and fix
$\tau_*\in I$.  Then for every $\tau\in I$ each component of
$F_\tau^{-1}(B_2)$ contains exactly one component of the closed core
$F_\tau^{-1}(\overline B_{3/2})$, and the components are transported
isotopically through this core: there is a smooth family of
diffeomorphisms $\Psi_\tau$ of $\Sigma$, $\tau\in I$, with
$\Psi_\tau(F_{\tau_*}^{-1}(\overline B_{3/2}))
=F_\tau^{-1}(\overline B_{3/2})$, and the transported component
$\Sigma'_\tau$ of a component $\Sigma'_{\tau_*}$ of
$F_{\tau_*}^{-1}(B_2)$ is the component of $F_\tau^{-1}(B_2)$ which
contains
$\Psi_\tau(\Sigma'_{\tau_*}\cap F_{\tau_*}^{-1}(\overline B_{3/2}))$.
If the data are as in
Lemma~\ref{lem:fibrebox}\textup{(d)} and $I\subset[-\log\frac32,\infty)$,
then for every transported component $\Sigma'_\tau$, $\tau\in I$, the
function $f$ of \eqref{eq:fbox} is a smooth primitive of $\lambda$ on
$\bigcup_\tau\Sigma'_\tau\times\{\tau\}$ satisfying \eqref{eq:driftf}
and \eqref{eq:rescaledtrajectory}; it does not depend on the component.  The same holds
with $B_2$ replaced by a ball $B_{\varrho(\tau)}$, where $\varrho\ge2$
is a continuous function on $I$, if the full preimage of
$\{1\le|x|\le\varrho(\tau)\}$ is a two-sheeted graph as in
\textup{(H2)}: each component of $F_\tau^{-1}(B_{\varrho(\tau)})$
contains exactly one component of the same closed core
$F_\tau^{-1}(\overline B_{3/2})$, so that the components of
$F_\tau^{-1}(B_2)$ and of $F_\tau^{-1}(B_{\varrho(\tau)})$ correspond
bijectively, each of the former being contained in the corresponding
one of the latter, and the transport is again given by the action of
$\Psi_\tau$ on the core; the function $f$ is then defined
on the part of the component in $B_3\cup B(0,e^{\tau/2})$.
\end{corollary}

\begin{proof}
So let $b(p,\tau):=|F_\tau(p)|^2$ on $\Sigma\times I$. By the radial monotonicity in \textup{(H2)}, the derivative of $b$ with respect
to $\Sigma$ does not vanish on the collar
$\{1<|F_\tau|<2\}$. Now let $\chi$ be a cut-off function on $\Sigma\times I$ which is $1$
in a neighbourhood of $\{b=\frac94\}$, and whose support is in the collar. Let $Z:=-\chi\,(\partial_\tau b)\,\frac{\nabla^\Sigma b}{|\nabla^\Sigma b|^2}$ on the collar, and $0$ elsewhere. Since the support of $\chi$ is in the collar and $\nabla^\Sigma b\ne0$ there, this is a smooth vector field
on $\Sigma\times I$. Since $\Sigma$ is compact we obtain diffeomorphisms $\Psi_\tau$ generated by $\partial_\tau+Z$ with $\Psi_{\tau_*}=\mathrm{id}$. The space-time vector field $\partial_\tau+Z$ annihilates $b$ in a neighbourhood of
$\{b=\frac94\}$. Thus an integral curve meeting $\{b=\frac94\}$ stays in this set for $\tau$ both bigger and smaller than $\tau_*$, and by uniqueness of integral curves no other integral curve meets $\{b=\frac94\}$. Thus $\Psi_\tau$ preserves this level set and both sides of it; in particular
$\Psi_\tau(F_{\tau_*}^{-1}(\overline B_{3/2}))
=F_\tau^{-1}(\overline B_{3/2})$, and $\Psi_\tau$ maps the 
components of the core at $\tau_*$ bijectively onto the components of the core at $\tau$.

Now let $\tau$ be fixed. For the two sheets above $\{1\le|x|\le2\}$ we
take the coordinates $(\omega,|F_\tau|)$ and the retraction
$\mathrm{ret}_{3/2}$ of Section~\ref{ss:paths} -- with the collar
$\{1\le|x|\le2\}$ instead of $\{a\le|x|\le2\}$. The deformation
retraction from $F_\tau^{-1}(B_2)$ to the closed set
$F_\tau^{-1}(\overline B_{3/2})$ consists of capping the radial
coordinate at $\frac32$, and holding the points in
$F_\tau^{-1}(\overline B_{3/2})$ fixed. Therefore the inclusion of
the core induces a bijection between the components of the core and
the components of $F_\tau^{-1}(B_2)$, as desired. This also gives the
transported component $\Sigma'_\tau$.

By Lemma~\ref{lem:fibrebox}\textup{(d)}, for each $\tau\ge-\log\frac32$, the function $f$ is defined and smooth on the full preimage of $B_3\cup B(0,e^{\tau/2})$ under $F_\tau$. It is a primitive of $\lambda$ on each slice and satisfies \eqref{eq:driftf} and \eqref{eq:rescaledtrajectory} on its space-time domain. The fact that $f$ is defined on the full preimage makes the definition independent of the component.

To prove the last assertion, let us assume that $\varrho(\tau)\ge2$ and the full preimage of $\{1\le|x|\le\varrho(\tau)\}$ is a two-sheeted graph with radial monotonicity. Capping the radial coordinate $|F_\tau|\in[1,\varrho(\tau))$ of the sheets at $\frac32$ gives, as before, a deformation retraction of $F_\tau^{-1}(B_{\varrho(\tau)})$ onto the same closed core $F_\tau^{-1}(\overline B_{3/2})$. Therefore, both $F_\tau^{-1}(B_2)$ and $F_\tau^{-1}(B_{\varrho(\tau)})$ retract onto the same closed set, and each component of either preimage contains exactly one component of the core. So, there is a bijection between the two families of components. Furthermore, since a component of $F_\tau^{-1}(B_2)$ is connected, it is contained in the corresponding component of $F_\tau^{-1}(B_{\varrho(\tau)})$. The comparison involves only the closed core: for $\varrho(\tau)>2$, the open set $\Sigma'_\tau$ is usually not closed in the larger component, and no retraction onto it is involved. The isotopy $\Psi_\tau$ defined above acts on the core and is independent of $\varrho$; therefore, the transport is the same. By Lemma~\ref{lem:fibrebox}\textup{(d)}, the assertions about $f$ hold on the portion of the larger component lying in $B_3\cup B(0,e^{\tau/2})$.
\end{proof}

\subsection{The slice estimate}\label{ss:slice}

\begin{definition}[Comparison pairs; cf.\ {\cite[Definition~24]{LiSz}}]
\label{def:pairs}
Let $\tW$ be a small neighbourhood of $W_0$ among unions
$W=P_1'\cup P_2'$ of Lagrangian planes through $0$, with real angles
$\theta_{P_j'}$ near $\theta_0$, and let $\cW\subset\tW$ consist of the
pairs with $\theta_{P_1'}=\theta_{P_2'}$.  For an immersed Lagrangian $L$
which is a graph over $W_0$ on $A_{2,1/2}$, let $\cW_L=\cW$ if the two
ends lie on one parameter component of $L\cap B_2$, and $\cW_L=\tW$
otherwise.  For $W\in\cW_L$ the function $\theta_W$ is the locally
constant function equal to $\theta_{P_j'}$ on the component containing
the $j$-th end; it is defined on the union of the parameter components
of $L\cap B_2$ which contain an end, and it is well defined because
$\theta_{P_1'}=\theta_{P_2'}$ when both ends lie on one component.  By
\textup{(P3)} below, for the slices of the $(\dg)$-class to which the
definition is applied this union is the full parameter preimage of
$B_2$.  We write $d(W,W')$ for the distance in $\tW$,
$d_W$ for the distance to $W$, and
\[
  D_W(L,U)=\Bigl(\int_{L\cap U}d_W^2\,d\cH^n\Bigr)^{1/2}.
\]
\end{definition}

Here $P_j'$ is oriented like the nearby plane $P_j$, and $\theta_{P_j'}$ is the representative of the Lagrangian angle of $P_j'$ closest to $\theta_0$; we set
$d(W,W')=\sum_j\|\pi_{P_j'}-\pi_{P_j''}\|$.
We choose the neighbourhood $\tW$ so small that, for some constant $c_W>0$ and all $W\in\tW$,
\begin{equation}\label{eq:transverse}
  \max_j|\pi_{(P_j')^\perp}x|\ge c_W|x|\quad(x\in\CC^n),\qquad
  \operatorname{dist}(z,P_k')\ge c_W|z|\quad(z\in P_j',\ k\ne j),
\end{equation}
and $d(W,W')\le\frac14c_W$ for any $W,W'\in\tW$.
The following simple properties will be used repeatedly.

\smallskip\noindent\emph{(P1)} Suppose $L$ is a $c$-graph over $W\in\tW$ in an annulus with $c\le c_W/4$. Suppose the point $X=z+v(z)$ belongs to the $j$-th sheet. Then, in accordance with \eqref{eq:transverse}, the distance between the point $X$ and the other plane is no less than $\frac34c_W|z|>|v(z)|$. Hence,
\begin{equation}\label{eq:dWv}
  d_W(z+v(z))=|v(z)| .
\end{equation}

\noindent\emph{(P2)} For any $W,W'\in\tW$, there is a constant $c_P=c_P(\rho_0)>0$ such that
\begin{equation}\label{eq:pairs}
  c_P\,d(W,W')\le D_W(W',A_{1,\rho_0})\le C\,d(W,W') .
\end{equation}
Actually, since for $z\in P_j''$, the nearest plane from the set $W$ is $P_j'$, we have $d_W(z)=|M_jz|$ with
$M_j=\pi_{(P_j')^\perp}|_{P_j''}$ being the operator with norm $\|\pi_{P_j'}-\pi_{P_j''}\|$.
Also,
$\int_{P_j''\cap A_{1,\rho_0}}|M_jz|^2=\frac{\omega_n}{n+2}(1-\rho_0^{n+2})
\operatorname{tr}(M_j^TM_j)$,
where $\omega_n$ is the volume of the unit ball in $\RR^n$.

\noindent\emph{(P3)} Assume that $\cL$ belongs to the $(\dg)$-class and $L=\cL_{-1/2}$ is a graph over $W_0$ on $A_{2,1/2}$. Then each component of the preimage of $B_2$ under the parameter map contains one of the two ends, so $\theta_W$ is well-defined everywhere in the preimage. Indeed, a component which does not contain any ends is a union of components of $\Sigma$ whose images are contained in $\overline B_{1/2}$. On any closed component, $(\partial_t-\Delta)|x|^2=-2n$. Hence by the maximum principle, $\max|x|^2+2nt$ is a non-increasing function of $t$. Since $\max|x|^2\le \frac14$ at $t=-\frac12$, it follows that $\max|x|^2\le \frac14-2n\bigl(t+\frac12\bigr)$ for all $t$ while the component remains smooth. Thus, the closed component cannot stay smooth until $t_*=-\frac12+\frac1{8n}<0$: at $t_*$, we would have $\max|x|^2\le0$, so the closed $n$-dimensional component would map to the single point $0$, which is impossible for an immersion. This contradicts the smoothness of $\cL_t$ for all $t<0$.

\smallskip
Scaling yields the following property for any $\rho>0$:
\begin{equation}\label{eq:scaling}
  D_W(\rho^{-1}L,A_{1,\rho_0})=\rho^{-(n+2)/2}
  \Bigl(\int_{L\cap A_{\rho,\rho\rho_0}}d_W^2\,d\cH^n\Bigr)^{1/2}.
\end{equation}
For a $1$-form $\eta$ on $W_0$ and $U\subset W_0$ we write
$\|\eta\|_U=(\int_U|\eta|^2\,d\cH^n)^{1/2}$.

\begin{lemma}[Three annuli; Simon {\cite[Lemma~3.3]{Si85}},
{\cite[Lemma~26]{LiSz}}]\label{lem:threeannuli}
Let $0<\lambda_1<\lambda_2<1$.  There is
$\bar\rho=\bar\rho(\lambda_1,\lambda_2)>0$, independent of $n$, such that
for every $\rho_0\in(0,\bar\rho]$, every harmonic $1$-form $\eta$ on
$W_0\cap A_{1,\rho_0^3}$ with finite $L^2$ norm, by which we mean a
smooth $1$-form with $d\eta=0$ and $d^*\eta=0$,
satisfies:
\[
 \|\eta\|_{A_{\rho_0,\rho_0^2}}\ge\rho_0^{(n+2)/2-\lambda_1}
 \|\eta\|_{A_{1,\rho_0}}
 \ \Longrightarrow\
 \|\eta\|_{A_{\rho_0^2,\rho_0^3}}\ge\rho_0^{(n+2)/2-\lambda_2}
 \|\eta\|_{A_{\rho_0,\rho_0^2}} .
\]
\end{lemma}

\begin{proof}
In the present case $W_0$ is a pair of $n$-planes, and the general
statement of \cite{Si85,LiSz} can be verified directly.  It suffices to
expand $\eta$ on each of the two planes separately and to add the
resulting identities for the squared norms; so consider one plane,
$\RR^n$.  As $n\ge3$, the annulus is simply connected; so $d\eta=0$
gives $\eta=du$, and $d^*\eta=0$ gives $\Delta u=0$.  Hence
$u=\sum_{l,m}(\alpha_{lm}|x|^l+\beta_{lm}|x|^{2-n-l})Y_{lm}(x/|x|)$,
where for each $l\ge0$ the $Y_{lm}$ form an orthonormal basis of the
spherical harmonics of degree $l$ on $S^{n-1}$, with eigenvalue
$l(l+n-2)$; the series converges smoothly on compact subsets, and no
logarithmic term occurs because $n\ge3$.  The forms $d(|x|^lY_{lm})$,
$l\ge1$, are homogeneous of degree $l-1$, and the forms
$d(|x|^{2-n-l}Y_{lm})$, $l\ge0$, of degree $1-n-l$.
They are mutually orthogonal in $L^2$ on each annulus centred at the origin. This fact is a consequence of orthogonality of the $Y_{lm}$ functions and their gradients for different pairs $(l,m)$. For the same pair with $l\ge1$, the pointwise inner product of the two $1$-forms at $r\omega$, with $r>0$ and $\omega\in S^{n-1}$, is given by the formula
$r^{-n}\bigl(|\nabla Y_{lm}|^2-l(l+n-2)Y_{lm}^2\bigr)(\omega)$.
Here $\nabla$ means the gradient on the unit sphere and
$\int_{S^{n-1}}(|\nabla Y_{lm}|^2-l(l+n-2)Y_{lm}^2)=0$.
A differential form $\zeta$ that is homogeneous of degree $\gamma$ satisfies
$\|\zeta\|^2_{A_{\rho^k,\rho^{k+1}}} = \rho^{k(2\gamma+n)}\|\zeta\|^2_{A_{1,\rho}}$.
If we choose $\rho=\rho_0$ and let 
$N_k=\rho^{-(n+2)k/2}\|\eta\|_{A_{\rho^k,\rho^{k+1}}}$,
\[
  N_k^2=\sum_{\gamma}c_\gamma\,\rho^{2k(\gamma-1)},\qquad c_\gamma\ge0,
\]
where $c_\gamma$ stands for the sum of the plane contribution terms and $\gamma$ runs over all degrees $\{\dots,-n-1,-n,1-n\}\cup\{0,1,2,\dots\}$. The sum for all $\gamma\ge1$ will be denoted by $S_k$ and $G_k$ corresponds to $\gamma\le0$. We have $S_{k+1}\le S_k$ and $G_{k+1}\ge\rho^{-2}G_k$. The assumption is
$N_1\ge\rho^{-\lambda_1}N_0$; then we get
$S_1+G_1\ge\rho^{-2\lambda_1}S_0\ge\rho^{-2\lambda_1}S_1$, and thus
$S_1\le G_1/(\rho^{-2\lambda_1}-1)$. So,
\[
  N_2^2\ge G_2\ge\rho^{-2}G_1\ge\rho^{-2}(1-\rho^{2\lambda_1})N_1^2
  \ge\rho^{-2\lambda_2}N_1^2 ,
\]
as long as $\rho^{2-2\lambda_2}+\rho^{2\lambda_1}\le1$, which holds for all
$\rho\le\bar\rho(\lambda_1,\lambda_2)$.
\end{proof}

\subsubsection*{Lagrangian graphs over planes}
Let $P$ be a Lagrangian plane through $0$ with angle $\theta_P$, and let $X=z+v(z)$ be a Lagrangian normal graph over a simply connected domain in $P$. Writing $v=Jw$, where $w$ is tangent to $P$, we see from the Lagrangian condition that $Dw$ is symmetric, so $w=\nabla u$. We call $\eta=du$ the $1$-form of the graph; thus, $|\eta|=|v|$.
Fix unitary coordinates $x\in\RR^n$ such that $P$ is the image of $\RR^n$ under a unitary map with determinant $e^{i\theta_P}$. In these coordinates, the graph is $x\mapsto x+i\nabla u(x)$, and $\Omega$, applied to its tangent frame, is equal to $e^{i\theta_P}\det(I+iD^2u)$, where the orientation of the graph coincides with that of $P$. Hence, if $|D^2u|\le c$ and $n\arctan c<\frac{\pi}{2}$, then for the Lagrangian angle $\theta$ of the graph satisfying $|\theta-\theta_P|<\pi$,
\begin{equation}\label{eq:angleeq}
  \theta-\theta_P=\mathfrak F(D^2u):=\sum_k\arctan\mu_k(D^2u)
  =a^{kl}(D^2u)\,\partial_{kl}u,\qquad
  a(S)=\int_0^1(I+\tau^2S^2)^{-1}d\tau ,
\end{equation}
where $\mu_k$ are the eigenvalues and $(1+|S|^2)^{-1}I\le a(S)\le I$.
We shall need the following interior estimate. Let $\Omega'\Subset\Omega''$ be bounded smooth domains in $\RR^n$, where $\Omega''$ is connected, and suppose that $u\in C^3(\Omega'')$ satisfies $|D^2u|\le1$, $|D^3u|\le\Lambda_3$, and $\mathfrak F(D^2u)=g$. Then
\begin{equation}\label{eq:interior}
  \sup_{\Omega'}|\nabla u|+\|D^2u\|_{L^{2n}(\Omega')}
  \le C\bigl(\|\nabla u\|_{L^2(\Omega'')}+\sup_{\Omega''}|g|\bigr),
  \qquad C=C(n,\Omega',\Omega'',\Lambda_3).
\end{equation}
In fact, by \eqref{eq:angleeq}, $u$ satisfies the linear equation $a^{kl}(x)\,\partial_{kl}u=g$, where $a^{kl}(x)=a^{kl}(D^2u(x))$. Since $|D^2u|\le1$, we get $\frac12I\le(a^{kl}(x))\le I$. Also, since $S\mapsto a(S)$ is smooth, $|a^{kl}(x)-a^{kl}(x')|\le C(n)\Lambda_3|x-x'|$ provided the segment connecting $x$ and $x'$ is contained in $\Omega''$. Let $w=u-\bar u$, where $\bar u$ is the mean value of $u$ in $\Omega''$. Then $a^{kl}\partial_{kl}w=g$, and by Poincar\'e's inequality $\|w\|_{L^2(\Omega'')}\le C\|\nabla u\|_{L^2(\Omega'')}$. Choose a domain $\Omega_1$ such that $\Omega'\Subset\Omega_1\Subset\Omega''$, and a radius $0<\varrho<\frac12\operatorname{dist}(\Omega_1,\partial\Omega'')$.

\emph{From $L^2$ to $L^\infty$.} The local maximum principle
\cite[Theorem~9.20]{GT} requires only bounded measurable coefficients. If one uses it with the exponent $p=2$ for both $w$ and $-w$, which satisfy 
$a^{kl}\partial_{kl} (\pm w)= \pm g$ on the balls
$B_{2\varrho}(y)\subset\Omega''$,
for
$y\in\overline{\Omega_1}$, then we get \[
  \sup_{B_\varrho(y)}|w|\le C(n)\Bigl(\varrho^{-n/2}
  \|w\|_{L^2(B_{2\varrho}(y))}
  +\varrho\,\|g\|_{L^n(B_{2\varrho}(y))}\Bigr)
  \le C\bigl(\|\nabla u\|_{L^2(\Omega'')}+\sup_{\Omega''}|g|\bigr).
\]
Hence, the supremum of $|w|$ on $\Omega_1$ is bounded from above by
the right-hand side of \eqref{eq:interior}.

\emph{From $L^\infty$ to $W^{2,2n}$ and $C^1$.} Because for $t<\operatorname{dist}(\Omega_1,\partial\Omega'')$
the segment between two points in $\Omega_1$ at distance $t$ belongs to $\Omega''$,
the coefficients in $\Omega_1$ have modulus of continuity $C(n)\Lambda_3t$ at scale $t$.
The interior $L^p$ estimates \cite[Theorem~9.11]{GT}
with $p=2n$ therefore give
\[
  \|w\|_{W^{2,2n}(\Omega')}\le C\bigl(\|w\|_{L^{2n}(\Omega_1)}
  +\|g\|_{L^{2n}(\Omega_1)}\bigr)\le C\bigl(\sup_{\Omega_1}|w|
  +\sup_{\Omega''}|g|\bigr),
\]
and the Sobolev embedding $W^{2,2n}(\Omega')\hookrightarrow C^{1,1/2}(\overline{\Omega'})$
\cite[Theorem~7.26(ii)]{GT} with $2n>n$ bounds $\sup_{\Omega'}|\nabla w|$ from above
by $C\|w\|_{W^{2,2n}(\Omega')}$.
Because $\nabla w=\nabla u$ and $D^2w=D^2u$, we get \eqref{eq:interior}.
The first step replaces the embedding $W^{2,2}\hookrightarrow L^\infty$,
which is available only for $n\le3$.

\begin{lemma}[Linearization; after {\cite[Lemma~23]{LiSz}}]
\label{lem:linearization}
There is $\bar c_{\rm lin}>0$, with
$\bar c_{\rm lin}\le\min\{\bar c_{\rm cone},\frac14c_W\}$ and
$n\arctan\bar c_{\rm lin}<\frac\pi2$, such that the
following holds for $c_0\le\bar c_{\rm lin}$; here $\bar c_{\rm cone}$
is the threshold of \textup{(T4)}.  Let $L_i$ be proper Lagrangian
$c_0$-graphs (without boundary
in $U$) over pairs $W_i\in\tW$,
$W_i\to W_0$, on $U=A_{1,\rho_0^3}$, written as graphs of $1$-forms
$\eta_i$, with
$D_{W_i}(L_i,U)\le Ce_i\to0$ and
$e_i^{-1}\sup_{L_i\cap U}|\theta-\theta_{W_i}|\to0$, where
$\theta_{W_i}$ is the angle of the plane under each sheet.  Then, after
identifying the planes of $W_i$ with those of $W_0$ by unitary maps
tending to the identity, a subsequence of $e_i^{-1}\eta_i$ converges
locally uniformly on $W_0\cap U$ to a harmonic $1$-form $\eta_\infty$.
Each component of $W_0\cap U$ is simply connected because $n\ge3$, so
$\eta_\infty$ is
exact.  Moreover, for $k=0,1,2$,
\begin{equation}\label{eq:normlimit}
  \|\eta_\infty\|_{A_{\rho_0^k,\rho_0^{k+1}}}\le\liminf_{i\to\infty}
  e_i^{-1}\Bigl(\int_{L_i\cap A_{\rho_0^k,\rho_0^{k+1}}}d_{W_i}^2
  \,d\cH^n\Bigr)^{1/2},
\end{equation}
and for $k=1$ the limit exists and equality holds.
\end{lemma}

\begin{proof}
Fix one of the two sheets and use the coordinates of \eqref{eq:angleeq} for the plane $P^i$ of $W_i$ under it; the unitary maps can be chosen to converge. The sheet is the normal graph of $v_i=Jw_i$ where $w_i$ is tangent to the plane over a domain $U_i'\subset\RR^n$ such that $|x|^{-1}|w_i|\le c_0$, $|Dw_i|\le c_0$, and $|x||D^2w_i|\le c_0$. As $L_i$ is proper and has no boundary in $U=A_{1,\rho_0^3}$, we have from \eqref{eq:pythagoras} that $\partial U_i'$ is composed of the two level sets $r_i(x):=|x|^2+|w_i(x)|^2=\rho_0^6$ and $r_i(x)=1$. With $\nabla r_i(x)=2x+2(Dw_i(x))^{\mathsf T}w_i(x)$ and $|(Dw_i(x))^{\mathsf T}w_i(x)|\le c_0^2|x|$, with $c_0\le\bar c_{\rm lin}$ sufficiently small, we obtain $(x/|x|)\cdot\nabla r_i(x)\ge(2-2c_0^2)|x|\ge|x|>0$. Then, by the proof following \textup{(H2)} and the properness of $L_i$ in $U$ instead of the compactness of $M$, each ray from $0$ meets $U_i'$ in a single open interval. Each component of $\partial U_i'$ is a $C^1$ radial graph over $S^{n-1}$ with uniformly bounded radial slope, and $U_i'$ is diffeomorphic to $S^{n-1}\times(0,1)$. Since $n\ge3$, the domain is simply connected.
The Lagrangian condition is equivalent to symmetry of $Dw_i$ and this means that $1$-form $w_i^\flat$ is closed and so exact on $U_i'$. Hence $w_i=\nabla u_i$ for some function $u_i$ on $U_i'$ for which $|x|^{-1}|\nabla u_i|\le c_0$, $|D^2u_i|\le c_0$ and $|x||D^3u_i|\le c_0$. Further, $U_i'$ satisfies uniform interior cone condition with radius $r_0=r_0(\rho_0)>0$ and aperture independent of $i$. From \eqref{eq:dWv} on the sheet the distance to $W_i$ is $|\nabla u_i|$ and the area element on the graph is $\ge dx$. Hence $\int_{U_i'}|\nabla u_i|^2\le C^2e_i^2$. Let $x_0\in U_i'$ for which
$h:=|\nabla u_i(x_0)|>0$, and let $\mathcal K_{r_*}(x_0)\subset U_i'$ be the truncated interior cone with vertex $x_0$ and radius
$r_*:=\min\{h/(2c_0),r_0\}$. Every radial segment from $x_0$ in
$\mathcal K_{r_*}(x_0)$ lies in $U_i'$. Therefore integrating the pointwise bound $|D^2u_i|\le c_0$ along these radial segments gives $|\nabla u_i|\ge h-c_0r_*\ge h/2$
on $\mathcal K_{r_*}(x_0)$. The uniform interior cone condition says $|\mathcal K_{r_*}(x_0)|\ge c\,r_*^n$ and so $C^2e_i^2\ge\int_{\mathcal K_{r_*}(x_0)}|\nabla u_i|^2\ge\frac14 c\,h^2r_*^n$.  This implies for large $i$:
$h\to0$ and therefore $r_*=h/(2c_0)$ and $c'h^{n+2}\le e_i^2$, which yields
$\sup_{U_i'}|\nabla u_i|\le Ce_i^{2/(n+2)}\to0$. Now using \eqref{eq:pythagoras}
one sees $|x|^2=\rho_0^6-|\nabla u_i(x)|^2\to\rho_0^6$ on inner boundary
and $|x|^2=1-|\nabla u_i(x)|^2\to1$ on outer boundary. This implies
$\partial U_i'$ converges uniformly to the spheres of radius
$\rho_0^3$ and $1$, and $U_i'$ contains every compact subset of
$\{\rho_0^3<|x|<1\}$ for large $i$.  Using \eqref{eq:angleeq} now gives
$\mathfrak F(D^2u_i)=g_i$ with $\sup|g_i|=o(e_i)$ (note that the real-valued
identity works as $|D^2u_i|\le c_0$ and with $n\arctan c_0<\frac\pi2$
and $|\theta-\theta_{W_i}|<\pi$.)

Let $\Omega'\Subset\Omega''$ be concentric annuli compactly contained in
$\{\rho_0^3<|x|<1\}$, and normalize $u_i$ by subtracting its mean on
$\Omega''$.  By \eqref{eq:interior} and its proof, $\tilde u_i=e_i^{-1}u_i$ is bounded in
$W^{2,2n}(\Omega')$ and $C^1(\Omega')$.  So, there exists a subsequence which weakly
converges in $W^{2,2n}$ and via compact embedding of
$W^{2,2n}(\Omega')\hookrightarrow C^1(\overline{\Omega'})$
\cite[Theorem~7.26(ii)]{GT}, $\nabla\tilde u_i$ uniformly on $\Omega'$
converges to $\nabla u_\infty$ where we use $u_\infty$ to denote the weak
limit.  But $\|D^2u_i\|_{L^{2n}(\Omega')}\le Ce_i\to0$ and $D^2u_i$ is
equicontinuous so $D^2u_i\to0$ uniformly.  Therefore
$a^{kl}(D^2u_i)\to\delta^{kl}$ uniformly.  Taking the limit of
$a^{kl}(D^2u_i)\partial_{kl}\tilde u_i=e_i^{-1}g_i\to0$ we find that
$\Delta u_\infty=0$.  Via diagonal argument for exhaustion we find
$\eta_\infty=du_\infty$ over the entire open annulus and
$e_i^{-1}\eta_i\to\eta_\infty$ is locally uniform.  $\eta_\infty$ is
closed and co-closed.

For \eqref{eq:normlimit}, on a compact subset $Z$ of the open annulus
$A_{\rho_0^k,\rho_0^{k+1}}$, uniform convergence, \eqref{eq:dWv},
and convergence of the area elements to $dx$ imply
$\|\eta_\infty\|_Z^2=\lim e_i^{-2}\int_{L_i\cap\{z\in Z\}}d_{W_i}^2$.
Let $Z$ exhaust the annulus.  When $k=1$, the closed annulus is a compact subset of $U$,
the convergence is uniform on a neighbourhood of it, and by
\eqref{eq:pythagoras} the domains $\{z:z+v_i(z)\in
A_{\rho_0,\rho_0^2}\}$ converge to it; so equality holds.
\end{proof}

\begin{lemma}[Cone recognition; after {\cite[Lemmas~28 and~30]{LiSz}}]
\label{lem:cone}
\textup{(a)} For every $c>0$ there is $\delta>0$ such that, if $\cL_t$
belongs to the $(\dg)$-class and $\cL_{-1}$ is a $\delta^2$-graph over
$W_0$ on $A_{\delta^{-1},\delta}$, then $\cL_{-1/2}$ is a $c$-graph over
$W_0$ on $A_{c^{-1},c}$ and
$|\Theta(\cL_{-1/2},x,r)-\Theta(W_0,x,r)|\le c$ for $|x|\le1$ and
$r\in[c,1]$.

\textup{(b)} Let $\rho_0\le\frac14$.  Given $c_0\le\bar c_{\rm lin}$ and
$\varepsilon\in(0,\rho_0^4)$ there are $\delta,\kappa_*>0$ such that the following holds for flows
$\cL_t$ in the $(\dg)$-class.  Suppose $\cL_{-1}$ is a $\delta^2$-graph
over $W_0$ on $A_{\delta^{-1},\delta}$, $|x|<\delta$, $r\le\frac12$, and
$\widetilde L=r^{-1}(\cL_{-1/2}-x)$ satisfies
$\Theta(\widetilde L)>2-\kappa_*$ and is a $c_0$-graph over $W_0$ on
$A_{2,1}$.  Then $\widetilde L$ is an $\varepsilon^2$-graph, on
$A_{\varepsilon^{-1},\varepsilon}$, over some pair $W'$ of Lagrangian
planes through $0$ with $d(W',W_0)\le4c_0$, and for every $W\in\tW$ and
$m\in\{0,1\}$
\begin{equation}\label{eq:compare}
 \bigl|D_W(\rho_0^{-m}\widetilde L,A_{1,\rho_0})-D_W(W',A_{1,\rho_0})\bigr|
 \le C_\star\varepsilon^2 ,
\end{equation}
so that, with $C_{\rho_0}=2C_\star$,
\begin{equation}\label{eq:conestep}
 \bigl|D_W(\rho_0^{-1}\widetilde L,A_{1,\rho_0})
      -D_W(\widetilde L,A_{1,\rho_0})\bigr|\le C_{\rho_0}\varepsilon^2 .
\end{equation}
\end{lemma}

\begin{proof}
\emph{Comparison \eqref{eq:compare}.} First we establish that
if $L'$ is an $\varepsilon^2$-graph over a pair $W'\in\tW$ on $A_{2,\rho_0/2}$, then, for each $W\in\tW$,
$|D_W(L',A_{1,\rho_0})-D_W(W',A_{1,\rho_0})|\le C_\star\varepsilon^2$.
Given $\varepsilon<\rho_0^4\le \rho_0^2/2$, $A_{2,\rho_0/2}$ is a subset of both $A_{\varepsilon^{-1},\varepsilon}$ and $\rho_0^{-1}A_{\varepsilon^{-1},\varepsilon}$. Hence both $\widetilde L$ and
$\rho_0^{-1}\widetilde L$ are $\varepsilon^2$-graphs over $W'$ on
$A_{2,\rho_0/2}$, which establishes \eqref{eq:compare} for both values of
$m$. Parametrize $L'\cap A_{1,\rho_0}$
by $X(z)=z+v(z)$, $z\in U'$, where $|v|\le \varepsilon^2 |z|$ and
$|\nabla v|\le \varepsilon^2$. Using \eqref{eq:pythagoras},
we conclude that $|z|\le |X|\le (1+\varepsilon^4)^{1/2}|z|$. Therefore the
symmetric difference of $U'$ and $W'\cap A_{1,\rho_0}$ lies in the union of two spherical shells of thickness $\varepsilon^4$, and its volume does not exceed $C\varepsilon^4$. The function $d_W$ is $1$-Lipschitz and
bounded by $1$ on $B_1$, while the graph area element satisfies $1\le\mathcal J\le 1+C\varepsilon^4$.
Minkowski gives
\[
 \Bigl|\Bigl(\int_{U'}d_W(X)^2\mathcal J\Bigr)^{1/2}
      -\Bigl(\int_{U'}d_W(z)^2\Bigr)^{1/2}\Bigr|
 \le\Bigl(\int_{U'}\bigl(|v|+(\mathcal J^{1/2}-1)\bigr)^2\Bigr)^{1/2}
 \le C\varepsilon^2 ,
\]
so that the square root of integrals of $d_W^2$ over $U'$ and
$W'\cap A_{1,\rho_0}$ can differ by at most $(C\varepsilon^4)^{1/2}$.

\emph{Proof of \textup{(a)}.} Assume that for some $c>0$ there are flows $\cL^i$ such that $\delta_i\to0$ but the conclusion fails to hold. Using Remark~\ref{rem:dichotomy}(C), we know that $h_i\to0$. Passing to a subsequence, the flows $\cL^i$ converge to a static limit $T$ in the sense of either Proposition~\ref{prop:compactness} or Remark~\ref{rem:dichotomy}(A). Since $\cL^i_{-1}$ are graphs over $W_0$ with norm $\delta_i^2\to0$ on $A_{\delta_i^{-1},\delta_i}$, from \eqref{eq:C0} we conclude that the mass of $\cL^i_{-1}$ in $B_{\delta_i}$ tends to zero, and hence $|T|=|P_1|+|P_2|$. Now applying Proposition~\ref{prop:compactness}(3)--(4) with $O=\CC^n\setminus\{0\}$, or by smooth convergence in the second case, for $i$ sufficiently large $\cL^i_{-1/2}$ is a $c$-graph over $W_0$ on $A_{c^{-1},c}$ and its Gaussian densities are $c$-close to those of $W_0$ on the compact set above. This contradicts the assumed failure of \textup{(a)}.

\emph{Proof of \textup{(b)}.}  Let us take $c_0$, $\varepsilon$ fixed, and
assume by contradiction that the claim is false with $\delta_i=\kappa_{*,i}=1/i$.  Then we
can find flows $\cL^i$, points $x_i\to0$, and scales $r_i\le\frac12$ such
that $\widetilde L_i:=r_i^{-1}(\cL^i_{-1/2}-x_i)$ satisfies the hypotheses
but is not an $\varepsilon^2$-graph on $A_{\varepsilon^{-1},\varepsilon}$
over any pair of Lagrangian planes through $0$ within distance
$4c_0$ of $W_0$.  Let us now set up the flows
\[
  \mathcal M^i_s=r_i^{-1}\bigl(\cL^i_{-1/2+r_i^2s}-x_i\bigr),\qquad
  -\tfrac1{2r_i^2}\le s<\tfrac1{2r_i^2},
\]
such that $\mathcal M^i_0=\widetilde L_i$, and set $\Phi_i(s):=\Theta(\mathcal
M^i_s,0,\sqrt{1-s})$, which is non-increasing by
\eqref{eq:huisken}.  Note that $\Phi_i(0)>2-1/i$.  Finally note that at
$s=-1/(2r_i^2)\le-2$ the slice is given by $r_i^{-1}(\cL^i_{-1}-x_i)$, and
further $\Phi_i(s)=\Theta(\cL^i_{-1},x_i,(\frac12+r_i^2)^{1/2})\to2$ since
$\cL^i_{-1}\to W_0$ as in (a) and $x_i\to0$.  It follows that
\begin{equation}\label{eq:drop}
  \Phi_i(-2)-\Phi_i(0)\le o(1) .
\end{equation}
Now by Remark~\ref{rem:dichotomy}(C), passing to a subsequence if
necessary the flows $\mathcal M^i_s$ for $s\in[-2,1]$ converge to a
static limit $T$.  In the first case in the dichotomy we use
Proposition~\ref{prop:compactness} with $A=4$ for the triples
$(z_i,t_i-3\varrho_i^2,\varrho_i)$ with $\varrho_i=h_ir_i$.  This is
admissible since $t_i+2\varrho_i^2<0$ and also because the base times
$t_i-3\varrho_i^2\ge T_i-h_i^2$ converge to $0$.  So they are in the
range of existence of $L_t$ for large $i$.  In the second case in the
dichotomy we use Remark~\ref{rem:dichotomy}(A).  Note that here
$t_i-2\varrho_i^2\ge T_i\ge-2$.  Either way $|T|$ is a stationary integral
varifold with the area bound.  And $\Theta(T,0,\sqrt{1-s})=\lim\Phi_i(s)$
for $s\in[-2,0]$.  By \eqref{eq:drop} and (T2), $\Theta(T,0,\cdot)$ is
constant on $[1,\sqrt3]$.  So $T$ is a cone with vertex $0$.

The submanifolds $\widetilde L_i$ are $c_0$-graphs over $W_0$ on $A_{2,1}$ with $C^{k_0}$ bounds uniformly. Thus, a subsequence converges in $C^{k_0-1}$ on $A_{2,1}$, and $|T|\llcorner A_{2,1}$ is a multiplicity-one $c_0$-graph over $W_0$. Then, by (T4), which is valid since $c_0\le\bar c_{\rm lin}\le\bar c_{\rm cone}$, $|T|=|P_1''|+|P_2''|$ where the planes are through $0$. They are Lagrangian, being limits of Lagrangian tangent planes, and each of them is a graph over $P_j$ of a linear map with norm at most $c_0$. Therefore, $W''=P_1''\cup P_2''$ is such that $d(W'',W_0)\le4c_0$. Now Proposition~\ref{prop:compactness}(4) with $O=\CC^n\setminus\{0\}$ at the interior time $s=0$, or smooth convergence in the second case, gives us that $\widetilde L_i$ is an $\varepsilon^2$-graph over $W''$ on $A_{\varepsilon^{-1},\varepsilon}$ for sufficiently large $i$. This contradicts the choice of the sequence. The estimates \eqref{eq:compare} and \eqref{eq:conestep} follow from the first step by using the same inclusion of annuli since $\varepsilon<\rho_0^4\le\rho_0^2/2$.
\end{proof}

Hereafter $\kappa_*\le\frac12$ will denote the constant of
Lemma~\ref{lem:cone}(b) with $c_0$, $\varepsilon$ as in
Proposition~\ref{prop:slice} below. We shall set $\kappa_1=\kappa_*/2$.
For slice $L=\cL_{-1/2}$ and $|x|\le1$ we shall define
\emph{conicality radius}
\begin{equation}\label{eq:r0}
  r_0(x)=\inf\bigl\{R\in(0,1]:\Theta(r^{-1}(L-x))\ge2-\kappa_1
       \text{ for all }r\in(R,1)\bigr\}.
\end{equation}
Observe that $\Theta(r^{-1}(L-x))=\Theta(L,x,r)$ is continuous in $(x,r)$.
For $a\in[0,1)$ the set $\{r_0>a\}$ is the union over $r\in(a,1)$ of
the open sets $\{x:\Theta(L,x,r)<2-\kappa_1\}$, thus $r_0$ is
lower semicontinuous and achieves its minimum on $\overline B_1$ at
some $x_0$.
If $0<r_0(x)<1$ we must have $\Theta(L,x,r_0(x))=2-\kappa_1$ from
continuity.
If $r_0(x)=1$ then $\Theta(L,x,1)\le2-\kappa_1$. We shall say $r\in(r_0(x),1)$
is \emph{good} for $x$. Set $r_0=r_0(x_0)$.
Set $\widetilde L=L-x_0$ and
for $W\in\cW_L$
\[
  E(\rho)=D_W(\rho^{-1}\widetilde L,A_{1,\rho_0}),\qquad
  E_j=E(\rho_0^j).
\]

\begin{lemma}[Growth propagation]\label{lem:B}
Let $0<\lambda_1<\lambda<\lambda_2<1$ and
$\rho_0\le\bar\rho(\lambda_1,\lambda_2)$.  Let $\bar c_{\rm lin}$ be
the threshold of Lemma~\ref{lem:linearization}, let
$C_G\ge1$ be the constant in the change of reference pair of
Section~\ref{ss:conventions}, and fix
$\bar c_B\in(0,\bar c_{\rm lin}/(2C_G)]$ so small that this change of
reference pair applies to $c$-graphs over $W_0$ with $c\le\bar c_B$.
If $c_0\le\bar c_B$ and $\kappa_0$ is small enough, depending on $c_0$,
with in particular $C_G\kappa_0\le\frac12\bar c_{\rm lin}$, the
following holds.
Let $L$ be a proper Lagrangian $c_0$-graph (without boundary in
$A_{1,\rho_0^3}$) over $W_0$ on $A_{1,\rho_0^3}$,
$W\in\tW$ with $d(W,W_0)<\kappa_0$, let $\theta_W$ be a locally constant
function on $L\cap B_1$ equal to the angle of the plane of $W$ under
each sheet of $L\cap A_{1,\rho_0^3}$,
$\bar\theta=\sup_{L\cap B_1}|\theta-\theta_W|$ and
$F_k=D_W(\rho_0^{-k}L,A_{1,\rho_0})$.  If $F_1<\kappa_0$ and
\[
  F_1\ge\rho_0^{-\lambda}\max\{F_0,\kappa_0^{-1}\bar\theta\},
\]
then $F_2\ge\rho_0^{-\lambda}F_1$.
\end{lemma}

\begin{proof}
We follow the proof of \cite[Lemma~27(b)]{LiSz} using the middle
annulus to measure angles.
If $F_1=0$ then there is no problem.
Suppose that there is a sequence $\kappa_{0,i}\to0$
for which the statement does not hold.
Then there are $L_i,W_i$ as above satisfying
$F_2^i<\rho_0^{-\lambda}F_1^i$.
Let $e_i=F_1^i\in(0,\kappa_{0,i})$.
Now $F_0^i\le\rho_0^{\lambda}e_i$,
$\bar\theta_i\le\kappa_{0,i}\rho_0^{\lambda}e_i=o(e_i)$.
By \eqref{eq:scaling}
$D_{W_i}(L_i,A_{1,\rho_0^3})^2=\sum_{k=0}^2\rho_0^{(n+2)k}(F_k^i)^2\le
Ce_i^2$.
Also $W_i\to W_0$.
Let $U=A_{1,\rho_0^3}$.
Set $\sigma_0=\frac12(\rho_0^2-\rho_0^3)$.
Set $U_\sigma=A_{1-\sigma,\rho_0^3+\sigma}$ for $0<\sigma\le\sigma_0$.
Then $\overline{U_\sigma}\subset U$.
$U_\sigma$ for $\sigma\downarrow0$ is an exhaustion of $U$.
$U_{\sigma_0}\subset U_\sigma$ is a fixed open neighbourhood of the
closed middle annulus
$\overline A_{\rho_0,\rho_0^2}$.  Since $\overline{U_\sigma}\subset U$
and $W_i\to W_0$ we can use change of reference pair from
Section~\ref{ss:conventions} on $U_\sigma$ with its buffer being
$U\setminus U_\sigma$.  Thus there exists $i_\sigma$ such that for $i\ge i_\sigma$
the $L_i$ are proper Lagrangian $C_G(c_0+\kappa_{0,i})$-graphs
over $W_i$ on $U_\sigma$, with no boundary in $U_\sigma$, and for
$c_0\le\bar c_B$ and $C_G\kappa_{0,i}\le\frac12\bar c_{\rm lin}$ for
large $i$
\[
  C_G(c_0+\kappa_{0,i})\le C_G\bar c_B+C_G\kappa_{0,i}
  \le\tfrac12\bar c_{\rm lin}+\tfrac12\bar c_{\rm lin}=\bar c_{\rm lin}.
\]
Also
$D_{W_i}(L_i,U_\sigma)\le D_{W_i}(L_i,U)\le Ce_i$ and
$\bar\theta_i=o(e_i)$.  Lemma~\ref{lem:linearization} and its proof
may be applied with $U$ replaced by $U_\sigma$ since only the
aforementioned properties of $L_i$ on the open annulus are used (and the
constants also depend on $\sigma$).  With this, for $\sigma=\sigma_0/m$,
$m=1,2,\dots$, we can take successive subsequences and a diagonal
subsequence to obtain a harmonic $1$-form $\eta_\infty$ on
$W_0\cap U$ with $e_i^{-1}\eta_i\to \eta_\infty$ locally uniformly on
$W_0\cap U$.
Limits are the same on all $U_\sigma$ since these are limits of the same forms.

\emph{Outer and inner annuli.} Given any compact subset $Z$ of the open annulus $W_0\cap A_{1,\rho_0}$, we have $Z\subset U_\sigma$ for some $\sigma$, and for all sufficiently large $i$ and $z\in Z$, $z+v_i(z)\in A_{1,\rho_0}$ because $\sup|v_i|\to 0$ as shown in the proof of Lemma~\ref{lem:linearization}. Therefore, as in the proof of \eqref{eq:normlimit},
\[
  \|\eta_\infty\|_Z^2=\lim_{i\to\infty}e_i^{-2}
  \int_{L_i\cap\{z\in Z\}}d_{W_i}^2\,d\cH^n
  \le\liminf_{i\to\infty}e_i^{-2}
  \int_{L_i\cap A_{1,\rho_0}}d_{W_i}^2\,d\cH^n
  =\liminf_{i\to\infty}\Bigl(\frac{F_0^i}{e_i}\Bigr)^2\le\rho_0^{2\lambda}.
\]
Taking an exhausting sequence of compact sets $Z$ results in
$\|\eta_\infty\|_{A_{1,\rho_0}}\le\rho_0^{\lambda}$. Analogously, considering compact subsets of $A_{\rho_0^2,\rho_0^3}$ and using \eqref{eq:scaling} as well as the estimate $F_2^i<\rho_0^{-\lambda}e_i$ gives
$\|\eta_\infty\|_{A_{\rho_0^2,\rho_0^3}}\le
\liminf_i\rho_0^{n+2}F_2^i/e_i\le\rho_0^{n+2-\lambda}$.

\emph{Middle annulus.} For $i\ge i_{\sigma_0}$ the $L_i$ are graphs
over $W_i$ on the fixed neighbourhood $U_{\sigma_0}$ of
$\overline A_{\rho_0,\rho_0^2}$, on which the convergence is
uniform. Moreover, according to \eqref{eq:pythagoras} the domains
$\{z:z+v_i(z)\in A_{\rho_0,\rho_0^2}\}$ converge to $\overline A_{\rho_0,\rho_0^2}$. Thus (as for $k=1$
in \eqref{eq:normlimit}, thanks to \eqref{eq:scaling}) we have
\[
  \|\eta_\infty\|_{A_{\rho_0,\rho_0^2}}^2=\lim_{i\to\infty}e_i^{-2}
  \int_{L_i\cap A_{\rho_0,\rho_0^2}}d_{W_i}^2\,d\cH^n
  =\lim_{i\to\infty}\rho_0^{n+2}\Bigl(\frac{F_1^i}{e_i}\Bigr)^2
  =\rho_0^{n+2};
\]
especially $\eta_\infty\ne0$. We cannot work with a smaller annulus
with inequality because we need the equality on the whole of the
closed middle annulus for our limit not to vanish. So we have
$\eta_\infty$, a $1$-form on $W_0\cap A_{1,\rho_0^3}$ which is
harmonic and satisfies
\[
 \|\eta_\infty\|_{A_{1,\rho_0}}\le\rho_0^{\lambda},\qquad
 \|\eta_\infty\|_{A_{\rho_0,\rho_0^2}}=\rho_0^{(n+2)/2},\qquad
 \|\eta_\infty\|_{A_{\rho_0^2,\rho_0^3}}\le\rho_0^{n+2-\lambda}.
\]
Because of the first two relations and $\lambda>\lambda_1$, we get
$\|\eta_\infty\|_{A_{\rho_0,\rho_0^2}}\ge\rho_0^{(n+2)/2-\lambda_1}
\|\eta_\infty\|_{A_{1,\rho_0}}$. Lemma~\ref{lem:threeannuli} gives
$\|\eta_\infty\|_{A_{\rho_0^2,\rho_0^3}}\ge\rho_0^{n+2-\lambda_2}$.
This together with the third relation leads to the contradiction
$\lambda_2\le\lambda$.
\end{proof}

\begin{lemma}[Witness lemma]\label{lem:A}
Assume \textup{(N)} and fix $c_0\le\bar c_B$, $\rho_0$, $\lambda$,
$\kappa_0$ and $\kappa_1$ as above.  There are $k_1$ and $\delta_1>0$
such that, for flows in the $(\dg)$-class with $\cL_{-1}$ a
$\delta^2$-graph over $W_0$ on $A_{\delta^{-1},\delta}$ and
$\delta<\delta_1$, the following cannot hold simultaneously:
\begin{itemize}
\item[(M)] $x_0$ minimizes $r_0$ on $\overline B_1$ and
  $\rho_0s\le r_0<s$ for a scale $s$ with $\rho_0^{-k_1}s\le\frac12$;
\item[(G)] for every $r\in[s,\frac12]$, $r^{-1}\widetilde L$ is a
  $c_0$-graph over $W_0$ on $A_{2,1}$;
\item[(D)] for some $W\in\tW$ with $d(W,W_0)<\delta_1$,
  $E(\rho_0^{-m}s)\le\rho_0^{m\lambda}\kappa_0$ for $0\le m\le k_1$.
\end{itemize}
\end{lemma}

\begin{proof}
Assume that for each $i$ there exist a flow $\cL^i$ with $\delta_i<1/i$, a slice $L^i=\cL^i_{-1/2}$ with a minimizer $x_0^i$, a scale $s_i$, and a pair $W^i$ with $d(W^i,W_0)<1/i$, such that (M), (G) and (D) hold with $k_1=i$. Then $s_i\le \frac12\rho_0^i\to0$. Denote $\widetilde L^i=L^i-x_0^i$ and denote the corresponding data by $(X_i,T_i,h_i)$.

\emph{Step 0: $x_0^i\to0$.} By Lemma~\ref{lem:cone}(a) the Gaussian densities of $L^i$ converge to those of $W_0$ uniformly for $|x|\le1$ and $r$ in compact subsets of $(0,1]$. Suppose that, along a subsequence, $x_0^i\to x_*\ne0$. Since every $r\in(s_i,1)$ is good for $x_0^i$, we have $\Theta(W_0,x_*,r)\ge2-\kappa_1$ for all $r\in(0,1)$. However, $x_*$ lies in at most one of the two planes, so $\Theta(W_0,x_*,r)$ converges to either $1$ or $0$ as $r\to0$, a contradiction.

\emph{Step 1: the limit at scale $s_i$.} According to Remark~\ref{rem:dichotomy}(C), with $x_i=x_0^i$ and $r_i=s_i$, a subsequence of $s_i^{-1}\widetilde L^i$ converges to either a calibrated integral cycle $T$ or a union of affine planes $T$. In both cases, the weights and Gaussian densities converge. Furthermore, by \eqref{eq:ratio}, the physical scales satisfy $h_is_i/\sqrt{-t_i}\le\sqrt2\,s_i\to0$. By (G), on $\{1<|x|<1/s_i\}$, the surfaces $s_i^{-1}\widetilde L^i$ are two-sheeted graphs over $W_0$ with the scale-invariant $C^{k_0}$ norm bounded by $c_0$. Thus, they converge in $C^{k_0-1}_{\rm loc}$ on $\{|x|>1\}$ to a graph $\Gamma$ over $W_0$, and $T\llcorner\{|x|>1\}=\Gamma$ with multiplicity one. For fixed $m\ge2$, taking the limit in (D) on the closed annulus with radii $\rho_0^{1-m}$ and $\rho_0^{-m}$, and using $W^i\to W_0$,
\[
  D_{W_0}(\rho_0^{m}\Gamma,A_{1,\rho_0})\le\rho_0^{m\lambda}\kappa_0 .
\]
Since by \eqref{eq:dWv}, the graph functions of $\rho_0^m\Gamma$ over $W_0$ on $A_{1,\rho_0}$ converge to zero in $L^2$ as $m\to\infty$, and since they are bounded in $C^{k_0-1}$, they also converge to zero in $C^1$. As all radii are covered by the successive annuli we see that $R^{-1}\Gamma\to W_0$ in $C^1_{\rm loc}(\CC^n\setminus\{0\})$ as $R\to\infty$. In combination with the area bound we get $(\eta_R)_\#|T|\to|P_1|+|P_2|$. So the tangent cone of $T$ at infinity is $W_0$ with multiplicity 1.

\emph{Step 2: $T$ is a translate.} If the physical centres converge to $(0,0)$, the triples $(z_i,t_i,h_is_i)$ satisfy the requirements of Definition~\ref{def:good}, and (N) implies that $T$ is a translate of $W_0$. Otherwise, $T$ is a union of affine planes, and Remark~\ref{rem:dichotomy}(B) gives us the same result. Therefore, $|T|=|P_1+c|+|P_2+c|$.

\emph{Step 3: the competitor.} Let $x_i=x_0^i+s_ic$, which is in $\overline B_1$ for sufficiently large $i$, and let $b_i=r_0^i(x_i)$. Using the minimality condition, $b_i\ge r_0^i(x_0^i)\ge\rho_0s_i$, while $\Theta(L^i,x_i,b_i)\le2-\kappa_1$. In case $b_i/s_i$ tends to a limit $b<\infty$ along a subsequence, we get
\[
 \Theta(L^i,x_i,b_i)=\Theta\bigl(s_i^{-1}\widetilde L^i,c,b_i/s_i\bigr)
 \longrightarrow\Theta(T,c,b)=\Theta(W_0,0,b)=2 ,
\]
which is a contradiction. In case $b_i$ tends to a limit $b>0$ along a subsequence, using Lemma~\ref{lem:cone}(a) and $x_i\to0$ we conclude that $\Theta(L^i,x_i,b_i)\to\Theta(W_0,0,b)=2$, which is a contradiction again. Therefore $b_i/s_i\to\infty$ and $b_i\to0$.

\emph{Step 4: a cone.} Using Remark~\ref{rem:dichotomy}(C) with $r_i=b_i$, we find a subsequence such that $b_i^{-1}\widetilde L^i$ converges to a stationary integral varifold $V$ satisfying the area bound, with convergence of the Gaussian densities. As $\Theta(L^i,x_i,b_i)=\Theta(b_i^{-1}\widetilde L^i,(s_i/b_i)c,1)$ and $(s_i/b_i)c\to0$, we have $\Theta(V,0,1)\le2-\kappa_1$. For any fixed $r\in(0,1)$, the scale $rb_i$ is larger than $s_i>r_0^i(x_0^i)$ for sufficiently large $i$, and is therefore good for $x_0^i$. We deduce that $\Theta(V,0,r)\ge2-\kappa_1$. Using (T2), $\Theta(V,0,\cdot)$ is constant on $(0,1]$, and $V$ is a cone with vertex $0$.

\emph{Step 5: contradiction.} Using (G), with $r=b_i\in[s_i,\frac12]$, $b_i^{-1}\widetilde L^i$ is a $c_0$-graph over $W_0$ on $A_{2,1}$. Therefore, $V\llcorner A_{2,1}$ is a multiplicity-one $c_0$-graph over $W_0$. Using (T4), $\Theta(V,0,1)=2$, contradicting Step 4.
\end{proof}

\begin{proposition}[Slice estimate; after
{\cite[Proposition~25(b)]{LiSz}}]\label{prop:slice}
Assume \textup{(S1)--(S4)} and \textup{(N)}.  There are constants
$\lambda\in(0,1)$, $\rho_0,c_0\in(0,\frac14)$ and $\delta,C>0$ with the
following property.  Let $\cL_t$ belong to the $(\dg)$-class with
$\cL_{-1}$ a $\delta^2$-graph over $W_0$ on $A_{\delta^{-1},\delta}$,
let $L=\cL_{-1/2}$, $d<\delta$ and $W\in\cW_L$, and suppose
\begin{itemize}
\item[(i)] $|\theta-\theta_W|<d$ on $L\cap B_2$;
\item[(ii)] on $A_{2,\rho_0/2}$, $L$ is a $c_0$-graph over $W$ of height
  less than $d$.
\end{itemize}
Then every minimizer $x_0$ of \eqref{eq:r0} satisfies $|x_0|\le Cd$, and:
\begin{itemize}
\item[(a)] \emph{Qualitative graph.}  For every $r\in[\delta^{-1}d,1]$
  the full preimage of $r^{-1}(L-x_0)\cap A_{2,1/2}$ is a two-sheeted
  $c_0$-graph over $W_0$.
\item[(b)] \emph{Height.}  For $r\in[\delta^{-1}d,1]$,
  $r^{-1}(L-x_0)$ is a graph over $W$ on $A_{1,1/2}$ of height at most
  $Cdr^{-\lambda}$.  Hence $L\cap(B_1\setminus B_{\delta^{-1}d})$ is a
  graph over $W$ of height at most $Cd$, and $d_W\le C\delta^{-1}d$ on
  $L\cap B_1$.
\end{itemize}
Only the height of the graph function is estimated linearly in $d$.
\end{proposition}

\begin{proof}
\emph{Selection of constants.}
We denote $C_\sharp\ge 1$ as the constant from \eqref{eq:E0E1} below and note that it depends only on $n$, $C_0$, and $W_0$.
Select $0<\lambda_1<\lambda<\lambda_2<1$, and then select
$\rho_0\le\min\{\bar\rho(\lambda_1,\lambda_2),\frac14\}$
such that $C_\sharp^2\rho_0^{1-\lambda}\le\frac12$; denote $Q=\rho_0^{-\lambda}>1$.
Fix $c_0\le\min\{\bar c_B,c_W/4\}$ so small that every pair with $d(W',W_0)\le4c_0$ lies in $\tW$ and $c_0$-graphs satisfy \textup{(H2)}. Denote $c_P$ the constant from \eqref{eq:pairs}, and let $C_G$ be the constant corresponding to the change of the reference pair in Section~\ref{ss:conventions}.
We fix $\kappa_0\le1$ as in Lemma~\ref{lem:B}, additionally requiring $4C_Gc_P^{-1}\kappa_0\le c_0$.
We select $\varepsilon<\rho_0^4$ such that
\[
  \frac{Q}{Q-1}\,C_{\rho_0}\varepsilon^2<\frac{\kappa_0}{2},\qquad
  C_G\varepsilon^2\le\frac{c_0}{4} ,
\]
Let $(\delta_7,\kappa_*)$ be given by Lemma~\ref{lem:cone}(b), put $\kappa_1=\kappa_*/2$, and let $(k_1,\delta_1)$ be given by Lemma~\ref{lem:A}.
The constant $\delta$ is selected in Steps 1 and 4.
We write
$\bar\theta=\sup_{L\cap B_2}|\theta-\theta_W|\le d$.

\emph{Step 1: smallness.} Let $\eta>0$. We assert that, for small enough $\delta$, depending on $\eta$, $L$ is an $\eta$-graph over $W_0$ on $A_{\eta^{-1},\eta}$, $r_0\le\eta$, $|x_0|\le\eta$, and $d(W,W_0)\le C(\eta+\delta)$. The first statement, along with the inequality $|\Theta(L,x,r)-\Theta(W_0,x,r)|\le\eta'$ for $|x|\le1$, $r\in[\eta',1]$, and any given $\eta'$, is a consequence of Lemma~\ref{lem:cone}(a). As $\Theta(W_0,0,r)=2$, taking $\eta'<\min\{\eta,\kappa_1\}$ gives $r_0\le r_0(0)\le\eta'$. From \eqref{eq:transverse}, there exists $r_\flat=r_\flat(\eta)\in(0,1)$ such that $\Theta(W_0,x,r_\flat)\le\frac32$ whenever $\eta\le|x|\le1$. Then, if $\eta'<\min\{r_\flat,\frac18\}$ and $|x_0|\ge\eta$, $\Theta(L,x_0,r_\flat)<2-\kappa_1$, and hence $r_0\ge r_\flat>\eta'$, which is a contradiction. Finally, in view of (ii) and the first statement, every sheet of $L\cap A_{2,\rho_0/2}$ lies within $d$ of a plane of $W$ and within $2\eta$ of the corresponding plane of $W_0$, over which it projects onto an annulus; so the unit vectors of that plane are within $2\eta+d$ of the plane of $W$. We choose $\eta$ so small that
\[
  \begin{gathered}
  \eta\le\min\{2^{-k_0-2}\varepsilon^3,\delta_7,\tfrac1{10}\rho_0,\tfrac1{16}c_W\rho_0\},\qquad
  \eta<\rho_0^{k_1+2},\\
  C(\eta+\delta)<\min\{\kappa_0,c_P^{-1}\kappa_0,\delta_1,c_0/(4C_G)\},\qquad
  Q\max\{C_\sharp(\eta+\delta),\kappa_0^{-1}\delta\}<\tfrac12\kappa_0,
  \end{gathered}
\]
and then set $\delta<\min\{\delta_7,\delta_1\}$.

\emph{Step 2: the induction.}  Set
$M_*=\max\{E_0,\kappa_0^{-1}\bar\theta\}$ and $\mathcal J$ to be the
set of integers $j\ge0$ such that
\[
  \rho_0^j>\rho_0^{-k_1-2}r_0\qquad\text{and}\qquad
  Q^{j+1}M_*<\kappa_0/2 ;
\]
which is an initial segment of integers.  Consider for $j\ge0$:
\begin{itemize}
\item[$(\mathrm G_j)$] $\rho_0^{-j}\widetilde L$ is a
  $\varepsilon^2$-graph on $A_{\varepsilon^{-1},\varepsilon}$ over a pair
  $W_j'$ satisfying $d(W_j',W)\le2c_P^{-1}\kappa_0$,
\item[$(\mathrm B_j)$]
  $E_{j+1}\le Q\max\{E_j,\kappa_0^{-1}\bar\theta\}$.
\end{itemize}
Then due to the choice of constants, $(\mathrm G_j)$ implies that
$\rho_0^{-j}\widetilde L$ is a $c_0$-graph over $W_0$, and a graph over
$W$, on $A_{\varepsilon^{-1},\varepsilon}\supset A_{1,\rho_0^3}$, and
according to \eqref{eq:conestep} $|E_{j+1}-E_j|\le C_{\rho_0}\varepsilon^2$.
We establish $(\mathrm G_j)$ and $(\mathrm B_j)$ by induction for all
$j\in\mathcal J$, from which one concludes
\begin{equation}\label{eq:Ebound}
  E_j\le Q^jM_*\qquad\text{for }j-1\in\mathcal J\text{ or }j=0 .
\end{equation}

\textit{Proof of $(\mathrm G_j)$.} First of all, consider $j=0$. This claim follows directly from Step~1 and the choice of $\eta$, such that $W_0'=W_0$. Namely, $L$ is an $\eta$-graph over $W_0$ on $A_{\eta^{-1},\eta}$. Translating it by $x_0$ with $|x_0|\le\eta$, we translate domains of the graph functions by the tangential component of $x_0$ and translate the graph functions themselves by some constant with magnitude not exceeding $\eta$. As a result, for base points satisfying $|z|\ge\varepsilon/2$ the weighted norm of the translated graph function does not exceed $2^{k_0}\eta+2\eta/\varepsilon<\varepsilon^2$. Additionally, $d(W_0,W)\le C(\eta+\delta)<c_P^{-1}\kappa_0$.
Assume now that $j\ge1$, $j\in\mathcal J$, and the assertions hold for all smaller indices. Then $E_j\le Q^jM_*<\kappa_0/2$. The scale $\rho_0^j\le\frac12$ is good for $x_0$, so $\Theta(\rho_0^{-j}\widetilde L)\ge2-\kappa_1>2-\kappa_*$. Due to $(\mathrm G_{j-1})$, $\rho_0^{-j}\widetilde L$ is a $c_0$-graph over $W_0$ on $A_{2,1}$. Then Lemma~\ref{lem:cone}(b) guarantees that it is an $\varepsilon^2$-graph on $A_{\varepsilon^{-1},\varepsilon}$ over a pair $W_j'\in\tW$. It follows from \eqref{eq:compare} and \eqref{eq:pairs} that $c_P d(W_j',W)\le E_j+C_\star\varepsilon^2<\kappa_0$.

\emph{Proof of~$(\mathrm B_j)$.} Assume that $j\in\mathcal J$ and
$E_{j+1}>Q\max\{E_j,\kappa_0^{-1}\bar\theta\}$. By induction we shall prove
that for all $\ell\ge j+1$, $\rho_0^\ell>r_0$,
\begin{itemize}
\item[$(\mathrm R_\ell)$] We have~$(\mathrm G_{\ell-1})$ and~$(\mathrm G_\ell)$
 and $0<E_\ell<\kappa_0$, $E_\ell\ge Q\max\{E_{\ell-1},\kappa_0^{-1}\bar
 \theta\}$.
\end{itemize}
For $\ell=j+1$ we have~$(\mathrm G_j)$, so
$E_{j+1}\le E_j+C_{\rho_0}\varepsilon^2<\kappa_0$. The growth inequality is
given by assumption. The~$(\mathrm G_{j+1})$ then follows from
Lemma~\ref{lem:cone}(b), for the good scale $\rho_0^{j+1}$ as above.
Assume~$(\mathrm R_\ell)$ and $\rho_0^{\ell+1}>r_0$.
We apply Lemma~\ref{lem:B} to $\rho_0^{-(\ell-1)}\widetilde L$, which is a
$c_0$-graph over $W_0$ on $A_{1,\rho_0^3}$
by~$(\mathrm G_{\ell-1})$, with $(F_0,F_1,F_2)=(E_{\ell-1},E_\ell,E_{\ell+1})$;
its angle term is at most $\bar\theta$. Therefore
$E_{\ell+1}\ge QE_\ell\ge
Q\max\{E_\ell,\kappa_0^{-1}\bar\theta\}$. This combined with
$E_{\ell+1}-E_\ell\le C_{\rho_0}\varepsilon^2$,
which is due to $(\mathrm G_\ell)$, gives
\begin{equation}\label{eq:run}
  E_{\ell+1}\le\frac{Q}{Q-1}\,C_{\rho_0}\varepsilon^2<\kappa_0 ,
\end{equation}
and $(\mathrm G_{\ell+1})$ follows from Lemma~\ref{lem:cone}(b)
at the good scale $\rho_0^{\ell+1}$. Thus $(\mathrm R_{\ell+1})$ holds.

We have along this run $E_\ell\ge Q^{\ell-j-1}E_{j+1}$ for
$E_{j+1}>0$.  Further, $E_\ell<\kappa_0$.  So, this run is finite, $r_0>0$.
Put $\ell_*=\max\{m\in\mathbb Z:\rho_0^m >r_0\}$. Set
$s=\rho_0^{\ell_*}$.  From $j\in\mathcal J$ we get $\ell_*\ge j+k_1+2$.
Then $\rho_0s\le r_0<s$.  Furthermore,
$\rho_0^{-k_1}s\le\rho_0^{j+2}\le\frac12$.
This implies (M).  The index $\ell_*-m$ for
$0\le m\le k_1$ lies in the run.  $E(\rho_0^{-m}s)=E_{\ell_*-m}\le
Q^{-m}E_{\ell_*}<\rho_0^{m\lambda}\kappa_0$.
From $d(W,W_0)<\delta_1$ we obtain (D).
Let $r\in[s,\frac12]$.
Fix $0\le i\le\ell_*$ such that $\rho_0^{i+1}<r\le\rho_0^i$.
From $(\mathrm G_i)$ (for
$i\le j$ by induction hypothesis, for $j<i\le\ell_*$ by run) we obtain a
$c_0$-graph $r^{-1}\widetilde L$ over $W_0$ on
$A_{2,1}$.
This is (G).
Lemma~\ref{lem:A} is contradicted.
This yields $(\mathrm B_j)$.

\emph{Step 3: the centre.} Let us assert that
\begin{equation}\label{eq:E0E1}
  E_0\le C_\sharp(d+|x_0|),\qquad
  E_1\ge C_\sharp^{-1}\rho_0^{-1}\bigl(|x_0|-C_\sharp d\bigr) .
\end{equation}
The points of $\widetilde L\cap A_{1,\rho_0}$ correspond to $X-x_0$ where
$X\in L\cap A_{2,\rho_0/2}$ which by (ii), \eqref{eq:dWv} has
$d_W(X)<d$, thus $d_W\le d+|x_0|$ there.  By \eqref{eq:C0} this yields
the first inequality.  To obtain the second, we take a $j$ with
$|\pi_{(P_j')^\perp}x_0|\ge c_W|x_0|$, by \eqref{eq:transverse}.  The
distance of $X-x_0$ to $P_j'$ is $\ge c_W|x_0|-d$ for $X$ on the $j$th
sheet and with $0.6\rho_0<|X-x_0|<0.9\rho_0$.  Also the distance to the
other plane is $\ge\frac14c_W\rho_0\ge c_W|x_0|$.  Indeed, writing $X=z+v(z)$ we have
$|X|\ge\frac12\rho_0$ since $|x_0|\le\eta\le\frac1{10}\rho_0$ thus
$|z|\ge\frac12\rho_0(1+c_0^2)^{-1/2}>0.48\rho_0$;
$|v(z)|\le c_0|z|\le\frac14c_W|z|$, thus by \eqref{eq:transverse} we have
the distance of $X$ to the other plane $\ge\frac34c_W|z|$ which after
subtracting $|x_0|\le\frac1{16}c_W\rho_0$ is more than
$(0.36-\frac1{16})c_W\rho_0>\frac14c_W\rho_0$ independent of $d$.  The area
of this part of
the sheet is $\ge c\rho_0^n$, and the claim follows from
\eqref{eq:scaling}.

We see that $0\in\mathcal J$. In fact, according to Step 1, $r_0\le\eta<\rho_0^{k_1+2}$. Furthermore, by the first inequality of \eqref{eq:E0E1}, by $\bar\theta\le d<\delta$, and by the choice of $\eta$ and $\delta$,
$QM_*\le Q\max\{C_\sharp(\eta+\delta),\kappa_0^{-1}\delta\}<\kappa_0/2$.
Therefore, from $(\mathrm B_0)$, we get
$E_1\le\rho_0^{-\lambda}\max\{C_\sharp(d+|x_0|),\kappa_0^{-1}d\}$.
Combining with \eqref{eq:E0E1} and noting that $C_\sharp^2\rho_0^{1-\lambda}\le\frac12$, we obtain
\[
  |x_0|\le C_xd,\qquad M_*\le C_Md,
\]
with constants $C_x$ and $C_M$ depending on $C_\sharp$ and $\kappa_0$.

\emph{Step 4: the range.} Set $\mathcal J_d=\{j\ge0\,:\,\rho_0^j\ge\rho_0^3\delta^{-1}d\}$. For any such $j$, one has
$Q^{j+1}M_*\le\rho_0^{-4}(\delta/d)^{\lambda}C_Md\le C_M\rho_0^{-4}\delta<\kappa_0/2$
for $\delta$ sufficiently small. We claim that for $\delta$ sufficiently small one has
\begin{equation}\label{eq:range}
  r_0<\rho_0^{k_1+5}\delta^{-1}d ,
\end{equation}
so $\mathcal J_d\subset\mathcal J$. Indeed, otherwise there would be flows $\cL^i$ with $\delta_i\to0$ satisfying the hypotheses with $d_i<\delta_i$ and $r_0^i\ge\rho_0^{k_1+5}\delta_i^{-1}d_i>0$. If $j_i$ denotes the largest integer such that $\rho_0^{j_i}>\rho_0^{-k_1-2}r_0^i$, then any $j\le j_i$ satisfies $\rho_0^j\ge\rho_0^3\delta_i^{-1}d_i$, and hence belongs to $\mathcal J$. By \eqref{eq:Ebound},
\[
  E^i_j\le C_Md_i\rho_0^{-\lambda j}\le C_Md_i\rho_0^{-j}
  \le C_M\rho_0^{-4}\delta_i\qquad(j\le j_i+1) .
\]
Now, by Step 1, $r_0^i\to0$. Using Remark~\ref{rem:dichotomy}(C) and \eqref{eq:ratio}, it follows that after passing to a subsequence, $(r_0^i)^{-1}\widetilde L^i$ converges to a limit $T$ with physical scale ratio at most $\sqrt2\,r_0^i$. By $(\mathrm G_j)$ for $j\le j_i$, these surfaces are $c_0$-graphs over $W_0$ on $\{\rho_0^{-k_1-2}\le|x|\le1/r_0^i\}$. Moreover, the inequality above and \eqref{eq:dWv} imply that the $L^2$ norms of the graph functions over $W^i\to W_0$ tend to zero on any fixed compact annulus. Hence $T=W_0$ with multiplicity one outside a ball. In particular, $T$ has tangent cone $W_0$ at infinity, and using \textup{(N)} or Remark~\ref{rem:dichotomy}(B), similarly as in Step 2 of Lemma~\ref{lem:A}, one has $|T|=|P_1+c|+|P_2+c|$. Since $P_j+c=P_j$ outside a ball, it follows that $c\in P_1\cap P_2=\{0\}$, so $\Theta(T,0,1)=2$. However,
$\Theta((r_0^i)^{-1}\widetilde L^i)=\Theta(L^i,x_0^i,r_0^i)=2-\kappa_1$,
which is a contradiction. This concludes the proof of \eqref{eq:range}.

\emph{Step 5: conclusions.} Take $r\in[\delta^{-1}d,1]$ and find $j$ with $\rho_0^{j+1}<r\le \rho_0^j$. It follows that $j\in\mathcal J_d\subset\mathcal J$. Using ($\mathrm G_j$), we see that $r^{-1}\widetilde L$ is a two-sheeted $c_0$-graph over $W_0$, and a graph over $W$, on $A_{2,1/2}$. That gives part (a).
In order to establish part (b), represent each sheet of $r^{-1}\widetilde L$ over the corresponding plane of $W$ as the gradient graph of the function $u_r$ defined on $\Omega''=\{0.4<|x|<1.5\}$. Fix $\Omega'=\{0.42<|x|<1.1\}$ which covers the base points of all graph points included in $A_{1,1/2}$. Indeed, \eqref{eq:pythagoras} shows that this domain covers the base points of the sheet lying in $A_{1,1/2}$, as the graph constant is less than $\frac12$. According to \eqref{eq:angleeq} and (i), $\mathfrak F(D^2u_r)=g$ where $\sup|g|\le d$. Furthermore, $|D^2u_r|,|D^3u_r|\le C$ by virtue of $(\mathrm G_j)$ alone, as $\rho_0^{-j}r\,\Omega''\subset\{0.4\rho_0<|x|<1.5\}\subset A_{\varepsilon^{-1},\varepsilon}$.
The ambient radii of points of $\widetilde L$ situated above $r\Omega''$ lie in $[0.4r,1.7r]$, as the graph constant is less than $\frac12$ and $1.5\sqrt{1+(1/2)^2}<1.7$. For $\rho_0\le\frac14$ the ambient radii of points lie in the lattice annuli of indices $j-1,j,j+1$ or if $j=0$ then also in the region of (ii) with $d_W\le d+|x_0|$ ($1.7r+|x_0|<2$). From \eqref{eq:dWv}, \eqref{eq:scaling}, \eqref{eq:Ebound}, Step 3, $Q^{j+1}=Q\rho_0^{-\lambda j}\le Qr^{-\lambda}$ and $d\le dr^{-\lambda}$ we see that
\[
  \|\nabla u_r\|_{L^2(\Omega'')}\le C\bigl(\max_{i\le j+1}E_i+d\bigr)
  \le C\bigl(Q^{j+1}M_*+d\bigr)\le Cdr^{-\lambda} ,
\]
and from \eqref{eq:interior} we deduce that $\sup_{\Omega'}|\nabla u_r|\le Cdr^{-\lambda}$. This establishes the height estimate in (b). The height of $\widetilde L$ above $W$ on $\{\frac12\delta^{-1}d\le|x|\le1\}$ is bounded in the original (unrescaled) variables by $Cdr^{1-\lambda}\le Cd$. Translating back by $x_0$, with $|x_0|\le C_xd$, adds a translation in the domain of the graph function plus an additive constant of magnitude at most $C_xd$. Thus for $\delta\le 1/(2C_x)$, points of $L\cap(B_1\setminus B_{\delta^{-1}d})$ correspond to points of $\widetilde L$ at radii $[\frac12\delta^{-1}d,1]$ or in the region of (ii). Thus $L\cap(B_1\setminus B_{\delta^{-1}d})$ is a graph above $W$ of height $\le Cd$.
Last, from \eqref{eq:dWv}, one finds that $d_W\le Cd$ on this set. Also, for $X\in L\cap B_{\delta^{-1}d}$, $d_W(X)\le|X|\le\delta^{-1}d$.
\end{proof}

\begin{lemma}[Liouville form on a graph]\label{lem:C}
Let $P$ be a Lagrangian plane through $0$ and $X=z+v(z)$ a graph over a
domain of $P$ with $v(z)\in JP$.  Then
\begin{equation}\label{eq:C}
  X^*\lambda=d\ip{Jz}{v}-2\ip{J\,dz}{v}.
\end{equation}
\end{lemma}

\begin{proof}
$X^*\lambda=\ip{J(z+v)}{dz+dv}$.
Now since $P$ is a Lagrangian subspace, $Jz\in JP$ is perpendicular to $dz\in P$, whereas $Jv\in P$ is perpendicular to $dv\in JP$. Therefore,
$\ip{Jz}{dz}=0$ and $\ip{Jv}{dv}=0$.
Also,
$\ip{Jz}{dv}=d\ip{Jz}{v}-\ip{J\,dz}{v}$ and $\ip{Jv}{dz}=-\ip{v}{J\,dz}$.
Adding up gives us \eqref{eq:C}.
\end{proof}

\begin{corollary}[Oscillation of the primitive]\label{cor:osc}
In the setting of Proposition~\ref{prop:slice}, let $L=N_s$, $s\ge0$,
be a slice of the rescaled flow of admissible data which satisfy the
conditions of Lemma~\ref{lem:fibrebox}\textup{(d)}, let
$a=2\delta^{-1}d$ and suppose that $a\le\frac1{16}$.  Then
\textup{(H1)} holds about the centre $x_0$, and on each component
$\Sigma'$ of the preimage of $B_2$ the primitive $f$ of
\eqref{eq:fbox}, one half of the Reeb height of the rescaled Legendrian
lift, satisfies
\[
  \osc_{\Sigma'\cap\{|X-x_0|<r\}}f\le C(a^2+rd)
  \qquad\text{for }a\le r\le1 .
\]
Thus, whenever both graphical sheets lie in the same component $\Sigma'$
of the preimage of $B_2$, the Reeb height $2f$ of the rescaled lift
oscillates by at most $2C(a^2+rd)$ over those two graphical sheets and
the core between them.
\end{corollary}

\begin{proof}
This follows from the application of the conclusions of
Section~\ref{ss:paths} to the translated slice $\widetilde F = F - x_0$
and the components $\widetilde\Sigma'$ of $\widetilde F^{-1}(B_2)$. Indeed,
these conclusions are applicable to an arbitrary Lagrangian immersion
of a closed manifold satisfying \textup{(H1)--(H3)} and do not require
that the translated centre be admissible. The mapping $\widetilde F$ is
the Lagrangian immersion of the closed manifold $\Sigma$ with the same angle
$\theta$ as $F$. Hypothesis (H3) for $\widetilde F$ holds since the bound
of the area in \eqref{eq:C0} holds for $F$ and is translation invariant.
Moreover, (H2) holds for $\{a \le |x| \le 2\}$ by Proposition~\ref{prop:slice}(a)
because $a\ge\delta^{-1} d$ and $c_0$-graphs satisfy the condition of
monotonicity. By (H2) the domain
$\widetilde\Sigma' \cap \widetilde F^{-1}(\overline{B_{3/2}})$ is connected.
Since $|x_0| < \frac12$, this domain is contained in $F^{-1}(B_2)$ and
hence $\theta_W$ is constant on it. By (i) of Proposition~\ref{prop:slice},
$d < \pi/3$, and $8a \le \frac12$, hypothesis (H1) holds with $\theta_*$ equal to this value.
Finally, by Lemma~\ref{lem:fibrebox}\textup{(d)}, $f$ is a primitive of $F^*\lambda$
on the full preimage of $B_3$, which contains $\widetilde F^{-1}(B_2)$ since
$|x_0| < \frac12$.

\emph{Components.}  By Lemma~\ref{lem:cone}(a) and (ii), the slice is
graphical, with radial monotonicity about $x_0$, on a neighbourhood of
$\{1\le|x|\le3\}$.  Together with (H2), the full preimage of
$\{a\le|\widetilde F|\le3\}$ consists of two sheets, graphs with constant $c<\frac12$
over the planes of $W_0$, and along a ray $\varrho\mapsto\varrho\omega$ of the base
plane
\[
  \frac{d}{d\varrho}|F|^2=\frac{d}{d\varrho}|\widetilde F|^2
  +2\ip{x_0}{\partial_\varrho\widetilde F}\ge2\varrho(1-c^2)-4|x_0|>0 ,
\]
as $\varrho\ge\frac12a$ and $|x_0|\le C_xd=\frac12C_x\delta a$
for small $\delta$.  Thus $|F|$ and $|\widetilde F|$ both increase
along these rays.  Let $\Sigma'$ be a component of $F^{-1}(B_2)$.
Since $F^{-1}(B_2)\subset\widetilde F^{-1}(B_3)$ and $\widetilde F^{-1}(\overline
B_{3/2})\subset F^{-1}(B_2)$,
moving the points of $\Sigma'$ with $|\widetilde F|>\frac32$ inward along the rays
until $|\widetilde F|=\frac32$ defines a deformation retraction
within $\Sigma'$ of $\Sigma'$ onto $K'=\Sigma'\cap\widetilde F^{-1}(\overline
B_{3/2})$.  Then $K'$ is non-empty and connected, and lies in one component
$\widetilde\Sigma'$ of $\widetilde F^{-1}(B_2)$.  Conversely, $\widetilde\Sigma'\cap\widetilde F^{-1}(\overline{B}_{3/2})$ is connected, contains $K'$ and lies in $F^{-1}(B_2)$, hence in $\Sigma'$. Therefore
\[
  \Sigma'\cap\widetilde F^{-1}(\overline B_{3/2})
  =\widetilde\Sigma'\cap\widetilde F^{-1}(\overline B_{3/2}) ,
\]
and in particular, the points of $\Sigma'$ with $|F-x_0|\le\frac32$, among them the core about $x_0$, belong to $\widetilde\Sigma'$.

Let $f$ be the primitive \eqref{eq:fbox}, and let $p\in\Sigma'$ be such that $|F(p)-x_0|<r$. If $|F(p)-x_0|>2a$, then $p$ belongs to a sheet which is a graph $X=z+v(z)$ over a plane $P'$ in $W$, where $|v|\le Cd$ on $\{\delta^{-1}d\le |X|\le 2\}$, see Proposition~\ref{prop:slice}(b) and (ii). Let $z_p$ be the base point of $p$ and $p'$ be the point on the sheet with $z_{p'}=\frac32a\,\frac{z_p}{|z_p|}$. Then the segment connecting $z_{p'}$ and $z_p$ is in the domain $U'$ of the graph. Note that $U'$ is an open subset of $P'$, and, since $|z|\le |X|\le |z|+Cd$ on the graph, each boundary point of $U'$ lies under a limiting graph point with $|X|=\frac12a$ or $|X|=2$. Thus, in particular, at each boundary point we have $|z|\le\frac12a$ or $|z|\ge 2-Cd$. It follows that the connected set $\{\frac12a<|z|<2-Cd\}$ is contained in $U'$ because it contains $z_p$, since $\frac32a<|z_p|\le r+|x_0|$ for sufficiently small $\delta$. This segment has length $\le |z_p|\le 2r$. Integration of \eqref{eq:C} along the segment yields
\[
  |f(p)-f(p')|\le|z_p||v(z_p)|+|z_{p'}||v(z_{p'})|+2\cdot2r\sup|v|
  \le Crd .
\]
Here there is no derivative of $v$. For sufficiently small $\delta$, we have $|F(p')-x_0|\le \frac32a+Cd+|x_0|\le2a$. Hence, $p'$ is in the core.
Finally, in $\widetilde\Sigma'\cap\widetilde F^{-1}(B_{6a})\subset\Sigma'$
there is a path of length $\le C_1a$ between any two points $p',q'$ of
the core by Lemma~\ref{lem:paths} applied to the immersion
$\widetilde F$ for which we checked \textup{(H1)--(H3)} above.
On that path, $|F^*\lambda|\le|F|\le7a$.  Therefore
$|f(p')-f(q')|\le7C_1a^2$.
The combination of these three estimates establishes the claim.
\end{proof}
\section{Decay along the rescaled flow}\label{sec:decay}

Throughout this section, we assume \textup{(S1)--(S4)} and \textup{(N)}. We proceed along the lines of \cite[Section~4]{LiSz}, which in turn develops the method of \cite{LSS}; see also \cite{CM15,CS}. Here the dimension $n\ge3$ is fixed, and all constants, including those called universal, may depend on $n$.

\subsection{Standing choices}
We fix once and for all the constants $\lambda,\rho_0,c_0$ of
Proposition~\ref{prop:slice}, and denote its remaining constants by
$\delta_{\rm s}$ and $C_{\rm s}$.  Let $\psi_0=\frac\pi6$ and fix
$\sigma_*>0$ with
\[
  \sigma_*\le\tfrac12\sigma_0(\psi_0),\qquad
  5\sigma_*\le b_{\rm box},\qquad
  \tfrac52\sigma_*^2\le\delta_{\rm box},
\]
where $\sigma_0$ is given by Proposition~\ref{prop:pinching} and
$b_{\rm box}$, $\delta_{\rm box}$ are the constants of the terminal Reeb
fibre box, Lemma~\ref{lem:fibrebox}.  Let
$\mathcal A(\sigma_*)$ be the set of admissible data $(y,S,R)$ with
\[
  |y|\le\sigma_*,\qquad R\le\sigma_*,\qquad -S\le\sigma_*^2 .
\]
In this section $M_\tau$, $\tau\ge-\log\frac32$, always denotes the
rescaled flow $N_\tau$ of data in $\mathcal A(\sigma_*)$, and all
constants are independent of the data.  The part of $M_\tau$ in
$B(0,e^{\tau/2})$ corresponds to the part of $L_t$ in $B_R(y)\subset
B_{\sigma_0}$ at a time $t\ge-\sigma_0^2$; hence, by
Proposition~\ref{prop:pinching},
\begin{equation}\label{eq:psi0}
  |\theta-\theta_0|\le\psi_0\qquad\text{on }M_\tau\cap B(0,e^{\tau/2}),
\end{equation}
and by Lemma~\ref{lem:fibrebox}\textup{(d)}, applied with
$\sigma=\sigma_*$, the full preimage of $B_3\cup B(0,e^{\tau/2})$ in
$M_\tau$ lies in the terminal Reeb fibre box: there
$|F_t|<5\sigma_*\le b_{\rm box}$ and
$-t\le\frac52\sigma_*^2\le\delta_{\rm box}$, because
$\tau\ge-\log\frac32$.  Hence,
$f=r^{-2}(\beta-\ip{Jy}{F_t})$, the primitive of $\lambda$
defined by \eqref{eq:fbox}, which is one half of the Reeb
height of the rescaled Legendrian lift, is a smooth, real-valued
function on this part of $M_\tau$ for all $\tau\ge -\log\frac32$ and all data in $\mathcal A(\sigma_*)$.
Moreover, it satisfies equations \eqref{eq:driftf} and
\eqref{eq:rescaledtrajectory}. No condition on the periods is needed beyond the standing assumption \textup{(S2)}. As per Lemma~\ref{lem:rolling},
every slice $M_\tau$ for $\tau\ge0$ is the slice $\cL_{-1/2}$ of
some flow in the $(\dg)$-class.

\subsubsection*{Subsolutions}
Let $\cD=\partial_\tau-\Delta+\frac12 x^T\cdot\nabla$. A function $u\ge0$ on the rescaled flow is defined to be a \emph{subsolution} provided that, locally, it is the maximum of finitely many smooth functions $u_k$ such that $\cD u_k\le 0$. Approximating this maximum by smooth, convex, non-decreasing functions shows that \eqref{eq:pointwise} holds for the corresponding function on the unrescaled flow. We will use the latter in the following form. Fix any $\varsigma\in[\frac12,1]$. Suppose $u$ is a subsolution of polynomial growth on $M_s$, where $s\in[\tau_0,\tau_0+\varsigma]$. For any point $X\in M_{\tau_0+\varsigma}$,
\begin{equation}\label{eq:kernel}
  u(X,\tau_0+\varsigma)^2\le C\,e^{|X|^2/(4p(\varsigma))}
  \int_{M_{\tau_0}}u^2e^{-|x|^2/4}\,d\cH^n,\qquad
  p(\varsigma)=\frac{1+e^{\varsigma}}2 .
\end{equation}
To check the inequality, let us denote $K_t=(-t)^{1/2}M_{\tau_0-\log(-t)}$ for all $t\in[-1,0)$, in particular, $K_{-1}=M_{\tau_0}$. Put $t_1=-e^{-\varsigma}$, $x=e^{-\varsigma/2}X$ and $H_*=1-e^{-\varsigma}$. Applying \eqref{eq:pointwise}, whose kernel at time $-1$ equals $(4\pi H_*)^{-n/2}e^{-|z-x|^2/4H_*}$, followed by the Cauchy--Schwarz inequality gives
\[
  u(X,\tau_0+\varsigma)^2\le\int_{K_{-1}}u^2e^{-|z|^2/4}\cdot
  \int_{K_{-1}}(4\pi H_*)^{-n}
  \exp\Bigl(-\frac{|z-x|^2}{2H_*}+\frac{|z|^2}4\Bigr)d\cH^n(z),
\]
After completing the square, we get
\[
 -\frac{|z-x|^2}{2H_*}+\frac{|z|^2}4
 =-\frac{2-H_*}{4H_*}\Bigl|z-\frac{2x}{2-H_*}\Bigr|^2
  +\frac{|x|^2}{2(2-H_*)},\qquad
 \frac{|x|^2}{2(2-H_*)}=\frac{|X|^2}{2(e^{\varsigma}+1)} .
\]
The Gaussian integral is estimated by \eqref{eq:C0}. In addition, since $\varsigma\ge\frac12$, $(4\pi H_*)^{-n}\le(4\pi(1-e^{-1/2}))^{-n}$. For $\varsigma=1$, we set $p_1=p(1)=(1+e)/2$.

\subsection{Graphical times and the distance to a pair}
For $\epsilon>0$, following \cite[(101)--(102)]{LiSz}, define
\begin{align*}
 T_1(\epsilon)&=\sup\{T:M_\tau\text{ is an }\epsilon^2\text{-graph over }
   W_0\text{ on }A_{\epsilon^{-1},\epsilon}\text{ for all }\tau\in[0,T]\},\\
 T_\Theta(\epsilon)&=\sup\{\tau:\Theta(M_\tau)>2-\epsilon\}.
\end{align*}
Both are non-decreasing functions of $\epsilon$. Also, from \eqref{eq:huisken}, $\Theta(M_\tau)>2-\epsilon$ for each $\tau<T_\Theta(\epsilon)$.

\begin{lemma}[Extension of the graphical region; after
{\cite[Lemma~30]{LiSz}}]\label{lem:extension}
\textup{(a)} For $c_0>0$ there is $\epsilon_0>0$ such that for
$\tau\in[0,T_1(\epsilon_0))$ and $\varrho\in[1,e^{\tau/2}]$,
$\varrho^{-1}M_\tau$ is a $c_0$-graph over $W_0$ on $A_{2,1/2}$.

\textup{(b)} For every $\epsilon>0$, $\tau_\flat>0$ and $D_0>0$ there is
$\delta>0$ such that, if $M_0$ is a $\delta^2$-graph over $W_0$ on
$A_{\delta^{-1},\delta}$, then $T_1(\epsilon)>\tau_\flat$ and
$E_{W_0}(M_s)<D_0$ for all $s\in[0,\tau_\flat]$, where $E_{W_0}$ is
defined in \eqref{eq:EW} below.
\end{lemma}

\begin{proof}
(a) Assume that $\tau_1\ge 0$ and set $K_t=(-t)^{1/2}M_{\tau_1-\log(-t)}$ on $t\in[-1,0)$. Equivalently, rescale $L$ around $(y,S)$ with $h=Re^{-\tau_1/2}$, so that $K_{-1}=M_{\tau_1}$. We claim that there exists $\epsilon_0>0$ such that if $K_{-1}$ is an $\epsilon_0^2$-graph over $W_0$ on $A_{\epsilon_0^{-1},\epsilon_0}$, then $K_t$ is a $c_0$-graph over $W_0$ on $A_{2,1/2}$ for all $t\in[-\frac12,0)$. To the contrary, assume that this claim does not hold. Then there exist $\epsilon_i\to0$, flows $K^i$ whose initial slices are $\epsilon_i^2$-graphs over $W_0$ on $A_{\epsilon_i^{-1},\epsilon_i}$, and times $t_i\in[-\frac12,0)$ at which the conclusion fails. Since $L_t$ lives inside a fixed ball, we have $h_i\to0$. Taking subsequences as necessary, we get that if $S_i\to0$, then $y_i\to0$, and Proposition~\ref{prop:compactness} can be applied to the sequence $(y_i,S_i-h_i^2,h_i)$ with $A=0$. On the other hand, if $S_i\to S_*<0$, then Remark~\ref{rem:dichotomy}(A) applies. In both cases, a subsequence converges to a static limit $T$. Since $K^i_{-1}\to W_0$, we get that $|T|=|P_1|+|P_2|$.  In the former case, the proof of Proposition~\ref{prop:compactness}(4) depends only on properties (2), (3) and (T3), which all are satisfied uniformly up until the end of the interval. With respect to the same subsequence, property (2) shows that the unique local graph exists near each point of the limit planes; therefore, the convergence is smooth on compact sets in $\CC^n \setminus \{0\}$, uniformly for $t \in [-\frac12 ,0)$. In the latter case, the flows stay smooth after $t=0$, so convergence is smooth on $[-1,0]$. This contradicts the choice of $t_i$.

Suppose now that $\tau<T_1(\epsilon_0)$, and let $\varrho\in[1,e^{\tau/2}]$.
If $\varrho\le\sqrt2$ we have the result directly from the definition of
$T_1$ for sufficiently small $\epsilon_0$.
Otherwise, let $\tau_1=\tau-2\log\varrho\in[0,\tau)$ and
$t=-\varrho^{-2}\in[-\frac12,0)$, so that
$\varrho^{-1}M_\tau=K_t$.
Use the claim.

\textup{(b)} If there are flows $M^i$ where $M^i_0$ is a $\delta_i^2$-graph with
$\delta_i\to0$ and the result is false, then $R_i\to0$. Set
$r_i=\sqrt{3/2}R_i$ and $\cL^i_t=r_i^{-1}(L_{S_i+r_i^2t}-y_i)$ for $t\in[-1,0)$,
so that $M^i_\tau=(-t)^{-1/2}\cL^i_t$ where $-t=\frac23e^{-\tau}$. In
the same way as in \textup{(a)}, a subsequence converges to a static
limit $T$, by Proposition~\ref{prop:compactness} or
Remark~\ref{rem:dichotomy}(A). The slice at $t=-\frac23$ is
$(2/3)^{1/2}M^i_0\to W_0$, so $|T|=|P_1|+|P_2|$. The times
$\tau\in[0,\tau_\flat+1]$ correspond to a compact subinterval of $(-1,0)$, so
Proposition~\ref{prop:compactness}(4), or smoothness in the second
case, shows that $M^i_s\to W_0$ smoothly on compact subsets of
$\CC^n\setminus\{0\}$ uniformly for $s\in[0,\tau_\flat+1]$. Thus for
large $i$ the slice $M^i_s$ is an $\epsilon^2$-graph over $W_0$ on
$A_{\epsilon^{-1},\epsilon}$ for $s\in[0,\tau_\flat+1]$, and hence
$T_1^i(\epsilon)\ge\tau_\flat+1>\tau_\flat$. Also
$\sup_{B_2\cap M^i_s}d_{W_0}\to0$: for large $i$ this follows away from the
origin from the smooth convergence and the density argument of Step~7
in the proof of Proposition~\ref{prop:compactness}, and near the origin
from $d_{W_0}\le|x|$. From the same facts and \eqref{eq:tail} we see
that the Gaussian integral of $d_{W_0}^2$ converges to $0$. For the angle,
in the first case convergence on balls follows from
\eqref{eq:step1}, while in the second case $\theta$ converges smoothly on the
two sheets to their values at the limit point, which both equal
$\theta_0$ by \eqref{eq:psi0} since the limit planes have angle
$\theta_0\pmod\pi$ and $\psi_0<\frac\pi2$. Tails are bounded by
\eqref{eq:C0} and \eqref{eq:tail}. Thus $E_{W_0}(M^i_s)\to0$ uniformly,
a contradiction.
\end{proof}

From now on $\epsilon_0$ is at most the constant of
Lemma~\ref{lem:extension}(a) for $c_0/(4C_G)$ in place of $c_0$, where
$C_G$ is the constant in the change of reference pair of
Section~\ref{ss:conventions}; moreover
$\epsilon_0\le\min\{c_0/(4C_G),\rho_0/4\}$, and $\epsilon_0$ will be
decreased finitely many times.  Consequently, for $\tau<T_1(\epsilon_0)$
and every $W\in\tW$ with $d(W,W_0)<\epsilon_0$, the graphs over $W_0$
furnished by Lemma~\ref{lem:extension}(a) and, on
$A_{\epsilon_0^{-1},\epsilon_0}\supset A_{2,\rho_0/2}$, by the definition
of $T_1(\epsilon_0)$ are also $c_0$-graphs over $W$; we use this freely.
Let $\tau<T_1(\epsilon_0)$.  By
Lemma~\ref{lem:extension}(a) the full preimage of
$\{\frac12\le|x|\le2e^{\tau/2}\}$ in $M_\tau$ is a two-sheeted graph over
$W_0$; in physical terms, a collar of $\partial B_R(y)$ is graphical for
all times.  As in the proof of Corollary~\ref{cor:primitive}, with the
collar $\{\frac12\le|x|\le e^{\tau/2}\}$ and with the parameter
preimage of $\overline B_{3/4}$ as the closed core, the
parameter components $M_{\tau,j}$ of $M_\tau\cap B(0,e^{\tau/2})$
correspond bijectively to the components of this core and are
therefore transported isotopically, and as in \textup{(P3)} of
Section~\ref{ss:slice} each contains an end.  Hence $\cW_{M_\tau}$ and
the locally constant function $\theta_W$ of Definition~\ref{def:pairs}
are defined on $M_\tau\cap B(0,e^{\tau/2})$ and do not depend on $\tau$.
For $W\in\cW_{M_\tau}$ set
\begin{equation}\label{eq:EW}
\begin{aligned}
 E_W(M_\tau)&=\sup_{B_2\cap M_\tau}d_W+\Bigl(\int_{M_\tau\cap
  B(0,e^{\tau/2})}\bigl(d_W^2+|\theta-\theta_W|^2\bigr)e^{-|x|^2/4}
  \,d\cH^n\Bigr)^{1/2},\\
 \tE_W(M_\tau)&=\sup_{s\in[\tau-3,\tau]}E_W(M_s)\qquad(\tau\ge3).
\end{aligned}
\end{equation}
This is the quantity of \cite[(108)--(109)]{LiSz} in the case
$\alpha=0$, up to the cut-off function used there, which plays no role
when $\alpha=0$.  By \eqref{eq:C0}, $E_W\le C$.  For $U,V\in\cW_{M_\tau}$ we have $|d_U-d_V|\le C\,d(U,V)|x|$ and $|\theta_U-\theta_V|\le
C\,d(U,V)$. The Minkowski inequality and \eqref{eq:C0} imply that
\begin{equation}\label{eq:EUV}
  |E_U(M_\tau)-E_V(M_\tau)|\le C\,d(U,V).
\end{equation}

\begin{lemma}[After {\cite[Lemma~33]{LiSz}}]\label{lem:33}
Given $B'>0$ and $\epsilon\in(0,\epsilon_0]$ there are
$\epsilon_{33}>0$ and $\tau_{33}$ such that, if
$\tau_{33}\le\tau<T_1(\epsilon)$ and $E_W(M_\tau)<\epsilon_{33}$ for
some $W\in\cW_{M_\tau}$ with $d(W,W_0)<\epsilon_{33}$, then
$T_1(\epsilon)>\tau+10B'$.
\end{lemma}

\begin{proof}
Suppose there are flows $M^i$, times $\tau_i\to\infty$ with
$\tau_i<T^i_1(\epsilon)$, and pairs $W_i\to W_0$ with
$E_{W_i}(M^i_{\tau_i})\to0$ but $T_1^i(\epsilon)\le\tau_i+10B'$. With
$r_i=R_ie^{-(\tau_i-1)/2}\to0$ and
$\cL^i_t=r_i^{-1}(L_{S_i+r_i^2t}-y_i)$, $t\in[-1,0)$, so that
$M^i_\tau=(-t)^{-1/2}\cL^i_t$ where $-t=e^{-(\tau-\tau_i+1)}$, as in
Lemma~\ref{lem:extension} a subsequence converges to a static limit
$T$.  The $\tau_i$ slice has $\sup_{B_2}d_{W_i}\to0$ and
$\int_{B(0,e^{\tau_i/2})}d_{W_i}^2e^{-|x|^2/4}\to0$ with
$e^{\tau_i/2}\to\infty$.  Thus $|T|$ is supported in $W_0$, and by
stationarity and the constancy theorem it is $m_1|P_1|+m_2|P_2|$.
Because $M^i_{\tau_i}$ is a multiplicity-one graph over $W_0$ on
$A_{\epsilon^{-1},\epsilon}$, $m_1=m_2=1$.  The times $\tau\in[\tau_i,\tau_i+10B'+1]$
correspond to a compact subinterval of $(-1,0)$, so $M^i_\tau$ converges to $W_0$ smoothly on compact subsets of
$\CC^n\setminus\{0\}$, uniformly in such $\tau$.  Thus for large $i$ and such
$\tau$, $M^i_\tau$ is an $\epsilon^2$-graph over $W_0$ on $A_{\epsilon^{-1},\epsilon}$,
giving $T_1^i(\epsilon)>\tau_i+10B'$, a contradiction.
\end{proof}

\subsection{Non-concentration}

\begin{proposition}[Non-concentration; after {\cite[Lemma~34]{LiSz}}]
\label{prop:nonconc}
Let $p_1=(1+e)/2$.  There are $\epsilon_0,C>0$ such that the following
holds.  Let $\tau_0<T_1(\epsilon_0)-1$, $W\in\cW_{M_{\tau_0}}$ with
$d(W,W_0)<\epsilon_0$, and suppose $E_W(M_s)<d$ for
$s\in[\tau_0-1,\tau_0]$ and that on $A_{2,\rho_0/2}$, $M_s$ is a
$c_0$-graph over $W$ of height less than $d$ for
$s\in[\tau_0-1,\tau_0+1]$.  Put $\bar d=\max\{d,e^{-\tau_0}\}<\epsilon_0$.
Then on $M_{\tau_0+1}\cap B(0,e^{\tau_0/2})$
\[
  d_W^2+|\theta-\theta_W|^2\le Ce^{|x|^2/(4p_1)}\bar d^{\,2},
\]
and for every $1\le p<p_1$
\[
 \Bigl(\int_{M_{\tau_0+1}\cap B(0,e^{\tau_0/2})}
 \bigl(d_W^{2p}+|\theta-\theta_W|^{2p}\bigr)e^{-|x|^2/4}\,d\cH^n
 \Bigr)^{1/p}\le C_p\bar d^{\,2}.
\]
Moreover, for $\varsigma\in[\frac12,1]$, $|\theta-\theta_W|\le C\bar d$
on $M_{\tau_0+\varsigma}\cap B_2$.
\end{proposition}

\begin{proof}
Write $E=e^{\tau_0/2}$. Since $e^{-\tau_0}\le\bar d<\epsilon_0$, we can make $E$ uniformly large by making $\epsilon_0$ small enough. We consider the following functions for $s\in[\tau_0,\tau_0+1]$.

\emph{Step 1: building blocks.} The linear function $\ell$ satisfies $\cD\ell=\frac12\ell$, because the components satisfy the heat equation on the unscaled flow. The vector $w=\pi_{P^\perp}X$ satisfies $\cD w=\frac12w$ for a plane $P$ through $0$, and for any $\epsilon'>0$,
\[
  \cD\sqrt{|w|^2+\epsilon'^2}
  =\frac{\ip{w}{\cD w}}{\sqrt{|w|^2+\epsilon'^2}}
   -\frac{|\nabla w|^2-|\nabla\sqrt{|w|^2+\epsilon'^2}|^2}
        {\sqrt{|w|^2+\epsilon'^2}}
  \le\tfrac12\sqrt{|w|^2+\epsilon'^2} .
\]
So we see that $e^{-(s-\tau_0)/2}(d_P^2+\epsilon'^2)^{1/2}$ is a smooth function with $\cD\le0$, and we can send $\epsilon'\to0$ at the end. Denote $g_P=e^{-(s-\tau_0)/2}d_P$. On the other hand, since $\cD\theta=0$, the inequality $\cD\le0$ also holds for $|\theta-\theta_*|$ with any constant $\theta_*$. In addition, we see that $\cD|x|^2=|x|^2-2n$, because on the $n$-dimensional slice we have $\Delta|x|^2=2n+2\ip{x}{H}$. So we see that $b=e^{-(s-\tau_0)}|x|^2-E$ satisfies $\cD b=-2ne^{-(s-\tau_0)}\le0$.

\emph{Step 2: the distance.} By Lemma~\ref{lem:extension}(a) and the choice of $\epsilon_0$, the full preimage of $\{\frac32\le|x|\le E\}$ consists of two ends. The $j$-th end is a $c_0$-graph over the plane $P_j'$ in $W$, with time-independent labels. Set
\[
 \hat f=\begin{cases}
   2\bar d & \text{on }\{|x|\le\frac32\},\\
   \max\{g_{P_j'},\,b,\,2\bar d\} & \text{on the $j$-th end, }
        \frac32\le|x|\le E,\\
   b & \text{on }\{|x|\ge E\}.
 \end{cases}
\]
On each end, the function is built from the plane associated with that end. The function satisfies $b<0$ near $\{|x|=\frac32\}$, while from the height property and \eqref{eq:dWv} it holds that $g_{P_j'}\le d_W<d\le\bar d$. Close to $\{|x|=E\}$ we know that $b\ge e^{-1}E^2-E>\max\{|x|,2\bar d\}$. Thus $\hat f$ is a subsolution (see, e.g., \cite[(117)]{LiSz}). For $s=\tau_0$, it follows from \eqref{eq:transverse} and \eqref{eq:dWv} that $d_{P_j'}=d_W$ on the $j$-th end. We have $b_+\equiv0$ on $\{|x|<E^{1/2}\}$. Since $E_W(M_{\tau_0})<d$ and because of \eqref{eq:C0} and \eqref{eq:tail},
\[
  \int_{M_{\tau_0}}\hat f^2e^{-|x|^2/4}\le C\bar d^{\,2}+d^2+Ce^{-E/16}
  \le C\bar d^{\,2}.
\]
Using \eqref{eq:kernel} with $\varsigma=1$, it follows that $\hat f^2\le Ce^{|X|^2/(4p_1)}\bar d^{\,2}$ on $M_{\tau_0+1}$. Moreover, on the ends we have $d_W\le e^{1/2}\hat f$. This proves the bound for $d_W$ on $\{\frac32\le|x|<E\}$.

\emph{Step 3: the angle.}  The function $\theta_W$ on
$M_s\cap B(0,E)$ is locally constant in space and in time.  If $\theta_W$
takes two values, then they occur on different transported components.
Denote $\tilde\theta=\max\{|\theta-\theta_W|,b\}$ on $\{|x|\le E\}$ and
$\tilde\theta=b$ on $\{|x|\ge E\}$ as in \cite[(123)]{LiSz}.  Near
$\{|x|=E\}$ we have $b>|\theta-\theta_W|$ by \eqref{eq:C0}, so
$\tilde\theta$ is a subsolution.  We have
$\int_{M_{\tau_0}}\tilde\theta^2e^{-|x|^2/4}\le d^2+Ce^{-E/16}\le
C\bar d^{\,2}$.  Since on $M_{\tau_0+\varsigma}\cap B(0,E)$,
$|\theta-\theta_W|^2\le Ce^{|X|^2/(4p(\varsigma))}\bar d^{\,2}$ by
\eqref{eq:kernel} for $\varsigma\in[\frac12,1]$, we obtain the bound on
angle, and the last assertion.

\emph{Step 4: inside $B_{3/2}$.} On $\{\rho_0/2<|x|<2\}$, we have $d_W<d$ by hypothesis. By Lemma~\ref{lem:rolling}, the slice $\cL_{-1/2}=M_{\tau_0+1}$ belongs to a flow in the $(\dg)$-class for which $\cL_{-1}=\sqrt{3/2}\,M_{\tau_0+1-\log(3/2)}$ is a
$\delta_{\rm s}^2$-graph over $W_0$ on $A_{\delta_{\rm s}^{-1},\delta_{\rm s}}$ since $\tau_0+1<T_1(\epsilon_0)$ with $\epsilon_0\le\delta_{\rm s}/2$. From Step~3 we get that (i) of Proposition~\ref{prop:slice} holds with $C\bar d$, and (ii) holds by assumption. For sufficiently small $\epsilon_0$, we have that $C\bar d<\delta_{\rm s}$ so, using part~(b) of the proposition, $d_W\le C\bar d$ on $M_{\tau_0+1}\cap B_1$.

\emph{Step 5: integrals.} For $1\le p<p_1$ we can integrate $e^{p|x|^2/(4p_1)-|x|^2/4}$ on $M_{\tau_0+1}$ by \eqref{eq:C0}. From the pointwise estimate, we get the $L^p$ estimate.
\end{proof}

\begin{corollary}[Improvement; after {\cite[Corollary~35]{LiSz}}]
\label{cor:improve}
Let $q>1$ be the exponent of Lemma~\ref{lem:linear}\textup{(4)}; it is
fixed once and for all.  There are $\epsilon_0>0$ and $C_{35}\ge1$, depending on
$q$, such that the following holds.  Assume the hypotheses of
Proposition~\ref{prop:nonconc} with $[\tau_0-1,\tau_0]$ replaced by
$[\tau_0-3,\tau_0]$ and $[\tau_0-1,\tau_0+1]$ by
$[\tau_0-3,\tau_0+1]$.  For every $\gamma\in(0,1]$ there is a compact
$K_\gamma\subset\CC^n\setminus\{0\}$, depending only on $\gamma$ and
containing $\overline A_{2,\rho_0/2}$, such that if
\begin{equation}\label{eq:pointwisehyp}
 d_W^2\le\gamma^2e^{|x|^2/4q}\bar d^{\,2},\qquad
 |\theta-\theta_W|^2\le\gamma^2e^{|x|^2/4q}\bar d^{\,2}\max\{|x|^{-2},1\}
\end{equation}
on $K_\gamma\cap M_s\cap B(0,e^{s/2})$ for
$s\in[\tau_0-\frac12,\tau_0+1]$, then
\[
  E_W(M_s)\le C_{35}\max\{\gamma d,e^{-\tau_0}\}\qquad
  \text{for }s\in[\tau_0,\tau_0+1].
\]
The constant $C_{35}$ does not depend on $\gamma$ or $d$; the
normalization $C_{35}\ge1$ is harmless, since the conclusion persists
when $C_{35}$ is enlarged.
\end{corollary}

\begin{proof}
Let $\bar d_\gamma=\max\{\gamma d,e^{-\tau_0}\}$, so that $\gamma\bar d\le\bar d_\gamma$, and fix $p=(1+p_1)/2$.

\emph{Step 1.} If $s'\in[\tau_0-\frac12,\tau_0+1]$, Proposition~\ref{prop:nonconc} can be applied with $\tau_0$ replaced by $s'-1$, and its conditions hold for times in the interval $[s'-2,s']\subset[\tau_0-3,\tau_0+1]$. Its amplitude $\max\{d,e^{-(s'-1)}\}\le e^{3/2}\bar d$ is allowed when the currently chosen $\epsilon_0$ is at most $e^{-3/2}$ times the constant $\epsilon_0$ of that proposition. Applying the proposition with $\tau_0$ replaced by $s'-1$, we have
\[
 \Bigl(\int_{M_{s'}\cap B(0,e^{(s'-1)/2})}
 \bigl(d_W^{2p}+|\theta-\theta_W|^{2p}\bigr)e^{-|x|^2/4}\Bigr)^{1/p}
 \le C\bar d^{\,2}.
\]

\emph{Step 2.} Denote by $I(s')$ the Gaussian integral in the definition of
$E_W(M_{s'})$. For $K_\gamma$ we apply \eqref{eq:pointwisehyp}. Note that
$q>1$ is fixed and $e^{|x|^2/4q-|x|^2/4}\max\{|x|^{-2},1\}$ is integrable on the
slice, the bound being independent of $\gamma$: outside the unit ball
this follows from \eqref{eq:C0}, and near the origin
the weight and $|x|^{-2}$ are of the same order. Sum up the area bound
\eqref{eq:C0} over dyadic shells $\{2^{-k-1}a\le|x|<2^{-k}a\}$:
\[
  \int_{M_{s'}\cap B_a}|x|^{-2}\,d\cH^n
  \le4C_0a^{n-2}\sum_{k\ge0}2^{-k(n-2)}\le C_na^{n-2}\qquad(0<a\le1).
\]
Note how the condition $n\ge3>2$ is used. The series converges due to
$n-2>0$, while the integral of $|x|^{-2}$ diverges logarithmically on a
plane of dimension two passing through the origin. Thus this contribution is at most
$C\gamma^2\bar d^{\,2}$, with $C$ independent of $\gamma$. On the
complement of $K_\gamma$ in $B(0,e^{(s'-1)/2})$, by H\"older's inequality and
Step~1 this part is at most $C\bar d^{\,2}\,m_\gamma^{1-1/p}$ where
$m_\gamma$ denotes the complement's Gaussian measure. If we choose
$K_\gamma=\{\varrho_\gamma\le|x|\le\varrho_\gamma^{-1}\}$,
$\varrho_\gamma\le\rho_0/2$ small, then by \eqref{eq:C0} and \eqref{eq:tail} we
have $m_\gamma\le\gamma^{2p/(p-1)}$.
On the remaining shell $\{e^{(s'-1)/2}\le |x|\le e^{s'/2}\}$ we have
the integrand $\le C|x|^2e^{-|x|^2/4}$, giving at most $e^{-2\tau_0}$.
Thus we get in total
\[
  I(s')\le C\bar d_\gamma^{\,2}\qquad
  \text{for }s'\in[\tau_0-\tfrac12,\tau_0+1].
\]

\emph{Step 3.} Let $s\in[\tau_0,\tau_0+1]$. The function $\tilde\theta$ in the proof of Proposition~\ref{prop:nonconc}, defined using initial time $s-\frac12$, has the property
$\int_{M_{s-1/2}}\tilde\theta^2e^{-|x|^2/4}\le I(s-\frac12)+e^{-2\tau_0}$.
The application of \eqref{eq:kernel} for $\varsigma=\frac12$ results in
$|\theta-\theta_W|\le C\bar d_\gamma$ on $M_s\cap B_2$.

\emph{Step 4.} As $K_\gamma\supset\overline A_{2,\rho_0/2}$, one obtains from \eqref{eq:pointwisehyp} and \eqref{eq:dWv} that, on $A_{2,\rho_0/2}$, the slice $M_s$ has the property of being a graph over $W$ with height bounded by
$C\gamma\bar d\le C\bar d_\gamma$. Taking this along with Step~3 into account, and arguing analogously to Step~4 in the proof of Proposition~\ref{prop:nonconc}, using Proposition~\ref{prop:slice}(b), one concludes that
$d_W\le C\bar d_\gamma$ on $M_s\cap B_1$, and hence on $M_s\cap B_2$. Together with Step~2 this proves the claim.
\end{proof}

\begin{remark}[Homogeneity]\label{rem:homogeneity}
In Corollary~\ref{cor:improve}, if $d\ge e^{-\tau_0}$, the assumption \eqref{eq:pointwisehyp} and the conclusion depend on $\gamma,d$ only through $\gamma d$, whereas the two conditions $E_W<d$ and height less than $d$ depend only on $d$. If the latter two conditions hold for a rough bound $D$ and the pointwise bounds hold for the amplitude $m$, $0<m\le D$, then the corollary with $d=D$ and $\gamma=m/D\in(0,1]$ gives the bound $C_{35}\max\{m,e^{-\tau_0}\}$, with $D$ entering only through $K_{m/D}$.
\end{remark}

\subsection{Linear theory and linearization along the flow}

\begin{lemma}[Linear theory; {\cite[Lemmas~11--14]{LiSz}}]
\label{lem:linear}
Let $\eta(s)$, $s\in I$, be a smooth family of exact $1$-forms on
$W_0\setminus\{0\}$ solving the drift heat equation
$\partial_s\eta=\Delta\eta+\frac12(\eta-x\cdot\nabla\eta)$, such that
$|\eta|$ and $|d^*\eta|$ are bounded on $B_2\setminus\{0\}$, locally
uniformly in $s$, and the Gaussian $L^2$ norm of $\eta(s)$ on
$W_0\setminus B_1$ is bounded uniformly for $s$ in compact subsets of
$I$.  Let $\|\cdot\|$ be the Gaussian $L^2$ norm on
$W_0$.
\begin{enumerate}
\item \emph{Expansion.}  $\eta(s)=\sum_ja_je^{\nu^{(j)}s}\,d\varphi_j$
  with the $d\varphi_j$ orthonormal for $\|\cdot\|$ and with a discrete
  set of real rates.  Write $\eta=\eta_0+\eta_{<0}+\eta_{>0}$ according
  to the sign of the rate.  The potentials $\varphi_j$ are Hermite
  polynomials on one of the two planes, extended by zero to the other,
  and a potential of degree $m\ge1$ has the rate $1-\frac m2$: the rate
  $\frac12$ belongs to the constant $1$-forms, the rate $0$ to the forms
  of \textup{(2)}, and all other rates are at most $-\frac12$.  Thus
  every non-zero
  rate has absolute value at least the \emph{spectral gap} $g=\frac12$,
  and $g$ is the only positive rate.  In particular, if
  $\eta(s)=0$ for one $s$, then $\eta\equiv0$.
\item \emph{Static part.}  $\eta_0=d(q_j+c_j|x|^2)$ on $P_j$, with $q_j$
  a harmonic quadratic and $c_j\in\RR$; thus $d^*\eta_0=-2nc_j$ on $P_j$.
\item \emph{Three annuli.}  There are exponents
  $0<\nu_1<\nu_2<g=\frac12$, which we fix once and for all as
  $\nu_1=\frac18$ and $\nu_2=\frac16$, such that
  $\|\eta(1)\|\ge e^{\nu_1}\|\eta(0)\|$ implies
  $\|\eta(2)\|\ge e^{\nu_2}\|\eta(1)\|$.  The three-annulus exponent
  $\nu_2$ is strictly smaller than the spectral gap $g$, and the
  implication is false for $\nu_2=g$; see the discussion after the
  lemma.
\item \emph{Pointwise bounds.}  There are $q>1$ and $C_L$ with
  \[
   |\eta(1)|^2(x)\le C_Le^{|x|^2/4q}\|\eta(0)\|^2,\qquad
   |d^*\eta(1)|^2(x)\le C_Le^{|x|^2/4q}\max\{|x|^{-2},1\}\|\eta(0)\|^2,
  \]
  and for every compact $K\subset W_0\setminus\{0\}$ the derivatives of
  $\eta(1)$ of order at most two in space and one in time are bounded on
  $K$ by $C_K\|\eta(0)\|$.
\end{enumerate}
\end{lemma}

\smallskip\noindent \emph{The spectral gap and the three-annulus
exponents.} In Lemma~\ref{lem:linear}, there are two constants that
must be separated. The optimal spectral gap $g=\frac12$ of
\textup{(1)} is universal for any dimension. In the parallel frame of
$P_j$, for $\eta$, the coefficients fulfil
$\partial_sf=\Delta f-\frac12x\cdot\nabla f+\frac12f$. In terms of the
Hermite polynomials of degree $k=m-1\ge0$, they are
eigenfunctions of $\Delta-\frac12x\cdot\nabla$ with eigenvalue
$-\frac k2$. The exponents in \textup{(3)} must be weaker than the sharp gap. Suppose that $\eta(0)\ne0$; denote $p_j=a_j^2/\sum_ka_k^2$
and $X_j=e^{2\nu^{(j)}}$. Then
$\|\eta(1)\|^2/\|\eta(0)\|^2=\sum_jp_jX_j$, whereas
$\|\eta(2)\|^2/\|\eta(0)\|^2=\sum_jp_jX_j^2$. From \textup{(1)}, we
get that $X_j\in(0,1]\cup\{e\}$, thus, $(X_j-1)(X_j-e)\ge0$ and
$X_j^2\ge(1+e)X_j-e$. When $\|\eta(1)\|\ge e^{1/8}\|\eta(0)\|$, then
\[
  \frac{\|\eta(2)\|^2}{\|\eta(1)\|^2}
  \ge1+e-e\,\frac{\|\eta(0)\|^2}{\|\eta(1)\|^2}
  \ge1+e-e^{3/4}>e^{1/3},
\]
We obtain \textup{(3)} with $\nu_1=\frac18$ and $\nu_2=\frac16$. On
the other hand, assume that $v$ is a static mode and $w$ is a
constant $1$-form on the same plane, orthonormal with respect to
$\|\cdot\|$. Let us see that solution $\eta(s)=av+be^{s/2}w$ (with $ab\ne0$) provides for
any $s$ the estimate $\|\eta(s+1)\|<e^{1/2}\|\eta(s)\|$. Note, that for
$\nu_1<\frac12$ and small enough $|a/b|$ the ratio
$\|\eta(1)\|/\|\eta(0)\|$ is bigger than $e^{\nu_1}$. Hence
\textup{(3)} (with $\nu_2=g$) is false. We use in the estimates below for
the "increasing" and "decreasing" terms only the information that for any
non-zero rate the absolute value is not less than $g>\nu_2$ and present our
estimates with exponent $\nu_2$.

\subsubsection*{Linearization along the flow}
Let $M^i$ be flows of data in $\mathcal A(\sigma_*)$,
$\tau_i\to\infty$, $s_a<s_b$, $W_i\in\cW_{M^i}$, $W_i\to W_0$,
$D_i\to0$, $e^{-\tau_i}\le CD_i$, and
$\tau_i+s_b<T_1^i(\epsilon_0)$ such that
\begin{equation}\label{eq:linhyp}
  E_{W_i}(M^i_{\tau_i+s})\le CD_i\qquad\text{for }s\in[s_a,s_b].
\end{equation}
Then, after passing to a subsequence, where the planes of $W_i$ are identified with those of $W_0$ by unitary maps tending to the identity,
\begin{itemize}
\item[(L1)] If $Z$ compact in $\CC^n\setminus\{0\}$, and
  $[a,b]\subset(s_a+2,s_b]$, then for large $i$, the full preimage in $M^i_{\tau_i+s}$
  $(s\in[a,b])$ of $Z$ is a graph over $W_i$ with $1$-forms
  $\eta_i(s)$, where $D_i^{-1}\eta_i\to\eta$ in $C^2$ (space) and $C^1$ (time) on compact subsets of
  $(W_0\setminus\{0\})\times(s_a+2,s_b]$.
\item[(L2)] $\eta$ satisfies the drift heat equation in the class of
  Lemma~\ref{lem:linear} on $(s_a+2,s_b]$ and
  $\|\eta(s)\|\le\liminf_iD_i^{-1}E_{W_i}(M^i_{\tau_i+s})$.
\item[(L3)] $D_i^{-1}(\theta-\theta_{W_i})\to-d^*\eta$ locally uniformly.
\end{itemize}

\begin{proof}
\emph{Graphs.} Let $s\in [s_a+2,s_b]$. Using $d=2CD_i$ on the interval $[\tau_i+s-2,\tau_i+s]\subset[\tau_i+s_a,\tau_i+s_b]$ with initial time $\tau_i+s-1$, we see from Proposition~\ref{prop:nonconc} that for all $s$ considered $|\theta-\theta_{W_i}|\le CD_i$ on $B_2$ and $d_{W_i}^2\le Ce^{|x|^2/(4p_1)}D_i^2$ on the slice. Indeed, the bound for $E_{W_i}$ in its hypotheses is \eqref{eq:linhyp}. Also, due to the choice of $\epsilon_0$, the slices are $c_0$-graphs over $W_i$ on $A_{2,\rho_0/2}$ with $d_{W_i}\le\sup d_{W_i}\le\sup_{B_2}d_{W_i}\le E_{W_i}\le CD_i$ by \eqref{eq:dWv}. Thus, Lemma~\ref{lem:extension}(a) implies that the slices are $c_0$-graphs over $W_0$ on $\{\frac12\le |x|\le2e^{(\tau_i+s)/2}\}$. Additionally, using Proposition~\ref{prop:slice}(a), just as in Step~4 of the proof of Proposition~\ref{prop:nonconc} with the amplitude tending to zero ($CD_i$), we get that they are $c_0$-graphs over $W_0$ on $\{C'D_i\le|x|\le 1\}$, centred at some point $x_0$ with $|x_0|\le CD_i$. Therefore, for sufficiently large $i$ the full preimage of $Z$ is a two-sheeted $c_0$-graph over $W_0$ and hence over $W_i$; its graph function $v_i$ satisfies $|v_i|=d_{W_i}\le C_ZD_i$ by \eqref{eq:dWv}.

\emph{Estimates.} On the fixed plane, the graph function of the rescaled mean curvature flow obeys the system
\[
  \partial_sv=g^{ab}(Dv)\,\partial_{ab}v+\tfrac12\bigl(v-z\cdot Dv\bigr),
  \qquad g_{ab}=\delta_{ab}+\ip{\partial_av}{\partial_bv},
\] 
(see \cite[(113)]{LiSz}). As $k_0\ge3$, the metric components $g^{ab}(Dv_i)$ are uniformly elliptic and $C^1$ bounded in space and time over $Z\times [s_a+2,s_b]$. From interior Schauder estimates of the linear system, we get $C^{2+\alpha,1+\alpha/2}$ bounds for $v_i$ on compact subsets of $(\operatorname{int}Z)\times(s_a+2,s_b]$ of size $C\sup|v_i|\le CD_i$. Consequently, from the Arzel\`a--Ascoli theorem and a diagonal argument, the convergence of $D_i^{-1}v_i$ stated in (L1) follows. Since $Dv_i$ tends uniformly to $0$, in the limit we have
$\partial_sv=\Delta v+\frac12(v-z\cdot Dv)$,
that is, the drift heat equation of $\eta$. In addition, as the sheets are Lagrangian, the analysis before \eqref{eq:angleeq} proves the forms $\eta_i$ to be closed. Finally, since each $P_j\setminus\{0\}$ is simply connected when $n\ge3$, $\eta$ is exact on $W_0\setminus\{0\}$.

\emph{The class.} The estimate $|v_i|\le CD_i$ on $B_2$ implies $|\eta|\le C$ on $B_2\setminus\{0\}$. As \eqref{eq:angleeq} gives
$\theta-\theta_{W_i}=\mathfrak F(D^2u_i)=\Delta u_i+O(|D^2u_i|^3)$ with $\eta_i=du_i$, we get (L3), since $\Delta u=-d^*du$; furthermore, $|\theta-\theta_{W_i}|\le CD_i$ on $B_2$ bounds $|d^*\eta|$. On the graph, from \eqref{eq:pythagoras},
$e^{-|X|^2/4}=e^{-|z|^2/4}e^{-|v_i|^2/4}$, the area element is at least $1$, and $|v_i|\to0$ on compact sets. So by Fatou's lemma, applied to an exhaustion,
$\|\eta(s)\|^2\le\liminf D_i^{-2}\int d_{W_i}^2e^{-|x|^2/4}$. By \eqref{eq:linhyp}, the right-hand side is at most $C^2$, uniformly in $s$, which is the uniform Gaussian bound required in Lemma~\ref{lem:linear}; and the displayed inequality is (L2).
\end{proof}

\subsection{The three-annulus property}

\begin{proposition}[Three annuli along the flow; after
{\cite[Proposition~6.2]{LSS}} and {\cite[Lemma~36]{LiSz}}]
\label{prop:threeannuliflow}
Fix $\nu\in(\nu_1,\nu_2)$, so that $0<\nu_1<\nu<\nu_2<g=\frac12$.
There are $B\ge15$ and $\epsilon_0$ such
that the following holds.  Suppose
\[
  3\le\tau<T_1(\epsilon_0)-2B,\qquad W\in\cW_{M_\tau},\quad
  d(W,W_0)<\epsilon_0,\qquad \tE_W(M_{\tau+B})>e^{-\tau}.
\]
If $\tE_W(M_{\tau+B})\ge e^{\nu B}\tE_W(M_\tau)$, then
$\tE_W(M_{\tau+2B})\ge e^{\nu B}\tE_W(M_{\tau+B})$.
\end{proposition}

\begin{proof}
Define $C_{14}=(2C_L)^{1/2}$ and $\gamma_{\rm lin}=1/(2C_{35}C_{14})$,
and take $B\ge\max\{15,4+\log(2C_{35})\}$ to be sufficiently large such that
\begin{equation}\label{eq:Bchoice}
  e^{-2\nu B}+e^{-2(\nu_2-\nu)B+20\nu_2}\le\gamma_{\rm lin}^2 .
\end{equation}
Assume the statement fails for the given $B$ and $\epsilon_0=1/i$. Then
there exist flows $M^i$, times $\tau_i$, and pairs $W_i\to W_0$ for which
$d_i:=\tE_{W_i}(M^i_{\tau_i+B})>e^{-\tau_i}$,
\[
  \tE_{W_i}(M^i_{\tau_i})\le e^{-\nu B}d_i,\qquad
  \tE_{W_i}(M^i_{\tau_i+2B})<e^{\nu B}d_i .
\]
For all $\tau\le\tau_i+2B$, the slice $M^i_\tau$ is an $i^{-2}$-graph over
$W_0$ on $A_{i,1/i}$. In view of \eqref{eq:psi0}, \eqref{eq:C0},
and \eqref{eq:tail}, $E_{W_i}(M^i_\tau)\to0$ uniformly, thus
$d_i\to0$ and $\tau_i\to\infty$.

\emph{Step 1: A rough bound.}
We set
$\mathfrak E_i=\sup_{s\in[-3,2B]}E_{W_i}(M^i_{\tau_i+s})$ and claim that
$C_4:=\max\{1,\sup_i\mathfrak E_i/d_i\}<\infty$. Suppose not and consider a subsequence of $i$ with $\mathfrak E_i/d_i\to\infty$. Linearize with
$D_i=\mathfrak E_i$ on $[-3,2B]$. Then we have $\eta$ defined on $(-1,2B]$
with $\|\eta(s)\|=0$ for $s\in(-1,0]$ by (L2).
Thus, according to Lemma~\ref{lem:linear}(1),
$\eta\equiv0$ on its domain. Take $s_i^*\in[-3,2B]$ such that
$E_{W_i}(M^i_{\tau_i+s_i^*})\ge\frac12\mathfrak E_i$.
By the three inequalities in display,
$s_i^*\in(0,2B-3)$ for sufficiently large $i$.
Let $\tau_0=\tau_i+\max\{s_i^*-1,0\}$ so that
$\tau_i+s_i^*\in[\tau_0,\tau_0+1]$. Applying Corollary~\ref{cor:improve}
with $d=2\mathfrak E_i$ and $\gamma=1/(8C_{35})\in(0,1]$:
the rough hypotheses hold on $[\tau_0-3,\tau_0+1]\subset[\tau_i-3,\tau_i+2B]$,
and $\bar d=d$ because $e^{-\tau_0}<d_i$. Since $\eta\equiv0$, (L1) and (L3) give
\eqref{eq:pointwisehyp} on
$K_\gamma$ for $s\in[\tau_0-\frac12,\tau_0+1]$ and sufficiently large $i$. Therefore
\[
  \tfrac12\mathfrak E_i\le E_{W_i}(M^i_{\tau_i+s_i^*})
  \le C_{35}\max\{2\gamma\mathfrak E_i,d_i\}
  =\max\{\tfrac14\mathfrak E_i,C_{35}d_i\},
\]
which is absurd for sufficiently large $i$.

\emph{Step 2: linear limit.} Linearize. Assume that $D_i=d_i$ on $[-3,2B]$. Then from (L2) it follows that $\|\eta(0)\|\le e^{-\nu B}$ and $\|\eta(2B)\|\le e^{\nu B}$. Now for any $0\le s\le2B$ from Lemma~\ref{lem:linear}(1) it follows that
\[
  \|\eta(s)\|^2\le\|\eta(0)\|^2+e^{-2\nu_2(2B-s)}\|\eta(2B)\|^2 ,
\]
because both the static and decaying parts do not increase and the increasing part grows exactly with the same rate as the spectral gap $g=\frac12>\nu_2$ (we use only the inequality $\nu_2\le g$). So we obtain from \eqref{eq:Bchoice} that $\|\eta(s)\|\le\gamma_{\rm lin}$ for $s\in[B-10,B+10]$.

\emph{Step 3: improvement.} By Lemma~\ref{lem:linear}(4) and properties (L1) and (L3), for every compact set $K\subset\CC^n\setminus\{0\}$ and all sufficiently large $i$, the estimates \eqref{eq:pointwisehyp} hold on $K\cap M^i_{\tau_i+s}$ for all $s\in[B-9,B+10]$ with $\gamma\bar d$ replaced by $C_{14}\gamma_{\rm lin}d_i$. Take $m=0,1,2,3$ and use Corollary~\ref{cor:improve} with $\tau_0=\tau_i+B-4+m$, rough amplitude $d=2C_4d_i$ (valid according to Step 1), and $\gamma=C_{14}\gamma_{\rm lin}/(2C_4)=1/(4C_{35}C_4)\in(0,1]$, see Remark~\ref{rem:homogeneity}.
Since $e^{-\tau_0}\le e^{4-B}d_i$,
\[
  d_i=\tE_{W_i}(M^i_{\tau_i+B})
  \le C_{35}\max\{C_{14}\gamma_{\rm lin},e^{4-B}\}\,d_i\le\tfrac12d_i ,
\]
we obtain a contradiction, since $d_i>0$.
\end{proof}

\begin{corollary}[Growth dichotomy; after {\cite[Corollary~37]{LiSz}}]
\label{cor:growth}
Let $\epsilon_1<\epsilon_0$.  There is
$\epsilon_2\in(0,\epsilon_1]$ such that if $M_0$ is an
$\epsilon_2^2$-graph over $W_0$ on $A_{\epsilon_2^{-1},\epsilon_2}$ and
$T_1(\epsilon_1)\le T_\Theta(\epsilon_2)$, then for all
$W\in\cW_{M_\tau}$ with $d(W,W_0)<\epsilon_2$ and
$\tau\in[3,T_1(\epsilon_1)-2B)$,
\[
 \tE_W(M_{\tau+B})\le\max\{e^{\nu B}\tE_W(M_\tau),e^{-\tau}\},
\]
and therefore
$\tE_W(M_{\tau+kB})\le e^{k\nu B}\max\{\tE_W(M_\tau),e^{-\tau}\}$ as
long as $\tau+kB<T_1(\epsilon_1)-B$.
\end{corollary}

\begin{proof}
Assume that the first inequality is violated for $\epsilon_2=1/i$, so that we have flows $M^i$, plane pairs $W_i\to W_0$ and times $\tau_i$ such that $a^i_1>\max\{e^{\nu B}a^i_0,e^{-\tau_i}\}$ where $a^i_k=\tE_{W_i}(M^i_{\tau_i+kB})$. From Proposition~\ref{prop:threeannuliflow} by induction (for $\tau_i+(k-1)B$) we know that $a^i_{k+1}\ge e^{\nu B}a^i_k$ for $\tau_i+(k+1)B<T_1^i(\epsilon_1)$ (note that we also have $a^i_k>e^{-\tau_i-(k-1)B}$ since $\nu>0$).

If $T_1^i(\epsilon_1)=\infty$ for infinitely many $i$, then $a^i_k\to\infty$ as $k\to\infty$, which contradicts the uniform bound $E_W\le C$. So we may assume that $T_1^i(\epsilon_1)<\infty$ and fix the largest $k\ge2$, such that $\tau_i+kB<T_1^i(\epsilon_1)$, say $k_i\ge2$, so $a^i_{k_i}\ge e^{\nu B}a^i_{k_i-1}$. Using Lemma~\ref{lem:extension}(b) we know that $T_1^i(\epsilon_1)\to\infty$ and since $M^i_0\to W_0$ we have $\Theta(M^i_0)\le2+o(1)$. Then, since $T_1^i(\epsilon_1)\le T_\Theta^i(1/i)$ and \eqref{eq:huisken} we know $|\Theta(M^i_\tau)-2|\to0$ uniformly for $\tau\in[0,T_1^i(\epsilon_1)]$.

Take $\tau_i^*=T_1^i(\epsilon_1)$, $H=10B+2$ and $h_i=R_ie^{-(\tau_i^*-H)/2}\to0$, let $K^i_t=h_i^{-1}(L_{S_i+h_i^2t}-y_i)$ for $t\in[-1,0)$ such that $M^i_{\tau_i^*+s}=(-t)^{-1/2}K^i_t$ with $-t=e^{-(H+s)}$. Then, as in the proof of Lemma~\ref{lem:extension}(a), a subsequence of the flows $K^i$ converges to a static limit $T$ by Proposition~\ref{prop:compactness} or Remark~\ref{rem:dichotomy}(A), with convergence of the weights and of the Gaussian densities. For $s\in(-H,0]$ we get $\Theta(M^i_{\tau_i^*+s})=\Theta(K^i_t,0,\sqrt{-t})$. Thus the pinching gives $\Theta(T,0,r)=2$ for $r\in[e^{-H/2},1)$, hence by (T2) $T$ is a cone with vertex $0$.
For fixed $s\in(-H,0)$ we see that the slices $M^i_{\tau_i^*+s}$ are uniform $C^{k_0}$ bounded $\epsilon_1^2$-graphs over $W_0$ on $A_{\epsilon_1^{-1},\epsilon_1}$ and converge with respect to the weight to the weight of the cone $T$. Hence by the proof of Lemma~\ref{lem:cone}(b) we see that $|T|\llcorner A_{2,1}$ is a multiplicity one $c_0$-graph over $W_0$ and by (T4) we have $|T|=|P_1'|+|P_2'|$ with $W'=P_1'\cup P_2'$ a pair of planes through $0$. Since the limit is smooth and has multiplicity one outside $0$, by Proposition~\ref{prop:compactness}(4), with $O=\CC^n\setminus\{0\}$, or smooth convergence in the second case, we obtain that $M^i_{\tau_i^*+s}\to W'$ smoothly on compact subsets of $\CC^n\setminus\{0\}$ uniformly for $s\in[-10B-1,1]$. These are times of a compact interval contained in $(-1,0)$.

We have $W'\ne W_0$: otherwise, for all $s\in[-1,1]$ and large $i$, $M^i_{\tau_i^*+s}$ would be an $\epsilon_1^2$-graph over $W_0$ on $A_{\epsilon_1^{-1},\epsilon_1}$, giving $T_1^i(\epsilon_1)\ge \tau_i^*+1$, which is absurd. Hence $W'\ne W_0$ and $m'=\sup_{B_2\cap W'}d_{W_0}>0$. We argue as in Lemma~\ref{lem:extension}(b) and using $d_{W_i}\le |x|$ on a ball of radius smaller than $m'$ and \eqref{eq:psi0}, \eqref{eq:C0}, \eqref{eq:tail} we have that $E_{W_i}(M^i_{\tau_i^*+s})$ for $s\in[-10B,0]$ converges uniformly to some $E_\infty\ge m'$ independent of $s$. With our assumption $\tau_i+(k_i+1)B\ge \tau_i^*$ and $B\ge15$ we have that the interval $[\tau_i^*-10B,\tau_i^*]$ contains $[\tau_i+kB-3,\tau_i+kB]$ at $k=k_i-1$ and $k=k_i$. So $a^i_{k_i}\to E_\infty$ and $a^i_{k_i-1}\to E_\infty$, and hence $a^i_{k_i}/a^i_{k_i-1}\to 1$, contradicting the lower bound $e^{\nu B}>1$.

\emph{Iterated bound.} We proceed by induction on $k$. If $a_k\le e^{-\tau-(k-1)B}$, the claim holds since $\nu>0$; otherwise, apply the first inequality at $\tau+(k-1)B$.
\end{proof}

\subsection{The decay step}

\begin{lemma}[Two-point comparison]\label{lem:twopoint}
Let $J_*=[s_1,s_1+1]$ with $s_1\ge0$, let $f$ be the primitive
\eqref{eq:fbox}, and let $X_k(s)$, $k=1,2$, $s\in J_*$, be the points
of the two sheets over fixed base points $z_k\in P_k'$, with
$|X_k(s)|<3$.  Then the difference $D(s)=f(X_1(s),s)-f(X_2(s),s)$, one
half of the difference of the Reeb heights of the two points in the
rescaled Legendrian lift, is a well-defined real number and
\[
  D'=D-2\bigl(\theta(X_1)-\theta(X_2)\bigr)
     +\ip{JX_1}{\dot X_1}-\ip{JX_2}{\dot X_2}.
\]
If $\theta(X_1)-\theta(X_2)\ge c_*d$ and
$|\ip{JX_k}{\dot X_k}|\le\frac12c_*d$ on $J_*$, then
\[
  |D(s_1)|+e^{-1}|D(s_1+1)|\ge c_*(1-e^{-1})\,d .
\]
\end{lemma}

\begin{proof}
These points belong to the same chart $U_0$ of the lift by Lemma~\ref{lem:fibrebox} so there is no issue about choice of branches or components when defining $D$. Using \cite[Lemma~4.2(a)]{TP} the lift of the curve satisfies $\alpha(\partial_t\widehat F)=-2\theta$ like \eqref{eq:reebspeed} and $\alpha$ annihilates the tangent spaces. Therefore, at a fixed parameter point the height evolves according to $\partial_t\mathsf z=2\lambda(H)-4\theta$. Combined with $\Delta\mathsf z=2\lambda(H)$ this produces the evolution equations in \cite[Lemma~3.1(d)]{PI},
\[
  (\partial_t-\Delta)\mathsf z=-4\theta,\qquad
  (\partial_t-\Delta)(\mathsf z+4t\theta)=0 .
\]
On a curve of parameter points whose image is $x(t)$ the height evolves with the speed $2\ip{Jx}{\dot x}-4\theta$, producing \eqref{eq:trajectory}. Performing the left translations and contact dilation from Lemma~\ref{lem:fibrebox}\textup{(d)} transforms this to \eqref{eq:rescaledtrajectory},
\[
  \frac{d}{ds}f(X_k(s),s)=f-2\theta(X_k)+\ip{JX_k}{\dot X_k},
\]
with the extra term $f$ on the right-hand side coming from the weight of the dilation, $r^{-2}=R^{-2}e^s$. Taking $k=1,2$ and subtracting produces
\[
  D'-D=-2\bigl(\theta(X_1)-\theta(X_2)\bigr)
     +\ip{JX_1}{\dot X_1}-\ip{JX_2}{\dot X_2},
\]
which is what needed to be proven. Therefore, under our bounds, $D'-D\le-2c_*d+c_*d=-c_*d$ on $J_*$, hence $(e^{-(s-s_1)}D)'\le-c_*d\,e^{-(s-s_1)}$. Integrating over $J_*$ yields $e^{-1}D(s_1+1)-D(s_1)\le-c_*(1-e^{-1})d$.
\end{proof}

\begin{remark}[Reeb chords and graph points]\label{rem:chord}
If the two paths have the same projection $X_1(s)=X_2(s)$
throughout the time interval and have distinct heights, their lifts
are the two endpoints of a Reeb chord of the lift,
the velocity terms cancel in Lemma~\ref{lem:twopoint}, and
in the unrescaled variables the identity becomes the formula
\[
  A_\beta'(t)=-2\bigl(\theta(p_1,t)-\theta(p_2,t)\bigr),\qquad
  A_\beta(t)=\beta(p_1,t)-\beta(p_2,t),
\]
for the \emph{signed} difference of the primitives at the
two parameter points $p_1=p_1(t)$ and $p_2=p_2(t)$,
\cite[Corollary~4.11 and (4.18)]{TP}; compare
\cite[Corollary~4.8]{PI}.
The signed difference depends on the labelling: swapping
$p_1$ and $p_2$ reverses the sign of both sides.
The two parameter points are taken here in $\mathcal U_{\rm box}$
and $\beta$ is the real-valued function of
Lemma~\ref{lem:fibrebox}\textup{(c)},
so $2\beta(p_1,t)$ and $2\beta(p_2,t)$ are the real heights $\mathsf
Z$ of the two lifts in the terminal Reeb fibre box.
In case $A_\beta\neq0$, the positive number $|A_\beta|$, which is independent of the numbering, is the action of the \emph{local} Reeb chord in this real height box. In particular, it is the integral of $\alpha$ along the arc of the Reeb fibre on which $\mathsf Z$ climbs from the height of the lower lift to the height of the upper lift. It is the action described in \cite[Corollary~4.11]{TP}. Since the Reeb fibres of $\mathsf N$ are circles and $\mathsf z$ is only defined up to an integer multiple of $c_{\rm fib}$, the same pair of endpoints is also joined by additional times-wrapped Reeb chords having actions equal to $|A_\beta|+\frac m2c_{\rm fib}$ and $\frac m2c_{\rm fib}-|A_\beta|$ for $m\ge1$. Such Reeb chords are not the ones we care about. The derivative of $|A_\beta|$ is either $A_\beta'$ or $-A_\beta'$ depending on whether $A_\beta>0$ or $A_\beta<0$, respectively. In case the heights are the same, namely, $A_\beta=0$, the two lifts correspond to one point of $\mathsf N$, and there is no non-trivial local chord at all. The Reeb trajectories connecting this point to itself are closed Reeb orbits winding the fibre $m\ge1$ times, and having action $\frac m2c_{\rm fib}$. The signed primitive-difference formula arises in the context of the regularity theory constructed in \cite{TP} for transverse planes at distinct angles. There, smoothness of the two sheets up to the final time is obtained in the beginning by proving that the lifts of the two sheets lie in two separate height layers at negative rescaled times \cite[Theorem~3.14]{TP}. The chord equation follows by applying Part~(e) of the latter theorem, which is stated in primitive form in \cite[Corollary~4.11]{TP}. In our context, however, the two planes have lifts of the same height layer (Lemma~\ref{lem:fibrebox}\textup{(a)}), hence the absence of Reeb chord a priori. So we look at the heights of the points lying on the graphs with different base points. These give rise to two velocities, namely $\ip{JX_k}{\dot X_k}$, which can be treated by the linear estimate in Step~6 of the proof of Proposition~\ref{prop:decay}.
\end{remark}

\begin{proposition}[Decay step; after {\cite[Proposition~7.3]{LSS}} and
{\cite[Proposition~38]{LiSz}}]\label{prop:decay}
There are $\epsilon_0$, $N$, $C_*\ge1$, $L_*$ with the following property.
Let $\epsilon_1<\epsilon_0$, let $\epsilon_2$ be given by
Corollary~\ref{cor:growth}, and assume $M_0$ is an $\epsilon_2^2$-graph
over $W_0$ on $A_{\epsilon_2^{-1},\epsilon_2}$ and
$T_1(\epsilon_1)\le T_\Theta(\epsilon_2)$.  Put
$\Lambda_*=2e^{N\nu B}$ and
$\fD_W(\tau)=\max\{\tE_W(M_\tau),\Lambda_*e^{-\tau}\}$.  If
$W\in\cW_{M_\tau}$,
\[
  3\le\tau<T_1(\epsilon_1)-L_*\qquad\text{and}\qquad
  d(W,W_0)+C_*\fD_W(\tau)<\epsilon_2,
\]
then there is $W'\in\cW_{M_\tau}$ with
\[
  d(W,W')\le C_*\fD_W(\tau),\qquad
  \fD_{W'}(\tau+NB)\le\tfrac12\fD_W(\tau).
\]
\end{proposition}

\begin{proof}
\emph{The case $\tE_W(M_\tau)\le e^{-\tau}$.} Put $W'=W$. If $L_*\ge (N+1)B$, Corollary~\ref{cor:growth} implies that
$\tE_W(M_{\tau+NB})\le e^{N\nu B}e^{-\tau} =\frac12\Lambda_*e^{-\tau}$
with
$\Lambda_*e^{-\tau-NB}\le\frac12\Lambda_*e^{-\tau}$.
It follows that $\fD_W(\tau+NB)\le\frac12\fD_W(\tau)$.

\emph{The case $\tE_W(M_\tau)>e^{-\tau}$.} It suffices to find $W'$ such that
$d(W,W')\le C_*\tE_W(M_\tau)$ and
$\tE_{W'}(M_{\tau+NB})\le\frac12\tE_W(M_\tau)$. The universal constants $C_*$ and
$N$ are chosen in Steps~3 and~6. Suppose that for these constants no pair $(L_*,\epsilon_0)$ has the required property. Taking $L_*=i$ and $\epsilon_0=1/i$, we obtain flows $M^i$, times $\tau_i$, and pairs $W_i$ fulfilling the hypotheses with $\epsilon_1^i\to0$ and such that
$d_i:=\tE_{W_i}(M^i_{\tau_i}) >e^{-\tau_i}$, $\tau_i<T_1^i(\epsilon_1^i)-i$,
and
\begin{equation}\label{eq:fail}
  \tE_{W'}(M^i_{\tau_i+NB})>\tfrac12d_i\qquad\text{for all }
  W'\in\cW_{M^i}\text{ with }d(W_i,W')\le C_*d_i .
\end{equation}
Thus, $W_i\to W_0$, $d_i\le\epsilon_2^i/C_*\to0$, and $\tau_i\to\infty$.

\emph{Step 1: Growth bound.} Set $\mathfrak E_i=\sup_{s\in[0,B]}\tE_{W_i}(M^i_{\tau_i+s})$. Applying Corollary~\ref{cor:growth} at time $\tau_i+s-B$ \begin{equation}\label{eq:recursion}
  \tE_{W_i}(M^i_{\tau_i+s})\le\max\{e^{\nu B}
  \tE_{W_i}(M^i_{\tau_i+s-B}),e^{-\tau_i}\}\qquad(B\le s\le i-2B).
\end{equation}
In particular, $E_{W_i}\le e^{\nu B}\mathfrak E_i$ on $[\tau_i-3,\tau_i+2B]$. Proceeding as in Step~1 of the proof of Proposition~\ref{prop:threeannuliflow}, setting now $d=2e^{\nu B}\mathfrak E_i$ and $\gamma=e^{-\nu B}/(8C_{35})\in(0,1]$, we get a contradiction to the assumption $\mathfrak E_i/d_i\to\infty$. Thus, $\mathfrak E_i\le C_\flat d_i$, where $C_\flat\ge1$ does not depend on $i$. Using \eqref{eq:recursion} \begin{equation}\label{eq:growthbound}
  \tE_{W_i}(M^i_{\tau_i+s})\le C_\flat e^{\nu(s+B)}d_i\qquad
  (0\le s\le i-2B).
\end{equation}

\emph{Step 2: linear limit.} We linearize using $D_i=d_i$ on $[-3,S]$ for all $S$, obtaining a solution $\eta$ on $(-1,\infty)$ in the class of Lemma~\ref{lem:linear} such that $\|\eta(s)\|\le C_\flat e^{\nu(s+B)}$ and $\|\eta(0)\|\le1$. Since $\nu<\nu_2<g$, and every positive rate equals the spectral gap $g=\frac12$, by Lemma~\ref{lem:linear}(1) we see that $\eta_{>0}=0$ and \[
  \eta=\eta_0+\eta_{<0},\qquad\|\eta_0\|\le1,\qquad
  \|\eta_{<0}(s)\|\le e^{-gs}\le e^{-\nu_2s}\quad(s\ge0).
\]

\emph{Step 3: corrected pair.} Lemma~\ref{lem:linear}(2) gives us that
$\eta_0=d(q_j+c_j|x|^2)$ on $P_j$. Moreover, $\|\eta_0\|\le1$
implies $\sup_{|x|=1}|q_j|+|c_j|\le C$, since all norms on the finite-dimensional space
of such forms are equivalent. If both ends lie on the same component,
use $\bar c=\frac12(c_1+c_2)$ on both sheets; otherwise, use $\bar c=c_j$ on $P_j$,
with $\bar c$ interpreted sheetwise.
We set
\[
  \eta_{00}=d(q_j+\bar c|x|^2),\qquad
  \eta_{01}=\eta_0-\eta_{00}=(c_j-\bar c)\,d|x|^2 ,
\]
and in particular $\eta_{01}=0$ for two components.
The graph of $tJ\nabla u$ over a Lagrangian plane, with $u$ a quadratic form, is a Lagrangian plane
through $0$, whose angle differs by $\mathfrak F(tD^2u)$ from that of the base by \eqref{eq:angleeq}. For
$t=d_i>0$,
the function $c\mapsto\mathfrak F(t(D^2q_j+2cI))$ is strictly increasing, its
derivative is
$2t\operatorname{tr}\bigl(I+t^2(D^2q_j+2cI)^2\bigr)^{-1}>0$. Also,
$\mathfrak F(t(D^2q_j+2cI))=2ntc+O(t^3)$
since $q_j$ is harmonic and $\operatorname{tr}(2cI)=2nc$.
Thus we can find
$c^i_j=\bar c+O(d_i^2)$
for which
$\mathfrak F(d_i(D^2q_j+2c^i_jI))=2nd_i\bar c$.
We denote the pair of graphs of
$d_iJ\nabla(q_j+c^i_j|x|^2)$
above planes of $W_i$ by $W_i'$.
We have $W_i'\in\cW_{M^i}$, with angles $\theta_{W_i}+2nd_i\bar c$,
and
\[
  d(W_i,W_i')\le\tfrac12C_*d_i
\]
for a universal constant $C_*\ge1$, which fixes $C_*$.
By hypothesis $d(W_i',W_0)<\epsilon_2^i$.
Expressing $M^i$ as graphs over $W_i'$ with $1$-forms $\eta_i'$,
a change of base plane shows that (L1)--(L3) hold for $\eta_i'$
with limit
\[
  \eta'=\eta-\eta_{00}=\eta_{01}+\eta_{<0},\qquad
  d_i^{-1}(\theta-\theta_{W_i'})\to-d^*\eta' ,
\]
where $-d^*\eta_{00}=2n\bar c$ is used.
Furthermore, $\|\eta'(s)\|\le C_b$ for $s\ge0$ with a universal constant $C_b$.
And by \eqref{eq:EUV} and \eqref{eq:growthbound},
\begin{equation}\label{eq:roughprime}
  \tE_{W_i'}(M^i_{\tau_i+s})\le(C_\flat e^{\nu(s+B)}+C)d_i .
\end{equation}

\emph{Step 4: bound independent of $N$.} Applying Lemma~\ref{lem:linear}(4), (L1) and (L3), for any compact subset $K\subset\CC^n\setminus\{0\}$ and sufficiently large $i$, the estimates in \eqref{eq:pointwisehyp} are satisfied by $W_i'$ on the set $K\cap M^i_{\tau_i+s}$ for all $s\in[NB-14,NB+10]$, with $\gamma\bar d$ replaced by $C_{14}C_bd_i$. We apply Corollary~\ref{cor:improve} to times $\tau_0\in[\tau_i+NB-13,\tau_i+NB+9]$ with the single rough amplitude
$D_i=C_Nd_i$, where $C_N=2(C_\flat e^{\nu(N+2)B}+C)+C_{14}C_b$. Using \eqref{eq:roughprime} and \eqref{eq:dWv}, we note that this amplitude dominates $\tE_{W_i'}$ and the heights on $A_{2,\rho_0/2}$ over the time interval. The pointwise amplitude satisfies $C_{14}C_bd_i\le D_i$ (see Remark~\ref{rem:homogeneity}). Thus, the ratio $\gamma=C_{14}C_b/C_N\in(0,1]$ does not depend on $i$ and the compact subset $K_\gamma$ does not change when $i\to\infty$. In view of $e^{-\tau_0}<d_i$,
\begin{equation}\label{eq:natural}
  E_{W_i'}(M^i_{\tau_i+s})\le C_\natural d_i\qquad
  \text{for }s\in[NB-13,NB+10],
\end{equation}
where $C_\natural=C_{35}\max\{C_{14}C_b,1\}$ does not depend on $N$.

\emph{Step 5: the case $\|\eta_{01}\|<\kappa_c$,} where $\kappa_c=1/(8C_{35}C_{14})$. For $N$ large enough that $e^{-\nu_2(NB-10)}\le\kappa_c$, we have $\|\eta'(s)\|\le2\kappa_c$ for all $s\ge NB-10$. Similarly to Step 4, we apply Corollary~\ref{cor:improve} with rough amplitude $2C_\natural d_i$ from \eqref{eq:natural} and pointwise amplitude $2C_{14}\kappa_cd_i$, at $\tau_0=\tau_i+NB-4+m$ with $m=0,\dots,3$. We obtain
\[
  \tE_{W_i'}(M^i_{\tau_i+NB})\le C_{35}\max\{2C_{14}\kappa_c,
  e^{4-NB}\}\,d_i\le\tfrac14d_i ,
\]
on the condition that $NB\ge4+\log(4C_{35})$. This contradicts \eqref{eq:fail}.

\emph{Step 6: the case $\|\eta_{01}\|\ge\kappa_c$.}  Then the two ends
lie on one component and $c_1-\bar c=-(c_2-\bar c)=:c_\sharp$ with
$|c_\sharp|\ge c\kappa_c$, where $c=(16n)^{-1/2}(4\pi)^{-n/4}$: for the
weight $e^{-|x|^2/4}$ one computes
$\|\eta_{01}\|^2=16n(4\pi)^{n/2}c_\sharp^2$.  Exchanging the planes we may assume
$c_\sharp>0$.  By Lemma~\ref{lem:linear}(2), $-d^*\eta_{01}$ equals
$2nc_\sharp$ on $P_1$ and $-2nc_\sharp$ on $P_2$.  Let
$c_*=2nc\kappa_c$, let $\rho\in(0,\frac14)$ be fixed below, let $z_k$ be
points of the planes of $W_i'$ with $|z_k|=\rho$, and let $X_k(s)$ be
the points of $M^i_{\tau_i+s}$ over $z_k$, for
$s\in J_*=[NB,NB+1]$.  By Lemma~\ref{lem:linear}(4), at $|z|=\rho$ and
$s\ge NB$,
$|d^*\eta_{<0}|+|\partial_s\eta_{<0}|\le C_\rho e^{-\nu_2(NB-1)}$.
Since $\eta_{01}$ is static, (L1) and (L3) give, for large $i$,
\[
 \theta(X_1)-\theta(X_2)\ge\bigl(4nc_\sharp-2C_\rho e^{-\nu_2(NB-1)}
   -o(1)\bigr)d_i,\qquad
 |\dot X_k|\le\bigl(C_\rho e^{-\nu_2(NB-1)}+o(1)\bigr)d_i ,
\]
because $\dot X_k$ is the time derivative of the graph function at the
fixed base point $z_k$.  Since $4nc_\sharp\ge2c_*$ and $|JX_k|\le2\rho$,
for $N\ge N(\rho)$ the hypotheses of Lemma~\ref{lem:twopoint} hold with $d=d_i$ for
large $i$; hence
\begin{equation}\label{eq:lowerD}
  |D(NB)|+e^{-1}|D(NB+1)|\ge c_*(1-e^{-1})\,d_i ,
\end{equation}
where $f$ is our primitive \eqref{eq:fbox} defined on $M^i_{\tau_i+s}\cap B_3$ for any $s\ge0$ by our choice of
$\sigma_*$. This is the Legendrian mechanism of the proof. The coefficient of the Reeb vector field in the velocity for the lift is $-2\theta$
due to \eqref{eq:reebspeed}, so the pure Reeb component of the velocity
is $-4\theta\,\partial_{\mathsf z}$.
Thus the static
mode, in which the angles of the two sheets differ, makes
the difference in Reeb heights grow at a rate proportional to
$d_i$; see Remark~\ref{rem:chord} and \cite[Corollary~4.11]{TP}. However, the two sheets are
joined through the core, across which the height oscillates only by
$O(d_i^2+\rho\,d_i)$, as follows. Let $s\in\{NB,NB+1\}$.
Proposition~\ref{prop:nonconc} and \eqref{eq:natural} imply $|\theta-\theta_{W_i'}|\le Cd_i$ on $B_2\cap M^i_{\tau_i+s}$. The height
above $W_i'$ on $A_{2,\rho_0/2}$ is bounded by $C_\natural d_i$.  So
Proposition~\ref{prop:slice} and Corollary~\ref{cor:osc} work for this
slice, taking $W=W_i'$ and $d=C_\diamond d_i$, for $C_\diamond$
independent of $N$, with $a=2\delta_{\rm s}^{-1}C_\diamond d_i\le\frac1{16}$
for large $i$.  The corollary condition that this slice is in the
rescaled flow of data in $\mathcal A(\sigma_*)$ is satisfied, and there
is no extra condition on the translation by the centre $x_0$ used in the
proof of the corollary, since Lemma~\ref{lem:paths} applies to arbitrary immersions satisfying \textup{(H1)--(H3)}.
The two ends lie on one component. By Corollary~\ref{cor:primitive}, it is immaterial whether components of the preimage of $B_2$ or of $B(0,e^{(\tau_i+s)/2})$ are meant, since both correspond bijectively to the components of one closed core, the preimage of $\overline B_{3/2}$.  Let $\Sigma'$ denote the component of
preimage of $B_2$ containing the two ends.  There is a graph over a ray
joining $X_k$ to the corresponding end inside $B_2$ on each sheet.  So
$\Sigma'$ contains $X_1$ and $X_2$ and $|X_k-x_0|<2\rho$.  Thus
\[
  |D(s)|\le C_{\rm osc}\bigl(a^2+2\rho\,C_\diamond d_i\bigr)
  =C_{\rm osc}\bigl(4\delta_{\rm s}^{-2}C_\diamond^2d_i^2
     +2\rho\,C_\diamond d_i\bigr).
\]
Choose $\rho$ such that $4C_{\rm osc}C_\diamond\rho\le\frac14c_*(1-e^{-1})$
and then choose $N$ for this step and for Step~5.  Since $d_i\to0$, the
last display contradicts \eqref{eq:lowerD} for large $i$.

In both cases, a contradiction arises; so a pair $(L_*,\epsilon_0)$ exists, and we may take $L_*\ge(N+2)B+20$.
\end{proof}

\subsection{Graphical persistence}

\begin{theorem}[Graphical persistence; after
{\cite[Proposition~31]{LiSz}}]\label{thm:persistence}
Assume \textup{(S1)--(S4)} and \textup{(N)}.  For every
$\epsilon>0$ there is $\delta>0$, depending only on $\epsilon$ and the
flow $L_t$, such that for every admissible $(y,S,R)$ with
\[
  |y|\le\sigma_*,\qquad R\le\sigma_*,\qquad -S\le\sigma_*^2 :
\]
if $N_0$ is a $\delta^2$-graph over $W_0$ on $A_{\delta^{-1},\delta}$,
then $T_1(\epsilon)\ge T_\Theta(\delta)$.
\end{theorem}

\begin{proof}
Suppose that $\epsilon_0$, $B$, $N$, $C_*$, and $L_*$ are as stated in Proposition~\ref{prop:decay}.
Fix $\epsilon_1<\min\{\epsilon,\epsilon_0\}$.
Choose $B'>0$ such that $10B'>L_*+NB$, and set $\epsilon_{33},\tau_{33}$ as in Lemma~\ref{lem:33} for $B'$ and $\epsilon_1$.
Let $\epsilon_2$ be as in Corollary~\ref{cor:growth},
and take $\varepsilon_\sharp=\min\{\epsilon_2,\epsilon_{33}\}$.
Let $\tau_0\ge\max\{3,\tau_{33}\}$ be such that
$3C_*\Lambda_*e^{-\tau_0}<\varepsilon_\sharp$, and define $D_0=\varepsilon_\sharp/(3C_*+3)$.
Finally, take $\delta\le\epsilon_2$ such that Lemma~\ref{lem:extension}(b)
holds for $\epsilon_1$, $\tau_\flat=\tau_0+L_*+1$, and $D_0$.

Let $N_0$ be a $\delta^2$-graph,
and assume that $T_1(\epsilon)<T_\Theta(\delta)$. By monotonicity in $\epsilon$,
\[
  T_1(\epsilon_1)\le T_1(\epsilon)<T_\Theta(\delta)\le
  T_\Theta(\epsilon_2),
\]
and $N_0$ is an $\epsilon_2^2$-graph on $A_{\epsilon_2^{-1},\epsilon_2}$. The hypotheses of Proposition~\ref{prop:decay} are thus satisfied, and we have $T_1(\epsilon_1)<\infty$. Since $\delta$ was chosen as above,
we have $T_1(\epsilon_1)>\tau_0+L_*$ and $\tE_{W_0}(N_{\tau_0})<D_0$. Consequently,
\[
  \fD_0:=\fD_{W_0}(\tau_0)<\frac{\varepsilon_\sharp}{3C_*}.
\]
Let $\tau_k=\tau_0+kNB$ and $W^{(0)}=W_0$. We claim that, for each $k$ such that $\tau_k<T_1(\epsilon_1)-L_*$, there exists $W^{(k)}\in\cW_{N_\tau}$ with
\[
  \fD_{W^{(k)}}(\tau_k)\le2^{-k}\fD_0,\qquad
  d(W^{(k)},W_0)\le2C_*(1-2^{-k})\fD_0 .
\]
This claim obviously holds for $k=0$. Assuming that the claim is true for some $k$ and $\tau_{k+1}<T_1(\epsilon_1)-L_*$, we then have
$d(W^{(k)},W_0)+C_*\fD_{W^{(k)}}(\tau_k)\le2C_*\fD_0<\epsilon_2$.
Proposition~\ref{prop:decay} gives $W^{(k+1)}$ such that
$d(W^{(k)},W^{(k+1)})\le C_*2^{-k}\fD_0$ and
$\fD_{W^{(k+1)}}(\tau_{k+1})\le2^{-k-1}\fD_0$.

Let $k_*$ be the largest $k$ with $\tau_k<T_1(\epsilon_1)-L_*$.  Then
$T_1(\epsilon_1)\le\tau_{k_*}+NB+L_*<\tau_{k_*}+10B'$.  On the other
hand $\tau_{33}\le\tau_{k_*}<T_1(\epsilon_1)$,
$E_{W^{(k_*)}}(N_{\tau_{k_*}})\le\fD_0<\epsilon_{33}$ and
$d(W^{(k_*)},W_0)\le2C_*\fD_0<\epsilon_{33}$, so Lemma~\ref{lem:33}
gives $T_1(\epsilon_1)>\tau_{k_*}+10B'$.  This contradiction proves
$T_1(\epsilon)\ge T_\Theta(\delta)$.

All constants were obtained by arguments ranging over the whole class
$\mathcal A(\sigma_*)$, so $\delta$ does not depend on the data.
\end{proof}
\section{Fixed and moving centres}\label{sec:centres}

We assume throughout \textup{(S1)--(S4)} and \textup{(N)}, where $M_\tau =e^{\frac{\tau}{2}}L_{-e^{-\tau}}$ is the rescaled flow centred at $(0,0)$, the choice of centre and scaling being as in the proof of \cite[Theorem~67]{LiSz}.

\begin{proposition}[Fixed centre; after {\cite[Theorem~67]{LiSz}}]
\label{prop:fixed}
For every $\epsilon>0$ there is $\tau_\epsilon$ such that $M_\tau$ is an
$\epsilon^2$-graph over $W_0$ on $A_{\epsilon^{-1},\epsilon}$ for all
$\tau\ge\tau_\epsilon$.  In particular, under \textup{(N)}, $W_0$ is the
unique tangent flow at $(0,0)$.
\end{proposition}

\begin{proof}
Take $\delta\le\epsilon$ as in Theorem~\ref{thm:persistence}, and write $\sigma_i$ for the scales appearing in \textup{(S4)}.

\emph{The initial slice.} For any sufficiently large $i$, we claim that $\sigma_i^{-1}L_{-\sigma_i^2}$ is a $\delta^2$-graph over $W_0$ on $A_{\delta^{-1},\delta}$. Apply Proposition~\ref{prop:compactness} with $A=1$ to the triples $(0,-2\sigma_i^2,\sigma_i)$, which satisfy $t_i+(A+1)r_i^2=0$; the flows are $\cL^i_t=\sigma_i^{-1}L_{\sigma_i^2(t-1)}$, $t\in[-1,1)$, and every subsequence has a further subsequence converging to a cycle $T$. By \textup{(S4)}, the weight measures of the slices converge to $\cH^n\llcorner W_0$, thus $\|T\|=\cH^n\llcorner W_0$ and $|T|=|P_1|+|P_2|$; here, an integral varifold is uniquely specified by its weight measure. In $\CC^n\setminus\{0\}$, the limit is smooth and embedded with multiplicity one, and $t=0$ is an interior time. Then Proposition~\ref{prop:compactness}(4) implies that the slices $\cL^i_0=\sigma_i^{-1}L_{-\sigma_i^2}$ converge smoothly to $W_0$ on compact subsets of $\CC^n\setminus\{0\}$. The claim follows.

\emph{The density.} By \eqref{eq:huisken} the function $\tau\mapsto\Theta(M_\tau)=\Theta(L_t,0,\sqrt{-t})$, where $t=-e^{-\tau}$, is non-increasing. Therefore, \textup{(S4)}, \eqref{eq:C0} and \eqref{eq:tail} imply $\Theta(M_{-2\log\sigma_i})=\Theta(\sigma_i^{-1}L_{-\sigma_i^2})\to\Theta(W_0)=2$. Hence $\Theta(M_\tau)\ge 2$ for all $\tau$.

\emph{Persistence.} Choose $i$ so large that the assertion holds and $\sigma_i\le \sigma_*$. Then $(0,0,\sigma_i)$ is admissible and belongs to ${\mathcal A}(\sigma_*)$. Also its rescaled version is $N_\tau=M_{\tau-2\log\sigma_i}$ and $N_0$ is a $\delta^2$-graph. Therefore, since $\Theta(N_\tau)\ge 2$ for all $\tau$, we have $T_\Theta(\delta)=\infty$, and Theorem~\ref{thm:persistence} then gives $T_1(\epsilon)=\infty$, so the statement holds with $\tau_\epsilon=-2\log\sigma_i$.

\emph{Tangent flows.} Let $\lambda_j\to 0$ and $t<0$. Then $\lambda_j^{-1}L_{\lambda_j^2t} =\sqrt{-t}\, M_\tau$ with $\tau=-\log(\lambda_j^2|t|)\to\infty$, and the first part together with \eqref{eq:C0} implies convergence of these slices to $\cH^n\llcorner W_0$ as Radon measures.
\end{proof}

\subsection*{Auxiliary facts}
We will state three facts. In the first two $L$ is a slice of the
parabolic rescaling of the flow. Hence for $L$ we have
\eqref{eq:C0}.

\smallskip\noindent\emph{Density of graphs}. For all $\varsigma>0$
and $r_*\in(0,1]$ we can find $\epsilon_G>0$ such that whenever $L$
is $\epsilon_G^2$-graph of $W_0$ on $A_{\epsilon_G^{-1},\epsilon_G}$
we have
\begin{equation}\label{eq:Gdens}
  |\Theta(L,x,r)-\Theta(W_0,x,r)|\le\varsigma\qquad
  \text{for }|x|\le2,\ r\in[r_*,2].
\end{equation}
Indeed, if this were false then we could find slices $L_j$ which are
$\epsilon_j^2$-graphs with $\epsilon_j\to0$, together with $(x_j,r_j)\to(x,r)$
contradicting \eqref{eq:Gdens}. Then $\|L_j\|$ converges on compact subsets
of $\CC^n\setminus\{0\}$ to $\cH^n\llcorner W_0$, and $\|L_j\|(B_\varrho)\le C_0\varrho^n$, so $\|L_j\|$ converges as Radon measures. By \eqref{eq:tail}, the Gaussian integrals outside large balls are uniformly small, and hence
$\Theta(L_j,x_j,r_j)\to\Theta(W_0,x,r)$, a contradiction.

\smallskip\noindent\emph{Translations of graphs.}
Let $c\in(0,1)$ and $\eta>0$ such that $2^{k_0}\eta^2\le \frac12c^2$ and $\eta\le \frac{c}{8}$. Let us assume now that $L$ is an $\eta^2$-graph over $W_0$ on $A_{\eta^{-1},2\eta}$ and $|y|\le \frac{c^3}{16}$. Then
\begin{equation}\label{eq:translate}
  L-y\ \text{ is a $c^2$-graph over $W_0$ on }A_{c^{-1},c}.
\end{equation}
In fact, the full preimage of $A_{c^{-1},c}$ under $L-y$ lies inside
the preimage of $A_{\eta^{-1},2\eta}$ under $L$. If the latter is the graph of $v$ over $P_j$, then the translation of the graph is the graph over
$P_j$ of
$\tilde v(z')=v(z'+\pi_{P_j}y)-\pi_{P_j^\perp}y$. Indeed, on the
relevant domain we have $|z'|\ge \frac{c}{2}$ and, for $z=z'+\pi_{P_j}y$, 
$\frac12|z'|\le |z|\le 2|z'|$, and
\[
  \sum_{k\le k_0}|z'|^{k-1}|\nabla^k\tilde v(z')|
  \le2^{k_0}\sum_{k\le k_0}|z|^{k-1}|\nabla^kv(z)|+\frac{|y|}{|z'|}
  <2^{k_0}\eta^2+\tfrac18c^2<c^2 .
\]
The requirements on the projected domain follow from \eqref{eq:pythagoras}.

\smallskip\noindent\emph{The local form of White's theorem.}  The
theorem \textup{(T3)} is local \cite{Wh}.  With the monotonicity formula
localized by a cut-off, compare \cite{Ec}, it takes the following form,
which we call \textup{(T3$'$)}.  There are $\varepsilon_W'\in(0,1)$ and
$C_W'$, depending only on $n$, with the following property.  Let $R>0$ and
$0<\varrho\le R\min\{\frac18,(2n)^{-1/2}\}$, and let $(\Gamma_s)$,
$s\in[s_0-5\varrho^2,s_0]$, be
a smooth mean curvature flow of immersed $n$-manifolds in $\RR^{2n}$ which
is proper in $B_{2R}(x_0)$.  For a space-time point $(x,s)$ put
\[
  \phi_{x,s}(z,s')=\Bigl(1-\frac{|z-x|^2+2n(s'-s)}{R^2}\Bigr)_+^3 .
\]
If $\int_{\Gamma_{s-\varrho^2}}\phi_{x,s}\,\rho_{x,s}(\cdot,s-\varrho^2)
\,d\cH^n\le1+\varepsilon_W'$ for all $x\in B_{2\varrho}(x_0)$ and
$s\in[s_0-4\varrho^2,s_0]$, then $|A|\le C_W'\varrho^{-1}$ on
$\Gamma_s\cap B_\varrho(x_0)$ for $s\in[s_0-\varrho^2,s_0]$.  We see for the mean curvature flow of an $n$-manifold that $(\partial_{s'}-\Delta)|z-x|^2=-2n$. Hence $u=|z-x|^2+2n(s'-s)$ solves the heat equation and so \begin{equation}\label{eq:cutoff}
  (\partial_{s'}-\Delta)\phi_{x,s}
  =-\frac{6}{R^4}\Bigl(1-\frac{u}{R^2}\Bigr)_+|\nabla u|^2\le0 .
\end{equation}
Here the exponent $3$ of the cut-off and the coefficient $6=3\times 2$, which comes from differentiating the cubic cut-off twice, are independent of the dimension, whereas the heat correction $2n(s'-s)$ depends on $n$.

To derive \textup{(T3$'$)} from \cite[Theorem~3.1]{Wh}, given $(x,s)$ as in the
hypothesis, we have $\operatorname{supp}\phi_{x,s}(\cdot,s')$~$\subset$ closed ball
$\{|z-x|^2\le R^2+2n\varrho^2\}$ for $s'\in[s-\varrho^2,s]$. This set is compact in
$B_{2R}(x_0)$ since $|x-x_0|<2\varrho\le\frac14R$ and $2n\varrho^2\le R^2$ so
for $n\ge3$ we have $2\varrho+\sqrt{R^2+2n\varrho^2}\le(\frac14+\sqrt2)R<2R$. The flow
is proper there. Using \eqref{eq:cutoff} and \eqref{eq:huisken} localized as in
\cite{Ec}, we have that
$s'\mapsto\int_{\Gamma_{s'}}\phi_{x,s}\,\rho_{x,s}(\cdot,s')$ is a non-increasing
function. So
\[
  \int_{\Gamma_{s-r^2}}\phi_{x,s}\,\rho_{x,s}(\cdot,s-r^2)\,d\cH^n
  \le1+\varepsilon_W'\qquad(0<r\le\varrho).
\]
The left side in the limit for $r\to0$ is the number of sheets of
$\Gamma_s$ through $x$ (as $\phi_{x,s}(x,s)=1$). We know the flow is embedded in
$B_{2\varrho}(x_0)$ for $s\in[s_0-4\varrho^2,s_0]$ since $1+\varepsilon_W'<2$. Now for
$a\in(0,\frac12]$ fixed and $x_1\in B_\varrho(x_0)$, $s_1\in[s_0-\varrho^2,s_0]$, we
look at the restriction of the flow to
$U_1=B_{2a\varrho}(x_1)\times(s_1-4a^2\varrho^2,s_1]$. For
$(x,s)\in U_1$, we have $x\in B_{2\varrho}(x_0)$,
$s\in[s_0-4\varrho^2,s_0]$ and $\phi_{x,s}(z,s')\ge(1-16a^2\varrho^2/R^2)^3\ge(1-\frac14a^2)^3$
for $z\in B_{2a\varrho}(x_1)$ and $s'\le s$.  Thus, at $(x,s)$, the Gaussian density ratios for the restricted flow at each scale $r\le 2a\varrho$ are bounded above by $(1-\frac14a^2)^{-3}(1+\varepsilon_W')$. We begin by fixing $a$, then taking $\varepsilon_W'$ suitably small so that this bound lies below the threshold of \cite[Theorem~3.1]{Wh}. The backwards parabolic distance of the top-time centre $(x_1,s_1)$ from the parabolic boundary of $U_1$ is $2a\varrho$. Consequently, by White's local regularity theorem at the terminal time in \cite[Theorem~3.1, Remark~3.3, and Corollary~3.4]{Wh}, we have the estimate $|A|\le C/(a\varrho)$ at $(x_1,s_1)$, i.e., \textup{(T3$'$)} with $C_W'=C/a$.

\subsection*{Normalization}
Assume $\bar\epsilon\in(0,\frac12]$ is a constant depending only on $n$,
$W_0$ and $\bar\epsilon^2\le\min\{\bar c_{\rm cone},\frac14c_W\}$
and $(1+\bar\epsilon^4)^{n/2}\le1+\frac13\varepsilon_W'$.  From now on,
fix $\epsilon\in(0,\bar\epsilon]$ and use Theorem~\ref{thm:persistence}
to define $\delta=\delta(\epsilon/2)\le\epsilon/2$ for $\epsilon/2$.
Fix $\kappa\in(0,\delta)$.  Let $c_\delta=\delta^3/16$ and pick
$\eta_\delta>0$ such that $2^{k_0}\eta_\delta^2\le\frac12\delta^2$ and
$\eta_\delta\le\delta/8$.  Proposition~\ref{prop:fixed} guarantees that
$M_\tau$ is an $\eta_\delta^2$-graph on $A_{\eta_\delta^{-1},\eta_\delta}$
as a graph over $W_0$ for all $\tau\ge-\log(\frac32R_0^2)$ with some
$R_0\in(0,\sigma_*]$.  We replace $L_t$ by the parabolic dilation
$R_0^{-1}L_{R_0^2t}$.  This does not affect assumptions
\textup{(S1)--(S4)} and hypothesis \textup{(N)}.  It also does not affect
the bounds \eqref{eq:C0}.  Change the Legendrian lift to the contact
dilation by $R_0^{-1}$, so that $R_0^{-2}a_0\ZZ$ is the period group, the
real primitive of Lemma~\ref{lem:fibrebox} changes to $R_0^{-2}\beta$,
the constants in the fibre box change to $R_0^{-1}b_{\rm box}\ge5$,
$R_0^{-2}\delta_{\rm box}\ge\frac52$ (since $R_0\le\sigma_*$) and $M_\tau$
becomes $M_{\tau-2\log R_0}$.  The triple $(y,S,R)$ is admissible for the
new flow if and only if $(R_0y,R_0^2S,R_0R)$ is admissible for the old
flow for which $-R_0^2S\le\frac12R_0^2$ and $R_0R\le R_0$.  Note that this
triple is in $\mathcal A(\sigma_*)$ and the two flows $N_\tau$ after
rescaling are the same.
After the dilation:
\begin{itemize}
\item[(D1)] if $-\frac12\le S\le0$ and $|y|\le c_\delta$, then $L_{S-1}-y$
is a $\delta^2$-graph over $W_0$ on $A_{\delta^{-1},\delta}$;
\item[(D2)] on $\{(p,t):|F_t(p)|\le2,\ -4\le t<0\}$, $|\theta-\theta_0|\le\psi_0$
and we have Lemma~\ref{lem:fibrebox}\textup{(d)} with $\sigma=1$, so that we
have the primitive \eqref{eq:fbox} for any admissible triple;
\item[(D3)] we can use Theorem~\ref{thm:persistence} for any admissible
triple with the same $\delta$.
\end{itemize}
Note that \textup{(D2)} and \textup{(D3)} are consequences of the choice of
$\sigma_*$ in Section~\ref{sec:decay} and correspondence of triples. Also,
\textup{(D1)} is true because $L_{S-1}=(1-S)^{1/2}M_{\tau'}$ where
$e^{-\tau'}=1-S\le\frac32$. This is an $\eta_\delta^2$-graph over $W_0$ on an
annulus that includes $A_{\eta_\delta^{-1},2\eta_\delta}$, and
\eqref{eq:translate} applies with $c=\delta$. And by Proposition~\ref{prop:fixed}
there is a non-increasing function $\omega_\tau\to0$ so that
\begin{equation}\label{eq:omega}
  M_{\tau'}\ \text{ is an $\omega_\tau^2$-graph over $W_0$ on }
  A_{\omega_\tau^{-1},\omega_\tau}\quad\text{for all }\tau'\ge\tau .
\end{equation}

\begin{definition}[Conicality radius along the flow]\label{def:rtau}
For $\tau\ge0$ and $x\in B_1$ let
\[
 r(\tau,x)=\inf\bigl\{\varrho\in(0,1]:\Theta(M_\tau,x,r)\ge2-\kappa
    \text{ for all }r\in(\varrho,1)\bigr\},
\]
let $x_\tau$ minimize $r(\tau,\cdot)$ on $\overline B_{1/2}$, and
$r_\tau=r(\tau,x_\tau)$.
\end{definition}

The defining set contains $\varrho =1$ and is upwards closed in $(0,1]$. Therefore,
\begin{equation}\label{eq:above}
  \Theta(M_\tau,x,r)\ge2-\kappa\qquad\text{for all }r\in(r(\tau,x),1).
\end{equation}
A minimizer exists by part~(a) of the following lemma.

\begin{lemma}[Selection]\label{lem:selection}
For large $\tau$: \textup{(a)} $r(\tau,\cdot)$ is lower semicontinuous
and its minimum over $B_1$ is attained in $B_{1/2}$;
\textup{(b)} $r_\tau\le r(\tau,0)\to0$; \textup{(c)} $x_\tau\to0$;
\textup{(d)} if $r_\tau>0$ then $\Theta(M_\tau,x_\tau,r_\tau)=2-\kappa$.
\end{lemma}

\begin{proof}
\emph{Lower semicontinuity.}  Let $x_j\to x$ in $B_1$ and
$\varrho'=\liminf r(\tau,x_j)$.  For $r\in(\varrho',1)$ we have
$r>r(\tau,x_j)$ for infinitely many $j$, so
$\Theta(M_\tau,x_j,r)\ge2-\kappa$ by \eqref{eq:above}, and
$\Theta(M_\tau,x,r)\ge2-\kappa$ by continuity.  Hence
$r(\tau,x)\le\varrho'$.  In particular $r(\tau,\cdot)$ attains its
minimum on $\overline B_{1/2}$.

\emph{A lower bound.}  By \eqref{eq:transverse},
$\Theta(W_0,e,r)=\sum_je^{-|\pi_{P_j^\perp}e|^2/4r^2}\le1+
e^{-c_W^2/4r^2}$ for $|e|=1$.  Fix $c_1\in(0,1)$ with
$e^{-c_W^2/4c_1^2}\le\frac14$, let $\epsilon_G$ be the constant of
\eqref{eq:Gdens} for $\varsigma=\frac14$ and $r_*=c_1$, and put
$\vartheta_\tau=\omega_\tau/\epsilon_G$.  Let $\tau$ be so large that
$\omega_\tau\le\epsilon_G$ and $\vartheta_\tau<\frac12$, and let
$\vartheta_\tau\le|x|<1$.  By \eqref{eq:omega}, $|x|^{-1}M_\tau$ is an
$\epsilon_G^2$-graph over $W_0$ on $A_{\epsilon_G^{-1},\epsilon_G}$, so
\[
  \Theta(M_\tau,x,c_1|x|)=\Theta\bigl(|x|^{-1}M_\tau,x/|x|,c_1\bigr)
  \le\tfrac32<2-\kappa ,
\]
and by \eqref{eq:above}
\begin{equation}\label{eq:lower}
  r(\tau,x)\ge c_1|x|\qquad\text{for }\vartheta_\tau\le|x|<1 .
\end{equation}

\emph{Proof of \textup{(b)}.} Fix $r_*\in(0,1]$. Since $\Theta(W_0,0,r)=2$, using \eqref{eq:Gdens} and \eqref{eq:omega} we have $\Theta(M_\tau,0,r)\ge 2-\kappa$ for $r\in [r_*,1]$ when $\tau$ is sufficiently large. Hence $r(\tau,0)\le r_*$ for sufficiently large $\tau$, and by minimality $r_\tau\le r(\tau,0)$.

\emph{Proof of \textup{(a)} and \textup{(c)}.} From \eqref{eq:lower}, for sufficiently large $\tau$ and $\frac12\le |x|<1$, $r(\tau,x)\ge \frac12 c_1>r(\tau,0)$. Thus the infimum over $B_1$ actually occurs on $\overline B_{1/2}$ and is attained in $B_{1/2}$. In particular, from \eqref{eq:lower}, $|x_\tau|\le \max\{\vartheta_\tau, r(\tau,0)/c_1\}\to 0$.

\emph{Proof of \textup{(d)}.} Assume that $0<r_\tau<1$. Then by \eqref{eq:above} and continuity, $\Theta(M_\tau, x_\tau,r_\tau)\ge 2-\kappa$. If this were a strict inequality, then due to continuity $\Theta(M_\tau, x_\tau,r)\ge 2-\kappa$ for all $r\in(r_\tau-\varsigma,1)$ for some $\varsigma>0$, a contradiction.
\end{proof}

\subsection*{Persistence at interior centres}
Take $\tau_*\ge\log2$ with $\frac12e^{-\tau_*/2}\le c_\delta$. We
shall use Theorem~\ref{thm:persistence} only through the following consequence.
\begin{itemize}
\item[(Q)] If $\tau\ge\tau_*$, $x\in\overline B_{1/2}$ and
  $\varrho\in(0,\frac{\sqrt3}{2}]$ and $\Theta(M_\tau,x,\varrho)\ge
  2-\kappa$, then $\varrho^{-1}(M_\tau-x)$ is an $(\epsilon/2)^2$-graph
  over $W_0$ on $A_{2\epsilon^{-1},\epsilon/2}$.
\end{itemize}
In order to establish \textup{(Q)} put $t=-e^{-\tau}$, $y=\sqrt{-t}\,x$
and $S=t(1-\varrho^2)$.  We then have $-\frac12\le t\le S<0$ and
$|y|^2\le\frac14|t|\le-S$, hence $(y,S,1)$ is admissible. Also
$|y|\le\frac12e^{-\tau/2}\le c_\delta$. The corresponding rescaled
flow is $N_s=e^{s/2}(L_{S-e^{-s}}-y)$. \textup{(D1)} asserts that
$N_0=L_{S-1}-y$ is a $\delta^2$-graph over $W_0$ on
$A_{\delta^{-1},\delta}$. Set $s_{\rm obs}\geq0$ to be given by
$e^{-s_{\rm obs}}=S-t=\varrho^2|t|$. We then have
\[
  N_{s_{\rm obs}}=(\varrho\sqrt{-t})^{-1}(L_t-y)=\varrho^{-1}(M_\tau-x),
  \qquad
  \Theta(N_{s_{\rm obs}})=\Theta(M_\tau,x,\varrho)\ge2-\kappa>2-\delta .
\]
Continuity of $s\mapsto\Theta(N_s)$ yields $T_\Theta(\delta)>s_{\rm
obs}$ and \textup{(D3)} and Theorem~\ref{thm:persistence} give
$T_1(\epsilon/2)\ge T_\Theta(\delta)>s_{\rm obs}$.  This is
\textup{(Q)}.  Observe that $\tau_*$ depends neither on $x$ nor on
$\varrho$.

\begin{proposition}[Regular alternative; cf.\
{\cite[Corollary~4.3]{Ne11}}]\label{prop:regular}
We have $r_\tau>0$ for all sufficiently large $\tau$.  Besides its
earlier use in Lemma~\ref{lem:fibrebox}, through
\cite[Corollary~4.9]{TP}, this is the only place where assumption
\textup{(S3)} is used.
\end{proposition}

\begin{proof}
Assume $r_{\tau_i}=0$ for some $\tau_i\to\infty$, let $t_i=-e^{-\tau_i}$, and let $x_i=x_{\tau_i}$. The constants $b$, $C_b$, $\Lambda$, and $\eta$ below depend only on $n$, $W_0$, and $C_0$, and are picked in the stated order; $i$ is picked last. Using \cite[Corollary~4.3]{Ne11} we use White's theorem for each of the two sheets through the double point.

\emph{Step 1: the slice $M_{\tau_i}$.} In view of \eqref{eq:above} we have $\Theta(M_{\tau_i},x_i,\varrho)\ge2-\kappa$ for all $\varrho\in(0,1)$. By \textup{(Q)}, for every $\varrho\in(0,\frac{\sqrt3}2]$, the full preimage of $x_i+A_{\varrho/\epsilon,\varrho\epsilon}$ is a two-sheeted graph over $x_i+W_0$ with gradient at most $\epsilon^2$. These annuli cover $B(x_i,\varrho_1)\setminus\{x_i\}$, where $\varrho_1=\frac{\sqrt3}2\epsilon^{-1}>\frac32$. In view of \eqref{eq:omega} for large enough $i$, the full preimage of $A_{2\Lambda,\omega_{\tau_i}}$ is a two-sheeted graph over $W_0$ with gradient at most $\omega_{\tau_i}^2\le\epsilon^2$. Together with $x_i\to0$ this gives that the union of the two regions covers $B_{2\Lambda}\setminus\{x_i\}$. On every sheet of either description, the tangent planes are graphs, over the corresponding base plane $P_j$, of linear maps of norm at most $\epsilon^2$. If an $n$-plane $S$ has this property then $\|\pi_S-\pi_{P_j}\|\le\epsilon^2$. On the other hand, $\|\pi_{P_1}-\pi_{P_2}\|\ge c_W$ by \eqref{eq:transverse}. Since $2\epsilon^2<c_W$ this can be true only for one of the planes $P_j$. Hence the tangent plane defines a locally constant label $j\in\{1,2\}$ on the full preimage of $B_{2\Lambda}\setminus\{x_i\}$. A point of label $j$ belongs to the sheet over $P_j$ in all descriptions containing it.

We claim that $\pi_{P_j}$ is injective on the set of points with label $j$. Let $p,q$ be two such points which have the same projection $z$, and write $X_p,X_q$ for their images in $M_{\tau_i}$. Set $d=|z-\pi_{P_j}x_i|$, so that $|X_p-x_i|\ge d$ and $|X_q-x_i|\ge d$. If $d> \frac12$, then for sufficiently large $i$ both images lie in $A_{2\Lambda,\omega_{\tau_i}}$ since $x_i\to 0$ and $\omega_{\tau_i} \to 0$; so $p$ and $q$ lie on the sheet over $P_j$ of the second description and $p=q$.
Now assume $d\le \frac12$. If $X_p = z +w$ belonged to the second description, with $w$ the value of its graph function, then
$|X_p - x_i|\le d+|w|+|x_i| \le \frac12 +2\Lambda \omega^2_{\tau_i}+ |x_i| < \frac32 <\varrho_1$
for large $i$. Hence in all cases $X_p \in B(x_i,\varrho_1)$, so $p$ lies on a sheet over $x_i+P_j$ of the first description, and \eqref{eq:pythagoras} gives
$d\le |X_p -x_i| \le (1+\epsilon^4)^{1/2} d$,
in particular $d>0$. The same holds for $q$, and therefore both points lie in the full preimage of $x_i + A_{d/\epsilon,d \epsilon}$ on its sheet over $x_i+P_j$. Hence $p=q$.
Thus, the full preimage $V$ of $B_{2\Lambda}\setminus\{x_i\}$ is a
disjoint union $V^1\sqcup V^2$ of open subsets in $\Sigma$, where $V^j$ is embedded as the graph, over a domain of $P_j$, of a map with gradient $\le \epsilon^2$.
The preimage of $x_i$ is finite, since $M_{\tau_i}$ is an immersion of a closed manifold, and a sufficiently small punctured neighbourhood of each of its points is connected, hence contained in $V^1$ or in $V^2$. If it is contained in $V^j$, then by continuity the tangent plane at that point is the graph over $P_j$ of a linear map of norm $\le \epsilon^2$.
So $\pi_{P_j}$ maps a neighbourhood of the point diffeomorphically onto a neighbourhood of $\pi_{P_j}x_i$.
But since $\pi_{P_j}$ is injective on $V^j$, there is at most one such point for each $j$.
Thus the closure of $V^j$ in the full preimage of $B_{2\Lambda}$ is still embedded as the graph, over a domain of $P_j$, of a map with gradient $\le \epsilon^2$.

\emph{Step 2: A collar.} Set $\varrho_\Lambda=\Lambda\sqrt{-t_i}$, and
\[
  G_s=\varrho_\Lambda^{-1}L_{t_i+\varrho_\Lambda^2s}
     =(\Lambda^{-2}-s)^{1/2}M_{\tau(s)},\qquad
  e^{-\tau(s)}=|t_i|(1-\Lambda^2s),\qquad s\in[-b,\Lambda^{-2}),
\]
where $b\in(0,1)$, $\Lambda\ge16$, and $\Lambda^{-2}\le b$. This is a mean curvature flow with $G_0=\Lambda^{-1}M_{\tau_i}$ such that $s\uparrow\Lambda^{-2}$ is equivalent to $t\uparrow0$. For $i$ large enough, $\tau(-b)$ will be so big that, by \eqref{eq:omega}, $G_{-b}$ is an $\eta^2$-graph over $W_0$ on $A_{\sqrt b/\eta,\sqrt{2b}\,\eta}\supset A_{8,1/16}$; here $\eta\le\sqrt b/8$.

For $x\in A_{4,1/8}$ and $\varsigma\in[\sqrt{b/2},\sqrt{2b}]$,
\begin{equation}\label{eq:collar}
  \Theta(G_{-b},x,\varsigma)\le(1+\eta^4)^{n/2}+C\varpi\bigl(c\,b^{-1/2}
  \bigr)
\end{equation}
for some constant $c>0$ depending on $W_0$. Indeed, suppose that a point $z+v(z)$ of $G_{-b}$ belongs to $B(x,c_W/32)$, where $z\in P_j$. Then $|v(z)|\le8\eta^2\le c_W/32$, so $\operatorname{dist}(x,P_j)\le c_W/16\le\frac12c_W|x|$. Using \eqref{eq:transverse}, one obtains that this holds for one value of $j$ only. Therefore, the part of $G_{-b}$ in $B(x,c_W/32)$ lies on one graph over $P_j$ with gradient at most $\eta^2$. Its area element is at most $(1+\eta^4)^{n/2}$, and $|z+v(z)-x|\ge|z-\pi_{P_j}x|$; so the part inside $B(x,c_W/32)$ contributes at most $(1+\eta^4)^{n/2}$. The remaining part is estimated by \eqref{eq:tail}, applied after a dilation by $\sqrt2/\varsigma$.

Choose now $b$ small enough to make the last term of \eqref{eq:collar} not exceeding $\frac12\varepsilon_W$ and $2\varrho\le\frac18$, where $\varrho=(b/10)^{1/2}$. Choose then $\eta$ small enough so that the conditions of the proof of \eqref{eq:collar}, $8\eta^2\le c_W/32$, and $(1+\eta^4)^{n/2}\le1+\frac12\varepsilon_W$ would be satisfied. Let $x_0\in A_{3,1/4}$ and $s_0\in[0,\Lambda^{-2})$. For $x\in B_{2\varrho}(x_0)$ and $s\in[s_0-4\varrho^2,s_0]$ we have by \eqref{eq:huisken}
\[
  \Theta(G_{s-\varrho^2},x,\varrho)\le\Theta\bigl(G_{-b},x,
  \sqrt{s+b}\bigr)\le1+\varepsilon_W ,
\]
since $s+b\in[\frac12b,2b]$. Since \textup{(T3)} holds, there exists $C_b$ such that
\begin{equation}\label{eq:speed}
  |H|\le C_b\qquad\text{on the full preimage of }A_{3,1/4}
  \text{ under }G_s,\quad s\in[0,\Lambda^{-2}).
\end{equation}

\emph{Step 3: transport of the sheets.}
Choose
$\Lambda\ge\max\{16,\sqrt{2n}\}$ satisfying $\Lambda^{-2}\le b$,
$C_b\Lambda^{-2}\le\frac1{100}$ and
\begin{equation}\label{eq:Lambdachoice}
  \frac3\Lambda+\sqrt{\frac1{16}+\frac{2n}{\Lambda^2}}<\frac12,\qquad
  (1+32n\Lambda^{-2})^3\le1+\tfrac13\varepsilon_W' .
\end{equation}
This is true for large $\Lambda$ because the left-hand side of the first inequality
converges to $\frac14$.  The choice $\Lambda\ge\sqrt{2n}$ and
\eqref{eq:Lambdachoice} will be used in Step~4.
Choose $p\in\Sigma$, $s_1\in[0,\Lambda^{-2})$ with
$0.35\le|G_{s_1}(p)|\le2.4$.
Then
\begin{equation}\label{eq:trapped}
  |G_s(p)-G_{s_1}(p)|\le\tfrac1{100}\qquad
  \text{for all }s\in[0,\Lambda^{-2}).
\end{equation}
Indeed, on the maximal interval containing $s_1$ such that
$|G_s(p)-G_{s_1}(p)|<\frac1{50}$ the point remains in $A_{3,1/4}$
so moves by at most $C_b\Lambda^{-2}$ according to \eqref{eq:speed}.
So the interval is an open-closed interval in $[0,\Lambda^{-2})$.

According to Step~1
$G_0^{-1}(B_1)=D^1\sqcup D^2$ where $D^j$ is the closure of
$V^j\cap G_0^{-1}(B_1)$ in $G_0^{-1}(B_1)$.
$D^j$ are disjoint open-closed in $G_0^{-1}(B_1)$.
And according to Step~1 $G_0(D^j)$ is graph over a domain of $P_j$
with gradient $\le\epsilon^2$.
We claim that for $s\in[0,\Lambda^{-2})$
\begin{equation}\label{eq:sheets}
  G_s^{-1}(\overline B_{0.9})\subset D^1\sqcup D^2 .
\end{equation}
If $|G_0(p)|\ge1$ and $|G_s(p)|\le0.9$
then there exists $s_1\in[0,s]$ with $|G_{s_1}(p)|=0.95$.
And then by \eqref{eq:trapped} $|G_0(p)|\le0.96$.
Contradiction.
The same argument shows that a point $p$ in the closure of $D^j$ but not
in $D^j$, for which $|G_0(p)|=1$, has a neighbourhood in
$\Sigma$ on which $|G_s(q)|>0.9$ for every point $q$ in the neighbourhood and all $s\in[0,\Lambda^{-2})$.
Then $\Gamma^j_s=G_s|_{D^j\cap G_s^{-1}(B_{0.9})}$ is a smooth mean
curvature flow of immersed $n$-manifolds,
proper in $B_{0.9}$.

\emph{Step 4: Gaussian ratios of one sheet.} Suppose
$R=\frac14$ and $\varrho'=1/(4\Lambda)\le R\min\{\frac18,(2n)^{-1/2}\}$
according to \textup{(T3$'$)},
since $\Lambda\ge\max\{16,\sqrt{2n}\}$. Suppose
$|x|\le3/\Lambda$, $s\in[\frac14\Lambda^{-2},\Lambda^{-2})$. Denote the
cut-off from \textup{(T3$'$)} as $\phi_{x,s}$. The support of
$\phi_{x,s}$ for $s'\in[0,s]$ is in $\{|z-x|^2<\frac1{16}+2n\Lambda^{-2}\}$,
which is a subset of $B_{1/2}$ by $|x|\le3/\Lambda$ and the first
inequality in \eqref{eq:Lambdachoice}. By the end of Step~3, the function
$f_j$ on $\Sigma\times[0,s]$ defined by $\phi_{x,s}(G_{s'}(p),s')$ for
$p\in D^j$ and zero elsewhere is of class $C^2$. Moreover, $f_j$ has
$(\partial_{s'}-\Delta)f_j\le0$ on the flow $G$ according to
\eqref{eq:cutoff}. The closed flow formula \eqref{eq:huisken} with this
weight implies non-increasingness for $s'\mapsto\int_{G_{s'}}f_j\,\rho_{x,s}$.
Thus
\[
  \int_{\Gamma^j_{s-\varrho'^2}}\phi_{x,s}\,\rho_{x,s}
  \le\int_{\Gamma^j_0}\phi_{x,s}(\cdot,0)\,\rho_{x,s}(\cdot,0)
  \le(1+32n\Lambda^{-2})^3(1+\epsilon^4)^{n/2}\le1+\varepsilon_W' .
\]
We used here $\phi_{x,s}(\cdot,0)\le(1+2ns/R^2)^3=(1+32ns)^3$ for
$s<\Lambda^{-2}$, the graph property of $G_0(D^j)$ (cf.
the proof of \eqref{eq:collar}), $\bar\epsilon$ and $\Lambda$
choices.

\emph{Step 5: conclusion.} Fix $i$ so large that
Steps~1 and~2 apply. Let $|x_0|\le2/\Lambda$ and
$s_0\in[\frac12\Lambda^{-2},\Lambda^{-2})$. Thus
$[s_0-5\varrho'^2,s_0]\subset(0,\Lambda^{-2})$,
$B_{2R}(x_0)\subset B_{0.9}$, and Step~4 covers all
$x\in B_{2\varrho'}(x_0)$ and $s\in[s_0-4\varrho'^2,s_0]$. \textup{(T3$'$)} implies $|A|\le4C_W'\Lambda$ on
$\Gamma^j_{s_0}\cap B_{\varrho'}(x_0)$ for $j=1,2$. \eqref{eq:sheets}
shows that the two sheets contain the full preimage of
$B_{2/\Lambda}$. In the initial variables
\[
  |A|\le\frac{4C_W'}{\sqrt{-t_i}}\qquad\text{on }
  \bigl\{(p,t):|F_t(p)|<2\sqrt{-t_i},\ \tfrac12t_i\le t<0\bigr\}.
\]
The set includes $\{|F_t(p)|<\varrho,\ -\varrho^2<t<0\}$ for
$\varrho=(|t_i|/2)^{1/2}$ which is contrary to \textup{(S3)}.
\end{proof}

\begin{remark}[Sheetwise regularity and the Legendrian lift]
\label{rem:sheetwise}
The proof of Proposition~\ref{prop:regular} uses White's theorem separately in the case of the two sheets that are transported. This is a Lagrangian counterpart of the local regularity theorem for Legendrian mean curvature flow \cite[Theorem~5.6]{PIIA}. By \cite[Lemma~4.2]{TP}, the lift of a sheet has the same area measure and the same norm of the second fundamental form as the sheet, so the curvature estimates for the sheet and its lift coincide. We give the proof for the sheet in $\CC^n$ using White's theorem directly, because the separation, transport, and local cut-off Gaussian estimates obtained in Steps~1--4 apply there too.
The terminal form of the Legendrian regularity theory, \cite[Theorem~6.2]{PIIA}, enters at an earlier stage of our proof: through \cite[Corollary~4.9]{TP} it provides the empty neighbourhoods on the Reeb fibre in Lemma~\ref{lem:fibrebox}, and hence the primitive from Sections~\ref{sec:slice} and \ref{sec:decay}. Namely, at $q_0$, the terminal contact density equals $2$, \cite[Corollary~4.9(1)]{TP}. Furthermore, under condition \textup{(N)}, Proposition~\ref{prop:fixed} implies that the projected tangent flow is $W_0$ regardless of the chosen vanishing sequence of scales, and Proposition~\ref{prop:pinching} guarantees the real angle $\theta_0$ for both planes; hence for each such scale sequence, after passing to a subsequence, the hypotheses of \cite[Corollary~4.9(2)]{TP} on the prescribed base-flow limit and its angles are satisfied. For the weak contact tangent flows corresponding to these subsequences, the equality of the real angles places both planes at the common height $4|s|\theta_0$, where $s<0$; so, as long as \textup{(N)} is in force, the lift does not separate the sheets.  This
is the difference from the two-sheet regularity theorem
\cite[Theorem~4.10]{TP}, which concerns planes with distinct real
angles $\bar\theta_1\ne\bar\theta_2$: in case~(i) of that theorem the
two sheets share one terminal fibre point, and their lifted tangent
planes lie at the distinct heights $4|s|\bar\theta_j$ at every negative
rescaled time, and in case~(ii) the two sheets pass through distinct
points of the fibre; see \cite[Remark~4.14(1)]{TP} for the pairs with
equal angles.  The two results are complementary: for equal angles a transverse crossing of two smooth sheets can occur as in Remark~\ref{rem:immersed}, whereas in the presence of a curvature singularity \textup{(S3)} the Main Theorem yields a Lawlor neck blow-up.
\end{remark}

\begin{proposition}[Moving centres; after {\cite[(305)--(307)]{LiSz}}]
\label{prop:moving}
There is $\tau_*$ such that for all $\tau\ge\tau_*$ with $r_\tau>0$ and
all $\mu\in(r_\tau,1]$, the rescaling
$\mu\,r_\tau^{-1}(M_\tau-x_\tau)$ is an $(\epsilon/2)^2$-graph over
$W_0$ on $A_{2\epsilon^{-1},\epsilon/2}$; in particular it is an
$\epsilon^2$-graph over $W_0$ on $A_{\epsilon^{-1},\epsilon}$.  The
threshold $\tau_*$ does not depend on $\mu$.
\end{proposition}

\begin{proof}
Put $\varrho:=r_\tau/\mu\in[r_\tau,1)$.
Then, using \eqref{eq:above}
and continuity we get $\Theta(M_\tau,x_\tau,\varrho)\ge2-\kappa$.

For $\varrho\le\frac{\sqrt3}2$ the claim follows from \textup{(Q)} with $x=x_\tau$
for $\tau\ge\tau_*$.

If $\varrho>\frac{\sqrt3}2$, choose $\eta$ depending only on $\epsilon$ and the fixed $k_0$ such that
$2^{k_0}\eta^2\le\frac18\epsilon^2$ and $\eta\le\epsilon/16$.
We get $\omega_\tau\le\eta$ and $2|x_\tau|\le(\epsilon/2)^3/16$ for $\tau\ge\tau_*$,
by \eqref{eq:omega} and Lemma~\ref{lem:selection}(c), possibly after increasing $\tau_*$.
$\varrho^{-1}M_\tau$ is then an $\eta^2$-graph over $W_0$ in an annulus containing
$A_{\eta^{-1},2\eta}$, so by \eqref{eq:translate} with $c=\epsilon/2$ and $y=\varrho^{-1}x_\tau$
we get the result.

In both cases the threshold is independent of $\varrho$ and hence of $\mu$.
\end{proof}

\begin{proposition}[Blow-up limits]\label{prop:limits}
Let $\tau_i\to\infty$.  A subsequence of
$L_i=r_{\tau_i}^{-1}(M_{\tau_i}-x_{\tau_i})$ converges, in the sense of
Proposition~\ref{prop:compactness}, to a cycle $T^\kappa$ calibrated by
$\Phi_0$ with:
\begin{enumerate}
\item $\Theta(T^\kappa,0,1)=2-\kappa$;
\item for every $0<\mu\le1$, $\mu T^\kappa$ is an
  $\epsilon^2$-graph over $W_0$ on $A_{\epsilon^{-1},\epsilon}$;
\item $\Theta(T^\kappa,x,1)\le2-\kappa$ for every $x\in\CC^n$.
\end{enumerate}
The corresponding physical scales $r_i=\sqrt{-t_i}\,r_{\tau_i}$ satisfy
$r_i/\sqrt{-t_i}\to0$.
\end{proposition}

\begin{proof}
Write $t_i=-e^{-\tau_i}$, $x_i=x_{\tau_i}$, $y_i=\sqrt{-t_i}\,x_i$ and $r_i=\sqrt{-t_i}\,r_{\tau_i}$, so that $L_i=r_i^{-1}(L_{t_i}-y_i)$. By Proposition~\ref{prop:regular} and Lemma~\ref{lem:selection}, we have $r_{\tau_i}>0$ for large $i$, $r_{\tau_i}\to 0$ and $x_i\to 0$; this is the last assertion. Now apply Proposition~\ref{prop:compactness} with $A=1$ to $(y_i,t_i-r_i^2,r_i)$, where $(t_i-r_i^2)+2r_i^2\le 0$, whose $t=0$ slice is $L_i$. Thus, after passing to a subsequence, we obtain a $\Phi_0$-calibrated limit $T^\kappa$ such that $[L_i]\to T^\kappa$, $|L_i|\to |T^\kappa|$, and the Gaussian densities converge uniformly on compact subsets of $\CC^n\times(0,\infty)$.

\emph{Proof of \textup{(1)}}: By part (d) of Lemma~\ref{lem:selection}, $\Theta(L_i,0,1)=\Theta(M_{\tau_i},x_i,r_{\tau_i})=2-\kappa$.

\emph{Proof of \textup{(2)}.} Assume $\mu\in(0,1]$. For all large $i$, we have $r_{\tau_i}<\mu$. As stated by Proposition~\ref{prop:moving}, $\mu L_i$ is an $(\epsilon/2)^2$-graph over $W_0$ on $A_{2\epsilon^{-1},\epsilon/2}$. The graph functions are uniformly bounded in $C^{k_0}$, i.e., in $W^{k_0,\infty}$. Hence, there exists a subsequence converging weakly-$*$ in $W^{k_0,\infty}$ and strongly in $C^{k_0-1}$ on compact sets. Since the weights also converge, the restriction of $|\mu T^\kappa|$ to the annulus equals to the multiplicity-one varifold corresponding to the limit graph function. This graph is stationary and $C^2$, hence smooth in the interior due to elliptic regularity for the minimal surface system. The bound
$\sum_{k\le k_0}|z|^{k-1}|\nabla^kv|\le(\epsilon/2)^2$
holds in the limit as well: the summands with $k<k_0$ converge locally uniformly, whereas for $k=k_0$ we invoke the lower semicontinuity of the $L^\infty$ norm on small balls with respect to weak-$*$ convergence, as well as the continuity of $\nabla^{k_0}v$. Consequently, the estimate is true in the limit as well, and restriction to $A_{\epsilon^{-1},\epsilon}$ produces an $\epsilon^2$-graph.

\emph{Proof of \textup{(3)}.} Let us fix any $x\in\CC^n$ and put $x_i'=x_i+r_{\tau_i}x$, which belongs to $\overline B_{1/2}$ for sufficiently large $i$. By minimality,
$r(\tau_i,x_i')\ge r_{\tau_i}>(1-\frac1i)r_{\tau_i}$.
Therefore, from the definition of $r(\tau_i,x_i')$, there exists
\[
  b_i\in\bigl((1-\tfrac1i)r_{\tau_i},1\bigr)\qquad\text{with}\qquad
  \Theta(M_{\tau_i},x_i',b_i)<2-\kappa .
\]
Let $\beta_i=b_i/r_{\tau_i}$. We see that $\Theta(L_i,x,\beta_i)<2-\kappa$. There exists a subsequence for which one of the following three possibilities holds.

\emph{Case 1: $\beta_i\to\beta\in[1,\infty)$.} Then
$\Theta(T^\kappa,x,\beta)\le2-\kappa$, and from \textup{(T2)},
$\Theta(T^\kappa,x,1)\le\Theta(T^\kappa,x,\beta)$.

\emph{Case 2: $\beta_i\to\infty$ and $b_i\ge b_*>0$.}  Since
$x_i'\to0$, \eqref{eq:Gdens} and \eqref{eq:omega} give
$\Theta(M_{\tau_i},x_i',b_i)\ge
2e^{-|x_i'|^2/4b_*^2}-o(1)\to2$, which is impossible.

\emph{Case 3: $\beta_i\to\infty$, $b_i\to0$.} Set
$\mu_i:=1/\beta_i\to0$ and
\[
  \check L_i=b_i^{-1}(M_{\tau_i}-x_i)=\mu_iL_i
  =(b_i\sqrt{-t_i})^{-1}(L_{t_i}-y_i).
\]
Note that for large $i$ we have $\mu_i\in(r_{\tau_i},1]$ since $b_i<1$,
$\beta_i>1$. The threshold for Proposition~\ref{prop:moving} is
independent of $\mu$, so for large $i$, $\check L_i$ is an
$(\epsilon/2)^2$-graph over $W_0$ on $A_{2\epsilon^{-1},\epsilon/2}$.
Now applying Proposition~\ref{prop:compactness} to the triples
$(y_i,t_i-b_i^2|t_i|,b_i\sqrt{-t_i})$ with $A=1$, there is a subsequence
of $\check L_i$ that converges to a calibrated cycle $V$ with $|V|$
stationary. As in the proof of \textup{(2)}, $V$ is a
multiplicity-one $\epsilon^2$-graph over $W_0$ on
$A_{\epsilon^{-1},\epsilon}$. Since $\Theta(\check L_i,x/\beta_i,1)<2-\kappa$
and $x/\beta_i\to0$, we get \[
  \Theta(V,0,1)\le2-\kappa .
\]
However, from \eqref{eq:above}, we know that for all $r\in(\mu_i,b_i^{-1})$,
$\Theta(\check L_i,0,r)=\Theta(M_{\tau_i},x_i,b_ir)\ge2-\kappa$.  And
the intervals $(\mu_i,b_i^{-1})$ exhaust $(0,\infty)$, so for every fixed
$r>0$, $\Theta(V,0,r)\ge2-\kappa$. Therefore, from \textup{(T2)}, we
have that for $r\in(0,1]$, $\Theta(V,0,r)=2-\kappa$. Thus, $V$ is a cone
with vertex $0$.  But from $\epsilon^2\le\bar c_{\rm cone}$ and $\epsilon\le\frac12$,
it follows from \textup{(T4)} that $V$ is a pair of planes with
$\Theta(V,0,r)=2$ and this is a contradiction.

Thus only Case~1 occurs, which proves \textup{(3)}.
\end{proof}
\providecommand{\ImPart}{\operatorname{Im}}
\section{Identification and proof of the Main Theorem}\label{sec:ident}

For all this section we keep a fixed $n\ge3$.  We determine the limits
of Proposition~\ref{prop:limits} using the theorem of Li and Wang
\cite{LiWa}, and we demonstrate that (N) is not possible, before we
prove the Main Theorem.  For any two equal phase transverse Lagrangian
planes in $\CC^3$ equality in the angle criterion is always true.  The
theorem of Li and Wang holds for every limit chosen in
Proposition~\ref{prop:limits} as well as for the limit of every good
blow-up sequence (Definition~\ref{def:good}).  For $n\ge4$ this is
no longer automatic: every equal-phase pair carries an integer
index $k\in\{1,\dots,n-1\}$ (Lemma~\ref{lem:index}), and equality holds
if and only if $k\in\{1,n-1\}$.  For example, the planes $\RR^4$ and $i\RR^4$
in $\CC^4$ are calibrated by $\RePart\Omega$, have index $2$, and have
characterizing angles
$\theta_1=\dots=\theta_4=\frac\pi2$, so $\theta_4<\theta_1+\theta_2+\theta_3$.
So in the first subsection, in addition to the asymptotic description of
a single limit, we prove a rigidity statement for the strict interval
$2\le k\le n-2$ (Proposition~\ref{prop:rigidity}): a cycle calibrated by
$\Phi_0$ whose blow-down is an equal-phase pair of index $2\le k\le n-2$
is a translate of that pair.  Then, in the second subsection,
we use this to deduce that the index of $W_0$ lies in $\{1,n-1\}$, and
finally prove the Main Theorem.  The diagonal argument there is
modelled on the final part of the proof of \cite[Theorem~67]{LiSz}.

An integral cycle throughout this section refers to a locally integral current of dimension $n$ with locally finite mass and no boundary. As in Proposition~\ref{prop:limits}, an integral cycle $S$ is called an $\epsilon^2$-graph over $W_0$ on an annulus if the restriction of $|S|$ to that annulus is the multiplicity-one varifold of such a graph. We write $T_R=(\eta_R)_\#T$ for the blow-down cycles, $T-c$ for the translate of $T$ under $x \mapsto x-c$, and $\omega_n$ for the volume of the unit ball in $\RR^n$.

\subsection{Asymptotic cones and strict-interval calibrated rigidity}
\label{ss:rigidity}

\subsubsection*{The index and the asymptotics of a single limit}

\begin{lemma}[The index of an equal-phase pair]\label{lem:index}
Let $P,Q$ be transverse Lagrangian planes in $\CC^n$ which, with
suitable orientations, are calibrated by a common form
$\RePart(e^{-i\vartheta}\Omega)$.
\begin{itemize}
\item[(a)] There are a unitary map $U$ and numbers
  $\varphi_1,\dots,\varphi_n\in(0,\pi)$, unique up to their order, with
  \[
    P=U\RR^n,\qquad Q=U\,\mathrm{diag}(e^{i\varphi_j})\RR^n,\qquad
    \sum_{j=1}^n\varphi_j=k\pi,\quad k\in\{1,\dots,n-1\}.
  \]
  We call $k=k(P,Q)$ the \emph{index} of the ordered pair.  Moreover
  $k(Q,P)=n-k(P,Q)$, so that the set $\{k,n-k\}$ depends only on the
  unordered pair $P\cup Q$.
\item[(b)] The index is locally constant: if $(P^j,Q^j)$ are pairs of
  the same kind, with phases $\vartheta_j$, and $P^j\to P$, $Q^j\to Q$,
  then $k(P^j,Q^j)=k(P,Q)$ for all large $j$.
\end{itemize}
\end{lemma}

\begin{proof}
\emph{\textup{(a)}} Just as in the proof of
Lemma~\ref{lem:angles} we get the normal form by setting $P=U_0\RR^n$
and $U_0^{-1}Q=A\RR^n$ with unitary $U_0$ and $A$. Then
$AA^T$ is a symmetric unitary matrix so that
$AA^T=O\,\mathrm{diag}(e^{2i\varphi_j})\,O^T$ for a real orthogonal $O$
and $\varphi_j\in[0,\pi)$. It follows that $A\RR^n=O\,\mathrm{diag}(e^{i\varphi_j})\RR^n$, we set
$U=U_0O$ and, by transversality, $\varphi_j\ne0$.  Now set
$e_j'=Ue_j$ and $q_j=U(e^{i\varphi_j}e_j)=\cos\varphi_j\,e_j'+\sin\varphi_j\,Je_j'$.
They are orthonormal bases for $P$ and $Q$ respectively.
\[
  \Omega(e_1',\dots,e_n')=\det U,\qquad
  \Omega(q_1,\dots,q_n)=\det U\,e^{i\sum_j\varphi_j}.
\]
Since both planes are calibrated by $\RePart(e^{-i\vartheta}\Omega)$, both displayed values of $\Omega$ equal
$\pm e^{i\vartheta}$. Thus,
$e^{i\sum_j\varphi_j}=\pm1$, and $\sum_j\varphi_j\in(0,n\pi)$ is
$k\pi$ for an integer $1\le k\le n-1$. In fact, setting
$\xi_P=\epsilon\,e_1'\wedge\dots\wedge e_n'$ for a sign $\epsilon$,
we get
\begin{equation}\label{eq:xiQ}
  \xi_Q=(-1)^k\epsilon\,q_1\wedge\dots\wedge q_n .
\end{equation} Now, in order to show that $\varphi_j$ are independent of choices, let us set $\mathfrak r_P=2\pi_P-1$ to be reflection in $P$. Since $P$ is Lagrangian, $\mathfrak r_P$ anticommutes with
$J$, and thus $\mathfrak r_Q\mathfrak r_P$ is a unitary on $\CC^n$. If $P=\RR^n$, then the map
$\mathfrak r_P$ is the complex conjugation. Setting
$D=\mathrm{diag}(e^{i\varphi_j})$ we get
$\mathfrak r_{D\RR^n}=D\,\mathfrak r_{\RR^n}D^{-1}$, and
$\mathfrak r_{\RR^n}D^{-1}\mathfrak r_{\RR^n}=D$. This gives in general
\begin{equation}\label{eq:souriau}
  \mathfrak r_Q\mathfrak r_P=U D^2U^{-1},
\end{equation}
and the numbers $e^{2i\varphi_j}$ are the eigenvalues of
$\mathfrak r_Q\mathfrak r_P$, which determine
$\varphi_j\in(0,\pi)$ up to order. Finally, the unitary map
$D^{-1}U^{-1}$ takes $Q$ to $\RR^n$ and $P$ to
$D^{-1}\RR^n=\mathrm{diag}(e^{i(\pi-\varphi_j)})\RR^n$. Thus, the ordered pair $(Q,P)$ has the angles
$\pi-\varphi_j$ and the index $n-k$.

\emph{\textup{(b)}} The unitary operator
$\mathfrak r_Q\mathfrak r_P=(2\pi_Q-1)(2\pi_P-1)$ depends continuously
on the pair, and so does the unordered $n$-tuple of its eigenvalues. In the case of transverse pairs, the eigenvalues belong to
$S^1\setminus\{1\}$, while the mapping $\varphi\mapsto e^{2i\varphi}$
is a homeomorphism of $(0,\pi)$ onto $S^1\setminus\{1\}$. It follows
that the function $\sum_j\varphi_j$ is continuous on the set of
transverse pairs of Lagrangian planes; on equal-phase pairs it takes its values in
the discrete set $\pi\ZZ$, so it and the index are locally constant there.
\end{proof}

\begin{lemma}[Asymptotics of a single limit]\label{lem:asymptotics}
Let $T$ be an integral $n$-cycle in $\CC^n$ which is calibrated by
$\Phi_0$ and satisfies the area bound
$\|T\|(B_\varrho(x))\le C_0\varrho^n$ of \eqref{eq:C0}.

\textup{(a)} Suppose that $(\eta_R)_\#|T|\to|P|+|Q|$ as $R\to\infty$
for transverse $n$-planes $P,Q$ through $0$.  Then $P$ and $Q$ are
Lagrangian and, suitably oriented, they are calibrated by $\Phi_0$.
With these orientations
\[
  (\eta_R)_\#T\to[P]+[Q]\qquad(R\to\infty).
\]
These assertions hold for every $n\ge3$.  The characterizing angles of
the oriented pair satisfy the equality
$\theta_n=\sum_{j<n}\theta_j$ if and only if the index of
Lemma~\ref{lem:index} satisfies $k(P,Q)\in\{1,n-1\}$
\textup{(}Lemma~\ref{lem:angles}\textup{)}; for $n=3$ this is always
the case.

\textup{(b)} There are $\epsilon_1\in(0,\bar\epsilon]$ and $C$ such
that the following holds for $\epsilon\le\epsilon_1$.  If $\mu T$ is an
$\epsilon^2$-graph over $W_0$ on $A_{\epsilon^{-1},\epsilon}$ for all
$0<\mu\le1$, then $T$ has a unique tangent cone at infinity
$W_T=P\cup Q\in\cW$ with $d(W_T,W_0)\le C\epsilon^2$, that is,
\[
  (\eta_R)_\#|T|\to|P|+|Q|\qquad(R\to\infty),
\]
and \textup{(a)} applies to $T$.
\end{lemma}

\begin{proof}
Since $\eta_R^*\Phi_0=R^{-n}\Phi_0$ and $\|T_R\|=R^{-n}(\eta_R)_\#\|T\|$, one gets for any $\varphi\in C_c(\CC^n)$: $T_R(\varphi\Phi_0)=R^{-n}\int\varphi\circ\eta_R\, d\|T\| = \int\varphi\, d\|T_R\|$. Since push-forward commutes with boundary, each $T_R$ is a cycle calibrated by $\Phi_0$, satisfies the same area bound, and has stationary varifold $|T_R|$.

\emph{Proof of \textup{(a)}.} Let $R_m\to\infty$. Using the Federer--Fleming compactness theorem \cite[\S27]{SiGMT} there is a subsequence of $T_{R_m}$ which converges to some integral cycle $S$. The lower semicontinuity of mass implies $\|S\|\le \lim \|T_{R_m}\|=\cH^n\llcorner (P\cup Q)$. As $\Phi_0$ has comass equal to one, for all $0\le\varphi\in C_c^\infty (\CC^n)$,
\[
  \int\varphi\,d\cH^n\llcorner(P\cup Q)=\lim_mT_{R_m}(\varphi\Phi_0)
  =S(\varphi\Phi_0)\le\int\varphi\,d\|S\| ,
\]
where both sides are integrals with respect to Radon measures and any non-negative function in $C_c(\CC^n)$ is the uniform limit of such $\varphi$ supported inside a fixed compact set. We conclude that $\|S\|=\cH^n\llcorner (P\cup Q)$ and $\ip{\Phi_0}{\vec S}=1$ $\|S\|$-almost everywhere. Moreover, almost everywhere on $P\setminus\{0\}$ we have $\vec S=\pm\xi_P$, $\xi_P$ being a unit $n$-vector for $P$. Hence $\Phi_0(\xi_P)=\pm 1$, so we choose the orientation on $P$ such that $\Phi_0(\xi_P)=1$. Therefore $\vec S =\xi_P$ a.e.\ on $P$ and similarly for $Q$. This means that both $P$ and $Q$ are $\Phi_0$-calibrated (and therefore Lagrangian) \cite{HL}. Also $S=[P]+[Q]$. Since the above limit does not depend upon the chosen subsequence we obtain $T_R\to [P]+[Q]$. No properties of the angles were utilized.  The
statement on the characterizing angles is Lemma~\ref{lem:angles}, and
for $n=3$ the index takes only the values $1$ and $2=n-1$.

\emph{Proof of \textup{(b)}, Step 1: every blow-down is a pair of planes.} Choose $\epsilon_1\le\bar\epsilon$ such that $2\epsilon_1^2\le\bar c_{\rm cone}$. According to (T2), the function $r\mapsto\Theta(T,0,r)$ is non-decreasing and bounded from above by the area bound. Let $\Theta_\infty$ be its limit when $r\to\infty$. We take a sequence $R_m\to\infty$. By Allard's compactness theorem \cite{Al}, \cite[\S42]{SiGMT}, some subsequence of the varifolds $|T_{R_m}|$ converges to a stationary integral varifold $V$. Using \eqref{eq:tail}, we conclude that the Gaussian densities converge, so
\[
  \Theta(V,0,r)=\lim_m\Theta(T,0,R_mr)=\Theta_\infty\qquad
  \text{for all }r>0,
\]
and according to (T2), $V$ is a cone with vertex at $0$.
For each $\lambda>0$ and $R_m\ge\lambda$, the current $\lambda T_{R_m}=T_{R_m/\lambda}$ is an $\epsilon^2$-graph over $W_0$ on $A_{\epsilon^{-1},\epsilon}$. Just as in the proof of Proposition~\ref{prop:limits}(2), the graphing functions converge, and $V$ restricted to $\CC^n\setminus\{0\}$ is the multiplicity-one varifold of a smooth two-sheeted graph over $W_0\setminus\{0\}$ with $\sum_{l\le k_0}|z|^{l-1}|\nabla^lv|\le\epsilon^2$. Therefore, in particular, it is a $2\epsilon^2$-graph over $W_0$ on $A_{2,1}$, and (T4) gives $V=|P|+|Q|$ where $P$ and $Q$ are $n$-planes passing through $0$. The plane $P$ is a graph over $P_1$ with a linear function of norm at most $\epsilon^2$, and similarly, the plane $Q$ is the graph over $P_2$. In particular, $\|\pi_P-\pi_{P_1}\|+\|\pi_Q-\pi_{P_2}\|\le C\epsilon^2$. Choosing smaller $\epsilon_1$, we will ensure that the planes $P$ and $Q$ are transverse; later, in Step 2, we shall prove that the planes are Lagrangian and thus the pair belongs to $\tW$.

\emph{Step 2: uniqueness.}  From Step~1 we have that the stationary
varifolds $|T_{R_m}|$ tend to $|P|+|Q|$ along our chosen subsequence
$R_m\to\infty$.  The calibration argument of \textup{(a)} now applies
to this subsequence to give an integral cycle $S$ with
$\|S\|=\cH^n\llcorner(P\cup Q)$ and $\ip{\Phi_0}{\vec S}=1$
$\|S\|$-almost everywhere.  Thus $P$ and $Q$ are $\Phi_0$-calibrated
(and so special Lagrangian; Lagrangian angle is $\theta_0$) and
$|P|+|Q|$ is a multiplicity-1 special Lagrangian tangent cone at
infinity, with link the disjoint union of two great
$(n-1)$-spheres in $S^{2n-1}$.  The normal bundle of the great sphere
$\Sigma=P\cap S^{2n-1}$ in $S^{2n-1}$ is the trivial bundle with fibre
$P^\perp$ (of rank $n$) equipped with its flat connection.
$\Delta_{S^{n-1}}+(n-1)$ is the Jacobi operator for $\Sigma$,
componentwise on $P^\perp$-valued functions.  For, $V$ is a Jacobi
field for the link if and only if its degree-$1$ extension $rV(x/r)$
is a Jacobi field for the cone $P$, i.e., is harmonic
$P^\perp$-valued on $P\setminus\{0\}$.
$\Delta_{\RR^n}\bigl(rV(x/r)\bigr)=r^{-1}\bigl(\Delta_{S^{n-1}}V
+(n-1)V\bigr)$.  The kernel is spanned by the first spherical harmonics with values in the normal space; it has dimension $n^2=\dim\mathrm{Gr}(n,2n)$, and consists of the initial velocities of rotations of the $n$-plane. Thus every Jacobi field for the link is integrable. For a special Lagrangian current with a multiplicity-one integrable tangent cone at infinity, the discussion following Definition~15 in \cite[\S2.3]{LiSz} records the uniqueness of the tangent cone at infinity; it is the version at infinity of the uniqueness theorem of Allard and Almgren \cite{AA}, see also \cite{Si83,Si85}. So the tangent cone at infinity is unique:
\[
  (\eta_R)_\#|T|\to|P|+|Q|\qquad(R\to\infty).
\]
This uniqueness holds for the varifold $|T|$ itself: By (a), $T_R\to [P]+[Q]$ as $R\to\infty$ and $W_T=P\cup Q\in\cW$ with $d(W_T,W_0)\le C\epsilon^2$.
\end{proof}

\subsubsection*{Torus forms and quaternionic axes}

In a Euclidean space $V$, the comass of the constant coefficient $n$-form $\psi$ is
$\|\psi\|^*=\max|\psi(x_1,\dots,x_n)|$.  The maximum is taken over
orthonormal $n$-tuples.  The following lemma is due to Morgan.  Torus forms underlie Nance's proof of the sufficiency of the angle criterion \cite{Na}, and we shall use them in the same spirit.  We
provide the short proof for the reader's benefit.

\begin{lemma}[Torus lemma; Morgan]\label{lem:torus}
Let $V=E_1\oplus\dots\oplus E_n$ be an orthogonal decomposition of a
Euclidean space into $2$-planes, and let $\psi\in\Lambda^nV^*$ be a
\emph{torus form}, that is, a linear combination of forms
$\ell_1\wedge\dots\wedge\ell_n$ with $\ell_j\in E_j^*$, extended by
zero on $E_j^\perp$.  Then
\[
  \|\psi\|^*=M(\psi):=\max\bigl\{|\psi(v_1,\dots,v_n)|:
  v_j\in E_j,\ |v_j|=1\bigr\}.
\]
\end{lemma}

\begin{proof}
Clearly $\|\psi\|^*\ge M(\psi)$.  For the converse we prove the
following claim.  \emph{Let $V=E\oplus W$ orthogonally with $\dim E=2$,
and let $\psi$ be a linear combination of forms $\ell\wedge\beta$ with
$\ell\in E^*$ and $\beta\in\Lambda^{n-1}W^*$.  Then
$\|\psi\|^*\le\max\{\|(\iota_a\psi)|_W\|^*:a\in E,\ |a|=1\}$.}  The
claim implies the lemma by induction on $n$, the case $n=1$ being
trivial: for a torus form and $E=E_1$, each $(\iota_a\psi)|_W$ is a
torus form on $W=E_2\oplus\dots\oplus E_n$ with
$M((\iota_a\psi)|_W)\le M(\psi)$.

Suppose that $\Pi\subset V$ is an $n$-plane. The symmetric bilinear form $(x,x')\mapsto\ip{\pi_Ex}{\pi_Ex'}$ on $\Pi$ has rank at most $2$. Diagonalization of this bilinear form gives an orthonormal basis $x_1,\dots,x_n$ of $\Pi$ such that $\pi_Ex_j=0$ for $j\ge3$ and $\pi_Ex_1\perp\pi_Ex_2$. Thus we can find an orthonormal basis $a_1,a_2$ of $E$, unit vectors $w_1,w_2\in W$, and $t,s\in[0,\frac\pi2]$ such that
\[
  x_1=\cos t\,a_1+\sin t\,w_1,\qquad x_2=\cos s\,a_2+\sin s\,w_2,
  \qquad x_3,\dots,x_n\in W ;
\]
if a cosine vanishes, choose the corresponding $a_i$ so that $a_1,a_2$ are orthonormal; if a sine vanishes, choose the corresponding unit vector $w_i\in W$ arbitrarily. We represent $\psi=a_1^*\wedge\beta_1+a_2^*\wedge\beta_2$, where $a_i^*=\ip{a_i}{\cdot\,}$ and $\beta_i=(\iota_{a_i}\psi)|_W$ is extended by zero on $E$. Since $a_1^*(x_j)=\cos t\,\delta_{j1}$ and $a_2^*(x_j)=\cos s\,\delta_{j2}$,
\[
  \psi(x_1,\dots,x_n)=\cos t\,\sin s\;\beta_1(w_2,x_3,\dots,x_n)
  -\sin t\,\cos s\;\beta_2(w_1,x_3,\dots,x_n).
\]
The norm of the $(n-1)$-vectors $w_i\wedge x_3\wedge\dots\wedge x_n$ in $W$ does not exceed $1$. Hence, denoting $m=\max\{\|\beta_1\|^*,\|\beta_2\|^*\}$, we see that
\[
  |\psi(x_1,\dots,x_n)|\le(\cos t\sin s+\sin t\cos s)\,m
  =\sin(t+s)\,m\le m .
\]
The proof is completed.
\end{proof}

Let $\mathbb H$ be the quaternions. For a unit imaginary quaternion $u$ and $a\in\RR$ let $q(a,u)=\cos a+u\sin a\in S^3\subset\mathbb H$. We use three elementary facts, in which $\ip uv$ is the inner product on $\operatorname{Im}\mathbb H=\RR^3$:
\begin{itemize}
\item[(Q1)] $\RePart\bigl(q(a,u)q(b,v)\bigr)=\cos a\cos b
  -\ip uv\sin a\sin b$;
\item[(Q2)] unit quaternions with the same real part are conjugate.
  $g\,q(a,u)\,g^{-1}=q(a,gug^{-1})$ for any unit quaternion $g$;
\item[(Q3)] $q(a,u)q(b,u)=q(a+b,u)$, $q(s,u)=-q(s-\pi,u)$.
\end{itemize}

\begin{lemma}[Axes]\label{lem:axes}
Let $n\ge4$, $2\le k\le n-2$ and $\varphi_1,\dots,\varphi_n\in(0,\pi)$
with $\sum_j\varphi_j=k\pi$.  Then there are a permutation $\sigma$ of
$\{1,\dots,n\}$ and unit imaginary quaternions $u_1,\dots,u_n$,
\emph{not all equal}, such that
\begin{equation}\label{eq:product}
  q(\varphi_{\sigma(1)},u_{\sigma(1)})\cdots
  q(\varphi_{\sigma(n)},u_{\sigma(n)})=(-1)^k .
\end{equation}
\end{lemma}

\begin{proof}
\emph{The case $n=4$, $k=2$.}  Here every order is admissible, and we
take $\sigma=\mathrm{id}$.  For $a,b\in(0,\pi)$, by (Q1) the angles
$\delta\in[0,\pi]$ with $\cos\delta=\RePart(q(a,u)q(b,v))$ for some
$u,v$ fill the interval
\[
  I(a,b)=\bigl[\,|a-b|,\ \min\{a+b,2\pi-a-b\}\bigr],
\]
and the interior points of $I(a,b)$ correspond to $-1<\ip uv<1$.  The
left end point is strictly smaller than the right one because
$a,b\in(0,\pi)$.  Since $\varphi_1+\dots+\varphi_4=2\pi$, the intervals
$I(\varphi_1,\varphi_2)$ and $I(\varphi_3,\varphi_4)$ have the same
right end point $\min\{\varphi_1+\varphi_2,\varphi_3+\varphi_4\}$, so
their interiors intersect.  Choose $\delta$ in both interiors, then
$u_1,u_2$ with $-1<\ip{u_1}{u_2}<1$ such that
$p:=q(\varphi_1,u_1)q(\varphi_2,u_2)$ has real part $\cos\delta$, and
$u_3',u_4'$ with
$\RePart(q(\varphi_3,u_3')q(\varphi_4,u_4'))=\cos\delta
=\RePart(p^{-1})$.  By (Q2) there is a unit quaternion $g$ with
$g\,q(\varphi_3,u_3')q(\varphi_4,u_4')\,g^{-1}=p^{-1}$; put
$u_j=gu_j'g^{-1}$ for $j=3,4$.  Then the product in
\eqref{eq:product} is $1=(-1)^2$, and $u_1\ne u_2$.

\emph{Induction.} Let $n\ge5$ and assume the lemma in all dimensions $4\le n'<n$. We reduce $(n,k)$ to an admissible tuple of lower dimension by one of the following four moves.
\begin{itemize}
\item[(B1)] $k=2$. The two smallest angles have sum
$s\le\frac2n\cdot2\pi<\pi$. Replace them by a single angle
$s\in(0,\pi)$: this yields $(n-1,2)$, and
$2\le(n-1)-2$.
\item[(B2)] $k=n-2$. The two largest angles have sum
$s\ge\frac2n(n-2)\pi>\pi$, while $s<2\pi$. Replace them by $s-\pi\in(0,\pi)$:
this yields $(n-1,n-3)$, and
$n-3\ge2$.
\item[(B3)] $3\le k\le n-3$, and some pair of angles has sum
$s\ne\pi$. If $s<\pi$, replace the pair by $s$, giving $(n-1,k)$;
if $s>\pi$, replace it by $s-\pi$, giving $(n-1,k-1)$. Both indices lie
in $[2,n-3]$.
\item[(B4)] $3\le k\le n-3$, and every pair of angles has sum $\pi$.
Then all angles equal $\frac\pi2$ and $n=2k\ge6$. Remove two angles:
this yields $(n-2,k-1)$ with $2\le k-1\le(n-2)-2$.
\end{itemize}
Let $\sigma'$ and the axes $u'$ be given for the reduced tuple by the
induction hypothesis. Let $u$ be the axis of the merged angle in \textup{(B1)}--\textup{(B3)}. Assign this axis to both merged angles and insert them adjacent to each other at the position of the merged angle. From \textup{(Q3)}, their product is $q(s,u)$ if $s < \pi$, or $q(s,u) = -q(s - \pi,u)$ if $s > \pi$. Thus the total product is $(-1)^k$ in either case ($(-1)^k$ if $s < \pi$, $-(-1)^{k-1} = (-1)^k$ if $s > \pi$). In \textup{(B4)}, assign the same axis $u$ to both removed angles and append them to the tuple. Then their product is $q(\frac{\pi}{2},u)^2 = u^2 = -1$, which is central, so the overall product again is $-(-1)^{k-1} = (-1)^k$. In all cases the set of axes includes those of the reduced tuple, so they cannot all be the same.
\end{proof}

\begin{remark}[Geodesic polygons in $S^3$]\label{rem:polygon}
With respect to the bi-invariant round metric on $S^{3}$ we have $d(g,g\,q(a,u)) = a$, $a\in[0,\pi]$. For the partial products $g_m = q(\varphi_{\sigma(1)},u_{\sigma(1)}) \cdots q(\varphi_{\sigma(m)}, u_{\sigma(m)})$, we get a geodesic polygon from $1$ to $(-1)^{k}$ whose sides have lengths $\varphi_{\sigma(m)}$ and whose total length is $k \pi$. Conversely, every such polygon yields a solution of \eqref{eq:product}. All axes coincide if and only if the polygon travels monotonically along a great circle $t\mapsto \exp(tu)$. When $k=1$, the length $\pi$ equals $d(1,-1)$, so it is a minimizing geodesic and all the axes coincide. For $k=n-1$, using the identity $q(\varphi, u)=-q(\pi-\varphi, -u)$, \eqref{eq:product} becomes $\prod_m q(\pi-\varphi_{\sigma(m)}, -u_{\sigma(m)})=-1$, and again all axes coincide since $\sum_{j} (\pi-\varphi_{j}) = \pi$. If all axes equal $u$, the form $\eta$ of \eqref{eq:eta} below is $\RePart\Omega$ for the complex structure $u$, i.e.\ $\eta=\alpha$. Thus the endpoints $k\in\{1,n-1\}$ give only $\eta=\alpha$, in agreement with the existence of Lawlor necks asymptotic to such pairs. For $2\le k\le n-2$ the polygon length $k\pi$
is larger than the end point distance, the polygon is slack. Realization of
the polygon by a real corner is possible by Lemma~\ref{lem:axes}.
\end{remark}

\subsubsection*{Ends of calibrated cycles}

\begin{lemma}[Ends]\label{lem:ends}
Let $T$ be a locally integral $n$-current in $\CC^n$, with locally
finite mass and $\partial T=0$, which
is calibrated by $\Phi_0$.  Suppose that
$(\eta_{\lambda_i})_\#T\to[P]+[Q]$ as currents for one sequence
$\lambda_i\to\infty$, where $P,Q$ are oriented $n$-planes through $0$
with $P\cap Q=\{0\}$.
\begin{itemize}
\item[(a)] $P$ and $Q$ are calibrated by $\Phi_0$; in particular they
  are Lagrangian.  The measures $\|(\eta_{\lambda_i})_\#T\|$ converge
  to $\cH^n\llcorner(P\cup Q)$, the varifolds
  $|(\eta_{\lambda_i})_\#T|$ converge to $|P|+|Q|$, and for every
  $x\in\CC^n$ the ratio $r^{-n}\|T\|(B_r(x))$ is non-decreasing in $r$
  and tends to $2\omega_n$ as $r\to\infty$.  In particular $T$
  satisfies the area bound $\|T\|(B_r(x))\le2\omega_nr^n$.
\item[(b)] The blow-down is unique: $(\eta_R)_\#T\to[P]+[Q]$ and
  $(\eta_R)_\#|T|\to|P|+|Q|$ as $R\to\infty$.  Moreover there are
  $c\in\CC^n$, $R_0>0$ and functions
  $f_E\in C^\infty(E\setminus B_{R_0})$, $E\in\{P,Q\}$, such that
  outside a compact set the translate $T-c$ is the sum of the
  multiplicity-one currents of the two disjoint graphs
  $\{x+J\nabla f_E(x):x\in E,\ |x|>R_0\}$, oriented like $E$, and
  \begin{equation}\label{eq:enddecay}
    |\nabla^jf_E(x)|\le C_j|x|^{2-n-j}\qquad(j\ge0).
  \end{equation}
\end{itemize}
\end{lemma}

\begin{proof}
\emph{\textup{(a)}} Let us define $T_\lambda=(\eta_\lambda)_\#T$ and $S=[P]+[Q]$. Since $\eta_\lambda^*\Phi_0=\lambda^{-n}\Phi_0$, each $T_\lambda$ is $\Phi_0$-calibrated, namely $\|T_\lambda\|(h)=T_\lambda(h\Phi_0)$ for $h\in C_c(\CC^n)$. We now estimate the local masses: fix an arbitrary $\varrho>0$ and pick $\chi\in C_c^\infty(\CC^n)$ such that $0\le\chi\le 1$ and $\chi=1$ on $B_\varrho$. Then
$\|T_{\lambda_i}\|(B_\varrho)\le T_{\lambda_i}(\chi\Phi_0)\to S(\chi\Phi_0)$.
Hence $\sup_i \|T_{\lambda_i}\|(B_\varrho)<\infty$. By the definition of the convergence of currents,
$T_{\lambda_i}(h\Phi_0)\to S(h\Phi_0)$ for all $h\in C_c^\infty(\CC^n)$,
which combined with the above shows that this also holds for all $h\in C_c(\CC^n)$. Letting $0\le h\in C_c(\CC^n)$, by the lower semicontinuity of mass and because $\Phi_0$ has comass one, we get
\[
  \|S\|(h)\le\liminf_i\|T_{\lambda_i}\|(h)
  =\lim_iT_{\lambda_i}(h\Phi_0)=S(h\Phi_0)\le\|S\|(h).
\]
Thus $\|T_{\lambda_i}\|\to \|S\|=\cH^n \llcorner (P\cup Q)$ as Radon measures, and $\ip{\Phi_0}{\vec S}=1$ $\|S\|$-a.e. Therefore $P$ and $Q$ are $\Phi_0$-calibrated and hence Lagrangian \cite{HL}. Calibrated cycles are stationary. By Allard's compactness theorem \cite{Al}, \cite[\S42]{SiGMT},
every subsequence of $|T_{\lambda_i}|$ has a further subsequence
converging to a stationary integral varifold with weight $\cH^n\llcorner(P\cup
Q)$, which is $|P|+|Q|$ because an integral varifold is determined by its
weight. Finally, the function $r\mapsto r^{-n}\|T\|(B_r(x))$ is
non-decreasing according to the monotonicity formula \cite[\S17]{SiGMT},
and $\lambda_i^{-n}\|T\|(B_{\lambda_i})=\|T_{\lambda_i}\|(B_1)\to
\cH^n((P\cup Q)\cap B_1)=2\omega_n$, the sphere $\partial B_1$ being a null
set for the limit measure.  Therefore, the ratio about the origin approaches $2\omega_n$, and the same holds for all centres $x$ since $B_{r-|x|}(0)\subset B_r(x)\subset B_{r+|x|}(0)$.

\emph{\textup{(b)}, Step 1: multiplicity one.} According to
\textup{(a)} and monotonicity, at each point $x$ the density
$\lim_{r\to0}\omega_n^{-1}r^{-n}\|T\|(B_r(x))$ cannot exceed $2$. If
this density equals $2$ at some point $x_0$, then the ratio centred at $x_0$ is
constant for all radii, $|T|$ is a cone with vertex $x_0$ \cite[\S19]{SiGMT}, and
$|T|=|P+x_0|+|Q+x_0|$ by \textup{(a)}. Otherwise, everywhere the density
is less than $2$. Then in both situations the multiplicity of $T$ as an
integer number is one almost everywhere in the sense of $\|T\|$.

\emph{Step 2: uniqueness of the blow-down and sublinear decay.} As per \textup{(a)} and Step~1, $T$ is an integral cycle of multiplicity one, calibrated by $\Phi_0$, and hence a special Lagrangian integral current. Furthermore, $|P|+|Q|$ is a multiplicity-one special Lagrangian tangent cone at infinity of $|T|$. Its link consists of two disjoint great $(n-1)$-spheres in $S^{2n-1}$, and every Jacobi field of the link is integrable, as shown in Step~2 of the proof of Lemma~\ref{lem:asymptotics}.  In this situation the theorem
of Allard and Almgren \cite{AA} (see also \cite{Si83,Si85}), in the
version at infinity recorded in the discussion following Definition~15
in \cite[\S2.3]{LiSz}, shows that $T$ is asymptotic to $P\cup Q$ at
some rate $\delta<2$: there is $R_1>0$ such that outside $B_{R_1}$
the cycle $T$ is the multiplicity-one current of the graph of a smooth
normal vector field $v$ over $(P\cup Q)\setminus B_{R_1}$ with
\[
  |\nabla^jv(x)|\le C_j|x|^{\delta-1-j}\qquad(j\ge0).
\]
That discussion concerns special Lagrangian currents with an
integrable tangent cone of multiplicity one at infinity, and only this
graphical decay is used here; the exactness which is part of
\cite[Definition~15]{LiSz} enters there in the subsequent
Proposition~16.  In particular the tangent cone at infinity is unique,
$(\eta_R)_\#|T|\to|P|+|Q|$ as $R\to\infty$, and the argument of
Lemma~\ref{lem:asymptotics}\textup{(a)}, with the area bound of
\textup{(a)}, gives $(\eta_R)_\#T\to[P]+[Q]$; the orientations are the
given ones because this is the limit along $\lambda_i$.  Fix $\beta$
with $\max\{0,\delta-1\}<\beta<1$, and let $v_E$ be the restriction of
$v$ to $E\setminus B_{R_1}$, a map into $E^\perp$.  Then
\begin{equation}\label{eq:sublinear}
  |x|^j|D^jv_E(x)|\le C_j|x|^\beta\qquad(j\ge0).
\end{equation}

\emph{Step 3: Expansion}. Fix $E\in\{P,Q\}$ and put $v=v_E$. In view of Step~2, outside some compact set, $\operatorname{spt}T$ consists of two components, which are the graphs of the functions $v_P$ and $v_Q$, satisfying $|v_E| + |x||Dv_E| \le C|x|^\beta$ for some $0 < \beta < 1$. By the theorem of J.~Lee \cite[Theorem~3.3]{JLee}, $T$ is a regular at infinity current in the sense of \cite[Definition~3.2]{JLee}. Namely, there exist vectors $a, b \in E^\perp$ such that
\begin{equation}\label{eq:expansion}
  v(x)=a+b|x|^{2-n}+w(x),\qquad w(x)=O(|x|^{1-n}).
\end{equation}
We claim that
\begin{equation}\label{eq:wdecay}
  |D^jw(x)|\le C_j|x|^{1-n-j}\qquad(j\ge0).
\end{equation}
The expansion \eqref{eq:expansion} gives the estimate on $w$ directly. Estimates on its derivatives can be found using two interior rescaling estimates sequentially. The order of the two passes matters: the decay of $Dv$ obtained in the first pass enters the coefficients and the right-hand side of the equation used in the second.

Since the graph of $v$ is minimal, $v$ satisfies the minimal surface
equations $g^{kl}(Dv)\,\partial_k\partial_lv=0$ where
$(g^{kl})$ is the inverse of $g_{kl}=\delta_{kl}+\ip{\partial_kv}{\partial_lv}$.
For $R\ge2R_1$ and $z\in\{\frac12<|z|<4\}\subset E$, put
\[
  V_R(z)=v(Rz)-a,\qquad h(z)=|z|^{2-n},\qquad
  A_R(z)=\bigl(g^{kl}(Dv(Rz))\bigr).
\]
So $A_R^{kl}\,\partial_k\partial_lV_R=0$ and all the components of
$V_R$ satisfy the scalar equation and $Dv(Rz)=R^{-1}DV_R(z)$. The
derivatives of order $j$ of $z\mapsto Dv(Rz)$ are bounded by
$C_jR^{\beta-1}$ by \eqref{eq:sublinear}. Hence the matrices $A_R$
are uniformly elliptic and bounded in $C^j$ for every integer $j\ge0$, uniformly in $R$. Here and below, $C^j$
estimates are meant on a slightly smaller concentric annulus, which
depends on $j$ and contains $\{1\le|z|\le2\}$.

\emph{First pass.} We know that $\sup|V_R|\le CR^{2-n}$ by
\eqref{eq:expansion}. The interior Schauder estimates \cite[Theorem~6.2]{GT}
apply to $V_R$ and to each of its derivatives, which satisfy the
respective differentiated equations. So
\[
  \|V_R\|_{C^j}\le C_jR^{2-n}\qquad\text{for every }j .
\]
Since $g_{kl}(Dv(Rz))-\delta_{kl}=R^{-2}\ip{\partial_kV_R}{\partial_lV_R}$, it follows that
\[
  \|A_R-I\|_{C^j}\le C_jR^{2-2n}\qquad\text{for every }j .
\]

\emph{Second pass.} Let $W_R=V_R-bR^{2-n}h$ where $W_R(z)=w(Rz)$. From \eqref{eq:expansion}, $\sup|W_R|\le CR^{1-n}$. Also since $h$ is harmonic,
\[
  A_R^{kl}\,\partial_k\partial_lW_R
  =-bR^{2-n}\bigl(A_R^{kl}-\delta^{kl}\bigr)\partial_k\partial_lh .
\]
Then from the first pass the right-hand side is bounded in $C^j$ by $C_jR^{4-3n}\le C_jR^{1-n}$. This implies by the interior estimates $\|W_R\|_{C^j}\le C_jR^{1-n}$ for $1\le |z|\le 2$. Then using $D^jW_R(z)=R^j(D^jw)(Rz)$ this proves \eqref{eq:wdecay}. Both passes use only the smooth exterior ends.

\emph{Step 4: same translation, $b_E=0$.} Here
$a_E,b_E,w_E$ stand for the data in Step~3. $E\in\{P,Q\}$. The linear map
$\CC^n\to P^\perp\oplus Q^\perp,c\mapsto(\pi_{P^\perp}c,\pi_{Q^\perp}c)$
has kernel $P\cap Q=\{0\}$. So it is an isomorphism. For a point $c$
with image $(a_P,a_Q)$ the $E$-end of the translate $T-c$ is the graph over
$E$ of
\[
  x\longmapsto v_E(x+\pi_Ec)-\pi_{E^\perp}c
  =b_E|x|^{2-n}+\widetilde w_E(x),\qquad
  D^j\widetilde w_E(x)=O(|x|^{1-n-j}),
\]
using
\eqref{eq:expansion}, \eqref{eq:wdecay},
$D^j(|x+e|^{2-n}-|x|^{2-n})=O(|x|^{1-n-j})$
for fixed $e$. The regular part of a $\Phi_0$-calibrated cycle is a
Lagrangian one \cite{HL}. And $JE$ is the normal space to a Lagrangian plane
$E$. Since $n\ge3$, the exterior domain $E\setminus B_{R_0}$ is simply connected.
Thus the graph function is $J\nabla f_E$
for some smooth function $f_E$ and
\[
  \nabla f_E=b'|x|^{2-n}+w',\qquad b'=-Jb_E\in E,\qquad
  D^jw'(x)=O(|x|^{1-n-j}).
\]
Because
$\partial_k\partial_lf_E$ is $k,l$-symmetric,
\[
  0=(2-n)|x|^{-n}\bigl(b'_lx_k-b'_kx_l\bigr)+O(|x|^{-n})
  \qquad\text{for all }k,l ,
\]
that is $b'_lx_k-b'_kx_l=O(1)$. Letting $|x|\to\infty$ along coordinate rays gives $b'=0$; here $n\ge3$ is used. So
$D^j\nabla f_E(x)=O(|x|^{1-n-j})$. In particular, $f_E$ converges along
any ray, and the limit is independent of the ray since $f_E$ has oscillation $O(r^{2-n})$
on the sphere of radius $r$. After normalizing the limit to $0$, we have
$f_E(x) = -\int_1^{\infty} \ip{\nabla f_E(tx)}{x}\,dt = O(|x|^{2-n})$, which gives \eqref{eq:enddecay}.
The two graphs are disjoint away from a compact set, since $P$ and $Q$ are transverse, and each is oriented like $E$, since the blow-down of $T$ is $[P]+[Q]$.
\end{proof}

The next lemma is a variant, for the potential $f$, of \cite[Theorem~3.8]{IJO}, where Imagi, Joyce, and Oliveira dos Santos prove the corresponding statement in every dimension $n\ge3$ for asymptotically conical special Lagrangian ends. We use it for $n\ge4$ under the decay \eqref{eq:enddecay} for three derivatives, and include a short self-contained proof in this range.

\begin{lemma}[Analyticity at infinity; after {\cite[Theorem~3.8]{IJO}}]
\label{lem:kelvin}
Let $n\ge4$ and let $f\in C^\infty(\{|x|>R\})$ on $\RR^n$ satisfy the
special Lagrangian equation
\begin{equation}\label{eq:SLf}
  \ImPart\det\nolimits_{\CC}(I+iD^2f)
  =\sum_{m\ge0}(-1)^m\sigma_{2m+1}(D^2f)=0
\end{equation}
and $|\nabla^jf(x)|\le C_j|x|^{2-n-j}$ for $j\le3$, where $\sigma_p$
is the $p$-th elementary symmetric function of the eigenvalues.  Then
the Kelvin transform $F(y)=|y|^{2-n}f(y/|y|^2)$, $0<|y|<R^{-1}$,
extends to a real analytic function on a neighbourhood of $y=0$.
\end{lemma}

\begin{proof}
Write $s=|y|$ and $x=y/s^2$, so that $|x|=s^{-1}$.

\emph{\textup{(1)} Boundedness of $F$ and Lipschitzness of
$\Delta F$.} Hypothesis for $j=0$ says that $|f(x)|\le C_0|x|^{2-n}$. So
$|F|\le C_0$. Kelvin's identity for $\Delta F$:
$\Delta F(y)=s^{-n-2}(\Delta f)(y/s^2)=:G(y)$.
Using~\eqref{eq:SLf} we have $\Delta f=\sum_{m\ge1}(-1)^{m+1}\sigma_{2m+1}(D^2f)$.
It follows that $|\Delta f|\le C|D^2f|^3\le C|x|^{-3n}$ and
$|\nabla\Delta f|\le C|D^2f|^2|D^3f|\le C|x|^{-3n-1}$. Because
$|\partial x/\partial y|\le Cs^{-2}$,
\[
  |G(y)|\le Cs^{2n-2},\qquad|\nabla G(y)|\le Cs^{2n-3}.
\]
Thus $G$ (with $G(0)=0$ extension) is Lipschitz on $B_{2r_1}$
for some $r_1>0$ such that $2r_1<R^{-1}$.

\emph{\textup{(2)} Removable singularity.} Let $w$ stand for the Newtonian potential of $G$ in the ball $B_{2r_1}$. As $G$ is bounded and Lipschitz there, $w$ is bounded, $w\in C^2(B_{2r_1})$, and $\Delta w=G$ \cite[Lemma~4.2]{GT}. Furthermore, $w$ satisfies the second-order H\"older estimates in the ball $B_{r_1}$ \cite[Lemma~4.4]{GT}. The function $F-w$ is bounded and harmonic in the punctured ball $B_{2r_1}\setminus\{0\}$; therefore, using the removable singularity result for bounded harmonic functions which is a particular instance of B\^ocher's theorem, $F-w$ can be extended harmonically to $B_{2r_1}$. This means that $F$ can be extended to a function in $C^2(B_{2r_1})$ satisfying $\Delta F=G$. Thus the interior H\"older estimates for Poisson's equation \cite[Theorem~4.6]{GT} yield that $F\in C^{2,\beta}(\overline{B_{r_1}})$ for any $\beta\in(0,1)$.

\emph{\textup{(3)} The equation is a polynomial.} The matrix
$\partial y_a/\partial x_i$ is $\mathsf b_{ia}(y)=s^2\delta_{ia}-2y_iy_a$.
We define $D_i=\sum_a\mathsf b_{ia}\,\partial/\partial y_a$, hence
$\partial/\partial x_i=D_i$. Now if $f(x)=s^{n-2}F(y)$ we find that $D_i(s^{n-2})= -(n-2)y_is^{n-2}$ and setting $\widetilde D_i=D_i-(n-2)y_i$, we obtain that $(D^2f)(y/s^2)=s^{n-2}H(y)$, where, summing over $a,b$ and writing $F_a=\partial F/\partial y_a$, \begin{align*}
  H_{ij}=\widetilde D_i\widetilde D_jF
  ={}&\mathsf b_{ia}\mathsf b_{jb}F_{ab}
  +\bigl(\mathsf b_{ia}\partial_a\mathsf b_{jb}
    -(n-2)y_j\mathsf b_{ib}-(n-2)y_i\mathsf b_{jb}\bigr)F_b\\
  &+(n-2)\bigl((n-2)y_iy_j-\mathsf b_{ij}\bigr)F .
\end{align*}
The coefficients multiplying $F_{ab}$, $F_b$, and $F$ are homogeneous polynomials in $y$ of degrees $4$, $3$, and $2$, respectively. By the Kelvin identity, $\operatorname{tr}(H)=s^4\Delta F$. Inserting this back into \eqref{eq:SLf} and dividing by $s^{n+2}$ we see the powers of $s$ associated with $\sigma_{2m+1}(H)$ are $(2m+1)(n-2)-(n+2)=2(m(n-2)-2)$ and thus for $0< |y| < 2 r_1$ we get \begin{equation}\label{eq:PhiF}
  \mathcal E(y,F,DF,D^2F):=\Delta F
  +\sum_{m=1}^{\lfloor(n-1)/2\rfloor}(-1)^m
  \Bigl(\sum_ay_a^2\Bigr)^{m(n-2)-2}
  \sigma_{2m+1}\bigl(H(y,F,DF,D^2F)\bigr)=0 .
\end{equation}
As $n \ge 4$ these exponents are all integers $\ge 0$ and hence $\mathcal E$ is a polynomial in all its variables. If however $n=3$, $m=1$, the exponent is $-1$; in this case one needs a further cancellation, as shown in the proof of \cite[Theorem~3.8]{IJO}, but for our purposes this case will not arise.
Since $F\in C^2(B_{2r_1})$, \eqref{eq:PhiF} also holds at $y=0$.

\emph{\textup{(4)} Ellipticity and analyticity.} Since $|H|\le C|y|^2\|F\|_{C^2}$ and $\partial\sigma_{2m+1}(H)/\partial F_{ab}=O(|H|^{2m}|y|^4)$ we see that on the $2$-jet of $F$ we have
\[
  \frac{\partial\mathcal E}{\partial F_{ab}}
  =\delta_{ab}+O(|y|^{2n}),
\]
and $\mathcal E$ is uniformly elliptic on a small ball about $0$.
By the standard bootstrap for non-linear elliptic equations, the $C^{2,\beta}$ solution $F$ is smooth near $0$. A smooth solution of a real analytic non-linear elliptic equation is real analytic \cite[\S5.8]{Mor}.
\end{proof}

\subsubsection*{The rigidity proposition}

\begin{proposition}[Strict-interval calibrated rigidity]
\label{prop:rigidity}
Let $n\ge4$.  Let $T$ be a locally integral $n$-current in $\CC^n$,
with locally finite mass and $\partial T=0$, which is calibrated by
$\Phi_0$, and suppose that for
one sequence $\lambda_i\to\infty$
\[
  (\eta_{\lambda_i})_\#T\to[P_1]+[P_2]\qquad\text{as currents},
\]
where $P_1,P_2$ are oriented $n$-planes through $0$ with
$P_1\cap P_2=\{0\}$.  Then $P_1$ and $P_2$ are calibrated by $\Phi_0$.
Let $k=k(P_1,P_2)$ be the index of Lemma~\ref{lem:index}.  If
$2\le k\le n-2$, then
\[
  T=[P_1+c]+[P_2+c]\qquad\text{for some }c\in\CC^n .
\]
\end{proposition}

\begin{proof}
\emph{Step 0: Normalization.} According to Lemma~\ref{lem:ends}(a), $P_1$ and $P_2$ are calibrated by $\Phi_0$. Set $U$ and $\varphi_1,\ldots,\varphi_n$ as described in Lemma~\ref{lem:index}(a). If needed, a composition with $\mathrm{diag}(1,\dots,1,-1)$ preserves the normal form and one can thus assume $\xi_{P_1}=U e_1\wedge\ldots \wedge U e_n$. As a consequence, $\det(U)=e^{i\theta_0}$ and $U^* \Phi_0=\RePart\Omega$. Replacing $T$ by its pushforward under $U^{-1}$, we may therefore assume
\[
  \theta_0=0,\qquad\alpha:=\Phi_0=\RePart\Omega,\qquad
  P:=P_1=\RR^n,\qquad
  Q:=P_2=\mathrm{diag}(e^{i\varphi_j})\RR^n,
\]
and, by \eqref{eq:xiQ},
\[
  \xi_P=e_1\wedge\dots\wedge e_n,\qquad
  \xi_Q=(-1)^kq_1\wedge\dots\wedge q_n,\qquad
  q_j=\cos\varphi_j\,e_j+\sin\varphi_j\,Je_j .
\]
The order of $\varphi_1,\ldots,\varphi_n$ will not be important in the sequel. By Lemma~\ref{lem:ends}\textup{(b)}, after a translation we may further assume that outside a compact set $T$ is the sum of the multiplicity-one currents associated with the graphs of $v_E=J \nabla f_E$ over $E\setminus B_{R_0}$ for $E\in\{P,Q\}$, satisfying \eqref{eq:enddecay}. In particular,
\begin{equation}\label{eq:vdecay}
  |v_E(x)|\le C|x|^{1-n},\qquad|Dv_E(x)|\le C|x|^{-n}.
\end{equation}

\emph{Step 1: a second calibration.}  Let $x_j,y_j$ be the coordinates
with respect to $e_j,Je_j$, let $E_j=\RR e_j\oplus\RR Je_j$, and let $\sigma,u_1,\dots,u_n$
be as in Lemma~\ref{lem:axes}.  For $S\subset\{1,\dots,n\}$ let $u^\sigma_S$
be the product of the quaternions $u_j$ for $j\in S$ in the order
$\sigma(1),\sigma(2),\dots$, with $u^\sigma_\emptyset=1$; let
$\vartheta^S_j=dy_j$ if $j\in S$ and $\vartheta^S_j=dx_j$ if
$j\notin S$, and put
\begin{equation}\label{eq:eta}
  \eta=\sum_S\RePart(u^\sigma_S)\,
  \vartheta^S_1\wedge\dots\wedge\vartheta^S_n ,
\end{equation}
not to be confused with the dilations $\eta_R$.  This is a torus form with
constant coefficients for the decomposition $\CC^n=E_1\oplus\dots\oplus E_n$, and
for $v_j=a_je_j+b_jJe_j\in E_j$
\[
  \eta(v_1,\dots,v_n)=\RePart\bigl[(a_{\sigma(1)}+b_{\sigma(1)}
  u_{\sigma(1)})\cdots(a_{\sigma(n)}+b_{\sigma(n)}u_{\sigma(n)})\bigr];
\]
the wedge product is taken in the order of the coordinates and the quaternionic product in
the order $\sigma$.  The factors are unit quaternions if $v_j$ are unit
vectors, so $M(\eta)\le1$.  Then by Lemma~\ref{lem:torus} we see $\eta$ is a
closed form of comass at most one.  And $\eta(\xi_P)=1$.  Then
\eqref{eq:product} shows that
\[
  \eta(\xi_Q)=(-1)^k\,\RePart\bigl[q(\varphi_{\sigma(1)},u_{\sigma(1)})
  \cdots q(\varphi_{\sigma(n)},u_{\sigma(n)})\bigr]=1 .
\]
So $\eta$ is a calibration that calibrates $P,Q$.

\emph{Step 2: first variation.}  Given an $n$-form $\psi$ of comass at
most one with constant coefficients, an oriented $n$-plane $E$ with
$\psi(\xi_E)=1$ and oriented orthonormal basis $\tau_1,\dots,\tau_n$,
a \emph{unit} vector $w\perp E$ we have that $t\mapsto\psi((\cos
t\,\tau_1+\sin t\,w)\wedge\tau_2\wedge\dots\wedge\tau_n)$ is the value
of $\psi$ on unit simple $n$-vectors.  This is maximal for $t=0$.
Therefore
$\psi(w\wedge\tau_2\wedge\dots\wedge\tau_n)=0$.  This is true for all
$w\in E^\perp$ by linearity in $w$.  The arbitrariness of the
oriented orthonormal basis implies that $\psi(w\wedge\zeta)=0$ for all
$w\in E^\perp$, $\zeta\in\Lambda^{n-1}E$.  If we use this for $\alpha$
and for $\eta$ and let $\gamma=\alpha-\eta$ and $E\in\{P,Q\}$ then
\begin{equation}\label{eq:gammavanish}
  \gamma(\xi_E)=0,\qquad\gamma(w\wedge\zeta)=0\quad
  \text{for all }w\in E^\perp,\ \zeta\in\Lambda^{n-1}E .
\end{equation}

\emph{Step 3: $T$ is calibrated by $\eta$.} We write $B^E_R=\{x\in E: |x|<R\}$ and for $R>R_0$ define $G_E(x)=x+v_E(x)$ and $h_E(s,x)=x+sv_E(x)$, $s\in [0,1]$, $x\in \partial B^E_R$. \[
  S_R=T-\sum_E(G_E)_\#[E\setminus\overline{B^E_R}],\qquad
  Z_R=S_R-\sum_E(h_E)_\#\bigl([0,1]\times[\partial B^E_R]\bigr)
  -\sum_E[B^E_R] .
\]
For large $R$ the current $S_R$ is the restriction of $T$ to a Borel set; these sets increase with $R$ and exhaust $\CC^n$, and $S_R$ has compact support. We have $\partial S_R=\sum_E (G_E)_\#[\partial B^E_R]$, and by the homotopy formula $\partial Z_R=0$.
Since $\gamma$ has constant coefficients there is an $(n-1)$-form $\varsigma$ on $\CC^n$ such that $\gamma = d\varsigma$. Now we choose $\chi$ to be a smooth function with compact support which is equal to 1 in some neighbourhood of the support of $Z_R$. Then $Z_R(\gamma)=Z_R(d(\chi \varsigma))=\partial Z_R (\chi \varsigma) =0$.
Note that all of the above uses only the definition of the boundary of a current and hence no interior regularity for $T$. It follows from (\ref{eq:gammavanish}) that $[B^E_R] (\gamma)=0$.  For the strip we have $h_E^*\gamma$ in terms of $\partial_s$ and an
orthonormal frame $\tau_1,\dots,\tau_{n-1}$ of the sphere as
$\gamma(v_E,\tau_1+sD_{\tau_1}v_E,\dots,\tau_{n-1}+sD_{\tau_{n-1}}v_E)$
where the part without derivative is zero by \eqref{eq:gammavanish} and
all other terms involve $D_\tau v_E$. This implies using
\eqref{eq:vdecay} that \[
  0\le S_R(\gamma)=\sum_E(h_E)_\#\bigl([0,1]\times[\partial B^E_R]
  \bigr)(\gamma)\le CR^{n-1}\max_E\sup_{\partial B^E_R}|v_E|\,
  \sup_{\partial B^E_R}|Dv_E|\le CR^{-n} ,
\]
as $S_R(\gamma)=\int(1-\ip{\eta}{\vec T})\,d\|S_R\|\ge0$ as
$\ip{\alpha}{\vec T}=1$ and $\eta$ has at most comass one. It follows
from this formula that $R\mapsto S_R(\gamma)$ is non-decreasing.
Consequently $S_R(\gamma)=0$ for large enough $R$ and thus we get
\begin{equation}\label{eq:etacal}
  \ip{\eta}{\vec T}=1\qquad\|T\|\text{-almost everywhere},
\end{equation}
and everywhere on the smooth ends. The comparison of a cycle with its planar ends
via a constant calibration of the cone is the machinery used in
\cite[Theorem~3.5]{JLee} but stated in terms of calibration energy for
cycles regular at infinity.

\emph{Step 4: The $P$-end is flat.} On the $P$-end, define $f=f_P$ and
$H=D^2f(x)$. The tangent $n$-vector
$\Xi_H=\bigwedge_j(e_j+\sum_iH_{ij}Je_i)$ is positively oriented, and
$|\Xi_H|=\sqrt{\det(I+H^2)}=1+\frac12\operatorname{tr}H^2+O(|H|^4)$.
On the vectors $e_j+\sum_iH_{ij}Je_i$, the forms $dx_i$ take the values
$\delta_{ij}$, while the $dy_i$ take the values $H_{ij}$. Therefore
$\vartheta^S_1\wedge\dots\wedge\vartheta^S_n(\Xi_H)$ equals the
principal minor $M_S(H)$ of $H$ of index set $S$, and
\[
  \eta(\Xi_H)=\sum_S\RePart(u^\sigma_S)M_S(H)
  =1-\sum_{i<j}c_{ij}\bigl(H_{ii}H_{jj}-H_{ij}^2\bigr)+O(|H|^3),
  \qquad c_{ij}=\ip{u_i}{u_j},
\]
because $\RePart u_j=0$ and $\RePart(u_iu_j)=-c_{ij}$ for either
ordering of the indices. By \eqref{eq:etacal}, we have $\eta(\Xi_H)=|\Xi_H|$.
Therefore,
\begin{equation}\label{eq:quadratic}
  0=\tfrac12\Bigl|\sum_iH_{ii}u_i\Bigr|^2
  +\sum_{i<j}(1-c_{ij})H_{ij}^2+O(|H|^3) .
\end{equation}
The remainder term is bounded by $C|H|^3$, with a constant uniform
in $x$, since $|H(x)|=|Dv_P(x)|\le C|x|^{-n}\to0$ by
\eqref{eq:vdecay}, after increasing $R_0$ if necessary. Both quadratic terms are non-negative. By Lemma~\ref{lem:axes},
there exists a pair $i_0<j_0$ for which $u_{i_0}\ne u_{j_0}$. Since
then $1-c_{i_0j_0}>0$, we have
\begin{equation}\label{eq:mixed}
  (\partial_{i_0}\partial_{j_0}f)^2\le C|D^2f|^3
  \qquad\text{on }\{|x|>R_0\}.
\end{equation}
The function $f$ satisfies \eqref{eq:SLf}, because its graph is calibrated by $\RePart\Omega$, and it satisfies \eqref{eq:enddecay}; so by Lemma~\ref{lem:kelvin} its Kelvin transform $F$ is real analytic near $0$. If $F\not\equiv0$ near $0$, write
$p_d\ne0$ for the first non-zero homogeneous polynomial
in the Taylor expansion of $F$ at $0$, of some degree $d\ge0$. We then have
\[
  R^{n-2+d}f(Rx)=|x|^{2-n}R^dF\bigl(x/(R|x|^2)\bigr)\longrightarrow
  \hbar(x):=|x|^{2-n-2d}p_d(x)\qquad(R\to\infty)
\]
in $C^\infty_{\rm loc}(\RR^n\setminus\{0\})$, and $\hbar\not\equiv0$
is homogeneous of degree $2-n-d<0$. Substituting $Rx$ into
\eqref{eq:mixed}, multiplying by $R^{2(n+d)}$, and using
the bound $O(R^{-(n+d)})$ on the right side,
we obtain $\partial_{i_0}\partial_{j_0}\hbar=0$
on $\RR^n\setminus\{0\}$.  On each line parallel to the $x_{i_0}$ axis that misses the origin, $\partial_{j_0}\hbar$ is a constant. Since it is homogeneous of degree $1-n-d$, it will be tending to zero at infinity, and therefore we get $\partial_{j_0}\hbar=0$ on these lines and therefore on $\RR^n\setminus\{0\}$. Doing the same for $\hbar$ with respect to the $x_{j_0}$ axis, we see that $\hbar=0$, which is a contradiction. Hence $F=0$ around $0$. Therefore, there exists $R_1$ such that $f=0$ for $\{|x|>R_1\}$. So that by increasing $R_1$ further, the $P$-end of $T$ becomes $[P\setminus \overline{B^P_{R_1}}]$.

\emph{Step 5: separate out $[P]$.} A calibrated current is area
minimizing \cite{HL}. We pre-localize and then use interior
regularity. We slice \cite[\S28]{SiGMT} and for a.e.~$R>0$, $T\llcorner B_R$, having finite mass by the area bound in
Lemma~\ref{lem:ends}\textup{(a)}, is a compactly supported integral
current with boundary
$\partial(T\llcorner B_R)=\langle T,|\cdot|,R\rangle$ lying in
$\partial B_R$, and by calibration, $T\llcorner B_R$ is an area
minimizer in $B_R$. Namely, if $S$ is a compactly supported integral
current with $\partial S=\partial(T\llcorner B_R)$ then $S-T\llcorner
B_R$ is a compactly supported cycle in $\CC^n$ and thus is a boundary.
Then, because $d\alpha=0$, we see that
$\mathbf M(T\llcorner B_R)=(T\llcorner B_R)(\alpha)=S(\alpha)\le\mathbf M(S)$.
Now, using the Almgren regularity theorem in the version of De~Lellis
and Spadaro \cite[Theorem~0.3]{DLS}, the interior singular set of
$T\llcorner B_R$ in $B_R$ is of Hausdorff dimension $\le n-2$. And
this singular set is $\operatorname{sing}T\cap B_R$.  By exhausting $\CC^n$ by the balls $B_R$, it follows that $\mathcal S=\operatorname{sing}T$ is closed and has Hausdorff dimension $\le n-2$. Near every point of $\operatorname{reg}T=\operatorname{spt}T\setminus\mathcal S$, the support is a smooth embedded minimal submanifold $N$, which is real analytic, being locally a graph solving the minimal surface system \cite[\S6.7]{Mor}, and $T=m[N]$ locally with an integer $m$ by the constancy theorem \cite[\S26]{SiGMT}. Let $M_0$ be the component of $\operatorname{reg}T$ that contains $P\setminus\overline{B^P_{R_1}}$. The linear functions vanishing on $P$ restrict to real analytic functions on $M_0$ and vanish on an open subset, so $M_0\subset P$, and $M_0$ is open in $P$. The open set $O:=P\setminus\mathcal S$ is connected: since $\cH^{n-1}(\mathcal S\cap P)=0$, for $x,x'\in O$ the orthogonal projection of $\mathcal S\cap P$ onto a hyperplane of $P$ orthogonal to $x'-x$ is $\cH^{n-1}$-null, so some segment parallel to $[x,x']$ with endpoints in small balls around $x$ and $x'$ misses $\mathcal S$.
Finally $M_0$ is closed in $O$: a limit point $x\in O$ of $M_0$ is in
$\operatorname{spt}T\setminus\mathcal S$ so near $x$ the support is a
connected embedded submanifold that intersects $M_0$, so is in $M_0$.
Thus $M_0=P\setminus\mathcal S$.
$M_0$ is a connected manifold that has locally constant multiplicity,
and it is multiplicity 1 with the orientation $\xi_P$ at the end.
Since $\|T\|(\mathcal S)=0$ for $\cH^n(\mathcal S)=0$,
\[
  T\llcorner P=[P],\qquad T':=T-[P]=T\llcorner(\CC^n\setminus P).
\]
$T'$ is an integral cycle because $\partial T'=\partial T-\partial[P]=0$.
It is $\alpha$-calibrated because $T'$ is the restriction of $T$ to the
Borel set $\CC^n\setminus P$.
In particular, $|T'|$ is a stationary integral varifold.
Since $T\llcorner P=[P]$ we have the measure equality
\[
  \|T'\|=\|T\|\llcorner(\CC^n\setminus P)=\|T\|-\cH^n\llcorner P .
\]
Let $x\in\CC^n$.
For $r>\operatorname{dist}(x,P)$, $P\cap B_r(x)$ is an $n$-ball of radius
$(r^2-\operatorname{dist}(x,P)^2)^{1/2}$, thus $r^{-n}\cH^n(P\cap B_r(x))\to\omega_n$
and Lemma~\ref{lem:ends}\textup{(a)} for $T$, whose blow-down is $[P]+[Q]$,
gives $r^{-n}\|T\|(B_r(x))\to2\omega_n$.
Thus
\[
  r^{-n}\|T'\|(B_r(x))
  =r^{-n}\|T\|(B_r(x))-r^{-n}\cH^n(P\cap B_r(x))
  \longrightarrow2\omega_n-\omega_n=\omega_n\qquad(r\to\infty).
\]
Also $(\eta_\lambda)_\#[P]=[P]$ so
$(\eta_{\lambda_i})_\#T'=(\eta_{\lambda_i})_\#T-[P]\to[Q]$.
In particular $T'\ne0$.
Let $x_0\in\operatorname{spt}T'$.  Density of $|T'|$ at $x_0$ is no less than one. According to the monotonicity formula \cite[\S17]{SiGMT}, the quotient $r^{-n}\|T'\|(B_r(x_0))$ is non-decreasing with respect to $r$, not less than $\omega_n$ for each $r$ and tends to $\omega_n$ as $r\to+\infty$. It follows that this quotient is constant, the density at $x_0$ is one and $|T'|$ is a cone with vertex $x_0$ \cite[\S19]{SiGMT}. Applying Allard's regularity theorem \cite{Al} yields the smoothness of $|T'|$ near $x_0$. Since a cone that is smooth at its vertex equals its tangent plane there, we conclude that $|T'|=|L+x_0|$ for an $n$-dimensional plane $L$ through the origin, with multiplicity one. Now the constancy theorem \cite[\S26]{SiGMT} implies that $T'=\pm[L+x_0]$ with some orientation of $L$, which entails that $(\eta_{\lambda_i})_\#T'=\pm[L+x_0/\lambda_i]\to\pm[L]$. Comparing this with the oriented blow-down $[Q]$ shows that $L=Q$ with orientation $\xi_Q$ and, thus, $T'=[Q+x_0]$. As $P\cap Q=\{0\}$ and $\dim P+\dim Q=2n$, we get $\CC^n=P\oplus Q$, so $P$ and $Q+x_0$ meet in exactly one point $c$; then $P=P+c$ and $Q+x_0=Q+c$, and $T=[P+c]+[Q+c]$. Undoing the normalizations of Step~0 proves the proposition.
\end{proof}

\begin{remark}[Scope]\label{rem:scope}
Proposition~\ref{prop:rigidity} refers to cycles calibrated by $\Phi_0$, where the phases of the two planes are the same with respect to the given complex structure. The conclusion of this proposition applies only when $2 \le k \le n-2$. By Lemma~\ref{lem:angles}\textup{(ii)}, these are precisely the equal-phase pairs for which the Lawlor--Nance angle criterion \cite{Na,La} gives the strict inequality $\theta_n < \theta_1 +\cdots+\theta_{n-1}$. When $k \in \{1, n-1\}$ equality holds, for instance when $\varphi_1=\cdots=\varphi_n = \pi/n$ and $k=1$. The classification of general stationary integral cycles asymptotic to a pair satisfying the strict inequality is a different problem, announced by Li and Wang in the introduction of \cite{LiWa} for forthcoming work.
The ingredients of the proof belong to others: the torus forms \eqref{eq:eta} are of the type introduced by Morgan and used by Nance \cite{Na}, the expansion for ends and the comparison in Step~3 are by J.~Lee \cite{JLee}, and analyticity at infinity is by Imagi, Joyce, and Oliveira dos Santos \cite{IJO}. Here we add the fact that for
$2\le k\le n-2$ we can take the axes of Lemma~\ref{lem:axes} to have
a corner and we detect the second calibration by a mixed second
derivative of the end potential.
\end{remark}

\subsection{Compactness of Lawlor necks and proof of the Main Theorem}
\label{ss:mainproof}

With Section~\ref{ss:lawlor} notation (following
\cite{La,HL,Jo15,IJO}) in $\CC^n$, given $a\in(0,\infty)^n$ set
\[
  P_a(s)=\frac{\prod_m(1+a_ms^2)-1}{s^2}
  =\sum_{l=1}^n\sigma_l(a)\,s^{2l-2},\qquad
  h_m(a,s)=\frac{a_m}{(1+a_ms^2)\sqrt{P_a(s)}},
\]
where $\sigma_l$ is the $l$-th elementary symmetric function,
set $\psi_m(y)=\int_{-\infty}^yh_m(a,s)\,ds$
and $\phi_m(a)=\psi_m(+\infty)$. Set
\[
  X_a(y,\omega)=\bigl(e^{i\psi_m(y)}\sqrt{a_m^{-1}+y^2}\;\omega_m
  \bigr)_{m=1}^n,\qquad(y,\omega)\in\RR\times S^{n-1}.
\]
Then $X_a$ is a proper embedding with image $N_a$, a special Lagrangian
asymptotic to
$\RR^n\cup\mathrm{diag}(e^{i\phi_m(a)})\RR^n$, with
$\sum_m\phi_m(a)=\pi$; see \cite[Example~3.9]{IJO}.
A \emph{Lawlor neck asymptotic to a pair $W$} is a set $U(N_a)+c$ where
$U$ is unitary, $c\in\CC^n$, and $U$ maps the asymptotic pair
of $N_a$ onto $W$.

This definition treats the two ends symmetrically, and it covers both endpoint indices.
Indeed, assume that the normal form for the transverse pair of equal phase $(P,Q)$ is $P=U\RR^n$, $Q=UD_\varphi\RR^n$ where $D_\varphi=\mathrm{diag}(e^{i\varphi_m})$, according to Lemma~\ref{lem:index}\textup{(a)}.
According to \cite[Example~3.9]{IJO} there is a one-to-one correspondence between the parameters $a\in(0,\infty)^n$ and the angle data of the form $(\phi_1,\dots,\phi_n,A)$, $\phi_m\in(0,\pi)$, $\sum_m\phi_m=\pi$, and $A>0$ given by the formula $A=\int_\RR ds/(2\sqrt{P_a(s)})$. In other words, any such collection of angles is obtained. If $k(P,Q)=1$, take $a$ for which $\phi_m(a)=\varphi_m$ and see that $U(N_a)$ is a Lawlor neck asymptotic to $P\cup Q$. If $k(P,Q)=n-1$, let $\varphi_m'=\pi-\varphi_m$, $\sum_m\varphi_m'=\pi$ and take $a$ for which $\phi_m(a)=\varphi_m'$. The unitary matrix $D_\varphi$ satisfies the following property:
\[
  D_\varphi\RR^n=U^{-1}Q,\qquad
  D_\varphi D_{\varphi'}\RR^n=(-1)\RR^n=U^{-1}P ,
\]
Thus, $UD_\varphi(N_a)$ is a Lawlor neck asymptotic to $P\cup Q$, the first end in the normal form being mapped to $Q$ and the second to $P$. Hence the case $k=n-1$ reduces to the case $k=1$ by reversing the two ends, as in \cite[Example~3.9]{IJO}, and no complex conjugation is needed.  Conversely, if a Lawlor neck $U'(N_a)+c$ approaches $P\cup Q$ asymptotically, then one of the ordered pairs $(P,Q)$ or $(Q,P)$ has angles $\phi_m(a)$ summing up to $\pi$, so from Lemma~\ref{lem:index}\textup{(a)}, we have that $k(P,Q)\in \{1,n-1\}$.
Therefore, Lawlor necks approaching an equal-phase pair asymptotically occur if and only if the index is equal to $1$ or $n-1$, and the lemma below requires no distinction of the two cases.

\begin{lemma}[Compactness of Lawlor necks]\label{lem:neckcompact}
Let $n\ge3$, let $W^j\to W_0$ be pairs of Lagrangian planes through
$0$ in $\CC^n$ with $W_0$ transverse, and let $N^j$ be Lawlor necks
asymptotic to $W^j$.  Then there are $s_j>0$, $c_j\in\CC^n$ and a
subsequence such that $s_j(N^j-c_j)$ converges locally smoothly to a
Lawlor neck asymptotic to $W_0$.
\end{lemma}

\begin{proof}
\emph{Scaling.} Let $\lambda>0$, then $\lambda N_a=N_{a/\lambda^2}$.
Actually, letting $a'=a/\lambda^2$ and $s'=\lambda s$, one finds that
$1+a'_m s'^2=1+a_m s^2$ and $P_{a'}(s')=\lambda^{-2} P_a(s)$. It follows
that $h_m(a',s')\,ds'=h_m(a,s)\, ds$ and
$\lambda X_a(y,\omega)=X_{a'}(\lambda y,\omega)$. In particular,
$\phi_m(a/\lambda^2)=\phi_m(a)$.

\emph{Normalization.} We write $N^j=U_j(N_{a^j})+c_j$, with $U_j$
unitary, and set $s_j=\bigl(\max_m a^j_m\bigr)^{1/2}$ and
$\tilde a^j=a^j/s_j^2$. Therefore
\[
  s_j(N^j-c_j)=U_j(N_{\tilde a^j}),\qquad\max_m\tilde a^j_m=1 .
\]
Here the maps $U_j$ are unitary independently of whether one end or the
other of the model $N_{a^j}$ is taken into one or the other plane of
$W^j$; this is the only place where the order of the ends could enter the argument, and it does not.

\emph{Bounds.} All elementary symmetric functions of $a$ are positive, so
\[
  P_a(s)\ \ge\ \sigma_1(a)\ \ge\ \max_ma_m .
\]
It follows that if $\max_m a_m=1$, then $P_a\ge1$ and
\begin{equation}\label{eq:phibound}
  \phi_m(a)\le\int_{\RR}\frac{a_m\,ds}{1+a_ms^2}=\pi\sqrt{a_m} .
\end{equation}
For a pair $(V,V')$ of $n$-planes in $\CC^n$, let $\measuredangle(V,V')\in[0,\frac\pi2]$ be the smallest angle
between a line in $V$ and a line in $V'$. The function $\measuredangle (V,V')$ is
continuous, symmetric, invariant under orthogonal transformations, and it is
positive for transverse $V$ and $V'$. If $V=\RR^n$ and
$V'=\mathrm{diag}(e^{i\phi_m})\RR^n$ with $\phi_m\in(0,\pi)$, then the
lines spanned by $e_m$ and $e^{i\phi_m} e_m$ yield that
$\measuredangle(V,V')\le\min\{\phi_m,\pi-\phi_m\}\le\phi_m$.
Since the map $U_j$ sends the asymptotic planes of $N_{\tilde a^j}$ to
the planes of $W^j\to W_0$, while $W_0$ is transverse, there exist
$\beta_*>0$ such that $\phi_m(\tilde a^j)\ge\beta_*$ for all $m$ and for
all sufficiently large $j$. By \eqref{eq:phibound},
\[
  (\beta_*/\pi)^2\le\tilde a^j_m\le1 .
\]

\emph{Convergence.} Consider a subsequence such that $\tilde a^j\to a$ and $U_j\to U$. The functions $h_m$ are smooth on $(0,\infty)^n\times \RR$ as $P_a$ is a positive polynomial in $s^2$ with coefficients being polynomials in $a$. Furthermore, $0<h_m(a,s)\le (1+(\beta_*/\pi)^2s^2)^{-1}$ for $a$ belonging to the compact set above. Hence by the dominated convergence theorem, we obtain $\int_\RR|h_m(\tilde a^j,s)-h_m(a,s)|\,ds\to0$. Therefore, the functions $\psi_m$ converge uniformly on $\RR$, and $\phi_m(\tilde a^j)\to \phi_m(a)$. The derivatives of $\psi_m$ in $y$, i.e., the derivatives of $h_m$, are locally uniformly convergent. This implies the local smooth convergence of $U_jX_{\tilde a^j}\to UX_a$. The property $|X_a(y,\omega)|^2=\sum_m(a_m^{-1}+y^2)\omega_m^2\ge y^2$ ensures that the preimage of $B_\varrho$ under each of these maps lies in $[-\varrho,\varrho]\times S^{n-1}$. In particular, since $X_a$ is an embedding, $U_j(N_{\tilde a^j})$ converges locally smoothly to $U(N_a)$. Lastly, $U_j$ maps $\RR^n\cup\mathrm{diag}(e^{i\phi_m(\tilde a^j)})\RR^n$ onto $W^j$; hence, in the limit, $U$ maps the asymptotic pair of $N_a$ onto $W_0$.
\end{proof}

We now prove part~\textup{(a)} of the Main Theorem. The planes
$P_1,P_2$ of $W_0$ carry the real angle $\theta_0$, so with the
orientations given by $\Phi_0$ they are calibrated by $\Phi_0$, and
the index $k(P_1,P_2)$ of Lemma~\ref{lem:index} is defined.

\begin{proposition}[The index of $W_0$]\label{prop:endpoint}
Assume \textup{(S1)--(S4)}.  Then $k(P_1,P_2)\in\{1,n-1\}$.  In
particular the characterizing angles of $W_0$ satisfy
$\theta_n=\theta_1+\dots+\theta_{n-1}$
\textup{(}Lemma~\ref{lem:angles}\textup{)}, and there are Lawlor necks
asymptotic to $W_0$.
\end{proposition}

\begin{proof}
In the case $n=3$, the claim follows immediately. For $n\ge 4$, we take $k=k(P_1,P_2)$ and suppose $2\le k\le n-2$. Here, it is still not known whether hypothesis \textup{(N)} is satisfied, and we derive a contradiction in each of the following two cases. Note that the absence of Lawlor necks asymptotic to $W_0$ does not decide \textup{(N)}, since a good blow-up sequence is not known in advance to converge to a neck.

\emph{Case 1: hypothesis \textup{(N)} does not hold.} Then there is a good blow-up sequence, and we denote its limit by $T$. According to Proposition~\ref{prop:compactness}, $T$ is an integral cycle, calibrated by $\Phi_0$ and satisfying the area bound. Additionally, Definition~\ref{def:good} entails that $(\eta_R)_\#|T|\to |P_1|+|P_2|$ as $R\to\infty$, and $T$ is not a translate of $W_0$. Finally, Lemma~\ref{lem:asymptotics}\textup{(a)} yields $(\eta_R)_\# T \to [P_1] + [P_2]$ with orientations coming from $\Phi_0$. Since $2\le k\le n-2$, Proposition~\ref{prop:rigidity} gives $T=[P_1+c]+[P_2+c]$ for some $c\in\CC^n$. It follows that $|T|=|P_1+c|+|P_2+c|$, hence $T$ is a translate of $W_0$; this contradicts our assumption.

\emph{Case 2: \textup{(N)} holds.} Hence all results from Sections~\ref{sec:slice}--\ref{sec:centres} hold true. By Lemma~\ref{lem:index}(b), we conclude that there is some $\epsilon_3>0$ so that for any pair $P\cup Q\in\cW$ of planes calibrated by $\Phi_0$ and satisfying $d(P\cup Q,W_0)\le\epsilon_3$, labelled so that $P$ is close to $P_1$ and $Q$ is close to $P_2$, we have $k(P,Q)=k$. Then let $\epsilon\in(0,\epsilon_1]$, where $C\epsilon^2\le\epsilon_3$ and $\epsilon_1,C$ are the constants from Lemma~\ref{lem:asymptotics}(b). Let $\delta=\delta(\epsilon/2)$; we pick $\kappa\in(0,\delta)$ and normalize the flow as in Section~\ref{sec:centres}. Proposition~\ref{prop:limits}, applied to the normalized flow with $\tau_i=i$, gives a cycle $T^\kappa$ calibrated by $\Phi_0$, satisfying the area bound and properties \textup{(1)--(3)} stated there.  By
Proposition~\ref{prop:limits}(2) and
Lemma~\ref{lem:asymptotics}\textup{(b)}, there exists a unique tangent
cone at infinity of $T^\kappa$, given by $W_{T^\kappa}=P\cup Q\in\cW$
with $d(W_{T^\kappa},W_0)\le C\epsilon^2\le\epsilon_3$.
Lemma~\ref{lem:asymptotics}\textup{(a)} tells us that the blow-downs
of $T^\kappa$ tend to $[P]+[Q]$ as currents. Here, the planes are
calibrated by $\Phi_0$. The sum of $\varphi_j$ is continuous on
transverse pairs and discrete (i.e., values from $\pi\ZZ$) on pairs of
the same phase. Hence, for our choice of $\epsilon_3$,
\[
  k(P,Q)=k,\qquad\text{and in either order}\qquad
  k(W_{T^\kappa})\in\{k,n-k\}\subset[2,n-2].
\] Proposition~\ref{prop:rigidity} implies that
$T^\kappa=[P+c]+[Q+c]$ for some $c\in\CC^n$. Therefore,
$\Theta(T^\kappa,c,1)=2$ and hence
$\sup_x\Theta(T^\kappa,x,1)=2>2-\kappa$ which is a contradiction to
Proposition~\ref{prop:limits}(3).

In any event, the supposition $2\le k \le n-2$ is contradictory. Therefore, $k \in \{1,n-1\}$. The statement about the angles follows from Lemma~\ref{lem:angles}, while the existence of necks was shown before Lemma~\ref{lem:neckcompact}.
\end{proof}

\begin{proposition}[Existence of a good blow-up]\label{prop:good}
Assume \textup{(S1)--(S4)}.  Then hypothesis \textup{(N)} is false.
\end{proposition}

\begin{proof}
Now suppose (N) so that Sections~\ref{sec:slice}--\ref{sec:centres} can be used. Let $\epsilon_j\to 0$, $\epsilon_j\le\epsilon_1$. Set $\delta_j=\delta(\epsilon_j/2)$. Let $\kappa_j\in(0,\delta_j)$. Normalize the flow of each $j$ by the scale $R_{0,j}$ in Section~\ref{sec:centres}. By Proposition~\ref{prop:limits} (with $\tau_i=i$) we obtain a limit $T^j=T^{\kappa_j}$. Let the rescaled normalized flow $\hat L_t=R_{0,j}^{-1}L_{R_{0,j}^2t}$ be sliced at $\hat r^{-1}(\hat L_{\hat t}-\hat y)$. We obtain $r^{-1}(L_t-y)$ where $t=R_{0,j}^2\hat t$, $y=R_{0,j}\hat y$, $r=R_{0,j}\hat r$. Then $r/\sqrt{-t}=\hat r/\sqrt{-\hat t}$. For each $j$, there are $(y_{i,j},t_{i,j})\to(0,0)$ and $r_{i,j}\to0$ as $i\to\infty$ such that
\begin{equation}\label{eq:Tk}
  E_{i,j}:=r_{i,j}^{-1}(L_{t_{i,j}}-y_{i,j})\to T^j,\qquad
  \frac{r_{i,j}}{\sqrt{-t_{i,j}}}\to0\qquad(i\to\infty),
\end{equation}
as currents and as varifolds. From now on we use centres, times and scales in these coordinates. The cycle $T^j$ is calibrated by $\Phi_0$. It has the bound \eqref{eq:C0} on the area, with the same $C_0$, it has properties \textup{(1)--(3)} in Proposition~\ref{prop:limits} with $\epsilon_j$, $\kappa_j$.

\emph{Step 1: each $T^j$ is a Lawlor neck.}  Proposition~\ref{prop:limits}(2) and
Lemma~\ref{lem:asymptotics}\textup{(b)} imply that $T^j$ has a unique
tangent cone at infinity, $W^j=P^j\cup Q^j\in\cW$, such that
$d(W^j,W_0)\le C\epsilon_j^2$.  By Lemma~\ref{lem:asymptotics}\textup{(a)},
the blow-downs of $T^j$ converge to $[P^j]+[Q^j]$ as currents
and to $|P^j|+|Q^j|$ as varifolds, where the transverse
planes $P^j,Q^j$ are oriented and calibrated by $\Phi_0$.  Now
Proposition~\ref{prop:endpoint} shows that $k(W_0)\in\{1,n-1\}$.  The
pairs $W^j$ converge to $W_0$; by Lemma~\ref{lem:index}\textup{(b)},
that is, by the continuity of the sum of the angles and the discreteness of $\pi\ZZ$,
discarding finitely many $j$ gives
\[
  k(W^j)=k(W_0)\in\{1,n-1\}\qquad\text{for all }j,
\]
with the same labelling of the planes as in $W_0$.  If the order is
reversed, the $k$ is replaced by $n-k$.  The set $\{1,n-1\}$ is the same.  Lemma~\ref{lem:angles} states that for all pairs $W^j$ the
characterizing angles satisfy $\theta_n=\theta_1+\dots+\theta_{n-1}$.  The
facts that $T^j$ is a stationary integral cycle and satisfies the above
two statements about asymptotics imply that Theorem~\ref{thm:LiWang}
(\cite[Theorem~1.1]{LiWa}) holds for all $T^j$.  Thus $T^j$ is a
translate either of $[P^j]+[Q^j]$, or of a Lawlor neck asymptotic to
$W^j$.  If it were the former, it would have vertex $c$, and we would
have $\Theta(T^j,c,1)=2$.  But this contradicts
Proposition~\ref{prop:limits}(3).  Therefore $|T^j|=|N^j|$, where $N^j$
is a Lawlor neck asymptotic to $W^j$ (see Section~\ref{ss:lawlor}), and $T^j$ is
the current of $N^j$ with $\Phi_0$ orientation.

\emph{Step 2: compactness in $j$.} Since $W^j\to W_0$, Lemma~\ref{lem:neckcompact} gives $s_j>0$, $c_j\in\CC^n$, and a subsequence, not relabelled, such that $s_j(N^j-c_j)$ converges locally smoothly to a Lawlor neck $N$ asymptotic to $W_0$. The cycles $\hat
T^j=s_j(T^j-c_j)$ are calibrated by $\Phi_0$, so $N$ is
calibrated by $\Phi_0$ for the limiting orientation, and $\hat T^j\to[N]$ as
currents and $|\hat T^j|\to |N|$ as varifolds.

\emph{Step 3: the diagonal sequence.} The two weak convergences are metrized as follows. Let $(\beta_l)$ be a sequence of smooth, compactly supported $n$-forms on $\CC^n$, and let $(g_l)$ be a sequence of compactly supported continuous functions on $\CC^n\times\mathrm{Gr}(n,2n)$, such that any compactly supported continuous $n$-form, respectively function, can be uniformly approximated up to any precision by an element from the appropriate sequence whose support is contained in a fixed compact subset. For pairs $(S,V)$ and $(S',V')$ of integral currents and integral varifolds, we put
\[
  \mathbf d\bigl((S,V),(S',V')\bigr)=\sum_{l\ge1}2^{-l}\min\bigl\{1,
  |S(\beta_l)-S'(\beta_l)|\bigr\}+\sum_{l\ge1}2^{-l}\min\bigl\{1,
  |V(g_l)-V'(g_l)|\bigr\} .
\]
We identify a slice $L$ of the rescaled flow with the pair $([L],|L|)$ and a calibrated cycle $T$ with $(T,|T|)$. On families with locally uniformly bounded mass, in particular on all pairs satisfying the area bound with constant $C_0$, $\mathbf d$-convergence is equivalent to simultaneous convergence as currents and as varifolds. Below we use only this fact and the triangle inequality. For any fixed $j$, we define
\[
  z_{i,j}=y_{i,j}+r_{i,j}c_j,\qquad
  \hat E_{i,j}=s_j(E_{i,j}-c_j)
  =\Bigl(\frac{r_{i,j}}{s_j}\Bigr)^{-1}(L_{t_{i,j}}-z_{i,j}).
\]
According to \eqref{eq:Tk}, as $i\to\infty$ we have $\hat E_{i,j}\to\hat T^j$ as currents and as varifolds, $z_{i,j}\to0$, and $r_{i,j}/(s_j\sqrt{-t_{i,j}})\to0$. Choose $i=i(j)$ so large that
\[
  \mathbf d\bigl(\hat E_{i,j},\hat T^j\bigr)<\frac1j,\qquad
  |t_{i,j}|+|z_{i,j}|<\frac1j,\qquad
  \frac{r_{i,j}}{s_j\sqrt{-t_{i,j}}}<\frac1j ,
\]
and put $z_j=z_{i(j),j}$, $t_j=t_{i(j),j}$, and $\varrho_j=r_{i(j),j}/s_j$. Therefore, $(z_j,t_j)\to(0,0)$, $\varrho_j<\sqrt{-t_j}$, $\varrho_j\to0$, and by Step~2,
\[
  \varrho_j^{-1}(L_{t_j}-z_j)\to N
\]
both as currents and as varifolds. By Proposition~\ref{prop:compactness}, applied to the triples $(z_j,t_j,\varrho_j)$ with $A=0$, a subsequence converges in the sense of that proposition, and its limit is $[N]$. The Lawlor neck $N$ has tangent cone $W_0$ at infinity with multiplicity one, and is not a translate of $W_0$ since $N$ is a connected smooth embedded submanifold. Consequently, $(z_j, t_j, \varrho_j)$ is a good blow-up sequence in the sense of Definition~\ref{def:good}, which contradicts \textup{(N)}.
\end{proof}

\begin{lemma}[Type II upgrade]\label{lem:typeII}
Let $(x_i,t_i,r_i)$ be a good blow-up sequence with limit $T$.  Then
there are $t_i'\le t_i$ with $t_i'\to0$ and
$r_i/\sqrt{-t_i'}\to0$ such that, after passing to a subsequence,
$(x_i,t_i',r_i)$ is a good blow-up sequence with the same limit $T$.
\end{lemma}

\begin{proof}
Given an integer $A\ge 1$, set $t_i^A:=t_i-Ar_i^2$. Because $r_i<\sqrt{-t_i}$,
\[
  t_i^A+(A+1)r_i^2=t_i+r_i^2\le0,\qquad
  \frac{r_i}{\sqrt{-t_i^A}}\le(A+1)^{-1/2} .
\]
So Proposition~\ref{prop:compactness} applies, with $A=0$ there, to the triples $(x_i,t_i^A,\sqrt{A+1}\,r_i)$, whose flows are
\[
  \cL^i_t=\bigl(\sqrt{A+1}\,r_i\bigr)^{-1}
     \bigl(L_{t_i^A+(A+1)r_i^2(t+1)}-x_i\bigr),\qquad t\in[-1,0).
\]
The slice at $t=-1$ is at time $t_i^A$, and the slice at $t=-1/(A+1)$ is at time $t_i$. For any subsequence there is a sub-subsequence such that the slices converge to the single cycle $T'$ for every $t$. The slice at $t=-1/(A+1)$ is
$(A+1)^{-1/2}\,r_i^{-1}(L_{t_i}-x_i)$, which converges to
$(\eta_{\sqrt{A+1}})_\#T$. Hence, for any such subsequence,
$T'=(\eta_{\sqrt{A+1}})_\#T$. The slice at $t=-1$ is
$(A+1)^{-1/2}\,r_i^{-1}(L_{t_i^A}-x_i)$, and by removing the scaling factor of $\sqrt{A+1}$, we see that
\[
  r_i^{-1}(L_{t_i^A}-x_i)\to T\qquad(i\to\infty)
\]
as currents and as varifolds on the whole sequence.

As in the proof of Prop.~\ref{prop:good}, take $\mathbf d$. Find $i_1<i_2<\ldots$ such that for $i\ge i_A$,
\[
  \mathbf d\bigl(r_i^{-1}(L_{t_i^A}-x_i),T\bigr)<\frac1A,\qquad
  Ar_i^2<\frac1A ,
\]
and let $A(i)=A$ for $i_A\le i<i_{A+1}$ and $t_i'=t_i-A(i)r_i^2$. Thus $A(i)\to\infty$, $t_i'\to0$, $r_i/\sqrt{-t_i'}\le(A(i)+1)^{-1/2}\to0$, and $r_i^{-1}(L_{t_i'}-x_i)\to T$ in both the current and the varifold sense. By Proposition~\ref{prop:compactness}, a subsequence of $(x_i,t_i',r_i)$ converges in the sense of the proposition, necessarily to $T$. Since $T$ has $W_0$ as tangent cone at infinity with multiplicity one and is not a translate of $W_0$, this is a good blow-up sequence.
\end{proof}

\begin{proof}[Proof of the Main Theorem]
Assume \textup{(S1)--(S4)}.

\emph{Part~\textup{(a)}: the index.} By Proposition~\ref{prop:endpoint}, the index of $W_0$ lies in $\{1,n-1\}$, whether or not \textup{(N)} holds. If \textup{(N)} does not hold, a good blow-up sequence with $2\le k\le n-2$ gives a non-planar calibrated limit asymptotic to $W_0$, which contradicts Proposition~\ref{prop:rigidity}. If $2\le k\le n-2$ and \textup{(N)} holds, Proposition~\ref{prop:rigidity} forces the limits $T^\kappa$ of Case~2 of Proposition~\ref{prop:endpoint} to be translates of pairs of planes, which contradicts the density gap in Proposition~\ref{prop:limits}(3).

\emph{Part (b): the Lawlor neck}. Using Prop~\ref{prop:good} we know there exists a good blow-up sequence $(x_m, t_m, r_m)$. By Lemma~\ref{lem:typeII} we may assume
\[
  \frac{r_m}{\sqrt{-t_m}}\to0 .
\]
Let the limit be $T$.

\emph{The limit is a Lawlor neck.} By Proposition~\ref{prop:compactness}, $T$ is an integral cycle calibrated by $\Phi_0$, $|T|$ is stationary and the area bound holds. By Definition~\ref{def:good}, $(\eta_R)_\#|T|\to |P_1|+|P_2|$ as $R\to\infty$. Using Lemma~\ref{lem:asymptotics}(a), one sees that both planes $P_1,P_2$, oriented by $\Phi_0$, are calibrated by $\Phi_0$ and the blow-down converges as currents,
\[
  (\eta_R)_\#T\to[P_1]+[P_2],\qquad(\eta_R)_\#|T|\to|P_1|+|P_2| .
\]
Using part~\textup{(a)}, one has $k(P_1,P_2)\in \{1,n-1\}$ and hence $\theta_n = \theta_1 +\ldots+ \theta_{n-1}$ by Lemma~\ref{lem:angles}. Therefore, using Li--Wang's Theorem~\ref{thm:LiWang}, it follows that $T$ must be a translate of $[P_1] + [P_2]$ or a Lawlor neck asymptotic to $W_0$. The first alternative is excluded by Definition~\ref{def:good}, since the limit of a good blow-up sequence is not a translate of $W_0$. Thus $|T|=|N_{\infty}|$ for a Lawlor neck $N_{\infty}$ asymptotic to $W_0$ (see Section~\ref{ss:lawlor}), which is a smooth embedded special Lagrangian submanifold diffeomorphic to $S^{n-1}\times \RR$, see \cite{La,HL,Jo15}.

{\emph{Smooth convergence.}}  Use Proposition~\ref{prop:compactness} for
$A=1$ for the triples $(x_m,t_m-r_m^2,r_m)$, where $(t_m-r_m^2)+2r_m^2\le0$.
The flows are $\cL^m_t=r_m^{-1}(L_{t_m+r_m^2t}-x_m)$, $t\in[-1,1)$, and
the $t=0$ slice is $r_m^{-1}(L_{t_m}-x_m)$.  Up to subsequence the flows
converge to a static limit. This has to be equal to $T$, due to the
$t=0$ slice. The limit is smooth and embedded with multiplicity one on all of
$\CC^n$, and $t=0$ is an interior time. Proposition~\ref{prop:compactness}(4),
which rests on White's theorem \cite{Wh}, implies that for every compact
$K\subset\CC^n$ and every $l$, the full preimage of a neighbourhood
of $K$ under $r_m^{-1}(L_{t_m}-x_m)$ is, for large $m$, a normal
graph over an open subset of $N_\infty$ whose $C^l$ norm tends to zero.

\emph{Conclusion.}  Set $z_m=x_m$ and $\Lambda_m=r_m^{-1}$, and pass to a
subsequence along which $t_m$ increases.  Then $z_m\to0$,
$t_m\uparrow0$, $\Lambda_m\to\infty$,
\[
  \Lambda_m\sqrt{-t_m}=\frac{\sqrt{-t_m}}{r_m}\longrightarrow\infty ,
\]
and $\Lambda_m(L_{t_m}-z_m)$ converges locally smoothly, with multiplicity one,
to the Lawlor neck $N_\infty$, whose asymptotic cone is $W_0$.
Finally, $N_\infty$ is connected and asymptotic to two distinct planes,
so it is not totally geodesic; pick $p\in N_\infty$ with
$|A_{N_\infty}|(p)=a_*>0$.  Due to the smooth convergence we have for large
$m$ that $\sup_{L_{t_m}}|A|\ge\frac12a_*\Lambda_m$, so that
\[
  \sqrt{-t_m}\,\sup_{L_{t_m}}|A|\ \ge\ \tfrac12a_*\,\Lambda_m\sqrt{-t_m}
  \longrightarrow\infty .
\]
Hence $\sqrt{-t}\,\sup_{L_t}|A|$ is unbounded as $t\uparrow0$, so
the singularity is of Type~II.
\end{proof}

\begin{remark}[A Floer-theoretic proof of part \textup{(a)} under
\textup{(N)}]\label{rem:floer-alt}
In case of \textup{(N)}, part~\textup{(a)} of the Main Theorem can be proved in an alternative way from the results in the Floer theory by Imagi, Joyce, and Oliveira dos Santos \cite{IJO} without using Proposition~\ref{prop:rigidity}. We outline here the idea of an alternative proof following the technique for the identification in the case of exact flows developed in \cite[\S5.3]{LiSz}. Assume \textup{(N)}. Small parameters are chosen in the following order. First, for $n$ and $W_0=P_1\cup P_2$, take $s_W\in(0,1]$ so that $\max_j\operatorname{dist}(z,P_j)\ge s_W|z|$ for all $z\in\CC^n$. Note that such a choice is possible since $P_1\cap P_2=\{0\}$. Let also $\chi\in C^\infty(\RR)$ be a cut-off function satisfying $0\le\chi\le1$, $\chi=1$ for $t\le2$ and $\chi=0$ for $t\ge\frac52$; let $C_\chi$ be the constant of \eqref{eq:floercutoff} depending only on $n$ and $\chi$. Next, let $\epsilon$ be the one in Case~2 of the proof of Proposition~\ref{prop:endpoint}, and also so small that \[
  \epsilon\le\tfrac12,\qquad C_\chi\epsilon^2<s_W,\qquad
  n\arctan(C_\chi\epsilon^2)<\frac\pi4 .
\] Choose $\delta=\delta(\epsilon/2)$, $\kappa\in(0,\delta)$, and normalize the flow as in Case~2 of the proof of Proposition~\ref{prop:endpoint}; only after these choices is $i$ taken large.  Denote $L_i = r_i^{-1}(L_{t_i} - y_i) \to T^\kappa$ the sequence according to Proposition~\ref{prop:limits}. Like in its proof, look at the flows \[
  G^i_s=r_i^{-1}\bigl(L_{t_i+r_i^2s}-y_i\bigr),\qquad s\in[-1,1),
\] parametrized by $F^i_s$ with $G^i_0=L_i$.

\emph{Embeddedness.}  By Proposition~\ref{prop:compactness}(3) the
Gaussian densities $\Theta(G^i_s,x,r)$ converge to
$\Theta(T^\kappa,x,r)$ uniformly for $s\in[-1,1)$, the left end point
included, and $(x,r)$ in the compact set $\overline{B_5}\times\{1\}$.
With Proposition~\ref{prop:limits}(3) this gives
$\sup_{x\in\overline{B_5}}\Theta(G^i_{-1},x,1)\le2-\kappa/2$ for all
large $i$.  Fix such an $i$.  For $x\in\overline{B_5}$, Huisken's
monotonicity formula \textup{(T1)} with centre $(x,0)$ shows that
$s\mapsto\Theta(G^i_s,x,\sqrt{-s})$ is non-increasing on $[-1,0)$,
and its limit as $s\uparrow0$ is the number of preimages of $x$ under
$F^i_0$.  Hence
\[
  \#(F^i_0)^{-1}(x)\ \le\ \Theta(G^i_{-1},x,1)\ \le\ 2-\frac\kappa2\ <\ 2
  \qquad\text{for all }x\in\overline{B_5},
\]
so $F^i_0$ is injective on the preimage of $\overline{B_5}$.  Thus,
for every large but finite $i$, the Type~II slice $L_i$ is embedded
in $B_5$, although the flow itself is only assumed to be immersed.

\emph{Capping off with $W_0$.} By Proposition~\ref{prop:moving} with $\mu=1$, the full preimage of $A_{4,1}$ under $F^i_0$ consists of two $\epsilon^2$-graphs, one over each plane $P_j$ of $W_0$. Each of them is Lagrangian, hence of the form $\{x+J\nabla f_j(x)\}$ because $H^1(S^{n-1};\RR)=0$ for $n\ge3$; by \eqref{eq:pythagoras} and $\epsilon\le\frac12$, $f_j$ is defined on a domain of $P_j$ containing $P_j\cap A_{3,5/4}$, and in coordinates of $P_j$,
\[
  |x|^{-1}|\nabla f_j|+|D^2f_j|+|x||D^3f_j|\le\epsilon^2 .
\]
Normalize $f_j$ by an additive constant so that it vanishes at a point of the gluing annulus $G_j = P_j \cap \overline{A}_{5/2,2}$. Any two points in $G_j$ can be connected by a path in $G_j$ of length at most $8$, and since $|\nabla f_j| \le 3\epsilon^2$ there, $|f_j| \le 24\epsilon^2$. Letting $g_j = \chi(|x|) f_j$ on $P_j\cap A_{3,5/4}$ and $g_j=0$ on $P_j\setminus B_{5/2}$ gives $g_j=f_j$ for $|x|\le 2$ and hence
\begin{equation}\label{eq:floercutoff}
  |x|^{-1}|\nabla g_j|+|D^2g_j|\le C_\chi\epsilon^2
  \qquad\text{on }P_j\setminus\overline B_{5/4},
\end{equation}
with $C_\chi$ depending only on $n$ and $\chi$. Define $\Gamma_j=\{x+J\nabla g_j(x): x\in P_j, |x|> \frac{5}{4}\}$ and let $K_i = (L_i \cap B_2)\cup\Gamma_1 \cup \Gamma_2$. Again by \eqref{eq:pythagoras}, $|x|\le|x+J\nabla g_j(x)|\le(1+C_\chi^2 \epsilon^4)^{1/2} |x|$. Also by our choice of $\epsilon$ and our assumption $n\ge3$, $C_\chi\epsilon^2<\tan\frac\pi{12}$. Hence since $g_j=f_j$ when $|x|<2$, we obtain that $\Gamma_j\cap B_2$ is composed of points of $L_i$. The points of $L_i$ in $A_{2,3/2}$ lie on the graphs over base points for which
$|x|>\frac32(1+\epsilon^4)^{-1/2}>\frac54$, and thus belong to $\Gamma_1\cup\Gamma_2$. Furthermore,
$K_i\setminus B_3=W_0\setminus B_3$, because $g_j=0$ when $|x|\ge\frac52$ and
$\frac52(1+C_\chi^2\epsilon^4)^{1/2}<3$. Hence,
$K_i\cap B_2=L_i\cap B_2$ and
$K_i\setminus\overline B_{3/2}=(\Gamma_1\cup\Gamma_2)\setminus\overline B_{3/2}$.
The set $L_i\cap B_2$ has been proved to be embedded before; $\Gamma_j$'s are embedded graphs and $\Gamma_1\cap\Gamma_2=\emptyset$. Indeed,
$\operatorname{dist}(z,P_j)\le|\nabla g_j(x)|\le C_\chi\epsilon^2|z|$
for any $z=x+J\nabla g_j(x)\in\Gamma_j$, and $C_\chi\epsilon^2<s_W$. Therefore $K_i$ is a properly embedded Lagrangian manifold, equal to $L_i$ in $B_2$ and to $W_0$ outside $B_3$.

Let $i$ be large. The parameter points of $L_i\cap B_2$
belong to $\mathcal U_{\rm box}$.  So the real-valued primitive $\beta$ of
Lemma~\ref{lem:fibrebox}\textup{(c)}, corrected by the exact
expression accounting for translation by $y_i$, gives the real-valued primitive
\[
  \beta_i=r_i^{-2}\bigl(\beta(\cdot,t_i)-\ip{Jy_i}{F_{t_i}}\bigr)
\]
of $\lambda$ on $L_i\cap B_2$.
Form $\lambda$ is closed on $\Gamma_j$.  Because $\Gamma_j$ is a graph over $P_j\setminus\overline B_{5/4}$
for $n\ge3$ then $H^1(\Gamma_j;\RR)=0$. 
So $\lambda|_{\Gamma_j}=dh_j$.  
Gluing annulus is given by $\Gamma_j\cap B_2$, which is a graph over
$\{x\in P_j:|x|>\frac54,\ |x|^2+|\nabla f_j(x)|^2<4\}$.  It is intersected with each ray in $P_j$ by an interval since
the radial derivative of $|x|^2+|\nabla f_j|^2$ is $\ge2(1-\epsilon^4)|x|>0$.
This implies that $\Gamma_j\cap B_2$ is connected. 
So there exists a constant $a_j$ such that $\beta_i-h_j=a_j$ on $\Gamma_j\cap B_2$.
Since $\Gamma_1,\Gamma_2$ are disjoint, we can independently substitute $h_1$ with $h_1+a_1$
and $h_2$ with $h_2+a_2$.  So, we can obtain a single smooth primitive for $\lambda$ on $K_i$.
So the Lagrangian $K_i$ is globally exact.  For the grading, by
\eqref{eq:angleeq} the function $\theta_0+\mathfrak F(D^2g_j)$ is a
real-valued Lagrangian angle on $\Gamma_j$, and by
\eqref{eq:floercutoff}
$|\mathfrak F(D^2g_j)|\le n\arctan(C_\chi\epsilon^2)<\frac\pi4$.  By
Proposition~\ref{prop:pinching} the real-valued angle $\theta$ of $L_i$
satisfies $|\theta-\theta_0|<\frac\pi4$ on $L_i\cap B_5$ for large $i$.
Both parts on the gluing annulus produce the same orientation. For the oriented unit tangent $n$-vectors $\xi_{\rm in}$ and $\xi_{\rm out}$ of the inner part and of the outer graph oriented in the same way as $P_j$, one can say that $\Phi_0(\xi_{\rm in})=\cos(\theta-\theta_0)>0$ and $\Phi_0(\xi_{\rm out})=\cos\mathfrak F(D^2g_j)>0$, because $n\arctan(C_\chi\epsilon^2)<\frac\pi2$ and $|\theta-\theta_0|<\frac\pi2$. On the connected gluing annulus $\Gamma_j\cap B_2$, the two real lifts of the angle of the oriented Lagrangian differ from each other by an integer multiple of $2\pi$ whose absolute value is smaller than $\frac\pi2$; in particular, they are the same. As a result, $K_i$ admits the real angle equal to $\theta$ on $L_i\cap B_2$ and to $\theta_0+\mathfrak F(D^2g_j)$ on $\Gamma_j$. The fact that $g_j=0$ on both ends of the plane means that on both ends of the plane, this angle is $\theta_0$. Hence, the grading of $K_i$ is $\theta_0$ on both ends of the plane and there is no jump by integer between the two ends.

Thus $K_i$ is a closed, embedded, exact, graded, and asymptotically conical Lagrangian at all negative rates with cone $W_0$, and the gradings match up at both ends. Set $W_0 = U(\RR^n\cup \mathrm{diag}(e^{i\varphi_j})\RR^n)$ as in Lemma~\ref{lem:index}. Note that applying $U^{-1}$ removes the same constant $\arg \det_\CC U$ from the grading on both ends. Thus $U^{-1}K_i$ is asymptotic to $C = \Pi_0\cup\Pi_\varphi$, where $\Pi_0=\RR^n$ and $\Pi_\varphi=\mathrm{diag}(e^{i\varphi_j})\RR^n$, with gradings that again match at both ends. Furthermore, the grading limit at the end approaching $\RR^n$ is an integer multiple of $\pi$. Hence, by the conventions of \cite{IJO}, we add a single constant in $\pi\ZZ$ to the grading of $U^{-1}K_i$ to make this limit zero while keeping the difference of the two limits unchanged; this normalization is done only after matching the orientations above. From \cite[Corollary~2.18]{IJO} the difference between the two limits is either $\sum_j \varphi_j - \pi$ or $\sum_j \varphi_j - (n-1)\pi$. Therefore, $\sum_j\varphi_j\in \{\pi, (n-1)\pi\}$, or equivalently $k\in \{1, n-1\}$.

The argument uses \textup{(N)}, via Sections~\ref{sec:decay}--\ref{sec:centres}. Note however that Proposition~\ref{prop:rigidity} is valid without \textup{(N)}. This is why the proof of Proposition~\ref{prop:endpoint} relies on this proposition.
\end{remark}

\begin{corollary}[The Legendrian lift of the neck]\label{cor:legendrian}
Assume \textup{(S1)--(S4)}, let $z_m$, $t_m$, $\Lambda_m$ and $N_\infty$
be as in the proof of the Main Theorem, and let $\beta$ be the
real-valued primitive of Lemma~\ref{lem:fibrebox}\textup{(c)}.  Fix a
point $p_*\in N_\infty$ and a primitive $\beta_{N_\infty}$ of $\lambda$
on $N_\infty$, choose $p_m\in\Sigma$ with
$\Lambda_m(F_{t_m}(p_m)-z_m)\to p_*$, and let $q_m=(z_m,c_m)$ with
\[
  c_m=2\beta(p_m,t_m)-2\ip{Jz_m}{F_{t_m}(p_m)}
      -2\Lambda_m^{-2}\beta_{N_\infty}(p_*) .
\]
For $s\in\RR$ put $t=t_m+\Lambda_m^{-2}(s+1)$ and consider the contact
rescalings of the Legendrian lift, written in the uncentred coordinates
$(x,\mathsf Z)$ of the chart $U_0$ from Lemma~\ref{lem:fibrebox}\textup{(b)},
\[
  \widehat G^m_s=\mathrm{dil}_{\Lambda_m}\circ\Upsilon_{q_m}\circ
  \widehat F_t=\bigl(\Lambda_m(F_t-z_m),\ 2\beta^m_s\bigr),\qquad
  \beta^m_s=\Lambda_m^2\bigl(\beta_t-\ip{Jz_m}{F_t}-\tfrac12c_m\bigr).
\]
Then $\widehat G^m_s$ converges locally smoothly in
$\mathrm{Heis}_n=\CC^n\times\RR$, uniformly for $s$ in compact subsets
of $\RR$, to
\[
  \widehat N_s(p)=\bigl(p,\ 2\beta_{N_\infty}(p)-4\theta_0(s+1)\bigr),
  \qquad p\in N_\infty .
\]
More precisely, for every compact $K\subset\CC^n$, every compact
interval $\mathcal I\subset\RR$ and every $l$, for large $m$ and all $s\in\mathcal I$
the full preimage of a neighbourhood of $K$ under $\Lambda_m(F_t-z_m)$
lies in $\mathcal U_{\rm box}$ (with the corresponding lifted points
lying inside the moving-centre contact chart around $q_m$, since
$\widehat F_{t_m}(p_m)\to q_0$ and hence $q_m\to q_0$ by
Lemma~\ref{lem:fibrebox}\textup{(b)}) and is the normal graph over an
open subset of $N_\infty$ of a section whose $C^l$ norm tends to zero,
and the functions $\beta^m_s$, transplanted to $N_\infty$ by this graph,
converge in $C^l$ to $\beta_{N_\infty}-2\theta_0(s+1)$.

The limit $\widehat N$ is an eternal solution of the Legendrian mean
curvature flow in $\mathrm{Heis}_n$: it is the Legendrian lift of the
Lawlor neck $N_\infty$, moving in the Reeb direction with the constant
velocity $-4\theta_0\,\partial_{\mathsf z}$.  Its restriction to $s<0$
is an ancient solution whose projected blow-down is the pair $W_0$ with equal
angles $\theta_0$, and it is the solution described in
\cite[Theorem~B and Theorem~5.3(b)]{PIII}.  In particular, the projected
blow-down of the limit along the sequence constructed here is $W_0$
(compare \cite[Corollary~6.12(c)]{PIII}, which assumes a two-plane
blow-down for limits taken at past curvature-maximum points).
\end{corollary}

\begin{proof}
Since the neck $N_\infty$ is diffeomorphic to $S^{n-1}\times\RR$ and $n\ge 3$, we have $H^1(S^{n-1}\times\RR;\RR)=0$, so the closed form $\lambda|_{N_\infty}$ has a primitive $\beta_{N_\infty}$. Let $\mathcal I=[s_-,s_+]$ with $s_- \le -1 \le s_+$, and let $K \subset \CC^n$ be compact.

\emph{Projections.} We use the time translation from Lemma~\ref{lem:typeII}. Set $r_m=\Lambda_m^{-1}$ and apply Proposition~\ref{prop:compactness} with $A=s_+-s_-+2$ to the triples $(z_m,\,t_m+(s_--1)r_m^2,\,r_m)$. The required condition $t_m+(s_++2)r_m^2\le0$ holds for large $m$, since $\Lambda_m\sqrt{-t_m}\to\infty$. The slice at $s-s_-+1$ of the corresponding flow is $\Lambda_m(L_{t_m+\Lambda_m^{-2}(s+1)}-z_m)$. The compact subinterval of $(-1,A)$ corresponding to $\mathcal I$ is $[1,A-1]$. A further subsequence of any subsequence of $(G^m_s)$ has a static limit, which is $[N_\infty]$, because of the slice at $s=-1$. Hence, by Proposition~\ref{prop:compactness}(4), for large $m$ and for $s\in\mathcal I$, the full preimage of a neighbourhood of $K$ under $G^m_s=\Lambda_m(F_t-z_m)$ is the normal graph over an open subset of $N_\infty$ of a section $u^m_s$ such that $\sup_{s\in\mathcal I}\|u^m_s\|_{C^l}\to 0$. The mean curvature of $G^m_s$ converges to zero uniformly on these sets. The velocity vector of the graph point over a fixed point of $N_\infty$ is normal to $N_\infty$, and its component normal to the graph is the mean curvature; so this velocity tends to zero uniformly as well. Moreover, the parameters under consideration satisfy the inequalities $|F_t(p)|\le |z_m|+C\Lambda_m^{-1}$ and $t_m+(s_-+1)\Lambda_m^{-2}\le t<0$. Thus, for sufficiently large $m$, these parameters belong to $\mathcal U_{\rm box}$, where $\beta^m_s$ is defined.

\emph{The heights.} By virtue of~\eqref{eq:liftsym}, $\beta^m_s$ is a primitive of $\lambda$ on $G^m_s$, and $2\beta^m_s$ is the height of $\widehat G^m_s$. By virtue of~\eqref{eq:trajectory}, as $dt=\Lambda_m^{-2}ds$, along a curve of parameter points having image $x(s)$ in $G^m_s$, we obtain
\begin{equation}\label{eq:betam}
  \frac{d}{ds}\beta^m_s=\ip{Jx}{\dot x}-2\theta .
\end{equation}
Let $K'\subset N_\infty$ be a compact, connected, smooth domain with boundary containing $p_*$ and $N_\infty\cap K$. In particular, $K'$ has finite intrinsic diameter. Denote by $b^m_s$ the transplantation of the function $\beta^m_s$ to $K'$ through the graph of $u^m_s$. Then
$db^m_s=(\mathrm{id}+u^m_s)^*\lambda$ converges to
$\lambda|_{N_\infty}=d\beta_{N_\infty}$ in $C^{l-1}(K')$ uniformly for $s\in\mathcal I$. By Proposition~\ref{prop:pinching}, $\theta\to\theta_0$ uniformly on the set of parameter points considered. Using~\eqref{eq:betam} on the graph point over $p_*$ whose velocity tends to zero, we see that $\frac{d}{ds}b^m_s(p_*)\to-2\theta_0$ uniformly on $\mathcal I$. By \eqref{eq:gradf}, $|\nabla\beta^m_s|\le|x|$. Since $G^m_{-1}(p_m)\to p_*$, this gradient bound gives $b^m_{-1}(p_*)-\beta^m_{-1}(p_m)\to0$, whereas $\beta^m_{-1}(p_m)=\beta_{N_\infty}(p_*)$ due to the choice of $c_m$. Therefore,
$b^m_s(p_*)\to\beta_{N_\infty}(p_*)-2\theta_0(s+1)$ uniformly on $\mathcal I$. Since $K'$ is connected, we infer that
$b^m_s\to\beta_{N_\infty}-2\theta_0(s+1)$ in $C^l(K')$, uniformly for $s\in\mathcal I$.

\emph{The limit.} Note that the contact form annihilates the map
$\widehat N_s$, which has zero mean curvature and angle $\theta_0$.
Moreover, the contact form evaluates to $-2\theta_0$ on
$\partial_s\widehat N$ according to \eqref{eq:reebspeed}. Its
projection is the properly embedded neck $N_\infty$, which satisfies the
area bound \eqref{eq:C0} and has blow-down $W_0$. So
$\widehat N_s$, $s<0$, is an ancient solution in the sense of
\cite[Definition~2.1]{PIII} with a two-plane blow-down of equal angles.
It is described as in \cite[Theorem~5.3(b)]{PIII}, that is, the slice
$s=-1$ is vertically translated by $-4\theta_0(s+1)$. The height
coordinate along Reeb fibres of $\mathsf N$ has period
$\Lambda_m^2c_{\rm fib}\to\infty$ (metric length
$\frac12\Lambda_m^2c_{\rm fib}\to\infty$) in the rescaled picture, hence
the limit lies in $\mathrm{Heis}_n$ itself.
\end{proof}

\begin{remark}[Role of the hypotheses]\label{rem:used}
Neither exactness nor almost calibration of $L_t$ is assumed. Rationality enters only through the Legendrian lift of Section~\ref{ss:lift}: the rational lift makes the lifted flow live in a compact nilmanifold, bringing in the structure and regularity theory of \cite{PI,PIIA,TP}, which in turn furnishes the terminal Reeb fibre box and the real-valued primitive of Lemma~\ref{lem:fibrebox} used both in Corollary~\ref{cor:osc} and in the two-point comparison of Proposition~\ref{prop:decay}. Zero Maslov class enters through the real-valued angle via Lemma~\ref{lem:lattice}, the lift, and Proposition~\ref{prop:pinching}. Assumption \textup{(S3)} is employed in two places: once in Lemma~\ref{lem:fibrebox}, where it ensures via \cite[Corollary~4.9]{TP} that the terminal contact density over the singular point is concentrated at a single point of the Reeb fibre, and once in Proposition~\ref{prop:regular}. The identification of the limit uses the theorem of Li and Wang \cite{LiWa} for a single cycle at a time, together with the explicit description of Lawlor necks from \cite{La}; once the limit is identified, \cite{PIII} applies to the smooth limit (Corollary~\ref{cor:legendrian}). For $n\ge4$, the proof also uses Proposition~\ref{prop:rigidity}, which rules out the middle indices $2\le k\le n-2$ using the torus calibrations of Morgan and Nance \cite{Na}, the expansion at infinity of J.~Lee \cite{JLee}, analyticity at infinity \cite{IJO}, and Almgren's regularity theorem \cite{DLS}. The main proofs use no Lagrangian Floer theory, although a Floer-theoretic variant of the proof of part~\textup{(a)} under hypothesis \textup{(N)} is outlined in Remark~\ref{rem:floer-alt}.
\end{remark}

\section*{AI declaration}
Large language models were used in preparing this paper.
The authors take full responsibility for its content.

\end{document}